\documentclass[a4paper,10pt]{amsart}
\usepackage[utf8]{inputenc}
\usepackage{amsthm}
\usepackage{amsmath}
\usepackage{comment}
\usepackage{bm}
\usepackage{amsfonts}
\usepackage{amssymb}
\usepackage{mathtools}
\usepackage{stmaryrd}
\usepackage{mathrsfs}
\usepackage{setspace}
\usepackage[dvipsnames]{xcolor}
\usepackage{textgreek}
\usepackage{todonotes}
\usepackage{caption}
\usepackage{tikz}
\usepackage{pgfplots}
    \pgfplotsset{
        compat=1.15,
        width=8cm,
    }
\usepackage[a4paper, left=2.8cm, right=2.8cm, top=3cm, bottom=3cm]{geometry}

\usepackage{thmtools} 
\usepackage{bm}
\usepackage{keyval}
\allowdisplaybreaks
\usepackage{esint}

\usepackage[pdfdisplaydoctitle,colorlinks,breaklinks,urlcolor=blue,linkcolor=blue,citecolor=blue]{hyperref} 
\mathtoolsset{showonlyrefs}

\newcommand{\R}{\mathbb{R}}

\newcommand{\n}{n} 
\newcommand{\Z}{\mathbb{Z}}

\newcommand{\T}{\mathcal{T}}

\newcommand{\one}{\mathbf{1}}

\DeclareMathOperator{\supp}{supp}

\newcommand{\dd}{\,\mathrm{d}}

\newcommand{\EE}{\mathbb{E}}

\newcommand{\NN}{\mathbb{N}}

\newcommand{\PP}{\mathbb{P}}
\newcommand{\QQ}{\mathbb{Q}}
\newcommand{\RR}{\mathbb{R}}

\newcommand{\TT}{\mathbb{T}}

\newcommand{\ZZ}{\mathbb{Z}}

\newcommand{\cH}{\mathcal{H}}

\newcommand{\vertiii}[1]{{\left\vert\kern-0.25ex\left\vert\kern-0.25ex\left\vert #1 
    \right\vert\kern-0.25ex\right\vert\kern-0.25ex\right\vert}}

\numberwithin{equation}{section}
\newtheorem{theorem}{Theorem}[section]

\newtheorem{definition}[theorem]{Definition}

\newtheorem{cor}[theorem]{Corollary}

\newtheorem{lemma}[theorem]{Lemma}

\newtheorem{proposition}[theorem]{Proposition}

\newtheorem{rmk}[theorem]{Remark}

\newtheorem{problem}[theorem]{Question}

\colorlet{RED}{red}
\theoremstyle{definition}
\newtheorem{assumption}[theorem]{Assumption}

\newtheorem{example}[theorem]{Example}

\title[Transport by Rough Ornstein-Uhlenbeck Flows]{Transport by Rough Ornstein-Uhlenbeck Flows: Well-Posedness and Turbulent Properties}

\author[E. Luongo]{Eliseo Luongo}
\address{Dipartimento di Matematica, Politecnico di Milano, Via E. Bonardi 9, 20133 Milano, Italy} 
\email{eliseo.luongo@polimi.it}
\author[U. Pappalettera]{Umberto Pappalettera}
\address{Departement Mathematik und Informatik, Universit\"at Basel, Spiegelgasse 1, CH-4051 Basel, Switzerland.} 
\email{umberto.pappalettera@unibas.ch}

\keywords{Transport equation, Ornstein-Uhlenbeck, pathwise well-posedness, path-by-path ill-posedness, anomalous regularization, anomalous dissipation, particle dispersion}
\date\today

\begin{document}

\begin{abstract}
We study the transport equation on the $d$-dimensional torus driven by stationary, spatially homogeneous, incompressible, Gaussian velocity fields whose Fourier modes evolve as Ornstein-Uhlenbeck processes.
The velocity field is rough in space, being either H\"older continuous or distribution-valued.
Under explicit conditions on the decorrelation rates of the Fourier modes, we prove strong existence and pathwise uniqueness of adapted weak solutions. We then show that these solutions exhibit several features of turbulent transport.

First, we show that the solutions satisfy anomalous Sobolev regularization estimates, recovering the regularization exponents of the associated white-in-time Kraichnan model. 

Then, we connect the anomalous regularization of the transport equation to anomalous dissipation and almost-sure path-by-path non-uniqueness, proving these two properties for our model. Therefore, our well-posedness result provides uniqueness in a setting where the corresponding random PDE is ill-posed.

Finally, if the Ornstein-Uhlenbeck velocity field is continuous, we link the transport equation to the corresponding particle evolution and establish, via the anomalous regularization properties of the former, quantitative particle separation estimates and almost-sure ODE non-uniqueness for the latter.
\end{abstract}

\maketitle
\tableofcontents

\section{Introduction}
Let $\TT^d:=(\R/2\pi\Z)^d$ be the $d$-dimensional torus, with $d\geq2$. In this paper we study the transport equation
\begin{equation}\label{eq:TE}\tag{TE}
 \begin{cases}
  \mathrm d\theta+u\cdot\nabla\theta\,\mathrm dt=0,
  \\
  \theta|_{t=0}=\theta_0\in L^2_x,
 \end{cases}
\end{equation}
where $u$ is a stationary, spatially homogeneous, divergence-free Gaussian velocity field, whose Fourier coefficients are Ornstein-Uhlenbeck processes with noise intensity and decorrelation rate depending on the Fourier mode. The velocity field is almost surely continuous in time and rough in space, with less than one space derivative. We point out that $u$ may be either H\"older continuous or distribution-valued in space.

Gaussian velocity fields with finite decorrelation times have a long history as \emph{synthetic} models of turbulent transport \cite{chertkov1996nonuniversality,antonov1999anomalous,adzhemyan2002anomalous,chaves2003lagrangian,wang2026space, maurelli2026}.
These models allow us to investigate how spatial roughness and temporal memory affect scalar transport and particle dispersion.
For a large family of noise covariances and decorrelation rates, here we establish \emph{anomalous} properties for \eqref{eq:TE}, including Sobolev regularization and dissipation of the $L^2_x$ norm, together with pathwise uniqueness in a suitable class of adapted solutions.

A fundamental benchmark for our results is the Kraichnan model for turbulence \cite{Kr68}, in which the advecting velocity is Gaussian and white-in-time. 
More precisely, choose a subset $\Z^d_+ \subset \Z^d_0 := \Z^d \setminus \{0\}$ containing exactly one representative for each pair $\{k,-k\}$ and define $\Z^d_- := \Z^d_0 \setminus \Z^d_+$.
For each $k \in \Z^d_0$ choose a real orthonormal basis of $k^\perp$, denoted $\{a_{k,\ell}\}_{\ell=1,\dots,d-1}$, and define the divergence-free fields
\begin{align}
 \sigma_{k,\ell}(x) := 
 \begin{cases}
 a_{k,\ell}\cos(k\cdot x), \quad k \in \Z^d_+,
 \\
 a_{k,\ell}\sin(k\cdot x), \quad k \in \Z^d_-,
 \quad
 \end{cases}
 x \in \TT^d.
\end{align}
Assume that the noise is spatially homogeneous, namely the coefficients $\{a_{k,\ell}\}_{k,\ell}$ and the intensity $\{q_{k,\ell}\}_{k,\ell}$ of the noise acting at each Fourier component $(k,\ell)$ satisfy
\begin{align} \label{eq:assumption.coefficients.noise.homogen}
a_{-k,\ell}=a_{k,\ell}, \quad q_{-k,\ell}=q_{k,\ell} \geq 0, \quad \forall k \in \Z^d_0, \quad \forall \ell \in \{1,\dots,d-1\}.
\end{align} 
The corresponding (stochastic) transport equation, interpreted
in the Stratonovich sense, is 
\begin{align} \label{eq:STE} \tag{STE}
  \begin{cases}
  \mathrm{d} \bar\theta + \sum_{\ell=1}^{d-1}\sum_{k \in \Z^d_0} \sigma_{k,\ell} \cdot \nabla \bar\theta \, \circ \sqrt{q_{k,\ell}} \dd W^{k,\ell} = 0,
  \\
  \bar\theta|_{t=0} = \theta_0 \in L^2_x,
  \end{cases}
\end{align}
where $\{W^{k,\ell}\}_{k,\ell}$ is a family of i.i.d. Brownian motions defined on a common filtered probability space $(\Omega,\mathcal{F},\{\mathcal{F}_t\}_{t\geq 0},\PP)$ satisfying the usual conditions. Solutions of \eqref{eq:STE} are meant in the standard analytically weak, probabilistically strong sense.

The rough isotropic model of \cite{Kr68} corresponds to the choice
\begin{equation}\label{eq:coefficients.q.Kraichnan}
 q_{k,\ell}=|k|^{-d-2\alpha},
 \qquad \alpha\in(0,1).
\end{equation}
This condition implies that almost every realization of the driving noise in \eqref{eq:STE} has $C^{\alpha'}_x$ space regularity at every fixed time for each $\alpha'<\alpha$, and no better. Gaussianity and delta-correlation in time yield closed equations for quantities such as the self-correlation of $\bar\theta_t$, and allow the description of the $n$-point motion of particles advected by the ``velocity'' $\mathrm{d}W$.
These features make the Kraichnan model particularly amenable to analytical investigation, and underlie the classical studies of physicists \cite{Kr68,kraichnan1994anomalous,gawedzki1995anomalous, bernard1998slow}.
More recent mathematical works on the Kraichnan model, either on the torus or in the full space, have rigorously established well-posedness in suitable classes of adapted solutions of \eqref{eq:STE}, anomalous Sobolev and Besov regularization, and dissipation of the $L^2_x$ norm \cite{le2002integration,rowan2024anomalous, GaGrMa26,drivas2025anomalous,Rowan25OC}.
In particular, for zero-mean initial data $\theta_0$, solutions satisfy regularization estimates of the form
\begin{equation}\label{eq:white_reg}
 \EE\left[\int_0^T\|\bar\theta_t\|_{V}^2
 \,\mathrm dt\right]
 \lesssim (1+T)\|\theta_0\|_{L^2_x}^2,
 \quad \text{with }V= \dot{H}^{1-\alpha-\delta}_x, \quad \forall \delta>0,
\end{equation}
and, for non-constant $\theta_0$ and $T>0$,
\begin{equation}\label{eq:white_diss}
 \EE\left[\|\bar\theta_T\|_{L^2_x}^2\right]
 <\|\theta_0\|_{L^2_x}^2.
\end{equation}
These properties are anomalous with respect to transport driven by a smooth, incompressible velocity field, since the latter preserves the $L^2_x$ norm and does not allow any Sobolev regularization of the solutions. 

However, the white-in-time assumption is only a mathematical idealization: turbulent velocities have finite, scale-dependent decorrelation times, see for instance \cite{shraiman2000scalar, falkovich2001particles}. Moreover, a white-in-time velocity is a distribution in time, rather than a function. In particular, it has formally infinite kinetic energy at every time\footnote{
Clearly, the same infinite energy objection to this model applies in the regimes in which $u$ is only a distribution with respect to space (with continuous-in-time trajectories). On the other hand, low space regularity is only \emph{one possible} subcase of our general setting, with independent mathematical interest, and is not a necessary requirement of the model (as opposed to the white-in-time assumption in the Kraichnan model). 
}.   
Dropping this assumption can affect scaling exponents \cite{chertkov1996nonuniversality} and Lagrangian particle dispersion \cite{chaves2003lagrangian, eyink2013suppression}. 
It is therefore natural to ask which of the properties above survive when temporal correlations of the velocity field are introduced in the model.

Another natural reason to consider \eqref{eq:TE} with random velocity $u$ is to investigate the typical behavior of transport by rough velocity fields, using randomness as a proxy for ``genericity''. Indeed, in recent years many works have constructed explicit examples of deterministic rough velocity fields exhibiting particular turbulent phenomena (cf. \autoref{ssec:biblio} for a more detailed discussion); however, how generic these phenomena are remains currently not well understood.
Furthermore, prescribing an explicit random, stationary velocity field for \eqref{eq:TE} also provides a tractable mathematical setting where one can study which statistics of the flow are sufficient to ``produce'' turbulent transport.

In this work, we replace each white-noise component of \eqref{eq:STE} with an Ornstein-Uhlenbeck process
\begin{align} \label{eq:ukj}
    \mathrm{d} u^{k,\ell} = - \lambda_{k,\ell} u^{k,\ell} \dd t + \lambda_{k,\ell} \sqrt{q_{k,\ell}} \dd W^{k,\ell},
\end{align}
where $\lambda_{k,\ell}^{-1}$ is the correlation time of the Fourier mode $(k,\ell)$, and we assume
\begin{align} \label{eq:assumption.coefficients.rate.homogen}
\lambda_{k,\ell}=\lambda_{-k,\ell}>0, \quad \forall k \in \Z^d_0, \quad \forall \ell \in \{1,\dots,d-1\}.
\end{align}
We then consider the resulting velocity field
\begin{align} \label{eq:u}
    u := \sum_{\ell=1}^{d-1}\sum_{k \in \Z^d_0}  u^{k,\ell} \sigma_{k,\ell}.
\end{align}
Since we will not take the decorrelation rates $\{\lambda_{k,\ell}\}_{k,\ell}$ to infinity at fixed $(k,\ell)$, the choice of the initial conditions $\{u^{k,\ell}_0\}_{k,\ell}$ does matter.  
Throughout the paper we use a stationary initialization, namely we suppose that the initial conditions $u^{k,\ell}_0$ are $\mathcal{F}_0$-measurable, mutually independent and independent of $\{W^{k,\ell}\}_{k,\ell}$, and distributed as $u_0^{k,\ell}\sim \mathcal N\!\left(0,\frac{\lambda_{k,\ell}q_{k,\ell}}{2}\right)$. 
Consequently, 
\begin{align}
 \EE[u^{k,\ell}_tu^{k',\ell'}_s]
 =\delta_{k,k'}\delta_{\ell, \ell'}\frac{\lambda_{k,\ell}q_{k,\ell}}{2}
       e^{-\lambda_{k,\ell}|t-s|},   
\end{align}
and the process $u$ is stationary.

One important observation is that the Ornstein-Uhlenbeck modelling choice effectively ``trades'' space regularity with time regularity of $u$, and in particular the spatial regularity of $u$ is directly influenced by the time decorrelation rates $\lambda_{k,\ell}$. To see this, consider for instance the isotropic Kraichnan spectrum \eqref{eq:coefficients.q.Kraichnan} and the power law choice of decorrelation rates
\begin{align} \label{eq:coefficients.lambda.Kraichnan}
\lambda_{k,\ell} :=|k|^\tau, \quad \tau \in \R.
\end{align}
Then, by stationarity,
\begin{align} \label{eq:variance.stationary}
    \EE\left[|u^{k,\ell}_t|^2\right]
    =
    \frac{\lambda_{k,\ell}q_{k,\ell}}{2} \sim |k|^{-d-2\alpha+\tau},
\end{align}
and thus the velocity $u$ has regularity 
\begin{align} \label{eq:regularity.OU.Kraichnan}
 u\in L^p_\omega C_t C_x^{\alpha-\tau/2-\delta},
 \quad
 \forall p<\infty,\quad \forall\delta>0.
\end{align}
Similarly, different choices of parameters $\{\lambda_{k,\ell}\}_{k,\ell}$ may result in a different regularity of $u$. We point out that, in the present work, we will not restrict ourselves to the particular choice \eqref{eq:coefficients.lambda.Kraichnan} or to the exactly isotropic case \eqref{eq:coefficients.q.Kraichnan}; cf. the more general \autoref{ass:concrete} below.

\subsection{Objectives of this work}
Here we are interested in understanding when the transport equation \eqref{eq:TE} with \emph{random} drift $u$ admits some form of well-posedness, and if this is the case, if its solution satisfies the analog of \eqref{eq:white_reg} and \eqref{eq:white_diss}, namely if there exists some regularity space $V$ such that, for every zero-mean $\theta_0 \in L^2_x$
\begin{align} \label{eq:corr_anomalies}
\mathbb{E}\left[\int_0^T \|\theta_t\|_V^2 \dd t\right] \lesssim (1+T)\|\theta_0\|_{L^2_x}^2,
\end{align}
and for $T \in (0,\infty)$ and non-constant $\theta_0 \in L^2_x$
\begin{align} \label{eq:corr_anomalies2}
    \EE\left[\| \theta_T \|_{L^2_x}^2\right] < \|\theta_0\|_{L^2_x}^2.
\end{align}

Let us point out that a solution to \eqref{eq:TE} implicitly requires the product $u \cdot \nabla \theta= \mathrm{div}(u\theta)$ to be a well-defined distribution. For example, in the particular setting of isotropic Kraichnan model \eqref{eq:coefficients.q.Kraichnan} with power law decorrelation rates \eqref{eq:coefficients.lambda.Kraichnan}, the choice of $V = \dot{H}^{1-\alpha-\delta}_x$, $\delta>0$ and \eqref{eq:regularity.OU.Kraichnan} already imposes the constraint $\tau < 2$. This observation highlights the fact that decorrelation cannot be arbitrarily fast and suggests that the regularization space $V$ should in fact play a role in the well-posedness theory of \eqref{eq:TE}.
This will be particularly evident in regimes for which $u$ is only a distribution in space.

Inspired by the recent works on the white-in-time Kraichnan model, following the seminal work by Coghi and Maurelli on the two-dimensional stochastic Euler equations \cite{CoMa23}, we identify a condition on the noise covariance $Q$ and the regularization space $V \hookrightarrow L^2_x$ (see \autoref{ass:Q.E.V}) that allows one to interpret well-posedness of \eqref{eq:TE} and anomalous regularization as two tightly connected phenomena. The condition is based on the norm in $V$ being a \emph{coercive} quantity for the It\=o-Stratonovich corrector appearing in the white-in-time equation \eqref{eq:STE}.  

Moving to the time correlated equation \eqref{eq:TE}, and in view of the discussion above, here we are interested in addressing the following:
\begin{problem} \label{problem.Q}
 Given a suitable noise covariance $Q$ and regularization space $V \hookrightarrow L^2_x$, what are sufficient conditions on the time decorrelation coefficients $\{\lambda_{k,\ell}\}_{k,\ell}$ such that solutions of \eqref{eq:TE} are unique in a suitable sense? Does the unique solution satisfy \eqref{eq:corr_anomalies}-\eqref{eq:corr_anomalies2}?
\end{problem}

From a mathematical point of view, the most relevant and interesting scenario is that in which \eqref{eq:TE} admits non-unique weak solutions, say for almost every realization of the velocity field $u$, but nonetheless we can select a \emph{unique} solution satisfying additional probabilistic features. 

In fact, we provide in \autoref{sec:main_results} sufficient conditions on the decorrelation rates under which \eqref{eq:TE} admits pathwise uniqueness and probabilistically strong existence of solutions in a space of \emph{adapted} functions of $L^2_{\omega,t} V$ regularity, cf. \autoref{ass:concrete} and \autoref{thm:well-posedness} for precise statements. 

As a byproduct of the $L^2_{\omega,t} V$ regularity, we show that these solutions also satisfy the expected dissipation of the $L^2_x$ norm stated in \eqref{eq:corr_anomalies2}, and can be recovered by the (unique) vanishing-diffusivity limit, see \autoref{thm:diss} and \autoref{prop:strong_existence}. 
Moreover, we provide a probabilistic well-posedness result for \eqref{eq:TE} in regimes where the random PDE obtained by fixing the velocity realization has non-unique \emph{path-by-path} weak solutions (\autoref{thm:path-by-path}). The latter can also be interpreted as a selection principle for \eqref{eq:TE}. 

Next, when the velocity field $u$ has spatially continuous paths, namely when the decorrelation rate is not too fast, it is natural to ask:
\begin{problem}
Do these ``Eulerian'' anomalous properties of \eqref{eq:TE} also have ``Lagrangian'' counterparts?
\end{problem}

We obtain a quantitative separation for two diffusive particles advected by $u$
\begin{align}
    \mathrm{d} X^\kappa_t = u(t,X^\kappa_t)\dd t + \sqrt{2\kappa} \dd B_t
\end{align}
initially released from the same point, uniformly as their molecular diffusivity vanishes. 
This corresponds to an analog of Richardson's law for particle dispersion \cite{richardson26}, see \autoref{thm:particle.separation}.
Moreover, we show non-uniqueness for the associated ODE 
\begin{align}
    \dot X_t = u(t,X_t),
\end{align}
almost surely for almost every initial condition $X_0 \in \TT^d$.
Nevertheless, the joint law of the velocity field and a diffusive particle has a unique zero-noise limit (\autoref{thm:particle.diffuse.limits}).
Furthermore, its conditional trajectory laws remain nontrivial, providing a quantitative form of spontaneous stochasticity  \cite{drivas2017lagrangian,drivas2024statistical,mailybaev2026renormalization}. 
More generally, for every integer $n\geq1$, we identify the unique zero-noise joint limit of the velocity and the diffusive $n$-point motion, in which the particles remain independent conditionally on the velocity; see \autoref{lem:particle.joint.limits}.
We refer to \autoref{sec:main_results} for additional details and for the precise statements of our results.  

\subsection{Methodology} \label{ssec:methodology}

The proof of the well-posedness and the anomalous regularization for \eqref{eq:TE} is based on the \emph{perturbed test function method} \cite{papanicolaou1977martingale, kushner1984approximation} applied to a suitable ``energy'', i.e. the square of a suitable negative Sobolev norm of a solution. 
The particular choice of the energy is suggested by previous anomalous regularization results for the white-in-time model \eqref{eq:STE}.
A finite number of correctors reintroduce the coercive covariance term of \eqref{eq:STE} in the It\=o Formula for the corrected energy, up to error terms (generated by the temporal correlation) that can be absorbed in the coercive term.
We refer to \autoref{ssec:abstract.setting} for more details.

For the other results, the key properties we use are the transport structure of the equation, boundedness of the solution map, and compactness of the embedding $V\hookrightarrow L^2_x$. 
The fundamental observation is that  compactness of the embedding $V \hookrightarrow L^2_x$ forces every sufficiently numerous orthonormal family $\{e_1,\dots,e_m\} \subset L^2_x$ to dissipate an arbitrarily large fraction of their initial energy at time $T$, on average. Indeed, compactness makes the total energy outside a large, but finite dimensional subspace small after integration with respect to time.
Writing $S_T$ for the solution operator of \eqref{eq:TE}, this yields
\begin{align}
    \frac1m \sum_{j=1}^m \EE \left[\|S_T e_j \|_{L^2_x}^2 \right]\to 0,
    \quad
    \mbox{as}\quad m\to \infty, 
\end{align}
uniformly over all orthonormal families
$\{e_1,\dots,e_m\}\subset L^2_x$.

We then apply this general observation to show $\PP$-almost sure dissipation for all continuous non-constant initial conditions, and dissipation in expectation for all non-zero initial conditions with zero spatial mean, by using two different short algebraic arguments.

Once anomalous dissipation is available, the proof of path-by-path non-uniqueness relies on ideas from \cite{DrElIyJe22,CoCrSo23} and consists in applying the solution map associated with a time reversal of the velocity field. Since the corresponding scalar may fail to be adapted to the filtration $\{\mathcal{F}_t\}_{t\geq 0}$ we need a pathwise realization of the solution operator, given by \autoref{lem:pathwise.contraction}.

When $u$ is spatially continuous, we give a lower bound on particle separation by introducing a suitable approximation of the identity on the torus (the so-called Fej\'er kernel) that can be written as a weighted sum of orthonormal cosine functions. Applying a weighted version of the observation above, we deduce an upper bound on the expectation of this Fej\'er kernel that, as a consequence, gives an upper bound on the probability that two particles are close, proving our quantitative result on particle separation. 
The latter also implies the existence of infinitely many trajectories solving the ODE and a form of spontaneous stochasticity.

We conclude remarking that the methodology just outlined fits well under a more general abstract framework (see \autoref{ssec:abstract.setting}), and we expect that this approach can be used to transfer properties of other white-in-time models to their time-correlated counterparts. We refer to \autoref{ssec:other.models} for concrete candidates and additional details.

\subsection{Bibliographic discussion} \label{ssec:biblio}
Passive scalar transport provides a simplified setting in which to study fluid dynamics.
Obukhov and Corrsin \cite{oboukhov1949structure,corrsin1951spectrum} relate the spectrum of the passive scalar to the spatial regularity of the advecting velocity field, and predict a transfer of energy towards small spatial scales, with a dissipation rate that remains positive as molecular diffusivity vanishes.
At the Lagrangian level, Richardson's law \cite{richardson26} describes the separation of particles that are initially located close to each other.
The connection between scalar dissipation and the persistence of randomness in particle trajectories is made precise by the Lagrangian fluctuation-dissipation relation of Drivas and Eyink \cite{drivas2017lagrangian}.

Following the classical statistical approach to turbulence, one can introduce synthetic models by prescribing a random advecting velocity field which is homogeneous in space and stationary in time: we mention, among others, the works \cite{taylor1935statistical,kolmogorov1941local,majdaKramer1999,shraiman2000scalar,falkovich2001particles}.
A particularly popular model for investigating turbulent phenomena is the white-in-time Kraichnan model \cite{Kr68}.
The mathematical study of the associated Lagrangian dynamics led to the notion of generalized flows \cite{e2000generalized} and stochastic flows of kernels \cite{le2002integration,LeJRai2004}. 
More recently, starting from \cite{CoMa23}, several works have studied anomalous dissipation and regularization by Kraichnan noise, including for nonlinear equations, compressible or anisotropic velocities, and equations with stretching \cite{rowan2024anomalous,bagnara2024anomalous,JiaLuo2025,JiaLuo2026,CrLuPa25,Rowan25OC,galeati2026anomalous,LuTa26}.
In particular, \cite{Rowan25OC} uses anomalous regularization and dissipation to derive an Obukhov-Corrsin spectrum for the forced version of \eqref{eq:STE}.

Meanwhile, starting from \cite{DrElIyJe22}, a series of works has constructed deterministic, spatially rough velocity fields exhibiting anomalous dissipation and related phenomena \cite{CoCrSo23, ElLi23+, ArVi23+, BuSzWu23+, JoSo24+,hess2025turbulent, BuSzWu26}. 
These results reach the Obukhov-Corrsin threshold allowing energy non-conservation, and establish non-selection of vanishing-diffusivity limits.

The problem of understanding to what extent these turbulent phenomena are generic is getting increasing attention.
Indeed, Rowan constructed in \cite{rowan2024anomalous} three families of time-correlated velocity fields that do not induce anomalous dissipation, although their formal white-in-time limits exhibit this property.
Moreover, the results of \cite{bagnara2026regularity} show that spatial roughness alone does not imply the expected turbulent behaviour. In particular, in two dimensions, continuous autonomous incompressible fields satisfying a mild nondegeneracy condition do not generically give anomalous dissipation.
In the opposite direction, \cite{HoPaZhZh25} proves anomalous dissipation for almost every realization of a velocity field solving the stochastic Navier-Stokes equations. The recent preprint  \cite{jimenez2026eddies} proposes a model that incorporates a
transport of small eddies by larger scales (as in \cite{ArVi23+}), together with scale-dependent time decorrelation rates. 
For a suitable version of this model, \cite{de2026obukhov} established anomalous regularization, uniformly in the diffusivity, up to the exponent predicted by Obukhov and Corrsin, while \cite{fefferman2026richardson} proved Richardson dispersion and anomalous dissipation.
Another closely related contribution is the recent preprint \cite{colombo2026effective}. They identify an \emph{effective} Lagrangian regularity for multiscale random velocity fields, different from their \emph{bare} space regularity, giving well-posedness of the associated ODEs and PDEs. For non-autonomous fields, in what they call \emph{refreshing regime} (including Gaussian Ornstein-Uhlenbeck fields as the ones considered here), they prove ODE uniqueness and path-by-path uniqueness for \eqref{eq:TE} if the spatial H\"older exponent plus half the refreshing exponent of the velocity field is greater than one. For our power-law example, their condition would correspond to $\alpha>1$, while here we cover the regime $\alpha\in(0,1)$. We will come back on this point again after \autoref{thm:path-by-path} and \autoref{thm:particle.diffuse.limits}.

To the best of our knowledge, the present work gives the first anomalous Sobolev regularization and dissipation results for (stationary) Gaussian velocities with Ornstein-Uhlenbeck dynamics, as well as a \emph{probabilistic} well-posedness theory for \eqref{eq:TE} even when analytic, path-by-path well-posedness fails. 

At the Lagrangian level, the work closest to our results is \cite{komorowski2004transport}, that considered spatially H\"older Gaussian fields with power-law spectra on $\mathbb R^d$, and proved uniqueness of the zero-noise limit of the joint law of the velocity field and a diffusive particle, leaving explicitly open if this limit satisfies an intrinsic stochasticity property \cite[Remark 2.6]{komorowski2004transport}.
Our \autoref{thm:particle.diffuse.limits} positively answer to this. 

We finally mention the results of \cite{fannjiang2003invariance, fannjiang2004convergence} where, by rescaling of properly spatially regularized, time-correlated velocity fields $u$ and letting the correlation times tend to zero, the authors proved convergence of \eqref{eq:TE} to the white-in-time Kraichnan model \eqref{eq:STE}.

\subsection{Frequently used notation}
We denote by $T_w$ the transport operator associated to a smooth, divergence-free vector field $w$, namely
\begin{align*}
    T_w:=w\cdot\nabla.
\end{align*}
We set
\begin{align*}
    \mathcal I:=\Z^d_0\times \{1,\dots,d-1\}, 
\end{align*}
and for $i=(k,\ell)\in \mathcal I$, we write $|i|:=|k|$ and use the notation $\mathcal{T}_i$ for the transport operator of index $i$, i.e.
\begin{align*}
    \mathcal{T}_i :=T_{\sigma_i}=\sigma_i \cdot \nabla.
\end{align*}

Functional spaces used here are (usually) defined on the torus $\TT^d$ equipped with the Lebesgue measure; we write $L^p_x:=L^p(\TT^d;\RR^N)$ and
$W^{s,p}_x:=W^{s,p}(\TT^d;\RR^N)$ for the usual Lebesgue and inhomogeneous
Sobolev spaces, respectively, with $N$ determined by the context.
For $\gamma \in \RR$ we denote the H\"older-Besov spaces $C^\gamma_x :=B^\gamma_{\infty,\infty}(\TT^d,\RR^N)$.
For positive $\gamma \notin \NN$ this is the usual H\"older space; for $\gamma<0$ these are spaces of spatial distributions. 
For a Banach space $E$, we use the abbreviations
\begin{align}
    L^p_t E := L^p([0,T];E),
    \quad
    C_tE := C([0,T];E),
    \quad
    L^p_\omega E := L^p(\Omega;E),
    \quad
    \mbox{etc.}
\end{align}
Mixed norms are interpreted in the displayed order, so that for example $L^p_\omega C_tE :=L^p(\Omega;C([0,T];E))$. The symbol $C_w([0,T];E)$ denotes weakly continuous functions taking values in $E$. For a Polish space $E$, we denote by $\mathrm{Prob}(E)$ the space of Borel probability measures on $E$, endowed with the topology of weak convergence.

For $z\in \R^d$, we denote by $\langle z\rangle$ the Japanese bracket, i.e. $\langle z\rangle:=(1+|z|^2)^{1/2}$. For each $s\in \R$ we equip $H^s_x:=W^{s,2}_x$ with the norm
\begin{align*}
  \|f\|_{H^s_x}^2:=\frac{1}{(2\pi)^d}\sum_{k\in \mathbb{Z}^d}\langle k\rangle^{2s}|\widehat{f}(k)|^2,\quad \text{where } \widehat{f}(k):=\int_{\TT^d} f(x) e^{-i k\cdot x }\dd x.
\end{align*}
We also denote by $\dot{H}^s_x$ the space of mean-zero periodic distributions with finite norm
\begin{align*}
 \|f\|_{\dot{H}^s_x}^2
 &=\frac{1}{(2\pi)^d}\sum_{k\in\ZZ^d_0}|k|^{2s}|\widehat f(k)|^2.
\end{align*}
As is well known, $\|\cdot\|_{H^s_x}$ and $\|\cdot\|_{\dot{H}^s_x}$ are equivalent on $\dot{H}^s_x$. In particular, $\|f\|_{\dot{H}^0_x}=\|f\|_{L^2_x}$ for every $f\in \dot{H}^0_x$, and
$\|f\|_{\dot{H}^1_x}=\|\nabla f\|_{L^2_x}$ for every $f\in \dot{H}^1_x$.

Given two linear operators $A,B$ we denote by $[A,B]$ their commutator, namely $[A,B]=AB-BA$. 
Finally, $a\lesssim b$ means that $a\leq C b$ for an unimportant constant $C \in (0,\infty)$ independent of the variables under consideration, and $a\sim b$ means that both inequalities hold.
When relevant, dependence of the inequalities on parameters $p_1,\dots,p_n$ is indicated by $a \lesssim_{p_1,\dots,p_n} b$. 
\subsection{Plan of the paper}\label{subsec:plan}
We start by describing our precise setting and rigorously stating our main results in \autoref{sec:main_results}. Then, in \autoref{sec:preliminaries}, we collect preliminary results, introduce notation and recall some Gaussian analysis tools used throughout the paper. We develop the perturbed test function method in \autoref{sec:pertubed_test} and use it to prove well-posedness and anomalous regularization for \eqref{eq:TE} in \autoref{sec:pathwise_uniqueness}. We then derive anomalous dissipation and path-by-path non-uniqueness in \autoref{sec:proofs}. 
In \autoref{sec:proofs_particles}, we study the corresponding Lagrangian properties of \eqref{eq:TE}, like particle dispersion and ODE non-uniqueness. Finally, \autoref{app:preliminaries} contains deferred proofs from \autoref{sec:preliminaries}, while \autoref{app:transport.commutators} contains some technical commutator estimates needed for the perturbed test function method.

On a first reading, we suggest consulting \autoref{sec:preliminaries} as needed and initially reading only the preamble of \autoref{sec:pertubed_test} and the statement of \autoref{prop:summed_ito_formula} therein. This proposition contains the corrected energy identity underlying the well-posedness and anomalous regularization results. The reader can then proceed to the detailed arguments in \autoref{sec:pathwise_uniqueness}, \autoref{sec:proofs} and \autoref{sec:proofs_particles}, returning to the technical construction in \autoref{sec:pertubed_test} afterwards.

\section{Main results}\label{sec:main_results}

\subsection{An abstract framework for pathwise uniqueness and regularization}
\label{ssec:abstract.setting}
It is convenient to reframe \autoref{problem.Q} in the following abstract setting.

We rewrite \eqref{eq:STE} as
\begin{align}
    \mathrm{d} \bar \theta + \sum_i \mathcal{T}_i[\bar\theta] \circ \sqrt{q_i} \dd W^i =0,
\end{align}
or equivalently in It\=o form
\begin{align}
\mathrm{d} \bar\theta
+\sum_i \mathcal{T}_i[\bar\theta]\sqrt{q_i}\dd W^i
= \frac12\sum_i \mathcal{T}_i^2[\bar\theta] q_i \dd t .
\end{align}
We denote the space of zero average scalar functions in $L^2_x$ as
\begin{align} \label{eq:definition.H}
    H :=\dot{H}^0_x= \left\{ \theta \in L^2_x : \int_{\TT^d} \theta(x) \dd x = 0\right\}.
\end{align}

Let $\mathfrak{m} : \Z^d_0 \to (0,\infty)$ be a bounded, symmetric Fourier multiplier inducing a linear continuous operator $\mathfrak{M}:H \to H$ and define the associated ``energy'' 
\begin{align}
    \mathcal{E}(\theta) := \langle \theta, \mathfrak{M} \theta \rangle.
\end{align}
Since $\mathfrak{M}$ is self-adjoint, we can compute the Fréchet derivatives
\begin{align}
  \langle  D \mathcal{E}|_\theta, \varphi \rangle = 2\langle \theta, \mathfrak{M}\varphi \rangle,
  \quad
  \langle \langle  D^2 \mathcal{E}|_\theta, \varphi \rangle , \psi \rangle = 2 \langle \psi,\mathfrak{M}\varphi \rangle,
\end{align}
and thus, formally applying It\=o Formula to $\mathcal{E}(\bar \theta)$, one gets
\begin{align} 
    \mathrm{d} \mathcal{E}(\bar\theta)
    &=
    -2\sum_i 
    \langle \bar\theta_t, \mathfrak{M}\, \mathcal{T}_i[\bar \theta] \rangle \sqrt{q_i} \dd W^i_t
    +
    \sum_i 
    \langle \bar \theta , \mathfrak{M}\, \mathcal{T}_i^2[\bar\theta] \rangle q_i \dd t
    +
    \sum_i 
    \langle \mathcal{T}_i[\bar \theta], \mathfrak{M}\, \mathcal{T}_i[\bar \theta] \rangle  q_i \dd t
    \\
    &=:    \label{eq:energy}
    -2\sum_i 
    \langle \bar\theta_t, \mathfrak{M}\, \mathcal{T}_i[\bar \theta] \rangle \sqrt{q_i} \dd W^i_t
    +   
    \mathcal{C}_{Q,\mathcal{E}}(\bar \theta) \dd t.
\end{align}
From the previous line it follows that, assuming the stochastic integral above is a true martingale, the quadratic form $\mathcal{C}_{Q,\mathcal{E}}$ is the only responsible for the evolution of the expectation of the energy $\mathcal{E}(\bar \theta)$.
We intend to encode the regularizing properties of the noise into the quadratic form $\mathcal{C}_{Q,\mathcal{E}}$ and a \emph{coercive} space $V \hookrightarrow H$ that will control the regularity of the passive scalars.

\begin{assumption} \label{ass:Q.E.V}
\eqref{eq:assumption.coefficients.noise.homogen} holds, $\sum_{i} q_{i} <\infty$, and there exist $\mathcal{E}$ as above, a separable Hilbert space $V \hookrightarrow H$, and constants $c,C \in (0,\infty)$ such that
\begin{align} \label{eq:Q.E.V}
    \mathcal{C}_{Q,\mathcal{E}} (\theta) \leq -c \| \theta \|_V^2 + C \mathcal{E}(\theta),
    \quad \forall \theta \in V. 
\end{align}
\end{assumption}

Under this assumption, heuristically one expects probabilistically strong existence and pathwise uniqueness for the equation with white-in-time drift \eqref{eq:STE}, in the space
\begin{align} 
\mathcal X_V :=
 \left\{
 \theta \in C_w([0,T];H) :
 \theta \mbox{ is $\{\mathcal{F}_t\}$-progressive}, \,
 \|\theta\|_{L^\infty_{\omega,t}H}<\infty, \,
 \int_0^T \EE \left[\|\theta_t\|_V^2\right] \dd t<\infty
 \right\}.
\end{align}
We only sketch a possible argument.
Suppose there are two solutions $\theta^1,\theta^2 \in \mathcal{X}_V$ starting from the initial condition $\theta_0$. Their difference $\vartheta := \theta^1-\theta^2$ satisfies the same equation with zero initial condition, hence by \eqref{eq:energy} and \eqref{eq:Q.E.V} we formally have
\begin{align}
    \EE \left[\mathcal{E}(\vartheta_t)\right] + c \int_0^t \EE \left[\| \vartheta_s \|_V^2 \right]\dd s
    \leq
    C \int_0^t \EE \left[\mathcal{E}(\vartheta_s)\right] \dd s,
    \quad
    \forall t \in [0,T].
\end{align}
Rigorously this inequality should be obtained by regularizing the equation first (for instance by taking diffusive approximations), applying It\=o Formula to a Fourier truncation of the energy (requiring suitable analogs of \eqref{eq:Q.E.V} for the truncated energies, if necessary), and then passing to the limit. Notice that the presence of a positive diffusion $\kappa \Delta$ at the right-hand side of \eqref{eq:STE} does not affect the bound, since the symbol $\mathfrak{m} >0$ and thus the operator $\kappa\Delta \mathfrak{M}$ is non-positive. Gr\"onwall's Lemma then gives that $\vartheta \equiv 0$.
For the existence part one could argue by weak compactness of the diffusive approximations.

\begin{example}
In order to fix the ideas, one can think to the $\alpha$ regular isotropic Kraichnan model in $\TT^d$ and to the following concrete setting:
\begin{align}
    \mathcal{E}(\theta) = \| \theta\|_{\dot{H}^{-\delta}_x}^2,
    \quad
    \delta \in (0,1-\alpha],
    \quad
    V= \dot{H}^{1-\alpha-\delta}_x .
\end{align}
This is the periodic counterpart of the coercivity estimate established on $\R^d$ in
\cite[Proposition 4.2]{GaGrMa26}. We refer to \autoref{prop:covariance.coercivity} for a precise statement and to \cite[Proposition 5.9]{GaKoMa27+} for a proof.
\end{example}

Notice how we can interpret Sobolev regularization as probabilistically strong existence in a suitable space. More importantly, this framework makes it easier to identify a target space regularity for which we expect regularization results in the time correlated case. Indeed, this might be natural in the white-in-time case (e.g. $\alpha \in (0,1)$ regularity of the noise gives $1-\alpha$ Sobolev derivatives) but in the time correlated case this becomes much more difficult, as the space regularity of $u$ has a priori no clear relation with the space regularity of the underlying noise, as exemplified in \eqref{eq:coefficients.q.Kraichnan} and \eqref{eq:regularity.OU.Kraichnan}. 

If we want to repeat the probabilistically strong existence and pathwise uniqueness argument of the white-in-time case \eqref{eq:STE} for the time correlated model \eqref{eq:TE}, under \autoref{ass:Q.E.V}, a natural strategy is to apply again It\=o Formula to the energy $\mathcal{E}(\theta)$ and add suitable \emph{correctors} in order to recover the coercive norm $\| \theta\|_V^2$ appearing in the white-in-time analog of \eqref{eq:energy}. This approach goes under the name of \emph{perturbed test function method} and consists in modifying the observable rather than the equation.
One solves Poisson equations for the generator of the velocity $u$, so that the generator applied to the corrected observable reveals the same \emph{effective} covariance operator of the white-in-time case, up to remainders. Then, the role of the decorrelation rates $\{\lambda_i\}$ is to make the corrections and the remainders sufficiently small, relative to the energy and its coercive drift.

More concretely, let us present the heuristic of this method with some formal computations. For a function $\varphi=\varphi(\theta,u)$, denote respectively
\begin{align}
D_\theta \varphi (\theta,u) := D\varphi(\cdot,u)|_\theta, 
\quad
\mbox{and}
\quad
D_u \varphi (\theta,u) := D\varphi(\theta,\cdot)|_u, 
\end{align}
the Fréchet derivatives with respect to its first and second variables, and similarly for higher order derivatives.
Rewrite \eqref{eq:ukj} more compactly as
\begin{align}
\mathrm{d} u = -\Lambda u \dd t + \Lambda Q^{1/2} \dd W,
\end{align}
with the operators $\Lambda,Q^{1/2}$ acting as multiplication by the scalars $\lambda_i,\sqrt{q_i}$ on each component $i$, respectively.
Let $\mathcal{L}_0$ be the infinitesimal generator of the Ornstein-Uhlenbeck process $u$:
\begin{align}
\mathcal{L}_0 \varphi 
&=
- \langle D_u\varphi, \Lambda u \rangle
+
\frac12 \mathrm{Tr} \left(  \Lambda Q \Lambda D^2_u\varphi \right)
\end{align}
and denote by $\mathcal{L}$ the (formal) infinitesimal generator of the joint process $(\theta,u)$:
\begin{align}
    \mathcal{L}\varphi &= 
    \mathcal{L}_0\varphi  - \langle D_\theta\varphi, u \cdot \nabla \theta \rangle
\end{align}

Consider now a first corrector $\varphi_1=\varphi_1(\theta,u)$ and apply It\=o Formula to $\mathcal{E}(\theta)+\varphi_1(\theta,u)$. Since $\theta$ has finite variation in this formal calculation, there is no quadratic covariation involving $\theta$ in the It\=o Formula and therefore we have
\begin{align} \label{eq:energy+corrector1}
\mathrm{d}(\mathcal{E}(\theta)+\varphi_1(\theta,u))
&=-\langle D_\theta \mathcal{E} , u \cdot \nabla \theta \rangle \dd t  
-\langle D_\theta \varphi_1 , u \cdot \nabla \theta \rangle \dd t + \mathcal{L}_0 \varphi_1 \dd t
\\
&\quad+ \langle D_u \varphi_1, \Lambda Q^{1/2}\dd W \rangle.
\end{align}
Now choose $\varphi_1$ solving the \emph{Poisson equation}:
\begin{align}
  \mathcal{L}_0 \varphi_1 =\langle D_\theta \mathcal{E} , u \cdot \nabla \theta \rangle , 
\end{align}
which is explicitly given by
\begin{align}
    \varphi_1 := -\langle D_\theta \mathcal{E} , (\Lambda^{-1} u) \cdot \nabla \theta \rangle
    = -\sum_i \frac{u^i}{\lambda_i} \langle D_\theta \mathcal{E}, \mathcal{T}_i[\theta] \rangle
\end{align}
since $\langle D_\theta \mathcal{E} , u \cdot \nabla \theta \rangle$ is linear in $u$ and $\mathcal{L}_0u=-\Lambda u$, while the last identity comes from recalling the definition of the operators $\mathcal{T}_i = \sigma _i \cdot \nabla$. Similarly,
\begin{align}
    -\langle D_\theta \varphi_1 , u \cdot \nabla \theta \rangle 
    &=\sum_i \frac{u^i}{\lambda_i} \langle D_\theta \langle D_\theta \mathcal{E}, \mathcal{T}_i[\theta] \rangle , u \cdot \nabla \theta \rangle\\
    &=\sum_{i,j} \frac{u^i u^j}{\lambda_i} \langle D_\theta \langle D_\theta \mathcal{E}, \mathcal{T}_i[\theta] \rangle , \mathcal{T}_j[\theta]\rangle.
\end{align}
Therefore, plugging this choice of $\varphi_1$ into \eqref{eq:energy+corrector1} we get
\begin{align}
 \mathrm{d}(\mathcal{E}(\theta)+\varphi_1(\theta,u))
&=\sum_{i,j} \frac{u^i u^j}{\lambda_i} \langle D_\theta \langle D_\theta \mathcal{E}, \mathcal{T}_i[\theta] \rangle , \mathcal{T}_j[\theta]\rangle \dd t
+\langle D_u \varphi_1, \Lambda Q^{1/2}\dd W \rangle.
\end{align}
Now the key observation is that the coercive term of \eqref{eq:energy} is exactly the expectation of the first term at the right-hand side above, when $u$ is sampled at stationarity and $\theta$ is considered as a fixed parameter. Indeed,
recalling \eqref{eq:variance.stationary} and \eqref{eq:energy} we have
\begin{align}
   \sum_{i,j} \frac{\EE[u^i u^j]}{\lambda_i} \langle D_\theta \langle D_\theta \mathcal{E}, \mathcal{T}_i[\theta] \rangle , \mathcal{T}_j[\theta]\rangle 
   =
   \frac12 \sum_{i} q_i \langle D_\theta \langle D_\theta \mathcal{E}, \mathcal{T}_i[\theta] \rangle , \mathcal{T}_i[\theta]\rangle
   =
   \mathcal{C}_{Q,\mathcal{E}}(\theta).
\end{align}
Hence, we can repeat the argument with a second corrector 
\begin{align}
\varphi_2(\theta,u)
:=
\sum_{i,j}\frac{u^i u^j - \EE[u^i u^j]}{\lambda_i(\lambda_i+\lambda_j)}
\langle D_\theta \langle D_\theta \mathcal{E}, \mathcal{T}_i[\theta] \rangle , \mathcal{T}_j[\theta]\rangle,
\end{align}
in such a way that
\begin{align}
    \mathcal{L}_0 \varphi_2 = -\sum_{i,j} \frac{u^i u^j - \EE[u^i u^j]}{\lambda_i} \langle D_\theta \langle D_\theta \mathcal{E}, \mathcal{T}_i[\theta] \rangle , \mathcal{T}_j[\theta]\rangle,
\end{align}
and the corrected energy satisfies
\begin{align} 
\mathrm{d}(\mathcal{E}(\theta)+\varphi_1(\theta,u)+\varphi_2(\theta,u))  
&=\mathcal C_{Q,\mathcal E}(\theta)\dd t-\langle D_\theta \varphi_2, u \cdot \nabla \theta \rangle \dd t\\
&\quad+ \label{eq:energy+corrector2}\langle  D_u(\varphi_1+\varphi_2), \Lambda Q^{1/2}\dd W \rangle.
\end{align}

Notice how the Stratonovich corrector has formally appeared at the right-hand side of \eqref{eq:energy+corrector2}, despite the velocity field $u$ is colored-in-time. Furthermore, as previously mentioned, the choice of the decorrelation rates will serve the purpose to make the correctors and the remainders in \eqref{eq:energy+corrector2} sufficiently small, permitting to repeat the well-posedness argument sketched above.
In particular, the choice of using only two correctors is completely arbitrary: in principle one could find finitely many correctors $\varphi_1,\dots,\varphi_m$, a remainder process $\mathcal{R}$, and a martingale $\mathcal{M}$ such that
\begin{align} \label{eq:energy+corrector3}
    \qquad\mathrm{d} \left(\mathcal{E}+\sum_{n=1}^m\varphi_n \right) = \mathcal{C}_{Q,\mathcal{E}} \dd t +\mathcal{R} \dd t + \dd \mathcal{M},
\end{align}
provided \autoref{ass:Q.E.V} holds and the following ``ingredients'' are available:
$i$) A rigorous justification of the It\=o Formula \eqref{eq:energy+corrector3}, both for the inviscid equation \eqref{eq:TE} and mutatis mutandis for its approximating diffusive counterpart 
\begin{align} \label{eq:ADE} \tag{ADE}
  \begin{cases}
   \mathrm{d} \theta^\kappa + u \cdot \nabla \theta^\kappa \dd t = \kappa \Delta \theta^\kappa \dd t,\quad \kappa \in (0,1),
   \\ \theta^\kappa|_{t=0} \equiv \theta_0;
 \end{cases}
\end{align}
$ii$) A suitable control of the correctors and the remainder, e.g.:
\begin{align}
    \EE \left[ \left|\sum_{n=1}^m\varphi_n \right|\right]
    \leq \frac12 \EE[\mathcal{E}(\theta)],
    \quad
     \EE \left[ |\mathcal{R}|\right] 
 \leq c' \EE\left[\|\theta\|_{V}^2\right] + C' \EE\left[\mathcal{E}(\theta)\right], 
\end{align}
for some $c'<c$ and $C' \in (0,\infty)$.
Of course this picture is just heuristic and should not be confused with a rigorous proof; the actual argument requires much more care and is developed more precisely in \autoref{sec:pathwise_uniqueness}.

Finding additional correctors $\varphi_3,\dots,\varphi_m$ can be done by explicitly solving the Poisson equations $\mathcal{L}_0 \varphi_n = \psi_n$ for certain processes $\psi_n$ in the $n$-th order Wiener chaos of the noise $W$ (conditional to $\theta$). Indeed, for every Wick monomial:
\begin{align}
    \mathcal{L}_0 \left( :u^{i_1}\cdots u^{i_n}: \right)
    =-(\lambda_{i_1}+\dots+\lambda_{i_n}) :u^{i_1}\cdots u^{i_n}:,
\end{align}
see \autoref{lem:OU.wick}, and thus $\mathcal{L}_0$ can be inverted explicitly. We refer to \autoref{ssec:correctors} for additional details. 
This makes it clear why the addition of successive correctors can be helpful: the high Fourier modes of the (potentially rough) velocity $u$ are damped by the factors $-(\lambda_{i_1}+\dots+\lambda_{i_n})^{-1}$ in successive correctors and remainders. 
In fact, we will need $m>2$ to cover certain regimes of parameters below.
In particular, to better exploit this damping it is useful to restrict the first index $i_1$ to modes with sufficiently large decorrelation rate $\lambda_{i_1}$. 
A quantitative explanation of how this restriction makes the correctors small while retaining control of the remainder is given at the beginning of \autoref{subsec:ito_f}.

\subsection{A criterion on the time decorrelation rates for well-posedness}
Having \autoref{problem.Q} in mind, we are interested in finding a sufficient condition on the time decorrelation rates $\{\lambda_i\}_{i}$ such that \eqref{eq:TE} can be framed in the abstract setting of \autoref{ssec:abstract.setting}. Equally important is that such sufficient condition be operatively verifiable for some concrete choices of $ \{\lambda_i\}_{i}$. 

Let us rewrite the set of indices $\mathcal{I}$ as a union of (overlapping) geometric annuli
\begin{align} \label{eq:definition.annuli}
    \mathcal{I}_n = \{ i=(k,\ell) : k \in \Z^d_0, \,2^{n-2} \leq |k| \leq 2^{n+2}, \,
    \ell \in \{1,\dots,d-1 \}\}, \quad n \in \NN,
\end{align}
of cardinality $|\mathcal{I}_n| \sim 2^{nd}$.

\begin{assumption} \label{ass:concrete}
\eqref{eq:assumption.coefficients.noise.homogen} and \eqref{eq:assumption.coefficients.rate.homogen} hold, and \eqref{eq:coefficients.q.Kraichnan} is satisfied with $\alpha \in (0,1)$ except for finitely many $i \in \mathcal{I}$. 
There exist exponents $r_{*} \leq r^*$ and constants $0< L_* \leq L^* < \infty$ such that for every $n$ sufficiently large
    \begin{align} \label{eq:assumption.lambda}
    \min_{i \in \mathcal{I}_n} \lambda_i \geq L_* 2^{nr_*},
    \quad\mbox{and}\quad 2^{-nd} \sum_{i \in \mathcal{I}_n} \lambda_i \leq L^* 2^{nr^*}.
    \end{align}
Moreover, one of the following conditions holds: either
\begin{align} \label{eq:assumption.lambda.rough.u}
2\alpha \leq r^* <2,\quad r_*> \frac{r^*}{2}+\frac{3(1-\alpha)}{4} + \frac{(r^*)^2}{16(1-\alpha)};
\end{align}
or
\begin{align} \label{eq:assumption.lambda.holder.u}
\quad r^*< 2\alpha,\quad r_*> \max \left\{ 1, \frac{1+\alpha}{2} + \frac{r^*}{4},\frac{(1-\alpha+r^*/2)(2-\alpha+r^*/2)-2(1-\alpha)(\alpha-r^*/2)}{3(1-\alpha)+r^*/2}\right\}.
\end{align}   
In this case, we say that we are in the \emph{distributional velocity regime} if \eqref{eq:assumption.lambda.rough.u} holds, and in the \emph{H\"older velocity regime} if \eqref{eq:assumption.lambda.holder.u} holds.
\end{assumption}

Before moving on, let us briefly comment on the previous assumption.
First, notice that its validity does not depend on any finite collection of the coefficients $\lambda_i$'s; moreover the two bounds \eqref{eq:assumption.lambda} also allow for a relatively small number of very fast Fourier modes. 
Second, under condition \eqref{eq:assumption.lambda.rough.u} the resulting velocity field $u$ is bounded in a space of distributions; on the other hand, under condition \eqref{eq:assumption.lambda.holder.u} $u$ will be spatially H\"older.
The resulting regularity for $u$, at statistical stationarity, is more generally given by the formula
\begin{align} \label{eq:regularity.u}
    u \in L^p_\omega C_t C^\gamma_x, \quad\forall p < \infty,
    \quad \forall \gamma < \alpha-\frac{r^*}{2},
\end{align}
see \autoref{prop:regularity.u}. This justifies the names for different regimes given in \autoref{ass:concrete}.  

The (almost) isotropic choice of coefficients $q_i$'s of \autoref{ass:concrete} guarantees the validity of  \autoref{ass:Q.E.V}, too.
More precisely we can take $\mathcal{E}:=\| \cdot \|_{\dot{H}^{\beta+\alpha-1}_x}^2$ and $V := \dot{H}^{\beta}_x$ therein, for any parameter $\beta \in [0,1-\alpha)$.
This suggests well-posedness of \eqref{eq:TE} in the space $\mathcal{X}_V$, following the approach presented in \autoref{ssec:abstract.setting}. 

Our first main result is the following:
\begin{theorem} \label{thm:well-posedness}
Suppose \autoref{ass:concrete} holds. Choose a parameter $\beta$ such that
\begin{align} \label{eq:definition.beta.rough}
    \frac{r^*}{2}-\alpha < \,\,&\beta < 1-\alpha,
    \quad
    \mbox{ if \eqref{eq:assumption.lambda.rough.u} holds},
    \\ \label{eq:definition.beta.holder}
    0 \leq \,\,&\beta < 1-\alpha, \quad
    \mbox{ if \eqref{eq:assumption.lambda.holder.u} holds},
\end{align}  
and define $V:=\dot{H}^\beta_x $.
Then for every $\theta_0 \in H$, strong existence and pathwise uniqueness in $\mathcal{X}_V$ hold for \eqref{eq:TE}. Moreover, for each $s\in [0,T]$, the unique solution $\theta \in \mathcal{X}_V$ satisfies 
\begin{align}\label{eq:apriori_bounds.diss}
\|\theta_t\|_H
 \leq\|\theta_s\|_H,
 \quad \mathbb{P}\text{-a.s. for every }t\in [s,T],
 \end{align}
and
\begin{align}\label{eq:apriori_bounds.reg}
  \EE\left[\int_0^T \|\theta_t\|_V^2\dd t\right]
 \lesssim (1+T)\|\theta_0\|_H^2.
\end{align}
\end{theorem}

\begin{rmk} \label{rmk:regularity.u}
Notice that by \eqref{eq:regularity.u},  \eqref{eq:definition.beta.rough}, and \eqref{eq:definition.beta.holder} above, the space regularity of the velocity field $u$ is such that the product $u \cdot \nabla \theta$ is $\PP$-a.s. well-defined for every $\theta \in \mathcal{X}_V$, since we can always choose $\beta+\gamma>0$.    
\end{rmk}

\begin{rmk}
Since $\alpha \in (0,1)$ and \eqref{eq:assumption.lambda.rough.u} implies $r^*<2$, conditions \eqref{eq:definition.beta.rough} and \eqref{eq:definition.beta.holder} impose no additional conditions beyond \autoref{ass:concrete}.
In both regimes, admissible $\beta$ always exist and can be chosen arbitrarily close to $1-\alpha$.
Moreover, since $\dot{H}^{\beta_1}_x \subset \dot{H}^{\beta_2}_x$ for $\beta_1 > \beta_2$, the unique solution $\theta$ does not depend on the choice of $V$. When there is no risk of ambiguity, we do not specify the choice of $V$ and we simply say that $\theta$ is the unique solution of \autoref{thm:well-posedness}. In particular, in the H\"older regime \eqref{eq:assumption.lambda.holder.u}, pathwise uniqueness for \eqref{eq:TE} holds in $\mathcal{X}_H$, i.e. the space of progressively measurable processes in $L^\infty_{\omega,t}H$ with weakly continuous paths.
\end{rmk}

Next, we briefly discuss some concrete examples in which \autoref{ass:concrete} is verified (and in particular the conclusions of \autoref{thm:well-posedness} hold). 

\begin{example} \label{example:power.law}
    Let $d \geq 2$, $\alpha \in (0,1)$ and suppose \eqref{eq:coefficients.q.Kraichnan} and \eqref{eq:coefficients.lambda.Kraichnan} hold for some $\tau \in \R$. Then \autoref{ass:concrete} is verified with $r_*=r^*=\tau$ if either $\alpha \in (0,3/4)$ and
    \begin{align} \label{eq:choice.lambda.rough} 2(1-\alpha) < \tau <6(1-\alpha),
\quad \mbox{and} \quad 2\alpha \leq \tau <2,       
    \end{align}
or $\alpha \in (1/2,1)$ and
\begin{align}\label{eq:choice.lambda.holder}
 \max\left\{\frac{2(1+\alpha)}{3}, 6\alpha-4\right\}< \tau <2\alpha.
\end{align}

Indeed, after simple algebraic manipulations, the inequalities in \eqref{eq:assumption.lambda.rough.u} correspond to $\tau \in [2\alpha,2)$ and
\begin{align}
\tau^2-8(1-\alpha)\tau+12(1-\alpha)^2<0 \quad \iff \quad 2(1-\alpha)<\tau<6(1-\alpha).    
\end{align}
On the other hand, the second quantity inside the maximum in \eqref{eq:assumption.lambda.holder.u} and the condition $\alpha>1/2$ give
\begin{align}
    \tau > \frac{2(1+\alpha)}{3} >1;
\end{align} 
moreover, the denominator of the third quantity inside the maximum is positive and therefore the third condition is equivalent to 
\begin{align}
(\tau-2(1-\alpha))(\tau-(6\alpha-4))>0,
\end{align}
which for $\tau>1$ is equivalent to 
\begin{align}
    \tau>6\alpha-4.
\end{align}
\end{example}

\begin{example}
By \eqref{eq:regularity.OU.Kraichnan}, the velocity field $u$ resulting from the previous example is a spatial distribution in the case \eqref{eq:choice.lambda.rough} (since $2\alpha\leq \tau$) and spatially H\"older in the case \eqref{eq:choice.lambda.holder} (since $\tau<2\alpha$). 
The particular value $\alpha=2/3$ falls in both settings; in this case one can choose
\begin{align}
    \frac{4}{3} \leq \tau<2,& \quad \mbox{for $u$ in a distributional regime,} \\
   \frac{10}{9}< \tau<\frac{4}{3},& \quad \mbox{for $u$ in a H\"older regime.}
\end{align}
\end{example}

The proof of \autoref{thm:well-posedness} is obtained in \autoref{sec:pathwise_uniqueness} by rigorously developing the heuristic approach presented in \autoref{ssec:abstract.setting}. This is made possible by the perturbed test function method described in  \autoref{ssec:abstract.setting} and detailed in \autoref{sec:pertubed_test} below.

\subsection{Compact regularization, dissipation, and path-by-path non-uniqueness}\label{ssec:dissipation_nonuni}

We next move our attention to the problem of anomalous dissipation.
We have the following result:
\begin{theorem} \label{thm:diss}
Suppose \autoref{ass:concrete} holds.
Then, for every continuous and nonconstant $\theta_0 \in H$, the associated solution of \eqref{eq:TE} strictly dissipates its $L^2_x$ norm with probability one, namely
\begin{align} \label{eq:a.s.dissipation}
\PP \left( \|\theta_T\|_{H} < \|\theta_0\|_{H} \right) = 1,
\quad
\forall T>0,\quad 
\forall \theta_0 \in H \cap C_x \setminus \{0\} .
\end{align}
Moreover, for every fixed $T>0$ there exists a constant $\delta>0$ such that
\begin{align}  \label{eq:dissipation}
\EE\left[\| \theta_T \|_{H}^2\right] \leq (1-\delta) \|\theta_0\|_{H}^2,
\quad
\forall \theta_0 \in H.
\end{align}
\end{theorem}

By \autoref{thm:well-posedness}, the unique solution $\theta$ of \eqref{eq:TE} belongs to the space $\mathcal{X}_V$, $V := \dot{H}^\beta_x$, at least for some $\beta>0$.
The key point behind \autoref{thm:diss}, already mentioned in the Introduction but worth repeating, is that compactness of the embedding $V \hookrightarrow H$ guarantees that every sufficiently numerous orthonormal family $\{e_1,\dots,e_m\} \subset H$ dissipates an arbitrarily large fraction of their initial energy at time $T$, on average, as described more quantitatively by \autoref{pro:abstract_diss}. We would like to mention that this criterion is very general and extends to different settings than ours, as pointed out in \autoref{rmk:orthonormal.family.dissipation}. Moreover, it will be a recurring and very useful tool also in the proofs of the other main results of this work.

Once this key observation is established, almost sure dissipation \eqref{eq:a.s.dissipation} is obtained by choosing the family of $e_j$'s as appropriate polynomials of $\theta_0$ that conserve their energy on the event $\{ \|\theta_T\|_{H} = \|\theta_0\|_{H} \}$; strict dissipation extends to every initial condition by applying the same criterion to appropriate sine and cosine functions.
The proof of \autoref{thm:diss} is presented in \autoref{sec:proofs}.

A direct consequence of \autoref{thm:diss} is \emph{path-by-path non-uniqueness} of solutions to \eqref{eq:TE}. 
Notice that this is not in contradiction with the pathwise uniqueness statement of \autoref{thm:well-posedness}: uniqueness in the class $\mathcal{X}_V$ requires that a solution $\theta$ is progressively measurable with respect to the filtration $\{\mathcal{F}_t\}$, but for a positive probability event $\Omega_0$ we might still have non-unique distributional solutions of the deterministic PDE
\begin{align} \label{eq:deterministic.TE}
    \begin{cases}
        \partial_t f + u(\omega) \cdot \nabla f = 0,\\
        f|_{t=0} = 0,
    \end{cases}
\end{align}
for every $\omega \in \Omega_0$. Here we can even take $\Omega_0$ with $\PP(\Omega_0)=1$. 
We refer to \cite[Section 1.3]{flandoli2011random} for a detailed discussion on the distinction between pathwise and path-by-path uniqueness. As shown in \cite{shaposhnikov2022pathwise} and \cite{anzeletti2024comparison}, examples where pathwise uniqueness holds but path-by-path uniqueness fails can also occur in finite-dimensional settings, even in one dimension.

The idea to construct distinct solutions of \eqref{eq:deterministic.TE}, already appeared for instance in \cite{DrElIyJe22} and \cite{CoCrSo23}, is to apply a time reversal to the velocity field, call it $\bar{u}_t :=-u_{T-t}$, which does not change its law; then apply the solution map of \autoref{thm:well-posedness} with velocity $\bar u$ to a function $\psi$ that strictly dissipates its energy at some time $s \in (0,T)$.
From time $t=T-s$, \eqref{eq:deterministic.TE} has then two distinct solutions: one obtained by following the trajectory $t \mapsto \psi_{T-t}$, with increasing energy, and another following the natural solution map of \autoref{thm:well-posedness}, whose energy decreases.
The only technical points are to define the solution map for the non adapted datum $\psi_s$, for which we need a pathwise realization of the solution map (see \autoref{lem:pathwise.contraction}), and to check that the resulting $f$ actually solves \eqref{eq:deterministic.TE} $\PP$-a.s.
\begin{theorem} 
\label{thm:path-by-path}
Suppose that the hypotheses of \autoref{thm:well-posedness} are satisfied with
\begin{align}
\beta>0, \quad \frac{2}{d}\beta^2+\gamma >0,
\end{align}
where $\beta$ is the Sobolev regularity of the coercive space $V$, while $\gamma$ denotes the spatial H\"older regularity of the velocity field $u$, given by \eqref{eq:regularity.u}. 

Then there exist deterministic $s\in(0,T)$ and $\beta_*>0$, and a random weak solution $f$ to \eqref{eq:TE} such that $f_t \equiv 0$ for every $t \in[0,s]$, $\PP \{ f_T \neq 0 \}=1$, and
\begin{align}
    \|f \|_{L^\infty_{\omega,t} H}<\infty,
    \quad \EE \left[\int_0^T \| f_t \|_{\dot{H}^{\beta_*}_x}^2 \dd t\right] <\infty.
\end{align}
In particular, the product $u f$ is a well-defined distribution and, for $\PP$-almost every realization of the velocity field $u$, the PDE \eqref{eq:TE} admits non-unique solutions of class $C_w H \cap L^2_t \dot{H}^{\beta_*}_x$.
\end{theorem}

\begin{example}
For $\alpha,\tau$ as in the setting \autoref{example:power.law}, the assumptions of \autoref{thm:path-by-path} are verified if either \eqref{eq:assumption.lambda.holder.u} holds (since in this regime $u$ is spatially H\"older, and no additional constraint on $\beta_*$ is required) or \eqref{eq:assumption.lambda.rough.u} holds and $\tau$ additionally satisfies
\begin{align}
    \tau < 2\alpha+\frac{4}{d}(1-\alpha)^2.
\end{align}
The second regime is nonempty, indeed for $d=2$ we have
\begin{align}
    2(1-\alpha) < 2\alpha+ 2(1-\alpha)^2, \quad \forall \alpha \in (0,3/4).
\end{align}
\end{example}
It is useful at this point to compare \autoref{thm:well-posedness} and \autoref{thm:path-by-path} with \cite[Theorems 4.2-4.3]{colombo2026effective}. In \cite[Section 6.1.2]{colombo2026effective}, the authors introduce the same family
of stationary Gaussian Ornstein-Uhlenbeck velocity fields considered here in the power-law setting of \autoref{example:power.law}. In particular, \cite[Theorem 4.2]{colombo2026effective} establishes path-by-path well-posedness of equation \eqref{eq:TE}  above what they call the \emph{refreshing uniqueness threshold}. Below this threshold, for $d\geq 3$, \cite[Theorem 4.3]{colombo2026effective} provides a specific random velocity field exhibiting almost sure non-uniqueness of solutions to the transport equation. It is important to point out that this final result relies on a separate construction and does not establish non-uniqueness for the Ornstein-Uhlenbeck family considered here. In the H\"older regime of our power-law model \autoref{example:power.law}, the spatial regularity index
is $\gamma:=\alpha-\tau/2>0$, while the temporal decorrelation rates are of order $|k|^\tau$.
Their well-posedness condition corresponds to $\gamma+\tau/2>1$, whereas in our setting
$\gamma+\tau/2=\alpha<1$. 
In view of the admissible values of $\alpha$ in \autoref{thm:path-by-path}, our examples lie strictly below that threshold. 
Consequently, \autoref{thm:path-by-path} establishes the sharpness of the refreshing uniqueness threshold for path-by-path well-posedness in the class of incompressible Gaussian Ornstein-Uhlenbeck velocity fields. This provides a positive answer, within our parameter range, to the PDE counterpart of the question raised in \cite[Problem 1]{colombo2026effective}. It is worth noting that despite this phenomenon, a well-posed stochastic notion of solution to \eqref{eq:TE} remains available in our framework below the refreshing uniqueness threshold in view of \autoref{thm:well-posedness}. The unique solution in this class is also recovered as the vanishing-diffusivity limit of the unique path-by-path solutions to \eqref{eq:ADE}, see \autoref{prop:strong_existence}.

\subsection{Particle separation and ODE non-uniqueness}\label{ssec:particles_main_results}
We next turn our attention to the motion of particles transported by the velocity field $u$. 
By the Feynman-Kac formula, the diffusivity of a passive scalar has a natural Lagrangian interpretation: the value observed at a given point is an average over (backwards) stochastic particle trajectories. 
If those trajectories concentrate when the diffusion goes to zero, this averaging mechanism disappears; on the other hand, if randomness of trajectories persists, dissipation persists in the limit as well.
This phenomenon is called \emph{(Lagrangian) spontaneous stochasticity} and can be quantified, for instance, by the Fluctuation-Dissipation relation (see \cite{drivas2017lagrangian}). 

In this subsection we need to further assume that $u\in C_{t,x}$, $\PP$-a.s., as in the case under \eqref{eq:assumption.lambda.holder.u} of \autoref{ass:concrete}.
Therefore, we can consider the equation of characteristics 
\begin{equation}\label{eq:particle.ODE}
\begin{cases}
    \dot X^x_t=u(t,X^x_t),\\ 
    X^x_0=x\in\TT^d,
\end{cases}
\end{equation}
and study their uniqueness.
In order to retain the philosophy of \cite{drivas2017lagrangian}, where failure of uniqueness for \eqref{eq:particle.ODE} is a consequence of persistence of stochasticity of the diffusive approximations, we introduce two independent $d$-dimensional Brownian motions $B^1,B^2$, also independent of the velocity field $u$, and first consider two particles starting from the same deterministic point $x \in \TT^d$:
\begin{equation}\label{eq:particle.SDE}
 \begin{cases}
\mathrm dX_t^{\kappa,j,x}=u(t,X_t^{\kappa,j,x}) \dd t +\sqrt{2\kappa} \dd B_t^j,\\
  X_0^{\kappa,j,x}=x,
 \end{cases}
 \qquad j \in \{1,2\},\quad \kappa \in (0,1).
\end{equation}

The following theorem translates the scalar regularization estimate of \autoref{thm:well-posedness} into quantitative particle separation. Moreover, the separation rate is directly connected to the space $V$ for which \autoref{ass:Q.E.V} is satisfied and, consequently, where anomalous regularization for \eqref{eq:TE} holds.
\begin{theorem}\label{thm:particle.separation}
Under the same assumptions of \autoref{thm:well-posedness}, additionally suppose that \eqref{eq:assumption.lambda.holder.u} is satisfied. Then, for each $\beta\in (0,1-\alpha),\ t>0$ and  $r\in (0,1]$ it holds:
    \begin{align}
    \sup_{\substack{x\in \TT^d,\, \kappa\in (0,1)}} \mathbb{P}\left(\mathrm{dist}(X_t^{\kappa,1,x},X_t^{\kappa,2,x})\leq r\right)
    &\lesssim 
    \left(\frac{1+t}{t}\right)^{\frac{d}{d+2\beta}}r^{\frac{2d\beta}{d+2\beta}}
    \label{eq:particle.smallball},
    \\
    \inf_{x\in \TT^d,\, \kappa \in (0,1)}   \EE \left[\mathrm{dist} (X_t^{\kappa,1,x},X_t^{\kappa,2,x})^2\right] 
    &\gtrsim 
    \left( \frac{t}{1+t}\right)^{\frac{1}{\beta}},
    \label{eq:particle.dispersion}
    \end{align}
with implicit constant independent of $t,r$.
\end{theorem}

\autoref{thm:particle.separation} provides a quantitative form of spontaneous stochasticity: particles released from the same point retain a nontrivial separation at every positive time, uniformly as the molecular diffusivity vanishes. As already mentioned, the connection between scalar dissipation and persistent Lagrangian randomness is developed in \cite[Section 4 and Appendix A]{drivas2017lagrangian}. 

The proof of \autoref{thm:particle.separation} starts, similarly to \autoref{thm:diss}, from the abstract result \autoref{pro:abstract_diss}. Consequently, the regularization estimate for \eqref{eq:ADE}, uniform in the molecular diffusivity, controls a weighted average of the energies of sine and cosine modes. We relate these energies to the statistics of particles solving \eqref{eq:particle.SDE} by representations through conditional trajectory laws, cf. \eqref{eq:representation_formula}; corresponding representations in the white-in-time setting appear in \cite[equations (3.23),(4.1),(4.2)]{le2002integration}.

For a frequency cutoff $K\geq1$, the weights are chosen to produce a normalized Fej\'er polynomial
\begin{align*}
     \Phi_K(x):=\prod_{j=1}^d\left(\frac{\sin((K+1)x_j/2)}{(K+1)\sin(x_j/2)}\right)^2.
\end{align*}
Its nonnegativity and uniform positivity near the origin allow us to detect particle separations at scale $(K+1)^{-1}$ by \eqref{eq:representation_formula}. 
In particular, the conditional independence of the two particles identifies the weighted average of scalar energies with the spatial average of the expected Fej\'er polynomial evaluated at the particle difference, as expressed in \eqref{eq:particle.forward.fejer}. Moreover, spatial homogeneity makes this expectation independent of the starting point. Therefore, the localization property of the polynomial  gives \eqref{eq:particle.smallball}.
The mean-square lower bound \eqref{eq:particle.dispersion} then follows by choosing a radius for which the small-separation probability is at most $1/2$.

It is worth mentioning that \eqref{eq:particle.dispersion} is reminiscent of Richardson's description of explosive pair dispersion \cite{richardson26}. For a $\gamma$-H\"older velocity field, Richardson's dimensional argument predicts a mean-square particle separation proportional to $t^{2/(1-\gamma)}$, recovering Richardson's $t^3$ law when $\gamma=1/3$. Recently, \cite[Theorem 1.4]{hess2025turbulent} constructed a deterministic incompressible velocity field matching this scaling rigorously. 
Observe that for the power-law rates of \autoref{example:power.law} this would heuristically predict a mean-square particle separation proportional to $t^{2/(1-\alpha+\tau/2)}$, which however gives faster separation than the lower bounds in \autoref{thm:particle.separation} under condition \eqref{eq:assumption.lambda.holder.u}. 
In fact, this dimensional argument does not account for temporal decorrelation of the advecting velocity field. 
Indeed, as described in \cite[Section 7]{chaves2003lagrangian}
and \cite[Section II.F]{eyink2013suppression}, for the power-law rates of \autoref{example:power.law}, when $\tau>1$, temporal decorrelation becomes faster than sweeping at sufficiently small scales, suggesting the same dispersion exponent as in the associated white-in-time model \eqref{eq:STE}. The white-in-time assumption changes the scaling argument and, under \eqref{eq:coefficients.q.Kraichnan}, the corresponding prediction is a mean-square separation proportional to $t^{1/(1-\alpha)}$ at small times. This fact has been rigorously established for the isotropic Kraichnan model in \cite{drivas2025anomalous}. In view of the above discussion, we expect our dispersion bounds to be sharp up to an arbitrarily small loss in the exponent, since the dispersion rate $t^{1/(1-\alpha)}$ corresponds to the limit, as $\beta\uparrow 1-\alpha$, of the exponents in \autoref{thm:particle.separation}. Moreover, since the quantitative particle separation of \autoref{thm:particle.separation} is a direct consequence of the anomalous regularization for \eqref{eq:TE}, this agreement supports the expected \emph{almost} sharpness of the regularization exponent in \autoref{thm:well-posedness}.

We next study the vanishing molecular diffusivity limit in \eqref{eq:particle.SDE} and its consequences for non-uniqueness of \eqref{eq:particle.ODE}. As already mentioned, the connection between anomalous dissipation and persistence of randomness of Lagrangian trajectories has been extensively studied in the literature \cite{bernard1998slow, e2000generalized, drivas2017lagrangian,rowan2024anomalous}. In particular, in view of \autoref{thm:diss}, the criterion of \cite[Theorem 1.3 and Section 4]{rowan2024anomalous} applies in our setting and yields non-uniqueness of (backward) characteristics on a set of positive spatial measure for \eqref{eq:particle.ODE}. In the present model, we obtain a stronger conclusion: on a common event of probability one, there are uncountably many ODE solutions from Lebesgue-almost every initial point, simultaneously on every interval $[0,T]$, however small. We also identify the unique joint vanishing-diffusivity limit measure of the velocity and a particle solving \eqref{eq:particle.SDE}, giving a periodic counterpart of \cite[Theorem 1.1]{komorowski2004transport} under the more general decorrelation assumptions of \autoref{ass:concrete}. 
In particular, \eqref{eq:particle.conditional.smallball} below implies not only that multiple ODE solutions of \eqref{eq:particle.ODE} exist, but also that the unique measure obtained by this vanishing-diffusivity procedure is almost surely nonatomic after conditioning on $u$. This answers the intrinsic-stochasticity question raised in \cite[Remark 2.6]{komorowski2004transport}. 

To simplify the notation of our final result, we set
\begin{align*}
    \mathscr U:=C_{\mathrm{loc}}([0,\infty)\times\TT^d;\mathbb R^d),
 \qquad \mathscr C:=C_{\mathrm{loc}}([0,\infty);\TT^d),
\end{align*}
both equipped with the topology of locally uniform convergence, and denote by $\mathsf P_u$ the law of $u$ on $\mathscr U$. We have the following:
\begin{theorem}\label{thm:particle.diffuse.limits}
    Assume the hypotheses of \autoref{thm:particle.separation}. 
    For every $x\in\TT^d$, the joint laws $\operatorname{Law}(u,X^{\kappa,1,x})$ have a unique vanishing-diffusivity limit $\mathsf Q^x\in\mathrm{Prob}(\mathscr U\times\mathscr C)$:
\begin{align*}
    \operatorname{Law}(u,X^{\kappa,1,x})  \rightarrow \mathsf Q^x,  \quad\text{as }\kappa\downarrow0,\text{ in }  \mathrm{Prob}(\mathscr U\times\mathscr C).
\end{align*}
This measure admits a disintegration $ \mathsf Q^x(\mathrm{d} v,\mathrm{d} X)=\mathsf P_u(\mathrm{d} v)\,\mathsf Q_v^x(\mathrm{d} X)$ with the following properties:
\begin{enumerate}
\item For $\mathsf P_u$-almost every $v$, the measure $\mathsf Q_v^x$ is supported on solutions of \eqref{eq:particle.ODE} with drift $v$ and starting from $x$.
\item Let $\mathsf Q_{v,t}^x$ be the image of $\mathsf Q_v^x$ under evaluation at time $t$.
For every $\beta\in (0,1-\alpha),\ t>0$ and $r\in(0,1]$,
\begin{align}
\label{eq:particle.conditional.smallball}
\int_{\mathscr U}(\mathsf Q_{v,t}^x \otimes\mathsf Q_{v,t}^x)
\left\{(y,z):\operatorname{dist}(y,z)\leq r\right\}\,\mathsf P_u(\mathrm{d} v)
\lesssim 
\left(\frac{1+t}{t}\right)^{d/(d+2\beta)} r^{\frac{2d\beta}{d+2\beta}},
\end{align}
with implicit constant independent of $t,r$.
\end{enumerate}

Moreover, for every $x\in\TT^d$, $\mathbb P$-a.s., \eqref{eq:particle.ODE} admits uncountably many solutions on $[0,T]$, simultaneously for every $T>0$.
There is also a set of full probability on which this conclusion holds for a.e. $x$, simultaneously for every time interval $[0,T]$.
\end{theorem}

\begin{rmk}
As mentioned above, \eqref{eq:particle.conditional.smallball} implies that, for every $x\in\TT^d$ and $t>0$, the conditional endpoint law $\mathsf Q_{v,t}^x$ is nonatomic for $\mathsf P_u$-almost every $v$.    
\end{rmk}

The proof of \autoref{thm:particle.diffuse.limits} combines scalar well-posedness and compactness of the embedding $V\hookrightarrow H$ with the quantitative separation established in \autoref{thm:particle.separation}. 
We first observe that vanishing of the Brownian perturbation in \eqref{eq:particle.SDE} ensures that every limiting joint law is supported on solutions of \eqref{eq:particle.ODE}. The main issue is then to identify a unique limiting law, despite non-uniqueness of the underlying characteristics.

Our argument for this identification differs from the one developed in \cite[Sections 3-5]{komorowski2004transport}, where uniqueness for the SPDE satisfied by the velocity field viewed from the moving particle, $u(t,X_t+\cdot)$, was studied. As noted in \cite[Remark 2.6]{komorowski2004transport}, extending that approach to two particles is obstructed by the fact that the corresponding quasi-Lagrangian process is not Markovian and, ultimately, this left open the intrinsic stochasticity question for \eqref{eq:particle.ODE} in their analysis. We instead rely on the pathwise well-posedness of \eqref{eq:TE} in $\mathcal{X}_V$ and the strong convergence of solutions of \eqref{eq:ADE} to those of \eqref{eq:TE}, based on the anomalous regularization and the compact embedding $V\hookrightarrow H$. As in the proof of \autoref{thm:particle.separation}, we use the representation formulas linking viscous solutions to conditional expectations of SDE observables. Here these formulas allow us to deduce strong convergence of the particle transition operators from the strong convergence of $\theta^\kappa$ to $\theta$; see \autoref{lem:scalar.shifted.convergence}. Moreover, since each viscous particle solving \eqref{eq:particle.SDE} is a time-inhomogeneous Markov process conditional on $u$, we can express conditional expectations of products of particle observables through successive compositions of transition and multiplication operators, cf. \eqref{eq:particle.conditional.cylinder}. Combining this formula with the strong convergence of the transition operators, we can pass to the limit as $\kappa\downarrow0$, first identifying the unique joint limit of the velocity and one particle, and then extending this identification to $n$ particles, for every $n\geq1$; see \autoref{lem:particle.joint.limits}. 
The advantage of this approach is that, conditionally on $u$, the viscous particles are independent. Their joint conditional expectations therefore factorize into one-particle conditional expectations, whose strong convergence allows us to pass to the limit in these products. The identification of the $n$-particle limit thus reduces to the one-particle case. This defines the limiting $n$-point motions, analogous to those studied in \cite{LeJRai2004}.

Once convergence of the $1$-point and $2$-point motions has been established, the quantitative separation properties of \autoref{thm:particle.diffuse.limits} follow by passing to the limit in the estimates of \autoref{thm:particle.separation}.
This yields \eqref{eq:particle.conditional.smallball} and hence nonatomicity of the conditional endpoint laws. 
A countability argument then gives uncountably many ODE solutions on every interval $[0,T]$, however small. 
Finally, translation invariance of $u$ and Fubini's theorem give the common full-probability event for almost every starting point.
We mention that the limit $2$-point motion retains also the mean-square dispersion bounds of \autoref{thm:particle.separation}.
We refer to \autoref{cor:particle.pair.limits} below for more details and, more generally, to \autoref{sec:proofs_particles} for the proofs of the results discussed in this subsection.

We conclude by returning to \cite{colombo2026effective}, whose PDE results were discussed above. \cite[Theorems 4.2-4.3]{colombo2026effective} also establish ODE well-posedness for \eqref{eq:particle.ODE} above the same \emph{refreshing uniqueness threshold} and construct examples of ODE non-uniqueness below it. In \cite[Problem 1]{colombo2026effective}, the authors ask whether such non-uniqueness also occurs for the stationary Ornstein-Uhlenbeck fields of \cite[Section 6.1.2]{colombo2026effective} considered here. Consequently, as in the PDE case discussed above, \autoref{thm:particle.diffuse.limits} provides a positive and \emph{sharp} answer to this question from a Lagrangian viewpoint.

\subsection{Other models} \label{ssec:other.models}

The starting point of our work is \autoref{ass:Q.E.V}, namely the existence of a quadratic \emph{energy} $\mathcal{E}$ for which the quadratic form $\mathcal{C}_{Q,\mathcal{E}}$, depending also on the spatial covariance structure of the noise, is coercive. In the corresponding white-in-time model \eqref{eq:STE}, this estimate provides the mechanism behind \emph{anomalous regularization}, namely existence of solutions having regularity properties that cannot hold if $u$ was replaced by a smooth velocity field.
Moreover, this coercivity also plays a key role in the pathwise uniqueness of \eqref{eq:STE}, as it allows us to absorb lower order norms and apply Gr\"onwall inequality.

The perturbed test function method allows us to recover this coercive term in the Ornstein-Uhlenbeck setting. More precisely, once $\mathcal E$ is fixed, the correctors can be formally defined, for $n\geq1$, by
\begin{align}\label{eq:perturbed_test_corrected}
    \varphi_n(\theta,u)
&:=(-1)^n\sum_{i_1,\ldots,i_n} \frac{:u^{i_1}\cdots u^{i_n}:}
 {\prod_{h=1}^n
(\lambda_{i_1}+\cdots+\lambda_{i_h})}
 \,\partial_\sigma^{i_n}\cdots
 \partial_\sigma^{i_1}\mathcal E(\theta),
\end{align}
where $:u^{i_1}\cdots u^{i_n}:$ denotes the Wick product and $\partial_\sigma^{i}F(\theta,u)=\langle D_\theta F(\theta,u),\mathcal{T}_i[\theta]\rangle$. 
The main difficulty is to control these correctors and the remainder terms. \autoref{ass:concrete} is therefore a technical requirement to develop rigorously the perturbed test function method and guarantee that the decay supplied by the denominator in the expression above compensates for the derivatives introduced by the operators $\mathcal{T}_i$ \footnote{as already discussed, to properly employ this decay, we will consider slightly different correctors with the first velocity field localized at sufficiently high modes.}. In particular, although we have restricted our analysis to \eqref{eq:TE}, this construction suggests possible extensions to other equations admitting an analogue of \eqref{ass:Q.E.V}. Here we mention some possible choices. 

First, let $a>1$ and consider the dyadic model:
\begin{align}\label{eq:dyadyc_model}
\mathrm{d}\bar{\theta}^n
=
a^{n-1}\bar{\theta}^{n-1}\circ \dd W^{n-1}-a^n \bar{\theta}^{n+1}\circ \dd W^{n},
\quad
\bar{\theta}^0 \equiv0,
\end{align}
where $(\bar{\theta}^n)_{n\in \NN}\in \ell^2(\NN)$ and $\{W^{n}\}_{n \in \NN}$ is a family of real i.i.d. Brownian motions. 
\cite[Theorem 5]{bianchi2021linear} gives an anomalous regularization result for  \eqref{eq:dyadyc_model}; namely, introducing the energy 
\begin{align*}
\mathcal E_{\mathrm{dyad},\delta}(\theta)
:=
\sum_{n\geq1}a^{-2n\delta}(\theta^n)^2
=:\|\theta\|_{H_{\mathrm{dyad}}^{-\delta}}^2,\quad  \text{for }\delta\in (0,1),
\end{align*} 
it is possible to show that
\begin{align*}
\mathcal{C}_{Q,\mathcal E}(\theta)
\leq 
-(1-a^{-2\delta})(1-a^{-2(1-\delta)})\|\theta\|_{H_{\mathrm{dyad}}^{1-\delta}}^2.
\end{align*}
Consequently, the analogous of \autoref{ass:Q.E.V} holds in this setting. Therefore, we expect that reproducing the computations presented in the present work for the setting above will suggest the analog of the concrete \autoref{ass:concrete} from which the analog of \autoref{thm:well-posedness}  follows.  
The compact embedding $H_{\mathrm{dyad}}^{1-\delta}\hookrightarrow\ell^2$ also makes this a natural setting in which to investigate the corresponding dissipation and path-by-path non-uniqueness properties.

We also mention that both \eqref{eq:TE} and the example discussed here concern linear equations and also the dynamics describing the velocity field is linear. Linear perturbations of the dynamics, as e.g. those treated in \cite{CrLuPa25}, are another natural candidate for applying the techniques developed in this work.

Finally, in view of the regularization and dissipation properties of transport noise for nonlinear equations, cf. \cite{CoMa23, galeati2026anomalous}, it is of independent interest to determine whether analogous properties hold when the noise has Ornstein-Uhlenbeck temporal correlations. A complementary direction is to study \emph{anomalous} properties of \eqref{eq:TE} in case of different random advecting velocity fields that are more realistic models of fluids and, for example, are governed by some nonlinear fluid-like equations, retaining additive noise and linear damping as in \eqref{eq:ukj}. We leave these questions for future investigation.

\subsection{Final Remarks}\label{ssec:remarks}

We conclude by discussing the (non)optimality of the parameter restrictions in \autoref{ass:concrete}, specializing for simplicity to the power-law setting of \autoref{example:power.law}. Ultimately, our application of the perturbed test function method brings to light the anomalous regularization properties of the white-in-time setting \eqref{eq:STE}. In view of \cite{eyink2013suppression}, recovering this regularization suggests restricting attention to $\tau>1$. The velocity then has regularity $u\in C_tC^{\alpha-\tau/2-}_x$, while the scalar regularity we aim to recover is $\theta\in L^2_t\dot{H}^{1-\alpha-}_x$, $\mathbb P$-a.s. This is not the only restriction on $\tau$ we expect. Indeed, in order to obtain well-defined dynamics, the product between $u$ and $\theta$ has to be defined in the sense of distributions. This in general requires $(1-\alpha)+(\alpha-\tau/2)>0$ or, equivalently, $\tau<2$. Finally, in view of the compact embedding $\dot{H}^{1-\alpha-}_x \hookrightarrow H$ we are in a context where the anomalous dissipation result applies. According to Obukhov-Corrsin theory, this is consistent with the regularity properties of $\theta$ and $u$ if $\tau>2(1-\alpha).$ In view of the above discussion, we expect, in the framework of \autoref{ass:Q.E.V}, that \autoref{thm:well-posedness} holds under the less stringent condition, compared to \autoref{example:power.law},
\begin{align}\label{eq:conj.cond}
    \max\{1,2(1-\alpha)\}<\tau<2.
\end{align}
The lower bound in \eqref{eq:conj.cond} also emerges naturally in our construction during the proof of \autoref{cl:remainder-completion}: it ensures that the damping provided by the denominators in \eqref{eq:perturbed_test_corrected} translates into an increasing gain in our estimates as more correctors are introduced. However, we do not know whether the larger regime \eqref{eq:conj.cond} can be reached by refining the estimates while keeping the same correctors defined in \eqref{eq:perturbed_test_corrected}.

In particular, from personal communications with Marco Bagnara and several interactions we had with ChatGPT, we expect that for $\alpha\in \left(1/2,1\right)$ the condition in \autoref{example:power.law} can be improved by using a version of the perturbed test function method and a structure of the correctors that is more Lagrangian in the spirit (similarly to that adopted in \cite{de2026obukhov}), although this does not suffice to recover the full conjectured range $\tau\in (1,2)$. 

This more Lagrangian construction has the drawback that it appears harder to extend to settings where a Lagrangian formulation is less clear, such as the dyadic model discussed above, and to distributional velocities, corresponding here to $\tau\geq2\alpha$. 
The latter regime necessarily includes $\alpha\in(0,1/2]$ under \eqref{eq:conj.cond}. 

We believe that our approach is clearer and more natural, and despite some technical computations in \autoref{sec:pertubed_test} it is easier to follow. Moreover, it is more intrinsic to the equation, as the correctors are constructed directly from the coercive energy structure in \autoref{ass:Q.E.V}, without requiring an additional Lagrangian structure. 
For these reasons, we chose to follow the approach developed in this paper, without compromising clarity for aiming at the optimality of the regimes of validity of our results. 

In addition, we tried as much as possible to isolate the key mechanisms that link our main results to each other. 
More specifically, if an analogue of \autoref{thm:well-posedness}, including the same uniform-in-diffusivity regularization estimates and strong convergence of viscous approximations, becomes available in a more general setting than \autoref{ass:concrete}, all our main results \autoref{thm:diss}, \autoref{thm:path-by-path}, \autoref{thm:particle.separation} and \autoref{thm:particle.diffuse.limits} immediately follow\footnote{Provided that their respective additional hypotheses are retained: the present proof of \autoref{thm:path-by-path} requires $\frac{2(1-\alpha)^2}{d}+\alpha-\frac{r^*}{2}>0$, while the particle results \autoref{thm:particle.separation} and \autoref{thm:particle.diffuse.limits} require $r^*<2\alpha$ to ensure that $u\in C_{t,x}$, $\mathbb P$-a.s.}, with the exact same proofs, cf. \autoref{thm:abstract-diss}, \autoref{thm:abstract-path-by-path}, and \autoref{thm:abstract-particles}. 
The strategies outlined above already suggested this, and it will become clearer in the detailed proofs in \autoref{sec:proofs} and \autoref{sec:proofs_particles} and the discussions therein. 
Indeed, the only ingredients they need are the well-posedness and uniform regularization estimates for \eqref{eq:ADE} and \eqref{eq:TE}, the strong convergence of the viscous approximations, the compact embedding $V\hookrightarrow H$ and the stationarity and spatial homogeneity of the Ornstein-Uhlenbeck velocity field $u.$ 

\section{Preliminaries}\label{sec:preliminaries}

\subsection{Properties of the velocity field}

In this subsection we collect standard properties satisfied by the advecting velocity field $u$ of \eqref{eq:TE}.

\begin{proposition} \label{prop:regularity.u}
Under \autoref{ass:concrete}, suppose that each $u^i$ solving \eqref{eq:ukj} is statistically stationary. Then the series \eqref{eq:u} converges, and it admits a version such that, for every $T<\infty$, $1\leq p<\infty$, and $\gamma<\alpha-r^*/2$, $u \in  L^p_{\omega}C_tC^\gamma_x.$
\end{proposition}

\begin{proof}
We first observe that, by stationarity of the Ornstein-Uhlenbeck coordinates, it holds
\begin{align}\label{eq:stationary_bounds}
\EE[|u^i_t|^2] = \frac{\lambda_iq_i}{2}, \quad \EE[|u^i_t-u^i_s|^2] = \lambda_iq_i (1-e^{-\lambda_i|t-s|}), \quad \forall t,s \in [0,T].
\end{align}
We next introduce a Littlewood-Paley decomposition of $u$, namely we take a family $\{\Delta_n\}_{n \in \NN}$ of operators whose Fourier symbols are supported in the annuli $\{\mathcal{I}_n\}_{n \in \NN}$ and form a partition of unity, cf. \cite[Chapter 2]{bahouri2011fourier}, and define the processes $u_n:=\Delta_n u$.
Since each $u_n$ has only finitely many active Fourier modes, it is a smooth process in space.

Since all the assumptions of the proposition can fail only for finitely many indices and finitely many dyadic blocks, we may assume, without loss of generality, that they hold for every $i$ and every $n \in \NN$, after possibly enlarging the implicit constants.
By \eqref{eq:coefficients.q.Kraichnan}, it holds $q_i\lesssim 2^{-n(d+2\alpha)}$ on $\mathcal{I}_n$. Using this bound, the independence of the coordinates $u^i$, the uniform boundedness of the fields $\sigma_i$, \eqref{eq:assumption.lambda} and \eqref{eq:stationary_bounds}, we obtain for every $s,t \in [0,T]$
\begin{subequations}
\begin{align}
 \sup_{x\in \TT^d}\EE\left[|u_n(t,x)|^2\right]
 &\lesssim 2^{-n(d+2\alpha)} \sum_{i\in \mathcal{I}_n}\lambda_i \lesssim 2^{n(r^*-2\alpha)},
 \label{eq:u.block.variance} \\
 \sup_{x\in \TT^d}\EE\left[|u_n(t,x)-u_n(s,x)|^2\right] &\lesssim 2^{n(r^*-2\alpha)}
 \min\{1,2^{n(d+r^*)}|t-s|\},
 \label{eq:u.block.increments}
\end{align}
\end{subequations}
where in the second line we have used the bound $\max_{i\in \mathcal{I}_n}\lambda_i \leq \sum_{i\in \mathcal{I}_n}\lambda_i \lesssim 2^{n(d+r^*)}$.

Let us now fix $\gamma<\alpha-r^*/2$ and $1\leq p<\infty$, and choose an auxiliary exponent $m>\max\{p,4\}$ sufficiently large such that 
\begin{align}
\gamma + r^*/2-\alpha + \frac{3d+2r^*}{m}<0,   
\end{align}
and set $\vartheta:=2/m<\frac{1}{2}$. Then, Gaussian moment estimates and \eqref{eq:u.block.increments} yield 
\begin{align*}
&\mathbb{E}\left[\int_{\TT^d}\int_0^T \int_0^T \frac{|u_n(t,x)-u_n(s,x)|^m}{|t-s|^{1+\vartheta m}} \dd s\dd t\dd x\right]
\\ &\quad  
\lesssim 2^{nm(r^*/2-\alpha)}\int_0^T\int_0^T
 \frac{\min\{1,2^{n(d+r^*)}|t-s|\}^{m/2}}{|t-s|^{1+\vartheta m}} \dd s \dd t
\\ &\quad \lesssim_{T,m,\vartheta} 2^{nm(r^*/2-\alpha)}2^{n\vartheta m(d+r^*)}.
\end{align*}
Together with \eqref{eq:u.block.variance}, which controls the $L^m_{t,x}$ part of the norm, this gives
\begin{align}
    \left(\EE\left[\|u_n\|_{W^{\vartheta,m}_tL^m_x}^m\right]\right)^{1/m}
 \lesssim_{T,m,\vartheta} 2^{n(r^*/2-\alpha)}2^{n\vartheta(d+r^*)}.
\end{align}
Since $\vartheta m>1$, the Sobolev embedding $W^{\vartheta,m}_tL^m_x \hookrightarrow C_tL^m_x$, together with Bernstein's inequality and the Fourier localization of $u_n$ to $\mathcal{I}_n$, implies
\begin{align*}
    \left( \EE\left[\sup_{t\in [0,T]}\|u_n(t)\|_{L^\infty_x}^m\right]
 \right)^{1/m}\lesssim 2^{n(r^*/2-\alpha)}2^{n(3d+2r^*)/m}.
\end{align*}
Moreover, for each dyadic Fourier block,
$\|u_n(t)\|_{C^\gamma_x}
 \lesssim 2^{n\gamma}\|u_n(t)\|_{L^\infty_x}$. Therefore, since $m\geq p$, Jensen's inequality yields
 \begin{align*}
 \sum_{n \in \NN}
 \left(\EE\left[\|u_n\|_{C_tC^\gamma_x}^p\right]\right)^{1/p}
 \lesssim \sum_{n \in \NN}2^{n(\gamma+r^*/2-\alpha+(3d+2r^*)/m)}
 <\infty.
 \end{align*}
 Hence, the series $\sum_{n\geq 0} u_n$ converges in $L^p_\omega C_tC^\gamma_x$, $\PP$-a.s. absolutely in $C_tC^\gamma_x$, and it coincides with the original process $u$. 
\end{proof}

\begin{lemma}\label{rmk:signed.reversal}
Let $u$ be the stationary velocity field of \autoref{prop:regularity.u}, and for every fixed $t>0$ consider the time reversal 
\begin{align*}
 \bar u(s,x) := -u(t-s,x),\quad s \in [0,t],\, x \in \TT^d.
\end{align*}
Then $u$ and $\bar u$ have the same law as random variables taking values in $C([0,t];C^\gamma_x)$, for every $\gamma<\alpha-r^*/2$. 
\end{lemma}
\begin{proof}
    The stationary Ornstein-Uhlenbeck coordinates satisfy 
\begin{align*}
 \EE[u_s^i u_r^j]
 =\delta_{ij} \frac{\lambda_i q_i}{2} e^{-\lambda_i|s-r|}=\EE[(-u_{t-s}^i)(-u_{t-r}^j)],
 \quad \forall i,j \in \mathcal{I}, \quad \forall s,r \in [0,t].   
\end{align*}
Hence, the two Gaussian families $\{u^i\}_{i \in \mathcal{I}}$ and $\{\bar u^i\}_{i \in \mathcal{I}}$ have the same finite-dimensional distributions, in particular $\sum_{n \leq N} \Delta_n u$ and $\sum_{n \leq N}  \Delta_n \bar u$ have the same law as $C([0,t];C^\gamma_x)$ random variables for every integer $N$. 
Passing to the limit as $N \to \infty$ and invoking the convergence of \autoref{prop:regularity.u} gives the claim.
\end{proof}

The following lemma gives space homogeneity of the velocity field $u$; for fixed $z \in \TT^d$, in the following we denote $\tau_z f := f(\cdot+z)$ the translation operator on the space variable.
\begin{lemma} \label{lem:u.homogeneous}
The stationary velocity field $u$ given by \autoref{prop:regularity.u} is spatially homogeneous, namely for every $z \in \TT^d$ the two stochastic processes $u$ and $\tau_z u$ have the same law as $C_t C^\gamma_x$-valued random variables.  
\end{lemma}

\begin{proof} 
Using the assumptions \eqref{eq:assumption.coefficients.noise.homogen} and \eqref{eq:assumption.coefficients.rate.homogen} on the coefficients we can rewrite $u$ as 
\begin{align} \label{eq:u.pairing}
    u(x)  &= \sum_{\ell =1 }^{d-1}\sum_{k \in \ZZ^d_+}  a_{k,\ell} \left( u^{k,\ell} \cos(k \cdot x) - u^{-k,\ell} \sin(k \cdot x) \right).
\end{align}
For every fixed $k\in\Z^d_+$ and $\ell \in \{1,\dots,d-1\}$, translation by $z$ transforms the functions in the sum above as
\begin{align}
  u^{k,\ell} \cos(k \cdot (x+z)) - u^{-k,\ell} \sin(k \cdot (x+z)) 
  &=
 \left( u^{k,\ell} \cos(k \cdot z) - u^{-k,\ell} \sin(k \cdot z)\right) \cos(k \cdot x) 
 \\
 &\quad
 - \left( u^{k,\ell} \sin(k \cdot z) + u^{-k,\ell} \cos(k \cdot z) \right) \sin(k \cdot x)
 \\
 &=: \tilde u^{k,\ell}  \cos(k \cdot x)  -  \tilde u^{-k,\ell} \sin(k \cdot x) ,
\end{align}
and the pair $(\tilde u^{k,\ell},\tilde u^{-k,\ell})$ has the same Gaussian law as $( u^{k,\ell}, u^{-k,\ell})$ since it is obtained by the latter by rotation.
Moreover, each pair $( u^{k,\ell}, u^{-k,\ell})$ is independent of all other pairs $\{( u^{h,l}, u^{-h,l})\}_{h,l}$ unless $h= \pm k$ and $l=\ell$, and hence translation preserves the joint law of the entire family of processes $\{(u^{k,\ell},u^{-k,\ell})\}_{k,\ell}$.
It follows that every finite sum in \eqref{eq:u.pairing} is spatially homogeneous, in particular so is each process $u_n$ defined in the proof of \autoref{prop:regularity.u}. Using the convergences $\sum_{n \geq 0} u_n \to u$ and $\sum_{n \geq 0} \tau_z u_n \to \tau_z u$ in $L^p_\omega C_t C^\gamma_x$, and in particular in law, yields the desired result.
\end{proof}

\subsection{Advection-diffusion equation}\label{subsec:advection_diff}

In the proof of \autoref{thm:well-posedness} we will need a diffusive approximation of \eqref{eq:TE} in order to show probabilistically strong existence of solutions. For this reason, we recall the (random) advection-diffusion equation \eqref{eq:ADE} for $\kappa \in (0,1)$:
\begin{align*}
    \mathrm{d} \theta^\kappa + u \cdot \nabla \theta^\kappa \dd t = \kappa \Delta \theta^\kappa \dd t.
\end{align*}
The next lemma establishes well-posedness for \eqref{eq:ADE} in the energy class. We include a proof based on the divergence-free structure and spatial regularity of $u$.
By \autoref{prop:regularity.u}, the product $u\theta^\kappa$ is well defined as a distribution whenever $\theta^\kappa\in L^2_tH^1_x$; the advection term is then interpreted as $u\cdot\nabla\theta^\kappa :=\operatorname{div}(u\theta^\kappa)$.
\begin{lemma} \label{lem:AD}
Under the same assumptions of \autoref{prop:regularity.u}, for every $s\in [0,T]$ and for every $\mathcal{F}_s$-measurable initial condition $\bar \theta \in L^\infty_\omega L^2_x$, the advection-diffusion equation \eqref{eq:ADE} is well-posed on the time interval $[s,T]$.
More precisely, probabilistically strong existence and path-by-path uniqueness of distributional solutions to \eqref{eq:ADE} on the time interval $[s,T]$ hold in the class
\begin{align}
    \theta^\kappa \in C([s,T];L^2_x) \cap L^2([s,T];H^1_x),
    \quad
    \PP\mbox{-a.s.}
\end{align}
In addition, the unique solution $\theta^\kappa$ satisfies $\PP$-a.s. the energy balance
\begin{align}\label{eq:viscous_energy_balance}
    \| \theta^\kappa_t \|_{L^2_x}^2 + 2\kappa \int_s^t \| \nabla \theta^\kappa_r \|_{L^2_x}^2 \dd r = \| \bar \theta\|_{L^2_x}^2, \quad \text{for each } t\in [s, T].
\end{align}
On the same event of probability one, the solution preserves the spatial mean:
\begin{equation}\label{AD:mean}
 \int_{\TT^d}\theta^\kappa_t(x) \dd x=\int_{\TT^d}\bar\theta(x) \dd x, \quad \text{for each } t\in [s, T].
\end{equation}
Finally, if $\bar\theta\geq0$ almost everywhere, $\mathbb{P}$-a.s., then, on an event of probability one,
\begin{equation}\label{AD:positivity}
 \theta^\kappa_t\geq0 \quad\text{almost everywhere}, \quad \text{for each } t\in [s, T].
\end{equation}
\end{lemma}

The proof of \autoref{lem:AD} is given in \autoref{app:preliminaries}.

\subsection{Gaussian spaces and Wick products} \label{ssec:wick}
We recall standard facts on Gaussian chaoses and Wick products and their relation to Ornstein-Uhlenbeck generators, fixing the notation used below. We refer to \cite{bogachev2018ou} and \cite[Chapters 2-3]{janson1997gaussian} for background and details on the concepts introduced here.

Recall that we have denoted the set of indices $\mathcal{I}$. We consider the product space $\mathbb R^{\mathcal I}$, endowed with its product $\sigma$-algebra $\mathcal{G}$, and define the Gaussian probability measure on $(\mathbb R^{\mathcal I},\mathcal{G})$
\begin{align*}
\mu:=\bigotimes_{i\in\mathcal I}\mathcal N\left(0,v_i\right),
\quad v_i:= \frac{\lambda_i q_i}{2}, \quad \lambda_i>0,\quad q_i\geq 0, 
\end{align*}
where we adopt the convention $\mathcal N(0,0):=\delta_0$.
Notice that, with the normalization of \eqref{eq:ukj}, $\mu$ is the invariant law of the processes $\{u^i\}_{i \in \mathcal{I}}$. 
We denote the coordinates in $\mathbb R^{\mathcal I}$ by $\{z^i\}_{i \in \mathcal{I}}$. In the following we will equivalently see each $z^i$ as a random variable on $(\mathbb R^{\mathcal I},\mathcal{G},\mu)$ with Gaussian law $\mathcal N\left(0,v_i\right)$.

For fixed $v \geq 0$, let $H_m^{(v)}$ denote the standard Hermite polynomials, defined by the relation
\begin{align}
    \sum_{m=0}^{\infty}\frac{t^m}{m!}H_m^{(v)}(z) :=\exp\left(tz-\frac{vt^2}{2}\right).
\end{align}

We use the following notation for the Wick products in $(\mathbb R^{\mathcal I},\mathcal{G},\mu)$: given indices $i_1,\dots,i_n \in \mathcal{I}$ and $i \in \mathcal{I}$, we denote $m_i:=|\{h : i_h=i\}|$ the multiplicity of the index $i$ among the $n$-tuple $i_1,\dots,i_n$; then we define the Wick monomial
\begin{align}  \label{eq:definition.wick}
    z^{:i_1,\dots,i_n:} := \prod_{i\in\mathcal I}H_{m_i}^{(v_i)}(z^i).    
\end{align}
We have used the notation $z^{:i_1,\dots,i_n:}$, instead of the more standard $:z^{i_1} \cdots z^{i_n} :$, in order to shorten some formulae in \autoref{sec:pertubed_test}. 

Let $\mathscr C \subset L^2(\mu)$ denote the smooth cylindrical functions on $\RR^\mathcal{I}$, namely those depending smoothly on finitely many coordinates $z^i$ and having derivatives of every fixed order growing at most polynomially. 
The Ornstein-Uhlenbeck infinitesimal generator $\mathcal L_0$ is given on cylindrical functions by the formula
\begin{equation} \label{eq:L0.cylindrical}
\mathcal L_0 F 
=\sum_{i\in\mathcal I}\lambda_i
\left(v_i\partial_{z^i}^2F-z^i\partial_{z^i}F\right),
\quad \forall F\in\mathscr C,
\end{equation}

For any integer $n \geq 1$, the $n$-th order Gaussian chaos $\mathscr H_n$ is defined as the closed span in $L^2(\mu)$ of the Wick monomials of the form $z^{:i_1,\dots,i_n:}$, with $i_1,\dots,i_n \in \mathcal{I}$. The space $\mathscr H_0$ is made of constant functions. 
For $n,m \in \NN$, $n \neq m$, the spaces  $\mathscr H_n$ and $\mathscr H_m$ are orthogonal in $L^2(\mu)$.
We denote $\mathcal{P}_n : L^2(\mu) \to \mathscr H_n $ the orthogonal projector on the $n$-th order Gaussian chaos.

With this notation in mind, we state the following result on the action of the Ornstein-Uhlenbeck infinitesimal generator $\mathcal L_0$ on Wick monomials. It is a direct consequence of \cite[Theorem 1.4]{bogachev2018ou} and the semigroup identity of \cite[p.202]{bogachev2018ou} by coordinatewise rescaling and tensorization.

\begin{lemma}\label{lem:OU.wick}
For every integer $n\geq1$ and $i_1,\dots,i_n\in\mathcal I$, the Wick monomial $z^{:i_1,\dots,i_n:}$ belongs to $D(\mathcal{L}_0)$ and satisfies
\begin{equation}\label{eq:L0.Wick}
\mathcal L_0 (z^{:i_1,\dots,i_n:})
=-\left(\lambda_{i_1}+\cdots+\lambda_{i_n}\right)z^{:i_1,\dots,i_n:}.
\end{equation}
\end{lemma}

The following identity is an immediate consequence of the Wick multiplication formula \cite[Theorem 3.15]{janson1997gaussian}, applied to two blocks of sizes $1$ and $n$.
\begin{lemma} 
For every integer $n \geq 1$ and indices $j,i_1,\dots,i_n \in \mathcal{I}$, it holds
    \begin{align} \label{eq:wick.products.relation}
    z^j z^{:i_1,\dots,i_n:} = z^{:j,i_1,\dots,i_n:} + \sum_{h=1}^n \delta_{j,i_h} v_j z^{:i_1,\dots,\widehat{i_h},\dots,i_n:},
\end{align}
where $\delta_{j,i_h}$ denotes the Kronecker delta and $z^{:i_1,\dots,\widehat{i_h},\dots,i_n:}$ is the Wick monomial of degree $n-1$ with index $i_h$ omitted, namely
\begin{align}
    z^{:i_1,\dots,\widehat{i_h},\dots,i_n:} := 
    \begin{cases}
    1 & \mbox{if } n=1,
        \\
        z^{:i_2,\dots,i_n:}, & \mbox{if } n>1,\, h=1,
        \\
        z^{:i_1,\dots,{i_{h-1}},{i_{h+1}}\dots,i_n:}, & \mbox{if } n>1,\,1<h<n
        \\
        z^{:i_1,\dots,i_{n-1}:}, & \mbox{if } n>1,\,h=n.
    \end{cases}  
\end{align}
\end{lemma}

To develop the following arguments, it is also convenient to introduce an additional function of the Gaussian space related to the spatial covariance structure of the velocity field $u$ defined in \autoref{prop:regularity.u}. Therefore, recalling the definition of the index annuli $\mathcal{I}_n$ given in \eqref{eq:definition.annuli}, we set, for $R \in \NN$, 
\begin{align}
    \label{eq:definition.JR} 
    \mathcal{J}_R := \bigcup_{n \leq R}\mathcal{I}_n \subset \mathcal{I},
\end{align}
and for $\gamma \in \R$ let us introduce the measurable function on $\RR^\mathcal{I}$ defined by 
\begin{align}
\label{eq:definition.function.U}
U(z)
:= 1+\sup_{R\in \NN}\sup_{G\in[0,\infty]}
 \left\|\sum_{\substack{i\in\mathcal J_R\\\lambda_i\leq G}}z^i\sigma_i\right\|_{C^\gamma_x}.
\end{align}
The function $U$ simultaneously controls the regularizations of the velocity field obtained by imposing cutoffs on both spatial frequencies (via the parameter $R$) and temporal decorrelation rates (via the parameter $G$).

Furthermore, let us define
\begin{align} \label{eq:definition.process.Ut}
    U_t:=U((u_t^i)_{i\in\mathcal I}).
\end{align}
Recalling the definition of the operator $\Lambda$ from \autoref{ssec:abstract.setting}, the following lemma holds: 
\begin{lemma}\label{lem:velocity.control}
Assume \autoref{ass:concrete} and fix $\gamma<\alpha-r^*/2$. 
Then
\begin{align*}
    U \in \bigcap_{p<\infty} L^p(\mu).
\end{align*}
Moreover, there is a constant $c_\Lambda>0$, independent of $\gamma$ and $T$, such that for every $\gamma_*<\gamma$ and $z\in \mathbb{R}^{\mathcal{I}}$ with $U(z)<+\infty$ it holds
\begin{equation}\label{eq:input.damped}
 \sum_{j\geq0}2^{j\gamma_*}\sup_{R\in \NN}\sup_{s\geq0}
 e^{c_\Lambda2^{jr_*}s}
\left\|\Delta_j e^{-s\Lambda}
\sum_{i\in\mathcal J_R}z^i\sigma_i\right\|_{L^\infty_x}
\lesssim U(z).
\end{equation}
Finally, the process $U_t$ defined by \eqref{eq:definition.process.Ut} is continuous, adapted and satisfies
\begin{equation}\label{eq:input.U}
 \EE\left[\sup_{0\leq t\leq T}U_t^p\right]\lesssim (1+T)\quad \text{for every }p<+\infty,
\end{equation}
\begin{equation}\label{eq:input.damped.temporal}
 \sum_{j\geq 0}2^{j\gamma_*}\sup_{R\in \NN}\sup_{s\geq 0}
 e^{c_\Lambda2^{jr_*}s}
 \left\|\Delta_j e^{-s\Lambda}
       \sum_{i\in\mathcal J_R}u_t^i\sigma_i\right\|_{L^\infty_x}
       \lesssim U_t,\quad \text{for each }t\in [0,T].
\end{equation}
\end{lemma}
We defer the proof of \autoref{lem:velocity.control} to \autoref{app:preliminaries}.

\subsection{Random Transport Maps}\label{subsec:abstract_map}
In this subsection we establish some abstract results for linear random maps.
We first construct a jointly measurable pathwise realization of a family of random non-expanding maps on a separable Hilbert space.
We then introduce a class of maps on $L^2(\TT^d)$ satisfying positivity and conservation properties, that we call \emph{Random Transport Solution Maps}, and prove \autoref{lem:transport.no.dissipation} on energy conservation.
These results will be applied to the solution map supplied by \autoref{thm:well-posedness} in the proofs of \autoref{thm:diss} and \autoref{thm:path-by-path}.

We begin with the following pathwise realization lemma, which adapts the argument of \cite[Theorem 3.1]{ThTh04} to a family of time-dependent operators. For the sake of completeness, we detail its proof in \autoref{app:preliminaries}.
\begin{lemma}
\label{lem:pathwise.contraction}
Let $(\Omega,\mathcal{F},\mathbb P)$ be a complete probability space and let $\cH$ be a separable real Hilbert space.
Let $\mathcal{S}:[0,T] \times \cH\to L^\infty_\omega \cH$ be a map, linear in the second argument, satisfying the following conditions:

\begin{align} \label{eq:Sf.contraction.as}
\forall t \in [0,T],   
\quad \forall f \in \cH:
\quad
\|(\mathcal{S}(t,f))(\omega)\|_{\cH} \leq \|f\|_{\cH},
\quad
&\PP \mbox{-a.s.};
\end{align}
and
\begin{align} \label{eq:Sf.weak.cont}
\forall f \in {\cH}:
\quad
\mathcal{S}(\cdot,f)(\omega) \in C_w([0,T];\cH),
\quad
&\PP \mbox{-a.s.}
\end{align}

Then there exists an $\mathcal{F} \otimes \mathcal{B}([0,T]) \otimes \mathcal{B}(\cH)$-measurable map $\widehat {\mathcal{S}}:\Omega\times[0,T] \times  \cH\to \cH$ 
such that:
\begin{enumerate}
\item for every $\omega\in\Omega$ and $t \in [0,T]$, the map $\widehat {\mathcal{S}}(\omega,t,\cdot)$ is a bounded real linear operator on $\cH$, with bound
\begin{align} \label{eq:hat.Sf.contraction.as}
    \|\widehat{\mathcal{S}}(\omega,t,f)\|_{\cH}\leq \|f\|_{\cH},
  \quad \forall f\in \cH;
\end{align}
\item for every $\omega\in\Omega$ and $f\in \cH$, it holds 
\begin{align} \label{eq:hat.Sf.weak.cont}
   \widehat{\mathcal{S}}(\omega,\cdot,f) \in C_w([0,T];\cH) ;
\end{align}
 \item For every $f \in \cH$, the processes $\widehat{\mathcal{S}}(\cdot,\cdot,f)$ and $\mathcal{S}(\cdot,f)(\cdot)$ are indistinguishable;
 \item
 if $\tilde{\mathcal{S}}:\Omega \times [0,T] \times \cH \to \cH$ is another $\mathcal{F} \otimes \mathcal{B}([0,T]) \otimes \mathcal{B}(\cH)$-measurable map satisfying properties $(1)$-$(2)$-$(3)$ above, then for $\PP$-almost every $\omega \in \Omega$ and every $t \in [0,T]$ it holds $\tilde{\mathcal{S}}(\omega,t,\cdot)=\widehat{\mathcal{S}}(\omega, t,\cdot)$ as linear operators on $\cH$.
\end{enumerate}
\end{lemma}

Morally speaking, the lemma says that if a map $\mathcal{S}$ as above is such that for every fixed $t \in [0,T]$ and $f \in \cH$ there exists a full-probability set, possibly depending on $t$ and $f$, such that the random variable $\mathcal{S}(t,f)$ has the properties in the statement, then one can find a full probability set such that the same properties hold simultaneously for all $t$ and $f$ up to indistinguishability. The concrete application in the following will be that of considering the solution map associated with \eqref{eq:TE} as a random variable taking values in deterministic maps from $[0,T] \times \cH$ to $\cH$.

We now specialize to $\cH=L^2_x$ and introduce an abstract class of random maps through positivity, preservation of constants, and preservation of the spatial integral. The preceding lemma allows us to formulate these conditions in terms of a unique pathwise realization.

\begin{definition} \label{def:transport.map}
Let $(\Omega,\mathcal{F},\mathbb P)$ be a complete probability space and let $\cH=L^2_x$.
We say that a map $\mathcal{S}:[0,T] \times \cH\to L^\infty_\omega \cH$ is a \emph{random transport solution map} if it satisfies the assumptions of \autoref{lem:pathwise.contraction}, and its pathwise realization $\widehat{\mathcal{S}} : \Omega \times [0,T] \times \cH \to \cH$ has the following properties:
\begin{enumerate}
    \item there exists a full probability set $\Omega_*\in\mathcal F$ such that for every $\omega \in \Omega_*$ and $t \in [0,T]$ 
    it holds $\widehat{\mathcal{S}}(\omega,t,1)=1$;
    \item 
    for every $f \in \cH$ with $f \geq 0$ there exists a full probability set $\Omega_f \in \mathcal{F}$ such that for every $\omega \in \Omega_f$ and $t \in [0,T]$ it holds $\widehat{\mathcal{S}}(\omega,t,f) \geq 0$ almost everywhere.
\end{enumerate}    
\end{definition}

\begin{rmk}\label{rmk:transport1}
Notice that, by item $(4)$ of \autoref{lem:pathwise.contraction}, the definition is independent of the choice of the pathwise realization $\widehat{\mathcal{S}}$.
Moreover, \eqref{eq:hat.Sf.contraction.as} and \cite[Chapter 1, Lemma 1.2]{Krengel1985} give that $\widehat{\mathcal{S}}(\omega,t,1)=1$ holds true if and only if the adjoint map $\widehat{\mathcal{S}}^*(\omega,t,\cdot) := (\widehat{\mathcal{S}}(\omega,t,\cdot))^*$ satisfies $\widehat{\mathcal{S}}^*(\omega,t,1)=1$. In particular, $\widehat{\mathcal{S}}(\omega,t,\cdot)$ preserves the spatial average:
    \begin{align}
        \int_{\TT^d} \widehat{\mathcal{S}}(\omega,t,f) \dd x = \int_{\TT^d} f \dd x,
        \quad
        \forall f \in L^2_x
    \end{align}
    if and only if $\widehat{\mathcal{S}}(\omega,t,1)=1$.
\end{rmk}
\begin{rmk}\label{rmk:transport2}
  \autoref{def:transport.map} actually implies that the full-probability event in item $(2)$  can be chosen independently of the nonnegative datum $f$. Indeed, let  
  \begin{align*}
      \cH_+ := \{f\in\cH : f\geq 0 \text{ almost everywhere}\}.
  \end{align*}
  Since $\cH$ is separable, we can fix a countable dense subset $D_+\subset \cH_+$ and set $\Omega_0=\bigcap_{f\in D_+}\Omega_f$, where $\Omega_f$ are the events of full probability introduced in \autoref{def:transport.map}. By definition $\PP(\Omega_0)=1$ and $\widehat{\mathcal S}(\omega,t,\cdot)$ is a non-expanding map on $\cH$ for each $\omega\in \Omega_0,\ t\in [0,T].$ We now show that item $(2)$ holds on $\Omega_0$ simultaneously for each $f\in \cH_+$. To this end, fix $f\in\cH_+$, and choose a sequence $(f_n)_{n\geq1}$ in $D_+$ converging to $f$ in $\cH$. For every $t\in[0,T]$ and $ \omega\in \Omega_0$, we have $\widehat{\mathcal S}(\omega,t,f_n)\in\cH_+$. Moreover, since the maps are non-expanding, we have $\|\widehat{\mathcal S}(\omega,t,f_n)-\widehat{\mathcal S}(\omega,t,f)\|_{\cH}\rightarrow 0$.
  Since the cone $\cH_+$ is closed in $\cH$, it follows that $\widehat{\mathcal S}(\omega,t,f)\in\cH_+$, proving the claim.
\end{rmk}
The next lemma provides a general property of dissipation for random transport solution maps: preservation of the $L^2_x$ norm for a bounded initial datum implies the same property for every bounded Borel function of that datum. Equivalently, dissipation for any such function implies strict dissipation for the original datum.

\begin{lemma}\label{lem:transport.no.dissipation}
Let $\mathcal S$ be a random transport solution map in the sense of \autoref{def:transport.map}, and let $\widehat{\mathcal S}$ be its pathwise realization.
There exists $\Omega_0\in\mathcal F$, with $\PP(\Omega_0)=1$, such that, for every $\omega\in\Omega_0$, $t\in[0,T]$ and $f\in L^\infty_x$ satisfying
\begin{align*}
    \|\widehat{\mathcal S}(\omega,t,f)\|_{\cH}=\|f\|_{\cH},
\end{align*}
we have
\begin{align*}
    \|\widehat{\mathcal S}(\omega,t,\Phi(f))\|_{\cH}=\|\Phi(f)\|_{\cH}
\end{align*}
for every bounded Borel function $\Phi:\RR\to\RR$.
\end{lemma}

\begin{proof}
By \autoref{def:transport.map}, \autoref{rmk:transport1} and \autoref{rmk:transport2} we can choose an event $\Omega_0$ of full probability on which, simultaneously for every $t\in[0,T]$, $\widehat{\mathcal S}(\omega,t,\cdot)$ is a linear
non-expanding map on $L^2_x$ preserving constants and positivity, and its adjoint also preserves constants and positivity. For each $\omega\in\Omega_0,\ t\in[0,T]$ we define
\begin{align*}
    A_{\omega,t}:=\widehat{\mathcal S}(\omega,t,\cdot)^*\widehat{\mathcal S}(\omega,t,\cdot).
\end{align*}
With this definition we have, on $\Omega_0\times [0,T]$, that $I-A_{\omega,t}$ is a nonnegative operator on $\cH$ and, for every $g\in\cH$, it holds $ \|g\|_{\cH}^2-\|\widehat{\mathcal S}(\omega,t,g)\|_{\cH}^2=\|(I-A_{\omega,t})^{1/2}g\|_{\cH}^2.$
Consequently, \begin{align}\label{eq:consequence_no_diss}
    \|\widehat{\mathcal S}(\omega,t,g)\|_{\cH}=\|g\|_{\cH}
 \quad\iff \quad A_{\omega,t}g=g.
\end{align}
Moreover, by definition, $A_{\omega,t}$ is self-adjoint, preserves positivity and satisfies $A_{\omega,t}1=1$. Therefore, for every $g\in L^\infty_x$, and almost every $x\in \TT^d$ it holds
\begin{align*}
 |A_{\omega,t}g(x)|
 &\leq A_{\omega,t}|g|(x)
 \leq \|g\|_{L^\infty_x}A_{\omega,t}1(x)=\|g\|_{L^\infty_x}.
\end{align*}
In addition, for every $g\in\cH$, self-adjointness and preservation of positivity give
\begin{align*}
 \|A_{\omega,t}g\|_{L^1_x}
 &\leq\int_{\TT^d}A_{\omega,t}|g| \dd x=\int_{\TT^d}|g| \dd x=\|g\|_{L^1_x}.
\end{align*}
Therefore, by density, $A_{\omega,t}$ extends to a positive contraction on $L^1_x$. Thus $A_{\omega,t}$ is a Markov operator and is conservative in the sense of \cite[p. 117]{Krengel1985}. Indeed, $1\in L^1_x$ and $A_{\omega,t}^n1=1$ for every
$n\geq1$, so conservativity follows from \cite[Chapter 3, Theorem 1.6]{Krengel1985}. Then \cite[Chapter 3, Lemma 3.3]{Krengel1985} implies that, for $g\in L^\infty_x$, $A_{\omega,t}g=g$ if and only if $g$ is $\mathcal{I}_{A_{\omega,t}}$-measurable, where
\begin{align*}
\mathcal{I}_{A_{\omega,t}}:=
\left\{B\subset\TT^d\text{ measurable}:
A_{\omega,t}\one_B=\one_B\ \text{a.e.}\right\}.
\end{align*}
By the assumption on $f$ and \eqref{eq:consequence_no_diss}, we have $A_{\omega,t}f=f$. The previous characterization therefore implies that $f$ is $\mathcal I_{A_{\omega,t}}$-measurable. Since $\Phi:\RR\to\RR$ is bounded and Borel measurable, $\Phi(f)$ is also $\mathcal I_{A_{\omega,t}}$-measurable. Hence, a further application of \cite[Chapter 3, Lemma 3.3]{Krengel1985} implies $A_{\omega,t}\Phi(f)=\Phi(f)$, and
\eqref{eq:consequence_no_diss} gives \begin{align*}
 \|\widehat{\mathcal S}(\omega,t,\Phi(f))\|_{\cH} =\|\Phi(f)\|_{\cH}.
\end{align*}
This proves the claim for every $\omega\in\Omega_0$ and $t\in[0,T]$.
\end{proof}

\subsection{Covariance coercivity}\label{subsec:coercivity_cov}
In this subsection we specify one explicit example of noise covariance satisfying \autoref{ass:Q.E.V}. We refer, in particular, to \cite[Proposition 5.9]{GaKoMa27+} for a proof of the following statement.
\begin{proposition} \label{prop:covariance.coercivity}
     Let $d \geq 2$ and suppose \eqref{eq:coefficients.q.Kraichnan} holds with $\alpha \in (0,1)$, except for finitely many indices $(k,\ell) \in \mathcal{I}$. 
Then, for every $\delta \in (0,1-\alpha]$, \autoref{ass:Q.E.V} is satisfied with
\begin{align}
    \mathfrak{m} (k) := |k|^{-2\delta},
    \quad
    \mathcal{E}(\theta) := \langle \theta, \mathfrak{M}\theta \rangle,
    \quad
    V:= \dot{H}^{1-\alpha-\delta}_x .
\end{align}
\end{proposition}
To rigorously apply It\=o Formula in \autoref{sec:pertubed_test} and exploit the coercivity estimate given by the previous proposition, we also use the following approximation result for the quadratic form $\mathcal{C}_{\mathcal{E}}$. We postpone its proof to \autoref{app:preliminaries}.

\begin{lemma}
\label{lem:covariance-dyadic}
Assume the hypotheses of \autoref{prop:covariance.coercivity} and retain its notation. Let $\{\rho_N\}_{N\geq 0}$ be a smooth partition of unity on $\mathbb R^d$ consisting of nonnegative even functions. For each $N\geq0$, define the Fourier multiplier $\mathfrak m_N(k):=\rho_N(k)\mathfrak m(k)$ for $k\in\ZZ^d_0$, $\mathfrak m_N(0)=0$. Let $\mathfrak M_N$ be the corresponding operator and set $\mathcal E_N(\theta):=\langle\theta,\mathfrak M_N\theta\rangle$.
Suppose that $\rho_0$ has compact support and that, for every $N\geq1$ and every multi-index $\eta$:
\begin{align*}
    \operatorname{supp}\rho_N
 \subset\{k\in \R^d: 2^{N-1}\leq | k|\leq 2^{N+1}\},
 \qquad
 |\partial^\eta \rho_N(k)| \lesssim_\eta 2^{-N |\eta|}.
\end{align*}
Then, for every $\theta\in V$,
\begin{align}\label{eq:covariance-dyadic}
    \sum_{N\geq 0}|\mathcal{C}_{\mathcal{E}_N}(\theta)|\lesssim \|\theta\|_{\dot{H}^{1-\alpha-\delta}_x}^2,\qquad
 \mathcal C_{\mathcal E}(\theta) =\sum_{N\geq 0}\mathcal C_{\mathcal E_N}(\theta).
\end{align}
\end{lemma}

\section{Corrected energy and It\=o Formulae}\label{sec:pertubed_test}
In this section we rigorously implement the perturbed test function method outlined in \autoref{ssec:abstract.setting}. 
We construct correctors for the localized energies $\mathcal E_N$ in \autoref{ssec:correctors}, where $N$ denotes the (dyadic) scale of Fourier frequencies at which the energy is localized.
In this way we derive It\=o Formulae for the localized energies, both with and without diffusivity.
Subsequently, in \autoref{subsec:ito_f}, we give summable bounds on the correctors and the remainders in the It\=o Formulae, allowing us to sum over the dyadic scales $N$. 
The resulting formulae retain the coercive covariance term, and will be used in \autoref{sec:pathwise_uniqueness} to prove \autoref{thm:well-posedness}.

Before moving to the arguments, we first introduce some notation used throughout this section. 
The index $N$ denotes the dyadic scale at which the energy is localized, while $L$ is a suitable frequency threshold of the velocity Fourier modes.
In the actual argument, we only correct high Fourier modes of the velocity, above the frequency threshold $L$. In this way, we can use the small factors $\lambda_i^{-1} \leq L^{-1}$, appearing in the expression of the correctors, to control their size.
We put the remaining low frequencies in the remainder terms of It\=o Formula; these can be controlled by an arbitrarily small multiple of $\|\theta\|_V^2$, up to a term proportional to $\mathcal E(\theta)$.

In \autoref{ssec:correctors} we formulate our results for a fixed parameter $L$, but we already warn the reader that $L$ will later depend on $N$ when we sum over the scales in \autoref{subsec:ito_f}. 
We also introduce a second frequency parameter $R$ that truncates the velocity to finitely many Fourier modes, allowing us to rigorously define the correctors and compute their generators. 
This auxiliary truncation will subsequently be removed by letting $R\to\infty$. 

To perform this passage to the limit, it is convenient to regard the correctors and their generator terms as random quadratic forms in the scalar variable $\theta$ (as also done in \cite[Sections 3-4]{DebPap2026}), and provide suitable estimates in these spaces.
Hence, for $\beta\geq 0$, we denote by $\mathscr Q_\beta$ the Banach space of continuous quadratic forms on $\dot{H}^\beta_x$ with finite norm
\begin{align*}
     \|\varphi\|_{\mathscr Q_\beta}
 :=
 \sup_{\theta\in \dot{H}^\beta_x\setminus\{0\}}
 \frac{|\varphi(\theta)|}
      {\|\theta\|_H\|\theta\|_{\dot{H}^\beta_x}}.
\end{align*}
In particular, $\mathscr Q_0$ is the space of continuous quadratic forms on $H$, whereas $\mathscr Q_1$ will be used for the additional terms generated by diffusivity.
A major difference with respect to the approach of \cite{DebPap2026} consists in the fact that, here, we view these forms as random variables on $(\mathbb R^{\mathcal I},\mathcal G,\mu)$, where $\mu$ is the stationary Gaussian law of the velocity coefficients. 
This viewpoint allows us to fully take advantage of the Gaussian structure of the velocity field $u$, exploiting cancellations that permit to rigorously define correctors of arbitrary order in the perturbed test function method (as opposed to the limitation to using only two correctors in \cite{DebPap2026}). 
Accordingly, with a slight abuse of notation, $u^i$ denotes both a velocity coefficient and the corresponding coordinate variable on this Gaussian space. The Wick monomials $u^{:i_1,\dots,i_n:}$ are consequently defined using \eqref{eq:definition.wick}. 

We also recall the notation introduced in \autoref{ssec:abstract.setting}.
For a smooth function $\varphi=\varphi(\theta,u)$, we denote by $D_\theta\varphi$ and $D_u\varphi$ its Fréchet derivatives with respect to the first and second variables, respectively.
The infinitesimal generator $\mathcal L_0$ of the velocity and the formal infinitesimal generator $\mathcal L$ of the joint process $(\theta,u)$ are
\begin{align*}
 \mathcal L_0\varphi
 &=
 -\langle D_u\varphi,\Lambda u\rangle
 +\frac12\mathrm{Tr}\left(\Lambda Q\Lambda D_u^2\varphi\right),
 \\
 \mathcal L\varphi
 &=
 \mathcal L_0\varphi
 -\langle D_\theta\varphi,u\cdot\nabla\theta\rangle.
\end{align*}
With a little abuse of notation, in the following we will interpret the generator $\mathcal{L}_0$ of the velocity process $u$ as the Ornstein-Uhlenbeck infinitesimal generator $\mathcal{L}_0$ given by \eqref{eq:L0.cylindrical} on cylindrical functions $\mathscr C \subset L^2(\mu)$, as defined in \autoref{ssec:wick}. Finally, for $i,i_1,\ldots,i_n\in\mathcal I$, to shorten the notation, we write
\begin{align*}
    \partial_\sigma^i\varphi
 :=\langle D_\theta\varphi,\mathcal T_i\theta\rangle,
 \qquad \partial_\sigma^{i_n,\ldots,i_1}\varphi
 :=\partial_\sigma^{i_n}\cdots \partial_\sigma^{i_1}\varphi.
\end{align*}

Finally, for each pair of real numbers $n_1,n_2$ satisfying  $0\leq n_1\leq n_2$, we denote by $\Pi_{n_1,n_2}$ the Fourier projection onto modes $k$ satisfying $n_1\leq |k|<n_2.$

\subsection{Localized energies and energy correctors}
\label{ssec:correctors}

The energy $\mathcal{E}$ to be corrected is given by $\mathcal{E}(\theta)=\langle \theta,\mathfrak{M}\theta\rangle$ where $\mathfrak{M}$ is associated with a Fourier multiplier $\mathfrak{m}$. 
To rigorously follow the approach presented in \autoref{ssec:abstract.setting}, we need to consider a suitable truncation of the energy $\mathcal{E}$. Let $\{\rho_N\}_{N \in \NN}$ be a Littlewood-Paley family of functions, each concentrated on a Fourier annulus of size approximately equal to $2^N$, respectively, and for $k \in \Z^d_0$ define the symbols $\mathfrak{m}_N (k) := \rho_N(k) \mathfrak{m}(k)$ and the associated operators $\mathfrak{M}_N$ and energy 
\begin{align}
    \mathcal{E}_N(\theta) := \langle \theta, \mathfrak{M}_N \theta \rangle.
\end{align}
The It\=o-Stratonovich corrector associated with the truncated energy $\mathcal{E}_N$ is defined by the formula in \eqref{eq:energy}, namely
\begin{align}
    \mathcal{C}_{Q,\mathcal{E}_N}(\theta)
    :=\sum_i  q_i \langle \theta, \mathfrak{M}_N \T_i^2[\theta] \rangle  
    +\sum_i  q_i \langle \T_i[\theta], \mathfrak{M}_N \T_i[\theta] \rangle.
\end{align}
Using \eqref{eq:energy} and self-adjointness of the operator $\mathfrak{M}_N$, we can rewrite the It\=o-Stratonovich corrector in a simplified form:
\begin{align} \label{eq:simplified.formula.corrector}
    \mathcal{C}_{Q,\mathcal{E}_N} = \frac12 {\sum_i} q_i \partial_\sigma^{i,i}\mathcal{E}_N. 
\end{align}
By \autoref{lem:OU.wick}, inverting $\mathcal L_0$ on the Wick monomial $u^{:i_1,\ldots,i_n:}$ introduces the factor $-(\lambda_{i_1}+\cdots+\lambda_{i_n})^{-1}$.
The growth of the decorrelation rates at large frequencies therefore provides small factors that help control the correctors and the remainder. This motivates correcting only the velocity modes above a frequency threshold. In view of the above discussion, let $\chi:(0,\infty) \to [0,1]$ be a smooth function satisfying $\chi(r) \equiv 0$ for $r\leq 1$ and $\chi(r) \equiv 1$ for $r \geq 2$, and for every $L > 0$ consider the rescaled infrared cutoff on the indices $i = (k,\ell) \in \mathcal{I}$ as
\begin{align}
\chi_L (i):= \chi(|k|/L), \quad \mbox{ if } i=(k,\ell) \in \mathcal{I}.
\end{align}
Let us recall the definition of the index annuli $\mathcal{I}_n$ given in \eqref{eq:definition.annuli}, and of $\mathcal{J}_R$ for $R \in \NN$ given by \eqref{eq:definition.JR}. 
For fixed parameters $L>0$, $N \in \NN$, and integer $n \geq 1$, let us define the truncated $n$-th corrector
\begin{align} \label{eq:definition.corrector.n}
\varphi_n^{L,N,R}  := \varphi_n^{L,N,R}(\theta,u) 
&:=  (-1)^n \sum_{i_1,\dots,i_n \in \mathcal{J}_R} \frac{\chi_L(i_1)\,u^{:i_1,\dots,i_n:}}{\lambda^\Pi_{i_1,\dots,i_n}} \partial^{i_n,\dots,i_1}_\sigma \mathcal{E}_N (\theta)   , \\
\text{where }\lambda^\Pi_{i_1,\dots,i_n} &:=  \prod_{h=1}^n(\lambda_{i_1}+\cdots+\lambda_{i_h}) .
\end{align}
Each $\varphi_n^{L,N,R}(\theta,\cdot)$ belongs to the $n$-th order Gaussian chaos $\mathscr{H}_n$, since it is a finite sum of Wick monomials of order $n$ (at fixed $\theta \in H$). We interpret $\varphi_n^{L,N,R}$ as a $\mathscr{Q}_0$-valued random variable on $(\RR^\mathcal{I},\mathcal{G},\mu)$.
The next lemma guarantees that the infinite sum over arbitrary $i_1,\dots,i_n \in \mathcal{I}$ is well-defined as element of $\mathscr{H}_n \subset L^2(\mu)$.
\begin{lemma} \label{lem:convergence.truncated.correctors}
Suppose \autoref{ass:concrete} holds, let  $\gamma\in (1-r_*,\alpha-r^*/2)$, and define the function $U$ by \eqref{eq:definition.function.U}.
Fix $L>0$ and integers $n\geq1$ and $N\in\NN$.
Then, as $R\to\infty$, the truncated correctors $\varphi_n^{L,N,R}$ converge in the space $ \bigcap_{p\in [1,+\infty)}L^p(\mu;\mathscr{Q}_0)$.

More precisely, there exists $\varphi_n^{L,N} \in \bigcap_{p\in [1,+\infty)}L^p(\mu;\mathscr{Q}_0)$ with the following property. For every $\xi\in (0,\gamma+r_*-1)$, there exists $c>0$ such that $\mu$-a.s. it holds for every $\theta\in H,\ R\in \NN$,
\begin{subequations}
\begin{align}\label{eq:corrected.uniform.endpoint.error}
    |\varphi_n^{L,N,R}(\theta,u)-\varphi_n^{L,N}(\theta,u)|
    &\lesssim L^{-\xi}2^{-cR}U(u)^n\|\theta\|_H^2,
    \\ \label{eq:corrected.uniform.endpoint.error2}
    |\varphi_n^{L,N,R}(\theta,u)|+|\varphi_n^{L,N}(\theta,u)|
    &\lesssim L^{-\xi}U(u)^n\|\theta\|_H^2,
\end{align}
\end{subequations}
with implicit constants independent of $L$ and $R$.

In particular, for every fixed $\theta\in H$ the function $\varphi_n^{L,N,R}(\theta,\cdot)$ converges in $L^2(\mu)$ to an element $\varphi_n^{L,N}(\theta,\cdot)\in\mathscr H_n$.

\end{lemma}

\begin{proof}
First, observe that \autoref{ass:concrete} implies
\begin{align}\label{eq:exponents.r.aux1}
    r_*>1, \quad
    r_*>\frac{r^*}{2}+1-\alpha.
\end{align}
Indeed, since $r_*\leq r^*$ by assumption, in the distributional regime we have by \eqref{eq:assumption.lambda.rough.u}
\begin{align}
r^*>\frac{r^*}{2}+\frac{3(1-\alpha)}{4}+\frac{(r^*)^2}{16(1-\alpha)}    
    \quad\iff\quad (r^*-2(1-\alpha))(r^*-6(1-\alpha))<0,
\end{align}
giving $r^*>2(1-\alpha)$.
Therefore
\begin{align*}
    r_*>
    \frac{r^*}{2}+1-\alpha
    +\frac{(r^*)^2-4(1-\alpha)^2}{16(1-\alpha)}
    >
    \frac{r^*}{2}+1-\alpha \geq 1,
\end{align*}
where the last inequality follows from $r^*\geq2\alpha$, giving \eqref{eq:exponents.r.aux1}.
On the other hand, in the H\"older regime we have immediately $r_*>1$ by assumption \eqref{eq:assumption.lambda.holder.u}, and since $r^*<2\alpha$ the second inequality in \eqref{eq:exponents.r.aux1} follows.

By \eqref{eq:exponents.r.aux1}, the set of $\gamma$ satisfying $\gamma\in (1-r_*,\alpha-r^*/2)$ is not empty, and $r_*>1$. Consequently, we introduce a parameter $\gamma_0$ satisfying 
    \begin{align*}
    \xi+1-r_*<\gamma_0<\gamma,
    \end{align*}
    and set $\gamma_1:=\gamma_0+r_*-1>\xi.$

\smallskip
\noindent\emph{Step 1: Preparation.}
Since every vector field $\sigma_i$ is divergence-free, integration by parts gives for every family of indices $i_1,\ldots,i_n\in\mathcal I$
\begin{equation}\label{eq:corrector.nested.commutator}
 \partial_\sigma^{i_n,\ldots,i_1}\mathcal E_N(\theta)
 =(-1)^n\left\langle\theta,
 [\mathcal T_{i_n},[\cdots,
 [\mathcal T_{i_1},\mathfrak M_N]]\cdots]\theta\right\rangle.
\end{equation}
Next, for $\boldsymbol i=(i_1,\ldots,i_n)\in\mathcal I^n$, write $u^{:\boldsymbol i:}:=u^{:i_1,\ldots,i_n:}$ and $\lambda^\Pi_{\boldsymbol i}:=\lambda^\Pi_{i_1,\ldots,i_n}$. We define the self-adjoint operators on $H$
\begin{align*}
 \mathfrak A_{\boldsymbol i}
 &:=
 \frac{\chi_L(i_1)}{\lambda^\Pi_{\boldsymbol i}}
 [\mathcal T_{i_n},[\cdots,
 [\mathcal T_{i_1},\mathfrak M_N]]\cdots],\\
 \mathfrak A_n^R(u)
 &:=
 \sum_{\boldsymbol i\in\mathcal J_R^n}
 u^{:\boldsymbol i:}\mathfrak A_{\boldsymbol i}.
\end{align*}
By definition of the vector fields $\{\sigma_i\}_{i \in \mathcal{I}}$ and the operator $\mathfrak{M}_N$, each $\mathfrak A_{\boldsymbol i}$ annihilates all sufficiently high Fourier modes and has range contained in the span of finitely many Fourier modes; in particular it belongs to $\mathcal L(H;\dot{H}^1_x)$.
Moreover, by definition of $\varphi_n^{L,N,R}$, it holds
\begin{align*}
    \varphi_n^{L,N,R}(\theta,u)=\langle\theta,\mathfrak A_n^R(u)\theta\rangle.
\end{align*}
Therefore, in the following we will focus on estimates on $\mathfrak A_{\boldsymbol i}$. We finally introduce the closed subspace
\begin{align*}
    \mathscr A_n:=\overline{\operatorname{span}
 \{\mathfrak A_{\boldsymbol i}:\boldsymbol i\in\mathcal I^n\}}^{\mathcal L(H;\dot{H}^1_x)}.
\end{align*}
Since $\mathcal I^n$ is countable, $\mathscr A_n$ is a separable Banach space. Consequently, $\mathfrak A_n^R$ is strongly measurable with values in $\mathscr A_n$, being a finite sum of the operators $\mathfrak A_{\boldsymbol i}$ with measurable scalar coefficients $u^{:\boldsymbol i:}$.

\smallskip
\noindent\emph{Step 2. Deterministic estimates on the coefficients $\mathfrak A_{\boldsymbol i}$.}
For vectors $z_1,\ldots,z_n\in \mathbb{R}^{\mathcal{I}}$ and $R'\geq R$, we prove in this step the following inequalities:
\begin{subequations}
    \begin{align}
\left\|\sum_{\boldsymbol i\in\mathcal J_R^n}
       z_1^{i_1}\cdots z_n^{i_n}\mathfrak A_{\boldsymbol i}\right\|_{\mathcal L(H;\dot{H}^1_x)}
 &\lesssim L^{-\xi}\prod_{h=1}^nU(z_h),
 \label{eq:viscous.multilinear.bound}\\
 \left\|\sum_{\boldsymbol i\in\mathcal J_{R'}^n}
       z_1^{i_1}\cdots z_n^{i_n}\mathfrak A_{\boldsymbol i}
       -\sum_{\boldsymbol i\in\mathcal J_R^n}
       z_1^{i_1}\cdots z_n^{i_n}\mathfrak A_{\boldsymbol i}\right\|_{\mathcal L(H;\dot{H}^1_x)}
 &\lesssim L^{-\xi}2^{-cR}\prod_{h=1}^nU(z_h).
 \label{eq:viscous.multilinear.tail}
\end{align}
\end{subequations}
Let us introduce the shorthand notation $\boldsymbol t := (t_1,\dots,t_n)$, with $t_1,\dots,t_n \in (0,\infty)$. 
We observe that the product defining $\lambda^\Pi_{i_1,\ldots,i_n}$ can be rewritten as 
\begin{align*}
 \frac1{\lambda^\Pi_{i_1,\ldots,i_n}}
 &=\int_{(0,\infty)^n}
   \exp\left(-\sum_{h=1}^nt_h
                    \sum_{a=1}^h\lambda_{i_a}\right)
        \dd\boldsymbol t=\int_{(0,\infty)^n}
   \prod_{a=1}^n
       e^{-\lambda_{i_a}(t_a+\cdots+t_n)}
        \dd\boldsymbol t.
\end{align*}
Consequently, 
\begin{align}
 &\sum_{i_1,\ldots,i_n\in\mathcal J_R}
 z_1^{i_1}\cdots z_n^{i_n}\mathfrak A_{\boldsymbol i}\\
 &\quad=\int_{(0,\infty)^n}
 \sum_{i_1,\ldots,i_n\in\mathcal J_R}
 \chi_L(i_1)\prod_{j=1}^n
 \left(z_j^{i_j}e^{-\lambda_{i_j}(t_j+\cdots+t_n)}\right)
 [\mathcal T_{i_n},[\cdots,
 [\mathcal T_{i_1},\mathfrak M_N]]\cdots]
 \dd\boldsymbol t.\label{eq:representation_formula_A_i}
\end{align}
By multilinearity of the nested commutator with respect to the transport operators $\mathcal T_{i_1}, \dots ,\mathcal T_{i_n}$ and the identity $e^{-s\Lambda}\sigma_i=e^{-s\lambda_i}\sigma_i$ for every $i \in \mathcal{I}$, the sum inside \eqref{eq:representation_formula_A_i} is again a nested commutator. The corresponding transport fields are given by
\begin{align}
  \begin{cases}
  e^{-(t_1+\cdots+t_n)\Lambda}        \sum_{i\in\mathcal J_R} \chi_L(i)z_1^i\sigma_i,
  &\mbox{if } j=1,
  \\
      e^{-(t_j+\cdots+t_n)\Lambda}        \sum_{i\in\mathcal J_R}z_j^i\sigma_i,
      &\mbox{if } j \in \{2,\dots,n\}.
  \end{cases}  
\end{align}
We decompose each of these transport fields into Littlewood-Paley blocks. For fixed $\ell_1,\ldots,\ell_n\geq0$, set
\begin{align}
w_j:= \begin{cases}  
 \Delta_{\ell_1}e^{-(t_1+\cdots+t_n)\Lambda}
 \sum_{i\in\mathcal J_R}\chi_L(i)z_1^i\sigma_i,
 &\mbox{if }j=1,\\
  \Delta_{\ell_j}e^{-(t_j+\cdots+t_n)\Lambda}
 \sum_{i\in\mathcal J_R}z_j^i\sigma_i,&\mbox{if } j \in \{2,\dots,n\}.
 \end{cases}
\end{align}
Therefore, by multilinearity, the integrand appearing in the right hand side of \eqref{eq:representation_formula_A_i} can be rewritten as 
\begin{align} \label{eq:aux.commutator.2}
\sum_{\ell_1,\ldots,\ell_n\geq0}
 [T_{w_n},[\cdots,
 [T_{w_1},\mathfrak M_N]]\cdots] .
\end{align}
By \autoref{eq:det.cutoff}, the $L^\infty_x$ norm of $w_1$ is bounded by that of the same Littlewood-Paley block without the factor $\chi_L(i)$, up to a uniform constant. Moreover, $w_1=0$ unless $2^{\ell_1}\gtrsim L$. Hence, we can apply \eqref{eq:det.commutator.elementary.H1} to each nested commutator of the form $[T_{w_n},[\cdots,
 [T_{w_1},\mathfrak M_N]]\cdots]$,  with $A_0:=\mathfrak M_N$ and $K_0:=C2^N$, where the constant $C$ bounds the Fourier support of $\mathfrak m_N$.
 Absorbing the fixed $N$-dependent factors into the implicit constant, we obtain
\begin{align} 
 &\|[T_{w_n},[\cdots,[T_{w_1},\mathfrak M_N]]\cdots]\|_{\mathcal L(H;\dot{H}^1_x)}\\
 &\quad\lesssim_{n,N}
 \left(\max_{1\leq j\leq n}2^{\ell_j}\right)
 \prod_{h=1}^{n-1}\left(\max_{1\leq j\leq h}2^{\ell_j}\right)
 \prod_{j=1}^n\|w_j\|_{L^\infty_x}\one_{\{2^{\ell_1}\gtrsim L\}}
 \\ \label{eq:aux.commutator.bound}
 &=\prod_{h=1}^n\left(\max_{1\leq j\leq h}2^{\ell_j}\right)
 \prod_{j=1}^n\|w_j\|_{L^\infty_x}\one_{\{2^{\ell_1}\gtrsim L\}}.
\end{align}

By \eqref{eq:input.damped}, and recalling \autoref{eq:det.cutoff}, it holds for every $j \in \{1,\dots,n\}$
\begin{align}\label{eq:viscous.damped.block}
     \left\| w_j\right\|_{L^{\infty}_x}
 \lesssim 2^{-\ell_j\gamma_0} e^{-c_\Lambda2^{\ell_jr_*}(t_j+\cdots+t_n)}U(z_j).
\end{align}

Next, consider again the integrand in \eqref{eq:representation_formula_A_i} and its rewriting as \eqref{eq:aux.commutator.2}.
For every $\ell_1,\dots,\ell_n$, apply the commutator bound \eqref{eq:aux.commutator.bound} above to the nested commutators, \eqref{eq:viscous.damped.block}, and \eqref{eq:det.time.integration} with $r=r_*$ and $c=c_\Lambda$ to the exponential factors therein, when integrated with respect to $t_1,\dots,t_n$.  
Then, summing over $\ell_1,\dots,\ell_n$ we obtain
\begin{align*}
 &\left\|\sum_{i_1,\ldots,i_n\in\mathcal J_R}
 z_1^{i_1}\cdots z_n^{i_n}\mathfrak A_{\boldsymbol i} \right\|_{\mathcal L(H;\dot{H}^1_x)}\\
 &\quad\lesssim_{n,N}\sum_{\substack{\ell_1,\ldots,\ell_n\geq0\\
                  2^{\ell_1}\gtrsim L}}
 \left(\prod_{h=1}^n\max_{1\leq j\leq h}2^{\ell_j}\right)
 \int_{(0,\infty)^n}\prod_{j=1}^n\left\|\Delta_{\ell_j}e^{-(t_j+\cdots+t_n)\Lambda}\sum_{i\in\mathcal J_R}z_j^i\sigma_i\right\|_{L^{\infty}_x}
  \dd\boldsymbol t\\
 &\quad\lesssim
 \prod_{j=1}^nU(z_j)
 \sum_{\substack{\ell_1,\ldots,\ell_n\geq0\\
                  2^{\ell_1}\gtrsim L}}
 \prod_{j=1}^n2^{-\ell_j\gamma_0}
 \prod_{h=1}^n\left(\max_{1\leq j\leq h}2^{\ell_j}\right)^{1-r_*}
 \\
 &\quad\lesssim
 \prod_{j=1}^nU(z_j)
 \sum_{\substack{\ell_1,\ldots,\ell_n\geq0\\
                  2^{\ell_1}\gtrsim L}}
 \prod_{j=1}^n2^{-\ell_j \gamma_1}.
\end{align*}
In the last line we have used that $r_*>1$ by \autoref{ass:concrete}, and the definition $\gamma_1:=\gamma_0+r_*-1$. 
Since $\gamma_1>\xi>0$, the restriction on $2^{\ell_1}\gtrsim L$ provides the desired decay in $L$, while the sum over $\ell_2,\dots,\ell_n$ is finite by convergence of the geometric series; this proves  \eqref{eq:viscous.multilinear.bound}.

To prove \eqref{eq:viscous.multilinear.tail}, change the cutoff from $R$ to $R'$ one index at a time.
By multilinearity, we can split the difference in \eqref{eq:viscous.multilinear.tail} as the sum of $n$ different terms depending on the indices $i_1,\dots,i_n$ in the following way:
In the $j$-th term, arguments before $j$ have cutoff $R'$, arguments after $j$ have cutoff $R$, and the $j$-th argument contains only indices in $\mathcal J_{R'}\setminus\mathcal J_R$. In formulae:
\begin{align}
\sum_{\boldsymbol i\in\mathcal J_{R'}^n}
       z_1^{i_1}\cdots z_n^{i_n}\mathfrak A_{\boldsymbol i}
       -\sum_{\boldsymbol i\in\mathcal J_R^n}
       z_1^{i_1}\cdots z_n^{i_n}\mathfrak A_{\boldsymbol i}
       &=
       \sum_{j=1}^n
       \sum_{\substack{i_1,\dots,i_{j-1} \in \mathcal{J}_{R'}, \\
        i_j \in  \mathcal J_{R'}\setminus\mathcal J_R, \\
        i_{j+1},\dots,i_{n} \in \mathcal{J}_{R} } }
       z_1^{i_1}\cdots z_n^{i_n}\mathfrak A_{\boldsymbol i}
       \\
       &= \int_{(0,\infty)^n}\sum_{j=1}^n \sum_{\ell_1,\ldots,\ell_n\geq 0}
 [T_{\tilde w^j_n},[\cdots,
 [T_{\tilde w^j_1},\mathfrak M_N]]\cdots] \dd \boldsymbol{t},
\end{align}
where the representation as nested commutators can be obtained as before; in this case, the velocities $\tilde w^j_h$ are given by
\begin{align}
\tilde w^j_h
:= \begin{cases}  
 \Delta_{\ell_1}
 e^{-(t_1+\cdots+t_n)\Lambda}
 \sum_{i\in\mathcal J_{R'}}
 \chi_L(i)z_1^i\sigma_i,
 &\mbox{if }j>h=1,
 \\
  \Delta_{\ell_h}e^{-(t_h+\cdots+t_n)\Lambda}
 \sum_{i\in\mathcal J_{R'}}z_h^i\sigma_i,
 &\mbox{if }j> h \in \{2,\dots,n\},
\\
 \Delta_{\ell_1}e^{-(t_1+\cdots+t_n)\Lambda}
 \sum_{i\in \mathcal J_{R'}\setminus\mathcal J_R }\chi_L(i)z_1^i\sigma_i,
 &\mbox{if }j=h=1,
 \\
  \Delta_{\ell_h}e^{-(t_h+\cdots+t_n)\Lambda}
 \sum_{i\in\mathcal J_{R'}\setminus\mathcal J_R }z_h^i\sigma_i,
 &\mbox{if }j= h \in \{2,\dots,n\}
 \\ 
  \Delta_{\ell_h}e^{-(t_h+\cdots+t_n)\Lambda}
 \sum_{i\in\mathcal J_{R}}z_h^i\sigma_i,&\mbox{if }j< h \in \{2,\dots,n\}.
 \end{cases}
\end{align}
Consequently, the nonzero Littlewood-Paley blocks of this field satisfy $2^{\ell_j}\gtrsim2^R$. Repeating the estimates used for \eqref{eq:viscous.multilinear.bound}, with the same exponent $\gamma_0$, therefore gives
\begin{align*}
     \left\|\sum_{\boldsymbol i\in\mathcal J_{R'}^n}
       z_1^{i_1}\cdots z_n^{i_n}\mathfrak A_{\boldsymbol i}
       -\sum_{\boldsymbol i\in\mathcal J_R^n}
       z_1^{i_1}\cdots z_n^{i_n}\mathfrak A_{\boldsymbol i}\right\|_{\mathcal L(H;\dot{H}^1_x)} &\lesssim_{n,N}\prod_{j=1}^nU(z_j)
 \sum_{\substack{\ell_1,\ldots,\ell_n\geq0\\
                  2^{\ell_1}\gtrsim L\\
                  \max_{1\leq j\leq n}2^{\ell_j}\gtrsim2^R}}
 \prod_{j=1}^n2^{-\gamma_1\ell_j}\\ & \lesssim L^{-\xi}\prod_{j=1}^nU(z_j)
  \sum_{\substack{\ell_1,\ldots,\ell_n\geq0\\
                  \max_{1\leq j\leq n}2^{\ell_j}\gtrsim2^R}}
 \prod_{j=1}^n2^{-(\gamma_1-\xi)\ell_j}.
\end{align*}
Here the additional restriction $\max_{1\leq j\leq n}2^{\ell_j}\gtrsim2^R$ comes from the fact that at least one argument belongs to the difference of the two truncations.
To conclude, we estimate the final sum in the inequality above.
The restriction $\max_{1\leq j\leq n}2^{\ell_j}\gtrsim2^R$ implies that at least one index
$h\in\{1,\ldots,n\}$ satisfies $2^{\ell_h}\gtrsim2^R$.
Consequently, it holds
\begin{align*}
 \sum_{\substack{\ell_1,\ldots,\ell_n\geq0\\\max_{1\leq j\leq n}2^{\ell_j}\gtrsim2^R}}
 \prod_{j=1}^n2^{-(\gamma_1-\xi)\ell_j}
 &\leq
 \sum_{h=1}^n\sum_{\substack{\ell_1,\ldots,\ell_n\geq0\\2^{\ell_h}\gtrsim2^R}}
 \prod_{j=1}^n2^{-(\gamma_1-\xi)\ell_j}\\
 &=n\left(\sum_{\substack{\ell\geq0\\2^\ell\gtrsim2^R}}2^{-(\gamma_1-\xi)\ell}\right)
 \left(\sum_{\ell\geq0}2^{-(\gamma_1-\xi)\ell}\right)^{n-1} \lesssim 2^{-(\gamma_1-\xi)R}.
\end{align*}
This proves the required decay and hence
\eqref{eq:viscous.multilinear.tail} with
$c:=\gamma_1-\xi>0$.

\smallskip
\noindent\emph{Step 3. Estimates for $\mathfrak A_n^R$.}
We now combine \eqref{eq:viscous.multilinear.bound},
\eqref{eq:viscous.multilinear.tail} and Gaussian computations to prove that, on a set of full $\mu$-measure, for every $R'\geq R$, it holds
\begin{subequations}
    \begin{align}
 \|\mathfrak A_n^R(u)\|_{\mathcal L(H;\dot{H}^1_x)}
 &\lesssim_{n,N} L^{-\xi}U(u)^n,\label{eq:viscous.wick.operator.bounds_1}\\
 \|\mathfrak A_n^{R'}(u)-\mathfrak A_n^R(u)\|_{\mathcal L(H;\dot{H}^1_x)}
 &\lesssim_{n,N} L^{-\xi}2^{-cR}U(u)^n.
 \label{eq:viscous.wick.operator.bounds}
\end{align}
\end{subequations}

We first recall that, by \cite[Theorem 3.4]{janson1997gaussian}, using $\int u^iu^j\,\mu(\mathrm{d} u)=\delta_{i,j}v_i$, we have
\begin{align}\label{eq:wick_ordering}
 u^{:i_1,\ldots,i_n:} =\sum_{P\in\mathscr P_n}(-1)^{|P|} \prod_{(a,b)\in P}\delta_{i_a,i_b}v_{i_a}\prod_{a\in\{1,\ldots,n\}\setminus V(P)}u^{i_a},
\end{align}
where
\begin{align*}
    \mathscr P_n:=
 \left\{
 P\subseteq\{(a,b):1\leq a<b\leq n\}:
 \begin{gathered}
 \{a,b\}\cap\{c,d\}=\varnothing \text{ for all }(a,b),(c,d)\in P\text{ s.t. } (a,b)\neq(c,d)
 \end{gathered}
 \right\},
\end{align*}
and, for $P\in\mathscr P_n$, 
\begin{align*}
    V(P):=\bigcup_{(a,b)\in P}\{a,b\}.
\end{align*}
Thus, each $P\in\mathscr P_n$ is a collection of disjoint pairs of vertices in $\{1,\ldots,n\}$, possibly empty, and $V(P)$ is the set of vertices appearing in these pairs.
For fixed $\ell\in \{0,\dots,\lfloor \frac{n}{2}\rfloor\}$ and $P=\{(a_1,b_1),\dots, (a_{\ell},b_{\ell})\}\in\mathscr P_n$, we introduce independent vectors $y_1,\ldots,y_\ell$ with law $\mu$ and set
\begin{align*}
    z_a:=
 \begin{cases}
 y_h&\text{if }a\in\{a_h,b_h\}\quad \text{for some }h\in \{1,\dots,\ell\},\\
 u&\text{if }a\notin V(P).
 \end{cases}
\end{align*}
Consequently, it holds
\begin{align}\label{eq:gaussian_reduction}
 \sum_{\boldsymbol i\in\mathcal J_R^n}
      \left(\prod_{(a,b)\in P}\delta_{i_a,i_b}v_{i_a}\right)
      \left(\prod_{a\notin V(P)}u^{i_a}\right)
      \mathfrak A_{\boldsymbol i}=
 \int\cdots\int
 \left(\sum_{\boldsymbol i\in\mathcal J_R^n}
 z_1^{i_1}\cdots z_n^{i_n}\mathfrak A_{\boldsymbol i}\right)
 \prod_{h=1}^\ell\mu(\mathrm{d} y_h).
\end{align}
Moreover, by definition,
\begin{align*}
    \prod_{a=1}^n U(z_a)=U(u)^{n-2\ell}\prod_{h=1}^{\ell}U(y_h)^2.
\end{align*}
Thanks to these two observations, we can apply \eqref{eq:viscous.multilinear.bound} inside the integrals appearing in \eqref{eq:gaussian_reduction} obtaining for each $P\neq\varnothing$, since $U\geq 1$ and $U\in L^2(\mu)$ by \autoref{lem:velocity.control},
\begin{align*}
& \left\|\sum_{\boldsymbol i\in\mathcal J_R^n}
      \left(\prod_{(a,b)\in P}\delta_{i_a,i_b}v_{i_a}\right)
      \left(\prod_{a\notin V(P)}u^{i_a}\right)
      \mathfrak A_{\boldsymbol i}
       \right\|_{\mathcal L(H;\dot{H}^1_x)}\\ 
       &\quad\leq
 \int\cdots\int
 \left\|
 \sum_{\boldsymbol i\in\mathcal J_R^n}
 z_1^{i_1}\cdots z_n^{i_n}\mathfrak A_{\boldsymbol i}
 \right\|_{\mathcal L(H;\dot{H}^1_x)}
 \prod_{h=1}^{\ell}\mu(\mathrm{d} y_h)\\
       &\quad \lesssim_{n,N}L^{-\xi}U(u)^{n-2\ell}
 \int\cdots\int\prod_{h=1}^\ell U(y_h)^2\prod_{h=1}^\ell\mu(\mathrm{d} y_h)\\
 &\quad =L^{-\xi}U(u)^{n-2\ell}\left(\int U(y)^2\,\mu(\mathrm{d} y)\right)^\ell \lesssim_{n,N} L^{-\xi}U(u)^n.
\end{align*}
For $P=\varnothing$, there are no auxiliary integrals, and the bound follows directly from \eqref{eq:viscous.multilinear.bound} with every $z_a=u$.

Summing the inequality above over the finitely many $P\in \mathscr{P}_n$, whose number depends only on $n$, gives \eqref{eq:viscous.wick.operator.bounds_1}.
Applying the same substitutions and integrations to \eqref{eq:viscous.multilinear.tail} gives \eqref{eq:viscous.wick.operator.bounds}.

\smallskip
\noindent\emph{Step 4. End of the proof.}
On the measurable set $\mathfrak U:=\{u:U(u)<\infty\}$, which has full $\mu$-measure by \autoref{lem:velocity.control}, \eqref{eq:viscous.wick.operator.bounds} implies that the sequence $\{\mathfrak A_n^R(u)\}_{R \in \NN}$ is Cauchy in $\mathscr A_n$. Consequently, we define
\begin{align*}
    \mathfrak A_n(u):=
 \begin{cases}
  \displaystyle\lim_{R\to\infty}\mathfrak A_n^R(u),
       &u\in\mathfrak U,\\
  0,&u\notin\mathfrak U,
 \end{cases}
 \qquad
 \varphi_n^{L,N}(\theta,u):=\langle\theta,\mathfrak A_n(u)\theta\rangle.
\end{align*}
Since it is the pointwise limit of strongly measurable maps, $\mathbf1_{\mathfrak U}\mathfrak A_n^R$, the operator $\mathfrak A_n$ is strongly measurable and takes values in $\mathscr A_n$.
The continuous map
\begin{align*}
     \mathfrak A\mapsto\langle\cdot,\mathfrak A\cdot\rangle \quad\text{from }\mathscr A_n\text{ to }\mathscr Q_0
\end{align*}
therefore makes $\varphi_n^{L,N}$ strongly measurable as a $\mathscr Q_0$-valued map. Its evaluation $(\theta,u)\mapsto\varphi_n^{L,N}(\theta,u)$ is also jointly measurable.

Finally, letting $R'\to\infty$ in \eqref{eq:viscous.wick.operator.bounds_1}-\eqref{eq:viscous.wick.operator.bounds} gives \eqref{eq:corrected.uniform.endpoint.error} and \eqref{eq:corrected.uniform.endpoint.error2}.
Since $U$ has moments of every finite order, these bounds also give convergence in $L^p(\mu;\mathscr Q_0)$ for every $1\leq p<\infty$.
Finally, for fixed $\theta\in H$, each truncated corrector belongs to $\mathscr H_n$, and so does its $L^2(\mu)$ limit by closedness of $\mathscr H_n$.
\end{proof}

The next lemma is the precursor of the It\=o Formula for the corrected energy, truncated at indices $i \in \mathcal{J}_R$. It also contains the expression for the remainders in the It\=o Formula; we will later take the limit $R \to \infty$. 
Recall the definition of the projector $\mathcal P_n :  L^2(\mu) \to \mathscr{H}_n$  onto the $n$-th order Gaussian chaos (in the variable $u$, holding $\theta$ fixed).

\begin{lemma} \label{lem:recursion.correctors}
Fix $L>0$, $N,R\in\NN$, and define
\begin{align}
    \T^R:=\sum_{i\in\mathcal J_R}u^i\partial_\sigma^i,
    \quad \mathcal{C}_{Q,\mathcal{E}_N}^{R}:=\frac12\sum_{i\in\mathcal J_R}q_i\partial_\sigma^{i,i}\mathcal E_N.    
\end{align}

For every $n\geq1$, the truncated correctors satisfy for every fixed $\theta  \in H$
\begin{align}\label{eq:L0.phi.n+1}
    \mathcal L_0\varphi_{n+1}^{L,N,R}=
    \mathcal P_{n+1}\left(\mathcal T^R\varphi_n^{L,N,R}\right).
\end{align}
Moreover, for every integer $m \geq 2$ it holds
\begin{align}  \label{eq:L.energy+correctors}
    (\mathcal{L}_0-\T^R) \left( \mathcal{E}_N+\sum_{n=1}^m \varphi_{n}^{L,N,R}  \right)
    =\mathcal{C}_{Q,\mathcal{E}_N}^R + \mathcal{R}_m^{L,N,R},
\end{align}
where the remainder $\mathcal{R}_m^{L,N,R}$ is given by
\begin{align} \label{eq:defnition.remainder}
    \mathcal{R}_m^{L,N,R} 
    &=  
    -\sum_{i \in \mathcal{J}_R} (1-\chi_L(i)) u^i \partial_\sigma^i \mathcal{E}_N
    -\frac12 \sum_{i \in \mathcal{J}_R} (1-\chi_L(i)) q_i \partial_\sigma^{i,i}  \mathcal{E}_N\\
    &\quad-\mathcal{P}_{m+1} (\mathcal{T}^R \varphi_m^{L,N,R})
    -\sum_{n=2}^m \mathcal{P}_{n-1} (\mathcal{T}^R \varphi_n^{L,N,R}).
\end{align}  
\end{lemma}
\begin{proof}
By \autoref{lem:OU.wick} we have
\begin{align}
\mathcal L_0 \varphi_{n+1}^{L,N,R}
    &=
    -(-1)^n \sum_{i_1,\dots,i_n,j \in \mathcal{J}_R} 
    \frac{\chi_L(i_1)\,\mathcal{L}_0 (u^{:i_1,\dots,i_n,j:})}{\lambda^\Pi_{i_1,\dots,i_n,j}} \partial^{j,i_n,\dots,i_1}_\sigma \mathcal{E}_N    
    \\
    &=(-1)^n \sum_{i_1,\dots,i_n,j \in \mathcal{J}_R} \frac{\chi_L(i_1)\,u^{:i_1,\dots,i_n,j:}}{\lambda^\Pi_{i_1,\dots,i_n}} \partial^{j,i_n,\dots,i_1}_\sigma \mathcal{E}_N.    
\end{align}
On the other hand, using \eqref{eq:wick.products.relation} separately on each subset of indices, we have that the right-hand side above equals  $\mathcal P_{n+1}(\mathcal T^R \varphi_n^{L,N,R})$, proving \eqref{eq:L0.phi.n+1}.

To prove \eqref{eq:L.energy+correctors} and  \eqref{eq:defnition.remainder}, observe that by \autoref{lem:OU.wick} it holds
\begin{align} \label{eq:aux.summation1}
    \mathcal{L}_0 \mathcal{E}_N =0,
    \quad
    \mathcal{L}_0 \varphi_1^{L,N,R}= 
    \sum_{i \in \mathcal{J}_R} \chi_L(i) u^{i} \partial_\sigma^i \mathcal{E}_N.
\end{align}
Moreover, by \autoref{lem:OU.wick} and the identity \eqref{eq:wick.products.relation} it holds for every $n \geq 1$
\begin{align} \label{eq:aux.summation2}
    \mathcal T^R \varphi_n^{L,N,R}
    &=\mathcal P_{n+1}(\mathcal T^R \varphi_n^{L,N,R})+\mathcal P_{n-1}(\mathcal T^R \varphi_n^{L,N,R}).
\end{align}
Putting together \eqref{eq:aux.summation1}, \eqref{eq:L0.phi.n+1}, \eqref{eq:aux.summation2} and telescopic summing we obtain
\begin{align}
(\mathcal{L}_0-\mathcal{T}^R) \left( \mathcal{E}_N+\sum_{n=1}^m \varphi_{n}^{L,N,R}  \right)
&=-\T^R \mathcal{E}_N + \sum_{i \in \mathcal{J}_R} \chi_L(i) u^{i} \partial_\sigma^i \mathcal{E}_N
\\
&\quad- \mathcal{P}_{m+1}(\T^R \varphi^{L,N,R}_{m})-\sum_{n=1}^m \mathcal{P}_{n-1}(\T^R \varphi^{L,N,R}_{n}).
\end{align}
Expanding $\T^R \mathcal{E}_N$, adding and subtracting $\mathcal{C}_{Q,\mathcal{E}_N}^R$, and observing that
\begin{align}
    \mathcal{P}_0(\T^R \varphi^{L,N,R}_1)
    &=- \sum_{i_1,i_2 \in \mathcal{J}_R} \frac{\chi_L(i_1)}{\lambda_{i_1}} \int_{\R^\mathcal{I}}  u^{i_1}u^{i_2}  \dd \mu \,\partial_\sigma^{i_2,i_1} \mathcal{E}_N
    \\
    &=- \frac12 \sum_{i \in \mathcal{J}_R} q_i \chi_L(i) \partial_\sigma^{i,i} \mathcal{E}_N \label{eq:identity_covariance_gaussian}
\end{align}
we obtain the desired identity.
\end{proof}

Having established convergence of the correctors in \autoref{lem:convergence.truncated.correctors}, we next study the convergence as $R \to \infty$ of the quantities \eqref{eq:L0.phi.n+1}, \eqref{eq:L.energy+correctors}, and \eqref{eq:defnition.remainder}.
Similarly to what already done in the proof of \autoref{lem:convergence.truncated.correctors}, also here we conveniently adopt the point of view of convergence of continuous quadratic forms; more specifically, here we work on the space $\mathscr{Q}_\beta$ of continuous forms on $V=\dot{H}^\beta_x$, with $\beta$ chosen in the admissible range of \autoref{thm:well-posedness}.

\begin{lemma} \label{lem:limit.corrected.generator}
Suppose \autoref{ass:concrete} holds, let $\gamma\in (\max\{1-r_*,-\beta\},\alpha-r^*/2)$ and define $U$ by \eqref{eq:definition.function.U}.
Let $\beta$ be given by \eqref{eq:definition.beta.rough}, \eqref{eq:definition.beta.holder}, according to the corresponding regime, and fix $L>0$ and $N\in\mathbb N$.
Then for every integer $m \geq 2$, $n\in \{1,\dots,m\},$ $R, R_0 \in \NN$ the functions
\begin{align} \label{eq:prelimits}
    \mathcal{L}_0 \varphi^{L,N,R}_n,
    \quad \T^R \mathcal{E}_N,
    \quad \T^R \varphi^{L,N,R}_n, 
    \quad \T^R \varphi^{L,N,R_0}_n, 
    \quad \mathcal{C}_{Q,\mathcal{E}_N}^R,
    \quad \mathcal{R}^{L,N,R}_m
\end{align}
converge in $\bigcap_{p\in  [1,+\infty)} L^p(\mu;\mathscr Q_\beta)$ as $R \to \infty$.

More precisely, for every $\xi\in (0,\min\{\gamma+r_*-1,\beta+\gamma\})$, there exists $c>0$ such that $\mu$-a.s. it holds for every $\theta \in V$ and $R \in \NN$, $ n\in \{1,\dots, m\} $
\begin{subequations}
\begin{align}
    \left| \mathcal{L}_0 \varphi^{L,N,R}_n (\theta,u)-\mathcal{L}_0 \varphi^{L,N}_n(\theta,u)\right|
    &\lesssim_N L^{-\xi}2^{-cR}U(u)^{m+1}\|\theta\|_H \|\theta\|_V,\label{eq:aux.convergencedomain} \\
    \left|\T^R \mathcal{E}_N(\theta,u)  \label{eq:aux.convergence12}  
    -\T \mathcal{E}_N (\theta,u)\right|
    &\lesssim_N 2^{-cR}U(u)^{m+1} \|\theta\|_H \|\theta\|_V,\\ 
    \label{eq:aux.convergence10} \left|\T^R \varphi^{L,N,R}_n (\theta,u)
    -\T \varphi^{L,N}_n (\theta,u)\right|&\lesssim_N L^{-\xi}2^{-cR}U(u)^{m+1} \|\theta\|_H \|\theta\|_V,\\
    \left|\T^{R} \varphi^{L,N,R}_n (\theta,u) \label{eq:aux.convergence13}
    -\T \varphi^{L,N,R}_n (\theta,u)\right|
    &\lesssim_N L^{-\xi}2^{-cR}U(u)^{m+1}\|\theta\|_H \|\theta\|_V,
    \\ \label{eq:aux.convergence11}
    \left|
        \mathcal C_{Q,\mathcal E_N}^R(\theta) -\mathcal C_{Q,\mathcal E_N}(\theta)\right|
    &\lesssim_N 2^{-cR}U(u)^{m+1}\|\theta\|_H \|\theta\|_V,
    \\
    \label{eq:aux.convergence14}
    \left|\mathcal R_{m}^{L,N,R}(\theta,u) -\mathcal R_{m}^{L,N}(\theta,u)\right|
    &\lesssim_N (1+L^{-\xi})2^{-cR}U(u)^{m+1}\|\theta\|_H \|\theta\|_V,
\end{align}
\end{subequations}
where $\varphi^{L,N}_n$ is given by \autoref{lem:convergence.truncated.correctors} and satisfies $\varphi_n^{L,N}(\theta,\cdot)\in D(\mathcal L_0)$ for every fixed $\theta \in V$, $\mathcal C_{Q,\mathcal E_N}$ is given by formula \eqref{eq:simplified.formula.corrector},
and we have denoted the limits \emph{drifts}
\begin{align}
    \T  \mathcal{E}_N:=\lim_{R \to \infty}\T^R  \mathcal{E}_N,
    \quad
    \T \varphi^{L,N}_n:=\lim_{R \to \infty}\T^R  \varphi^{L,N,R}_n,
    \quad
    \T \varphi^{L,N,R_0}_n:=\lim_{R \to \infty}\T^R  \varphi^{L,N,R_0}_n,
\end{align}
and the limit \emph{remainder} 
\begin{align}
\label{eq:defnition.remainder.limit}
    \mathcal{R}_m^{L,N}
    &=  
    -\sum_{i \in \mathcal{I}} (1-\chi_L(i)) u^i \partial_\sigma^i \mathcal{E}_N
    -
    \frac12 \sum_{i \in \mathcal{I}} (1-\chi_L(i)) q_i \partial_\sigma^{i,i}  \mathcal{E}_N
    \\
    &\quad-\mathcal{P}_{m+1} (\mathcal{T} \varphi_m^{L,N})-
    \sum_{n=2}^m \mathcal{P}_{n-1} (\mathcal{T} \varphi_n^{L,N}),
\end{align} 
each of them as an object in $\bigcap_{p\in  [1,+\infty)} L^p(\mu;\mathscr Q_\beta)$.

In addition, the modulus of both the truncated quantities and their respective limits satisfy the corresponding bounds above without the factor $2^{-cR}$, uniformly in $R$ and $R_0$.

As a consequence, for every fixed $L,N,m$ the identity \eqref{eq:L.energy+correctors} passes to the limit in $L^p(\mu;\mathscr{Q}_\beta)$, namely:
\begin{align} \label{eq:L.energy+correctors.limit}
 (\mathcal{L}_0-\T) \left( \mathcal{E}_N+\sum_{n=1}^m \varphi_{n}^{L,N}  \right)
    =\mathcal{C}_{Q,\mathcal{E}_N} + \mathcal{R}_m^{L,N}.
\end{align}
\end{lemma}
\begin{proof}
Similarly to the proof of \autoref{lem:convergence.truncated.correctors}, we fix $\gamma_0\neq 0$ satisfying 
\begin{align*}
    \max\{\xi+1-r_*,-\beta\}<\gamma_0<\gamma.
\end{align*}
We write $v^R(z):=\sum_{i\in\mathcal J_R}z^i\sigma_i$ and $v_L^R(z):=\sum_{i\in\mathcal J_R}\chi_L(i)z^i\sigma_i.$  By the definition of $U$, the Littlewood-Paley characterization of $C^\gamma_x$ and \autoref{eq:det.cutoff}, for every $z$ with $U(z)<\infty$, we have
\begin{align}\label{eq:estimate_localized_velocity}
    \|\Delta_\ell v_L^R(z)\|_{L^\infty_x}+\|\Delta_\ell v^R(z)\|_{L^\infty_x}
 \lesssim  2^{-\ell\gamma}U(z)\leq 2^{-\ell\gamma_0}U(z).
\end{align}

\smallskip
\noindent\emph{Step 1. Preparation.}
Recall the operators $\mathfrak A_{\boldsymbol i}$ introduced in the proof of \autoref{lem:convergence.truncated.correctors}.
For $\boldsymbol i=(i_1,\ldots,i_n)\in\mathcal I^n$ and $j\in\mathcal I$, define the operators
\begin{align*}
     \mathfrak D_{\boldsymbol i,j}:=2(-1)^{n+1}\mathcal T_j\mathfrak A_{\boldsymbol i}.
\end{align*}
By self-adjointness of $\mathfrak A_{\boldsymbol i}$, incompressibility of the vector fields $\sigma_i$, and \eqref{eq:corrector.nested.commutator}, the associated quadratic form is
\begin{align}\label{eq:definition.C}
 D(\boldsymbol i,j)(\theta) &:=
 \langle\theta,\mathfrak D_{\boldsymbol i,j}\theta\rangle  =  \frac{\chi_L(i_1)}{\lambda^\Pi_{\boldsymbol i}}\partial_\sigma^{j,i_n,\ldots,i_1}\mathcal E_N(\theta),
 \qquad \text{for }\theta\in V.
\end{align}
Next, we introduce the random operators
\begin{align*}
     \mathfrak B_n^{R,R_0}(u):=
 (-1)^n \sum_{\substack{\boldsymbol i\in\mathcal J_{R_0}^n\\ j\in\mathcal J_R}}
 u^j u^{:\boldsymbol i:}\mathfrak D_{\boldsymbol i,j}.
\end{align*}
By definition, it holds
\begin{align*}
     \T^R\varphi_n^{L,N,R_0}(\theta,u)
 =\langle\theta,\mathfrak B_n^{R,R_0}(u)\theta\rangle.
\end{align*}
Moreover, incompressibility and \eqref{eq:aux.summation1} give, for $\theta\in V$,
\begin{align*}
 \mathcal T^R\mathcal E_N(\theta,u)
 =-2\langle\theta,T_{v^R(u)}\mathfrak M_N\theta\rangle,\quad \mathcal L_0\varphi_1^{L,N,R}(\theta,u)
 =-2\langle\theta,T_{v_L^R(u)}\mathfrak M_N\theta\rangle.
\end{align*}

To prove strong measurability of the limit operator we introduce, similarly to the previous proof, the space $\mathscr B_m$ as the closed linear span in $\mathcal L(H;V^*)$ of the operators
\begin{align*}
    \mathcal T_j\mathfrak M_N,\quad
    {\mbox{and }\quad}
 \mathcal T_j
 [\mathcal T_{i_n},[\cdots,
 [\mathcal T_{i_1},\mathfrak M_N]]\cdots],
 \quad \text{for }n\in \{1,\dots,m\}\text{ and }(i_1,\ldots,i_n,j)\in\mathcal I^{n+1}.
\end{align*}
Since the generating family is countable, $\mathscr B_m$ is a separable Banach space.
Consequently, each $\mathfrak B_n^{R,R_0}$ is strongly measurable with values in $\mathscr B_m$, being a finite sum of fixed operators with measurable scalar coefficients.
Moreover, in view of the duality estimate
\begin{align*}
    \|\langle\cdot,B\cdot\rangle\|_{\mathscr Q_\beta} \leq \|B\|_{\mathcal L(H;V^*)}
\end{align*}
for each $B\in\mathscr B_m$, in order to prove the desired convergences of quadratic forms in $\mathscr{Q}_\beta$ we will prove convergence of the corresponding operators in $\mathcal L(H;V^*)$.

\smallskip
\noindent\emph{Step 2. Deterministic estimates on the coefficients $\mathfrak D_{\boldsymbol i,j}$} 
For vectors $z_0,\ldots,z_n\in\mathbb R^{\mathcal I}$, define
\begin{align*}
     \mathfrak G_n^{R,R_0}
 :=\sum_{\substack{\boldsymbol i\in\mathcal J_{R_0}^n\\j\in\mathcal J_R}}
 z_0^j\prod_{a=1}^nz_a^{i_a}\,\mathfrak D_{\boldsymbol i,j}.
\end{align*}
In this step we will prove the following inequalities, for fixed $R,R_0 \in \NN$:
\begin{subequations}
\begin{align}
 \|\mathfrak G_n^{R,R_0}\|_{\mathcal L(H;V^*)}
 &\lesssim 
 L^{-\xi}\prod_{a=0}^nU(z_a),\label{eq:generator.multilinear.bound}
 \\
 \|\mathfrak G_n^{R',R_0} -\mathfrak G_n^{R,R_0}\|_{\mathcal L(H;V^*)}
 &\lesssim 
 L^{-\xi}2^{-cR}\prod_{a=0}^nU(z_a),
\quad
\forall R' \geq R,
\label{eq:generator.multilinear.outer_tail}
 \\ \|\mathfrak G_n^{R,R_0'}-\mathfrak G_n^{R,R_0}\|_{\mathcal L(H;V^*)}
 &\lesssim 
 L^{-\xi}2^{-cR_0}\prod_{a=0}^nU(z_a),
 \quad
\forall R'_0 \geq R_0.
\label{eq:generator.multilinear.inner_tail}
\end{align}
\end{subequations}
By the definition of $\mathfrak D_{\boldsymbol i,j}$, we have
\begin{align} \label{eq:aux.Tv.01}
    \mathfrak G_n^{R,R_0}= 2(-1)^{n+1}T_{v^R(z_0)}\sum_{\boldsymbol i\in\mathcal J_{R_0}^n}z_1^{i_1}\cdots z_n^{i_n}\mathfrak A_{\boldsymbol i}.
\end{align}

Since $\beta+\min\{\gamma_0,0\}\geq0$, for $K \geq 1$ we have thanks to \autoref{lem:det.damped.transport} and \eqref{eq:estimate_localized_velocity}
\begin{align} \label{eq:aux.Tv.02}
     \|T_{v^R(z_0)}\Pi_{1,K}\|_{\mathcal L(H;V^*)}\lesssim U(z_0)K.
\end{align}
Moreover, arguing as in Step 2 of the proof of \autoref{lem:convergence.truncated.correctors}, we can rewrite the last sum in \eqref{eq:aux.Tv.01} as (time integral of) nested commutators $[T_{w_n},[\cdots,[T_{w_1},\mathfrak M_N]]\cdots]$, for suitable divergence-free velocity fields $w_1,\dots,w_n$, respectively supported on Fourier dyadic annuli $2^{\ell_1},\dots, 2^{\ell_n}$ in view of the support statement in the first part of \autoref{lem:det.fourier}. 
Thus we can use \eqref{eq:det.commutator.elementary}, followed by \eqref{eq:det.transport.rough} with $s=\beta$ and velocity exponent $\gamma_0$. 
Recalling also \eqref{eq:aux.Tv.02}, we obtain
\begin{align*}
 &\left\|T_{v^R(z_0)}
 [T_{w_n},[\cdots,[T_{w_1},\mathfrak M_N]]\cdots]
 \right\|_{\mathcal L(H;V^*)}\lesssim_{n,N,\beta,\gamma_0}
 U(z_0)\prod_{h=1}^n\max_{1\leq j\leq h}2^{\ell_j}
 \prod_{j=1}^n\|w_j\|_{L^\infty_x}.
\end{align*}
The estimate above and \eqref{eq:viscous.damped.block} yield \eqref{eq:generator.multilinear.bound}, after integrating with respect to time and summing the indices as in Step 2 of the proof of \autoref{lem:convergence.truncated.correctors}.  
The estimate \eqref{eq:generator.multilinear.inner_tail} follows by the same argument, using the telescopic decomposition from the proof of \eqref{eq:viscous.multilinear.tail}.
We omit the details.

For the bound \eqref{eq:generator.multilinear.outer_tail}, the definition of $U$ and the Fourier support of $v^{R'}-v^R$ imply for $R'\geq R$
\begin{align*}
\|\Delta_\ell(v^{R'}(z)-v^R(z))\|_{L^\infty_x}
\lesssim 2^{-(\gamma-\gamma_0)R}\,2^{-\ell\gamma_0}U(z).
\end{align*}
Consequently, if we apply \eqref{eq:det.transport.rough} to this difference and argue as above we recover \eqref{eq:generator.multilinear.outer_tail}.

\smallskip
\noindent\emph{Step 3. Bounds on $\mathfrak B_n^{R,R_0}$ and its chaos projections.}
By \eqref{eq:wick.products.relation}, it holds
\begin{align*}
 \mathfrak B_n^{R,R_0}(u)
 =(-1)^n\sum_{\boldsymbol i\in\mathcal J_{R_0}^n}
 \left(\sum_{j\in\mathcal J_R}
 u^{:j,\boldsymbol i:}\mathfrak D_{\boldsymbol i,j}+\sum_{a'=1}^n
 \mathbf1_{\{i_{a'}\in\mathcal J_R\}}v_{i_{a'}}u^{:i_1,\ldots,\widehat{i_{a'}},\ldots,i_n:}
 \mathfrak D_{\boldsymbol i,i_{a'}}\right).
\end{align*}
For every fixed $\theta\in V$, the quadratic forms associated with the first and second sums, including the prefactor $(-1)^n$, are the components of $\mathcal T^R\varphi_n^{L,N,R_0}(\theta,\cdot)$ in $\mathscr H_{n+1}$ and $\mathscr H_{n-1}$.

From the formula above, arguing as in Step 3 of the proof of \autoref{lem:convergence.truncated.correctors} and using \eqref{eq:generator.multilinear.bound}, \eqref{eq:generator.multilinear.outer_tail}, \eqref{eq:generator.multilinear.inner_tail}, we obtain, for $R'\geq R$ and $R_0'\geq R_0$,
\begin{align}
 \|\mathfrak B_n^{R,R_0}(u)\|_{\mathcal L(H;V^*)}
 &\lesssim L^{-\xi}U(u)^{n+1},\notag\\
\|\mathfrak B_n^{R',R_0}(u)-\mathfrak B_n^{R,R_0}(u)\|_{\mathcal L(H;V^*)}
 &\lesssim L^{-\xi}2^{-cR}U(u)^{n+1},\label{eq:generator.wick.operator.bounds_outer}\\
 \|\mathfrak B_n^{R',R_0'}(u) -\mathfrak B_n^{R,R_0}(u)\|_{\mathcal L(H;V^*)}
 &\lesssim L^{-\xi}\left(2^{-cR}+2^{-cR_0}\right)U(u)^{n+1}. \label{eq:generator.wick.operator.bounds}
\end{align}
The two components in $\mathscr H_{n+1}$ and $\mathscr H_{n-1}$ separately satisfy the same estimates, with powers $U(u)^{n+1}$ and $U(u)^{n-1}$, respectively. 
Indeed, for the first component, we apply \eqref{eq:wick_ordering}
to $u^{:j,\boldsymbol i:}$ and argue as in Step 3 of the proof of
\autoref{lem:convergence.truncated.correctors}.
Hence, we obtain, thanks to \eqref{eq:generator.multilinear.bound}, $U\geq1$ and $U\in L^2(\mu)$,
\begin{align*}
 &\left\|
 \sum_{\substack{\boldsymbol i\in\mathcal J_{R_0}^n\\
                  j\in\mathcal J_R}}
 u^{:j,\boldsymbol i:}\mathfrak D_{\boldsymbol i,j}
 \right\|_{\mathcal L(H;V^*)}\lesssim
 L^{-\xi}\sum_{\ell=0}^{\lfloor(n+1)/2\rfloor}
 U(u)^{n+1-2\ell}
 \left(\int U(y)^2\,\mu(\mathrm{d} y)\right)^\ell
 \lesssim L^{-\xi}U(u)^{n+1}.
\end{align*}
For the second component and ${a'}\in\{1,\ldots,n\}$ fixed , in view of $\int y^jy^{i_{{a'}}}\,\mu(\mathrm{d} y)=\delta_{j,i_{{a'}}}v_{i_{{a'}}}$, we have
\begin{align*}
 &\sum_{\boldsymbol i\in\mathcal J_{R_0}^n}
 \one_{\{i_{{a'}}\in\mathcal J_R\}}v_{i_{{a'}}}
 u^{:i_1,\ldots,\widehat{i_{a'}},\ldots,i_n:}
 \mathfrak D_{\boldsymbol i,i_{a'}}=
 \int\sum_{\substack{\boldsymbol i\in\mathcal J_{R_0}^n\\j\in\mathcal J_R}}
 y^jy^{i_{a'}}u^{:i_1,\ldots,\widehat{i_{a'}},\ldots,i_n:}\mathfrak D_{\boldsymbol i,j}\,\mu(\mathrm{d} y).
\end{align*}
We now expand the remaining Wick monomial by \eqref{eq:wick_ordering} and apply
\eqref{eq:generator.multilinear.bound} with $z_0=z_{a'}=y$. In particular, the integration in $y$ gives the factor $\int U(y)^2\,\mu(\mathrm{d} y)<+\infty$ by \autoref{lem:velocity.control}, while the expansion of the remaining $n-1$ variables can be treated as above. Consequently, it holds
\begin{align*}
 \left\|
 \sum_{\boldsymbol i\in\mathcal J_{R_0}^n}
 \one_{\{i_{a'}\in\mathcal J_R\}}v_{i_{a'}}
 u^{:i_1,\ldots,\widehat{i_a},\ldots,i_n:}
 \mathfrak D_{\boldsymbol i,i_a}
 \right\|_{\mathcal L(H;V^*)}&\lesssim
 L^{-\xi}\sum_{\ell=0}^{\lfloor(n-1)/2\rfloor}
 U(u)^{n-1-2\ell}\left(\int U(y)^2\,\mu(\mathrm{d} y)\right)^{\ell+1}\\ & \lesssim L^{-\xi}U(u)^{n-1}.
\end{align*}
Summing over ${a'}\in\{1,\ldots,n\}$ proves the bound for the
second component.
Finally, the same arguments applied to \eqref{eq:generator.multilinear.outer_tail} and \eqref{eq:generator.multilinear.inner_tail} give the bounds for differences of truncations.
We omit the details.

\smallskip
\noindent\emph{Step 4. Deterministic estimates on the terms $\mathcal T^R\mathcal E_N$, $\mathcal L_0\varphi_1^{L,N,R}$.}
Here we show that there exists $c>0$ such that the following estimates hold for all $R'\geq R$:
\begin{align*}
 \|T_{v^R(z)}\mathfrak M_N\|_{\mathcal L(H;V^*)}&\lesssim_N U(z),\\
 \|T_{v^{R'}(z)-v^R(z)}\mathfrak M_N\|_{\mathcal L(H;V^*)}&\lesssim_N 2^{-cR}U(z),\\
 \|T_{v_L^R(z)}\mathfrak M_N\|_{\mathcal L(H;V^*)}&\lesssim_N L^{-\xi}U(z),\\
 \|T_{v_L^{R'}(z)-v_L^R(z)}\mathfrak M_N\|_{\mathcal L(H;V^*)}&\lesssim_N
 L^{-\xi}2^{-cR}U(z).
\end{align*}
To prove the inequalities above, choose an auxiliary parameter
\begin{align*}
    \eta\neq 0,
    \quad
    -\beta<\eta<\gamma-\xi,
\end{align*}
which is possible since $\xi<\beta+\gamma$. Next, observe that, by the support assumption on $\mathfrak M_N$, there exists $K_N\geq1$ such that $\mathfrak M_N=\Pi_{1,K_N}\mathfrak M_N$. Therefore, since $\beta<1$ and $\beta+\eta>0$, applying \eqref{eq:det.transport.rough} with $s=\beta$ and velocity exponent $\eta$ gives, for every smooth divergence-free field $w$,
\begin{align*}
    \|T_w\mathfrak M_N\|_{\mathcal L(H;V^*)}\lesssim_N \|w\|_{C^\eta_x}.
\end{align*}
In view of the previous inequality, it is sufficient to estimate the $C^\eta_x$ norm of the vector fields appearing above, which we do using its characterization in terms of
Littlewood-Paley blocks. For $R'\geq R$, \eqref{eq:estimate_localized_velocity} also holds for the Littlewood-Paley blocks of $v^{R'}(z)-v^R(z)$ and $v_L^{R'}(z)-v_L^R(z)$. Since the two truncations agree at frequencies sufficiently below $2^R$, these differences have vanishing $\ell$-th blocks whenever $\ell<R-C$, for a fixed $C>0$ independent of $R$. Moreover, the cutoff $\chi_L$ removes frequencies below scale $L$. Thus the blocks of $v_L^R(z)$ and $v_L^{R'}(z)$, and hence of their difference, vanish unless $2^\ell\gtrsim L$. Therefore, we obtain
\begin{align*}
 \|v^R(z)\|_{C^\eta_x}&\lesssim\sup_{\ell\geq0}2^{\ell\eta}\|\Delta_\ell v^R(z)\|_{L^\infty_x}
 \lesssim U(z)\sup_{\ell\geq0}2^{-(\gamma-\eta)\ell}\lesssim U(z),\\
 \|v_L^R(z)\|_{C^\eta_x} &\lesssim U(z)\sup_{\substack{\ell\geq0\\2^\ell\gtrsim L}}
 2^{-(\gamma-\eta)\ell}\lesssim L^{-\xi}U(z), \\
 \|v^{R'}(z)-v^R(z)\|_{C^\eta_x}&\lesssim U(z)\sup_{\substack{\ell\geq0\\\ell\geq R-C}}
 2^{-(\gamma-\eta)\ell}\lesssim 2^{-cR}U(z),\\
 \|v_L^{R'}(z)-v_L^R(z)\|_{C^\eta_x}&\lesssim U(z)
 \sup_{\substack{\ell\geq0\\\ell\geq R-C\\2^\ell\gtrsim L}}
 2^{-(\gamma-\eta)\ell}\lesssim L^{-\xi}2^{-cR}U(z).
\end{align*}
where $c$ is such that $0<c\leq\gamma-\eta-\xi$. Combining these bounds with the transport estimate above proves the four operator estimates.

\smallskip
\noindent\emph{Step 5. End of the proof.}
On the measurable set $\mathfrak U:=\{u:U(u)<\infty\}$, which has full $\mu$-measure by \autoref{lem:velocity.control}, \eqref{eq:generator.wick.operator.bounds_outer}, \eqref{eq:generator.wick.operator.bounds} imply that $\{\mathfrak B_n^{R_0,R}(u)\}_{R_0 \in \NN}$ and $\{\mathfrak B_n^{R_0,R_0}\}_{R_0 \in \NN}$ are Cauchy sequences in $\mathscr B_m$. Consequently, we define
\begin{align*}
    \mathfrak B_n^{\infty,R}(u):=
 \begin{cases}
  \displaystyle\lim_{R_0\to\infty}\mathfrak B_n^{R_0,R}(u),
       &\mbox{if }u\in\mathfrak U,\\
  0,&\mbox{if }u\notin\mathfrak U,
 \end{cases}
 \qquad
  \mathfrak B_n(u):=
 \begin{cases}
  \displaystyle\lim_{R_0\to\infty}\mathfrak B_n^{R_0,R_0}(u),
       &\mbox{if }u\in\mathfrak U,\\
  0,&\mbox{if }u\notin\mathfrak U,
 \end{cases}
\end{align*}
Hence, $\mathfrak B_n(u),\ \mathfrak B^{\infty,R}_n(u)$ are strongly measurable and take values in $\mathscr B_m$. The two chaos components also converge, and their limits are strongly measurable.
We consequently define the limit transport terms by
\begin{align*}
 \mathcal T\varphi_n^{L,N,R}(\theta,u)
 :=\langle\theta,\mathfrak B_n^{\infty,R}(u)\theta\rangle,\quad 
 \mathcal T\varphi_n^{L,N}(\theta,u)
 :=\langle\theta,\mathfrak B_n(u)\theta\rangle.
\end{align*}
The continuous map from $\mathcal L(H;V^*)$ to $\mathscr Q_\beta$ introduced in Step 1 gives strong measurability of both transport terms with values in $\mathscr Q_\beta$. Consequently, joint measurability in $(\theta,u)$ follows from continuity of the evaluation map on $\mathscr Q_\beta\times V$. Since we know from \autoref{lem:velocity.control} that $U$ has moments of every finite order, \eqref{eq:generator.wick.operator.bounds}  and \eqref{eq:generator.wick.operator.bounds_outer} also give convergence in $L^p(\mu;\mathscr Q_\beta)$ for every $1\leq p<\infty$, together with the stated truncation bounds \eqref{eq:aux.convergence10} and \eqref{eq:aux.convergence13}. Moreover, for each fixed $\theta\in V$, continuity of the scalar chaos projections $\mathcal{P}_{n+1}$ and $\mathcal{P}_{n-1}$ in $L^2(\mu)$ identifies the two component limits with the corresponding projections of $\mathcal T\varphi_n^{L,N}(\theta,\cdot)$.

Arguing similarly, the four estimates of Step 4, together with the representations in Step 1, give convergence and the stated bounds for $\mathcal T^R\mathcal E_N$ and $\mathcal L_0\varphi_1^{L,N,R}$.
Their operator limits are strongly measurable in $\mathscr B_m$ by the same argument.
Moreover, for each $n\geq2$, \eqref{eq:L0.phi.n+1} gives $\mathcal L_0\varphi_n^{L,N,R}
 =\mathcal P_n\left(\mathcal T^R\varphi_{n-1}^{L,N,R}\right).$
Consequently, the convergence and the bounds \eqref{eq:aux.convergencedomain} follow from the highest-chaos component constructed above.
Hence, for every fixed $\theta\in V$, both $\varphi_n^{L,N,R}(\theta,\cdot)$ and its image under $\mathcal L_0$ converge in $L^2(\mu)$.
By closedness of $\mathcal L_0$, $\varphi_n^{L,N}(\theta,\cdot)\in D(\mathcal L_0),$ and $\mathcal{L}_0\varphi_n^{L,N}(\theta,\cdot)=\lim_{R\rightarrow +\infty}\mathcal{L}_0\varphi_n^{L,N,R}(\theta,\cdot)$ in $L^2(\mu).$

We now treat the covariance term. Since $\chi_{1/2}(i)=1$ for every $i\in\mathcal I$, \eqref{eq:identity_covariance_gaussian} with $L=1/2$ gives
\begin{align*}
     \mathcal C_{Q,\mathcal E_N}^R =
 -\int \mathcal T^R\varphi_1^{1/2,N,R}(\cdot,y)\,\mu(\mathrm{d} y).
\end{align*}
Consequently, applying \eqref{eq:aux.convergence10} with $n=1$ and $L=1/2$, and using the covariance identity above, we obtain
\begin{align*}
 &\left\|\mathcal C_{Q,\mathcal E_N}^R +\int\mathcal T\varphi_1^{1/2,N}(\cdot,y)\,\mu(\mathrm{d} y)
 \right\|_{\mathscr Q_\beta}
 \lesssim 2^{-cR}\int U(y)^{m+1}\,\mu(\mathrm{d} y)
 \lesssim 2^{-cR}.
\end{align*}
Since $\mathcal C_{Q,\mathcal E_N}^R$ is the corresponding partial sum of \eqref{eq:simplified.formula.corrector}, the inequality above identifies its limit as $\mathcal C_{Q,\mathcal E_N}$ and gives \eqref{eq:aux.convergence11}.

Finally, combining \eqref{eq:L.energy+correctors} with the previous convergences, we obtain the convergence of $\mathcal R_m^{L,N,R}$ in $L^p(\mu;\mathscr Q_\beta)$ for every finite $p$ and \eqref{eq:aux.convergence14}. 
The separate convergence of the chaos components and the finite support of $1-\chi_L$ allow us also to pass to the limit in each term of \eqref{eq:defnition.remainder}, identifying the remainder as \eqref{eq:defnition.remainder.limit}.
Passing to the limit in \eqref{eq:L.energy+correctors} then yields \eqref{eq:L.energy+correctors.limit}. 

The uniform bounds follow, by the $\mu$-a.s. convergence in $\mathscr Q_\beta$, passing to the limit in the previous estimates as $R\rightarrow +\infty$.
\end{proof}
Finally, the diffusion term $\kappa\Delta$ in \eqref{eq:ADE} produces additional drift terms in the evolution of the corrected truncated energy. The following lemma controls these terms and establishes their convergence in $L^p(\mu;\mathscr Q_1)$ as $R\to\infty$.
\begin{lemma}\label{lem:viscous_corrector}
   Suppose \autoref{ass:concrete} holds, let $\gamma\in (1-r_*,\alpha-r^*/2)$ and $U$ be given by \eqref{eq:definition.function.U}.
   Fix $L>0$ and integers $\n \geq 1$ and $N\in \NN$. 
   Then there exists $\mathscr{D}_n^{L,N} \in \bigcap_{p \in [1,\infty)} L^p(\mu;\mathscr{Q}_1)$ such that 
   \begin{align*}
     \mathscr D_n^{L,N,R}  :=D_\theta\varphi_n^{L,N,R}(\cdot,u)[\Delta \cdot]  
     \to
     \mathscr{D}_n^{L,N},
     \quad
     \mbox{ in } 
     \bigcap_{p \in [1,\infty)} L^p(\mu;\mathscr{Q}_1),
     \quad
     \mbox{ as } R \to \infty.
   \end{align*}
   More precisely, for every $\xi\in (0,\gamma+r_*-1),$ there exists $c>0$ such that $\mu$-a.s. it holds for every $\theta\in \dot{H}^1_x$ and $ R\in \NN$:
 \begin{subequations}
\begin{align}\label{eq:viscous.form}
|\mathscr D_n^{L,N,R}(\theta,u)|
+
|\mathscr D_n^{L,N}(\theta,u)|
 &\lesssim_N
 L^{-\xi}U(u)^n\|\theta\|_{H}\|\theta\|_{\dot{H}^1_x},
 \\
 |\mathscr D_n^{L,N,R}(\theta,u)-\mathscr D_n^{L,N}(\theta,u)|
 &\lesssim_N 
 L^{-\xi}2^{-c R}U(u)^n\|\theta\|_{H}\|\theta\|_{\dot{H}^1_x},\label{eq:fixed.viscous.tail}
\end{align}
 \end{subequations}
with implicit constants independent of $L$ and $R$.
In particular, for every fixed $\theta\in \dot{H}^1_x$, both $\mathscr D_n^{L,N,R}(\theta,\cdot)$ and $\mathscr D_n^{L,N}(\theta,\cdot)$ belong to $\mathscr H_n$.
\end{lemma}
\begin{proof}
Recall the operators $\mathfrak A_n^R(u)$ and their limit $\mathfrak A_n(u)$ from the proof of \autoref{lem:convergence.truncated.correctors}.
For smooth $\theta$, self-adjointness gives
\begin{align*}
    \mathscr D_n^{L,N,R}(\theta,u)=2\langle\Delta\theta,\mathfrak A_n^R(u)\theta\rangle.
\end{align*}
By duality, this identity defines a continuous quadratic form on $\dot{H}^1_x$, with bounds
\begin{subequations}
    \begin{align}\label{eq:viscous.operator.to.form}
 \|\mathscr D_n^{L,N,R}(\cdot,u)\|_{\mathscr Q_1}
 &\lesssim
 \|\mathfrak A_n^R(u)\|_{\mathcal L(H;\dot{H}^1_x)},
 \\   
 \|\mathscr D_n^{L,N,R}(\cdot,u)-\mathscr D_n^{L,N,R'}(\cdot,u)\|_{\mathscr Q_1}
 &\lesssim
 \|\mathfrak A_n^R(u)-\mathfrak A_n^{R'}(u)\|_{\mathcal L(H;\dot{H}^1_x)},
 \quad
 \forall R' \geq R.\label{eq:viscous.operator.cauchy}
\end{align}
\end{subequations}
Next, we define
\begin{align*}
    \mathscr D_n^{L,N}(\theta,u):=2\langle\Delta\theta,\mathfrak A_n(u)\theta\rangle.
\end{align*}
Strong measurability follows from Step 4 of the proof of \autoref{lem:convergence.truncated.correctors} and \eqref{eq:viscous.operator.to.form}.
Combining \eqref{eq:viscous.operator.cauchy} and \eqref{eq:viscous.wick.operator.bounds} we obtain \eqref{eq:viscous.form} and \eqref{eq:fixed.viscous.tail}. 
Together with \autoref{lem:velocity.control}, they imply convergence in $L^p(\mu;\mathscr Q_1)$ for every $1\leq p<\infty$.
Finally, for each fixed $\theta\in \dot{H}^1_x$, the truncated forms belong to $\mathscr H_n$, and so does their $L^2(\mu)$ limit by closedness of $\mathscr H_n$.
\end{proof}
In view of the lemmas above, even if not specified, in the following we will always assume 
\begin{align*}
   \max\{1-r_*,-\beta\} < \gamma < \alpha-r^*/2.
\end{align*}
We can now show the validity of It\=o Formula for the \emph{corrected energy} localized at scale $N$, both for solutions $\theta$ of \eqref{eq:TE} belonging to $\mathcal{X}_V$ and for the solution $\theta^\kappa$ of \eqref{eq:ADE} given by \autoref{lem:AD}, with fixed $\kappa \in (0,1)$.
In the following, both $\theta$ and $\theta^\kappa$ solve their respective equations on the time interval $[0,T]$, with the same initial condition $\theta_0 \in H$.
\begin{proposition}\label{prop:ito_scale_N}
Suppose \autoref{ass:concrete} holds, and let $\beta$ be given by \eqref{eq:definition.beta.rough}, \eqref{eq:definition.beta.holder}, according to the corresponding regime. Define $V:=\dot{H}^\beta_x$, let $u$ be the stationary velocity process given by \autoref{prop:regularity.u}, $\theta\in\mathcal X_V$ be a distributional solution of \eqref{eq:TE}, and $\theta^\kappa$ the unique solution of \eqref{eq:ADE} given by \autoref{lem:AD}, for fixed $\kappa \in (0,1)$.
Then, for every fixed $L>0$, $N\in\NN$, integer $m\geq2$ and $q \in [1,2)$ it holds
\begin{align}
\mathcal E_N(\theta_\cdot)
+
\sum_{n=1}^m \varphi_n^{L,N}(\theta_\cdot,u_\cdot)   &\in L^q_\omega C_t,\qquad \mathcal E_N(\theta^{\kappa}_\cdot)
+ \sum_{n=1}^m \varphi_n^{L,N}(\theta^{\kappa}_\cdot,u_\cdot)   \in L^q_\omega C_t \\
\mathcal{C}_{Q,\mathcal E_N}(\theta_\cdot)+\mathcal{R}_m^{L,N}(\theta_\cdot,u_\cdot) &\in L^q_{\omega,t},\qquad \mathcal{C}_{Q,\mathcal E_N}(\theta^{\kappa}_\cdot)+\mathcal{R}_m^{L,N}(\theta^{\kappa}_\cdot,u_\cdot)+\sum_{n=1}^m \mathscr D_n^{L,N}(\theta_\cdot^\kappa,u_\cdot) \in L^q_{\omega,t}
\end{align}
and there exist continuous martingales $\mathcal{M}^{L,N}_m,\ \mathcal{M}^{L,N,\kappa}_m\in L^q_\omega C_t$ such that $\PP$-a.s. it holds
\begin{align}
\mathcal E_N(\theta_t)+\sum_{n=1}^m \varphi_n^{L,N}(\theta_t,u_t)
&= \mathcal E_N(\theta_0) + \sum_{n=1}^m \varphi_n^{L,N}(\theta_0,u_0) \\
&\quad+\int_0^t \left( 
\mathcal{C}_{Q,\mathcal E_N}(\theta_s)+\mathcal{R}_m^{L,N}(\theta_s,u_s) \right) \dd s
+\mathcal M_m^{L,N}(t), \quad \text{for each } t \in [0,T],\label{eq:ito.formula}
\end{align} 
and
\begin{align}
\mathcal E_N(\theta^{\kappa}_t)+\sum_{n=1}^m \varphi_n^{L,N}(\theta^{\kappa}_t,u_t)
&=\mathcal E_N(\theta_0)+\sum_{n=1}^m \varphi_n^{L,N}(\theta_0,u_0) \\
&\quad+\int_0^t \left( 
\mathcal{C}_{Q,\mathcal E_N}(\theta^{\kappa}_s)+\mathcal{R}_m^{L,N}(\theta^{\kappa}_s,u_s)\right) \dd s
+\mathcal M_m^{L,N,{\kappa}}(t)\\
&\quad+\kappa  \int_0^t \left(
-2 \|\nabla\mathfrak{M}^{1/2}_N\theta^\kappa_s\|^2_{L^2_x} 
+
\sum_{n=1}^m \mathscr{D}^{L,N}_n(\theta^\kappa_s,u_s)\right) \dd s,\quad \text{for each } t \in [0,T],\label{eq:ito.formula_viscous}
\end{align} 
\end{proposition}

\begin{proof}
We start proving the inviscid result; the viscous one follows similarly and we will only highlight the main differences.
Let $\theta,u$ be as above.
We first justify the It\=o Formula for the truncated quantity 
\begin{align} \label{eq:aux.truncated.energy}
    \mathcal{E}_N(\theta_t)+ \sum_{n=1}^m \varphi_n^{L,N,R}(\theta_t,u_t).
\end{align}

Recalling \autoref{rmk:regularity.u}, we have for every smooth test function $\chi \in C^\infty(\TT^d)$
\begin{align}
    |\langle u \cdot \nabla \theta, \chi \rangle|
    \lesssim \| u \|_{C^\gamma_x} \| \theta\|_V \in L^1_t,
    \quad
    \PP\mbox{-a.s.}
\end{align}
Applying the bound above to $\chi$ in a complete orthonormal system of $H$ made of eigenfunctions of the Laplacian, we deduce that every Fourier component $\hat{\theta}(k)$, $k \in \mathbb{Z}^d_0$ has $\PP$-a.s. continuous paths with finite variation.

Since \eqref{eq:aux.truncated.energy} is a polynomial in a finite number of Fourier modes $\{\hat{\theta}(k)\}_{k \in \mathbb{Z}^d_0}$ and velocity coordinates $\{u^i\}_{i \in \mathcal{J}_R}$, where $\mathcal{J}_R$ was defined in \eqref{eq:definition.JR}, the classical It\=o Formula applies, giving $\PP$-a.s. for every $t \in [0,T]$
\begin{align}
\mathcal{E}_N(\theta_t)+ \sum_{n=1}^m \varphi_n^{L,N,R}(\theta_t,u_t)
&=
\mathcal{E}_N(\theta_0)+ \sum_{n=1}^m \varphi_n^{L,N,R}(\theta_0,u_0)
\\
&\quad -
\int_0^t \langle u_s \cdot \nabla \theta , D_\theta \left(
\mathcal{E}_N(\theta_s)+ \sum_{n=1}^m \varphi_n^{L,N,R}(\theta_s,u_s)  
\right) \rangle \dd s
\\
&\quad +
\int_0^t \sum_{n=1}^m (\mathcal{L}_0 \varphi_n^{L,N,R}(\theta_s,u_s)) \dd  s
\\
&\quad + 
\sum_{i \in \mathcal{J}_R} \lambda_i \sqrt{q_i}
\int_0^t \sum_{n=1}^m \partial_{u^i}\varphi_n^{L,N,R}(\theta_s,u_s) \dd W^i_s.
\end{align}

Next we want to identify 
\begin{align} \label{eq:aux.transport} 
\left\langle u_s \cdot \nabla \theta, D_\theta  \left( \mathcal{E}_N(\theta_s)+ \sum_{n=1}^m \varphi_n^{L,N,R}(\theta_s,u_s)  \right) \right\rangle
= \T \left(
\mathcal{E}_N(\theta_s)+ \sum_{n=1}^m \varphi_n^{L,N,R}(\theta_s,u_s)  \right).
\end{align}
To see this, let $u^n:= \sum_{i \in \mathcal{J}_n}u^i \sigma_i$ and observe that by \autoref{lem:limit.corrected.generator}, the convergence $u^n \to u$ in $L^p_\omega C_t C^\gamma_x$ and $\gamma+\beta>0$ we can identify both sides of \eqref{eq:aux.transport} with 
\begin{align}
   \lim_{j \to \infty} 
   \left\langle u^j_s \cdot \nabla \theta , D_\theta  \left(
\mathcal{E}_N(\theta_s)+ \sum_{n=1}^m \varphi_n^{L,N,R}(\theta_s,u_s)  
\right) \right\rangle
=    
\lim_{j \to \infty} \T^j \left(
\mathcal{E}_N(\theta_s)+ \sum_{n=1}^m \varphi_n^{L,N,R}(\theta_s,u_s)  
\right),
\end{align}
where the limits are identified for $\mu$-almost every $u$ as quadratic forms in $\theta \in V$; in particular, by stationarity of $u$ and the $L^2_{\omega,t}V$ bound on $\theta$, \eqref{eq:aux.transport} holds for almost every $(\omega,s)$.

Therefore, using identity \eqref{eq:L.energy+correctors} we obtain
\begin{align}
\mathcal{E}_N(\theta_t)+ \sum_{n=1}^m \varphi_n^{L,N,R}(\theta_t,u_t)
&=
\mathcal{E}_N(\theta_0)+ \sum_{n=1}^m \varphi_n^{L,N,R}(\theta_0,u_0)
\\
&\quad+
\int_0^t \left( \mathcal{C}^R_{Q,\mathcal{E}_N}(\theta_s)+ \mathcal R_m^{L,N,R}(\theta_s,u_s) \right) \dd  s
\\
&\quad+
\int_0^t (\T^R-\T)\left( \mathcal{E}_N(\theta_s)+ \sum_{n=1}^m \varphi_n^{L,N,R}(\theta_s,u_s) \right) \dd  s
\\
&\quad+ \label{eq:aux.local.martingale}
\sum_{i \in \mathcal{J}_R} \lambda_i \sqrt{q_i}
\int_0^t \sum_{n=1}^m \partial_{u^i}\varphi_n^{L,N,R}(\theta_s,u_s) \dd W^i_s\qquad \mathbb{P}\text{-a.s.}
\end{align}

Now we intend to pass to the limit $R \to \infty$ in the expression above. Therefore, fix $0<\xi<\min\{\gamma+r_*-1,\beta+\gamma\}$. First of all, by \autoref{lem:limit.corrected.generator}, and more specifically \eqref{eq:aux.convergence11}, \eqref{eq:aux.convergence12}, \eqref{eq:aux.convergence13}, \eqref{eq:aux.convergence14}, and recalling $\sup_{t \in [0,T]}\|\theta_t \|_H<\infty$ since $\theta \in \mathcal{X}_V$, we have for almost every $(\omega,s)$:
\begin{align}
\left| \mathcal{C}^R_{Q,\mathcal{E}_N}(\theta_s)+ \mathcal R_m^{L,N,R}(\theta_s,u_s)
-\mathcal{C}_{Q,\mathcal{E}_N}(\theta_s)- \mathcal R_m^{L,N}(\theta_s,u_s)\right|
&\lesssim (1+L^{-\xi})2^{-cR}U_s^{m+1}  \|\theta_s\|_V, \\
\left| (\T^R-\T)\left( \mathcal{E}_N(\theta_s)+ \sum_{n=1}^m \varphi_n^{L,N,R}(\theta_s,u_s) \right)\right|
&\lesssim  L^{-\xi}2^{-cR}U_s^{m+1}  \|\theta_s\|_V.
\end{align}
H\"older's inequality and \autoref{lem:velocity.control} give
\begin{align}
 2^{-cR}\| U_s^{m+1}  \|\theta_s\|_V \|_{L^q_{\omega,t}}
 \lesssim 2^{-cR} \| \theta \|_{L^2_{\omega,t}V} \to 0;
\end{align}
It follows that the integrands at the second and third lines of \eqref{eq:aux.local.martingale} converge in $L^q_{\omega,t}$ towards $\mathcal{C}_{Q,\mathcal{E}_N}(\theta_\cdot)+ \mathcal R_m^{L,N}(\theta_\cdot,u_\cdot)$, with limit in $L^q_{\omega,t}$. Similarly, by \autoref{lem:convergence.truncated.correctors}
\begin{align}
    \left| \sum_{n=1}^m \left( \varphi_n^{L,N,R}(\theta_t,u_t)-\varphi_n^{L,N}(\theta_t,u_t) \right) \right|
    \lesssim L^{-\xi}2^{-cR} U_t^m,
\end{align}
which is infinitesimal in $L^2_\omega$ for every fixed $t \in [0,T]$.

To finish the proof, we are left with rigorously justifying the limit procedure of the local martingale in \eqref{eq:aux.local.martingale}.
Observe that since each truncated corrector satisfies $\varphi^{L,N,R}_n \in \mathscr{H}_n$ we have, $\PP$-a.s.
\begin{align}
|\partial_{u^i}\varphi_n^{L,N,R}(\theta_s,u_s)| 
\lesssim
\left( 1+\sum_{i \in \mathcal{J}_R}|u^i_s|^{n-1}\right).
\end{align}
Stationarity of $u$ and Gaussian bounds imply that the local martingale in \eqref{eq:aux.local.martingale} is a true square-integrable martingale with $\PP$-a.s. continuous trajectories.
Denote this martingale $M^R$. The argument above and \eqref{eq:aux.local.martingale} give that $\{M^R_T\}_{R \in \NN}$ is a Cauchy sequence in $L^q_\omega$; by Doob maximal inequality we deduce that $M^R$ converges in $L^q_\omega C_t$ as $R \to \infty$, and its limit $M$ is a martingale by passing to the limit in the conditional expectations.

The preceding convergences allow us to pass to the limit the right-hand side of \eqref{eq:aux.local.martingale}, at each fixed time $t\in[0,T]$, obtaining
\begin{align}
\mathcal E_N(\theta_0)+\sum_{n=1}^m \varphi_n^{L,N}(\theta_0,u_0)
+\int_0^t \left( 
\mathcal{C}_{Q,\mathcal E_N}(\theta_s)+\mathcal{R}_m^{L,N}(\theta_s,u_s) \right) \dd s
+M_t,\quad \mathbb{P}\text{-a.s.}
\end{align}
Since the process above has continuous paths, it defines a continuous modification of the left-hand side of \eqref{eq:aux.local.martingale}, namely of $\mathcal E_N(\theta_t) + \sum_{n=1}^m \varphi_n^{L,N}(\theta_t,u_t)$.
With this choice of version for the corrected energy, the process $\mathcal M_m^{L,N}$ defined by \eqref{eq:ito.formula} is indistinguishable from $M$, and is therefore a continuous martingale.
This completes the proof of \eqref{eq:ito.formula}. 

We now treat the viscous case. By \autoref{lem:AD}, for every fixed $\kappa>0$, we have
\begin{align*}
    \theta^\kappa\in L^\infty_{\omega,t}H                  \cap L^2_{\omega,t}\dot{H}^1_x  \subset\mathcal X_V.
\end{align*}
Thus, the preceding finite-dimensional It\=o Formula leading to \eqref{eq:aux.local.martingale} applies almost unchanged, with the additional drift
\begin{align*}
    \kappa D_\theta\mathcal E_N(\theta^\kappa)[\Delta\theta^\kappa]
 +\kappa\sum_{n=1}^m
       \mathscr D_n^{L,N,R}(\theta^\kappa,u)
 =
 -2\kappa\|\nabla\mathfrak M_N^{1/2}\theta^\kappa\|_{L^2_x}^2
 +\kappa\sum_{n=1}^m
       \mathscr D_n^{L,N,R}(\theta^\kappa,u).
\end{align*}
Notice that the first term above is independent of $R$, and it belongs to $L^\infty_{\omega,t}$ since $\mathfrak M_N$ has finite Fourier support.
Hence, for the desired convergence in $L^q_\omega C_t$ as $R \to \infty$, we only need to justify convergence of the other terms.
Fix $n \in \{1,\dots,m\}$. Since the bounds in \autoref{lem:viscous_corrector} hold simultaneously for every $\theta\in \dot{H}^1_x$, by stationarity of $u$ they can be evaluated at $(\theta_s^\kappa,u_s)$ for almost every $(\omega,s)$. H\"older's inequality, \autoref{lem:velocity.control}, and \eqref{eq:fixed.viscous.tail} then give, for $1\leq q<2$,
\begin{align*}
 \|\mathscr D_n^{L,N,R}(\theta^\kappa_\cdot,u_\cdot)
       -\mathscr D_n^{L,N}(\theta^\kappa_\cdot,u_\cdot)
                                  \|_{L^q_{\omega,t}}\lesssim_{n,N,q,T,L}
 2^{-cR}
 \|\theta^\kappa\|_{L^\infty_{\omega,t}H}
 \|\theta^\kappa\|_{L^2_{\omega,t}\dot{H}^1_x}
 \rightarrow0.
\end{align*}
The same argument using \eqref{eq:viscous.form} shows that $\mathscr D_n^{L,N}(\theta^\kappa_\cdot,u_\cdot) \in L^q_{\omega,t}$.
Consequently, the time integrals of the additional drifts converge in $L^q_\omega C_t$. The rest of the argument proceeds as in the inviscid case and yields \eqref{eq:ito.formula_viscous}, together with the claimed continuity and integrability properties.
\end{proof}

\subsection{It\=o Formulae}\label{subsec:ito_f}
We now sum the localized It\=o Formulae obtained in \autoref{prop:ito_scale_N}. We specialize here to the concrete setting of \autoref{thm:well-posedness} and \autoref{prop:covariance.coercivity}.
To this end, fix $\beta$ as in \autoref{thm:well-posedness} and set
\begin{align}\label{eq:concrete_ito}
    \delta:= 1-\alpha-\beta, \quad
    \mathfrak{m}(k) := | k|^{-2\delta}, \quad
 \mathcal E(\theta):=\|\theta\|_{\dot{H}^{-\delta}_x}^2.
\end{align}
By \autoref{prop:covariance.coercivity}, this energy satisfies \autoref{ass:Q.E.V} with $V:=\dot{H}^\beta_x$.
Moreover, its symbols satisfy the assumptions of \autoref{app:transport.commutators}, as explained in \autoref{rem:assumptions_symbol}.
We use the dyadic localizations introduced above, with the partition of unity $\{\rho_N\}_{N \in \NN}$ from \autoref{lem:covariance-dyadic}, as well as the Littlewood-Paley blocks $\{\Delta_j\}_{j\geq 0}$ used in \autoref{prop:regularity.u}.

To obtain summability over $N$, we choose the lower bound on the corrected velocity frequencies as
\begin{equation}\label{eq:definition.L.cutoff}
 L=L(N):=L_0 2^{\eta N},
\end{equation}
where $L_0\geq1$ and $\eta\in(0,1)$ will be specified below. Throughout this subsection, the dependence $L=L(N)$ is implicitly assumed in the notation for the correctors and remainders.

To complete the plan above, corresponding to \autoref{prop:summed_ito_formula}, we need to improve our understanding of the different terms provided by \autoref{prop:ito_scale_N} and it will be done in \autoref{lem:viscous.correctors} and \autoref{cl:remainder-completion} below.
Here we try to explain more informally the choice of the parameters and the estimates needed to sum the localized identities of \autoref{prop:ito_scale_N}. As discussed in \autoref{ssec:abstract.setting} there are two requirements that we have to satisfy: the correctors must be small compared to $\mathcal E(\theta)$, so that the corrected energy remains comparable to the original one, while the remainder must be controlled by a small multiple of $\|\theta\|_V^2$, together with a term proportional to $\mathcal E(\theta)$.
The main difficulty comes from the fact that these requirements go in opposite directions. In particular, increasing $L$ helps to make the correctors small but it increases the remainder since the low-frequency part of the velocity is uncorrected. We explain below why the choice \eqref{eq:definition.L.cutoff} allows both requirements to be satisfied, referring to \autoref{sssec:corr} and \autoref{sssec:rem} for the precise estimates.

Let us first explain why the correctors become small compared to $\mathcal E(\theta)$. For the first corrector, \eqref{eq:definition.corrector.n} reads
\begin{align*}
 \varphi_1^{L,N}=-\sum_{i\in\mathcal I}\frac{\chi_L(i)u^i}{\lambda_i}\partial_\sigma^i\mathcal E_N(\theta)
 &=\sum_{i\in\mathcal I}\frac{\chi_L(i)u^i}{\lambda_i}
 \langle\theta,[\mathcal T_i,\mathfrak M_N]\theta\rangle= \left\langle\theta,[T_{\Lambda^{-1}v_L(u)},\mathfrak M_N]\theta\right\rangle,
\end{align*}
where
\begin{align*}
    v_L(u):=\sum_{i\in\mathcal I}\chi_L(i)u^i\sigma_i=\sum_{\ell\geq 0}\Delta_{\ell }v_L(u).
\end{align*}
The important thing in the formula above is that the velocity field in the commutator is weighted by the inverse decorrelation rates. The question is whether the fast growth of the decorrelation rates compensates for the spatial derivative introduced by transport operators.

To see this gain, we decompose $\Lambda^{-1}v_L(u)$ into Littlewood-Paley blocks. At frequencies of order $2^\ell$, \eqref{eq:assumption.lambda} gives $\lambda_i^{-1}\lesssim2^{-r_*\ell}$. Moreover, integrating the damped velocity bound \eqref{eq:viscous.damped.block} and using
$\Lambda^{-1}v_L(u)=\int_0^\infty e^{-t\Lambda}v_L(u)\dd t$ gives
\begin{align}\label{eq:formal_gain}
    \|\Delta_\ell\Lambda^{-1}v_L(u)\|_{L^\infty_x}\lesssim 2^{-(\gamma+r_*-)\ell}U(u).
\end{align}
The commutator estimate \eqref{eq:det.commutator.endpoint}, with $n=1$ and $0<\delta<1/2$, then yields
\begin{align*}
 \left|\langle\theta,[T_{\Delta_\ell\Lambda^{-1}v_L(u)},\mathfrak M_N]\theta\rangle\right|
 &\lesssim 2^\ell\|\Delta_\ell\Lambda^{-1}v_L(u)\|_{L^\infty_x}\mathcal E(\theta)
 \lesssim  2^{-(\gamma+r_*-1-)\ell}U(u)\mathcal E(\theta).
\end{align*}
In particular, the bound above shows that the fast decorrelation rates have supplied enough decay to compensate for both the size of the velocity block, localized at scale $2^\ell$, and the derivative in the commutator. Indeed, the exponent $\gamma+r_*-1-$ is positive, therefore these bounds are summable over $\ell$. Finally, the factor $\chi_L$ makes these blocks vanish unless $2^\ell\gtrsim L$. Consequently,
\begin{align*}
    |\varphi_1^{L,N}(\theta,u)|\lesssim
 U(u)\mathcal E(\theta)\sum_{2^\ell\gtrsim L}2^{-(\gamma+r_*-1-)\ell}
 \lesssim L^{-(\gamma+r_*-1-)}U(u)\mathcal E(\theta).
\end{align*}
For higher-order correctors, the same mechanism is obtained by the denominators $\lambda^\Pi_{i_1,\ldots,i_n}$ appearing in \eqref{eq:definition.corrector.n} since every factor contains $\lambda_{i_1}$.
Choosing the first mode at high frequency therefore provides a large decorrelation rate in every denominator, even if some modes have low frequencies. The precise estimates, proved in \autoref{lem:viscous.correctors} below, yield, for some $\xi\in (0,\gamma+r_*-1)$,
\begin{align*}
    |\varphi_n^{L,N}(\theta,u)| \lesssim L^{-\xi}U(u)^n\mathcal E(\theta). \end{align*}
Finally, we need smallness after summing over the scalar scales $N$. This motivates the dependence of $L$ on $N$. In particular, the choice $L=L_02^{\eta N}$ in \eqref{eq:definition.L.cutoff} gives
\begin{align*}
    |\varphi_n^{L,N}(\theta,u)|\lesssim_n L_0^{-\xi}2^{-\eta\xi N}U(u)^n\mathcal E(\theta).
\end{align*}
From the formula above we see that the factor $2^{-\eta\xi N}$ makes this sum convergent,
while $L_0^{-\xi}$ makes it small compared to $\mathcal E(\theta)$, once $U$ is bounded. 

Since taking $L$ large makes the control on the remainder more difficult, it has to be treated using a different source of smallness: the difference between the energy norm and the regularized norm. Since $\mathfrak m_N(k)=\rho_N(k)| k|^{-2\delta}$, for $k\in \ZZ^d_0$ and $s\leq1-\alpha$ we have
\begin{align}\label{eq_comparison_localized_norms}
    \|\mathfrak M_N^{1/2}\theta\|_{\dot{H}^{s}_x}^2\sim 2^{2s N}\mathcal E_N(\theta), \quad
 \sum_{N\geq0} \|\mathfrak M_N^{1/2}\theta\|_{\dot{H}^{s}_x}^2 =\|\theta\|_{\dot{H}^{s-\delta}_x}^2.
\end{align}
These identities explain where the gain to treat the remainder has to come from: the remainder need not be small relative to the energy $\mathcal{E}$ and it can contain a growing factor in $N$, provided it grows strictly more slowly than $2^{2(1-\alpha)N}$.

More specifically, the terms appearing in \eqref{eq:defnition.remainder.limit} have to be treated differently depending on the fact that they are low-frequency remainders due to $\chi_L$, i.e. the first two terms, or if they are terms generated by transport operators acting on the correctors.

The low-frequency terms involve velocity fields with Fourier modes below $2L$; they are smooth, but their derivative bounds grow with $L$. In view of this fact, the commutator estimates of \autoref{lem:det.commutator} allow us to control them with factors of order $L^{1-\gamma}U(u)$ and $L^{2(1-\alpha)}$, respectively. Therefore, the choice \eqref{eq:definition.L.cutoff} is compatible with a growth slower than $2^{2(1-\alpha)N}$ in \eqref{eq_comparison_localized_norms}, corresponding to $\|\mathfrak M_N^{1/2}\theta\|_{\dot{H}^{1-\alpha}_x}^2$, if 
\begin{align}\label{eq:cond_1_eta}
    \eta(1-\gamma)<2(1-\alpha),\quad \eta<1,
\end{align}
which explains the upper bounds on $\eta$ in \eqref{eq:remainder.parameters}. 

The higher-order terms present different difficulties. The final term $\mathcal P_{m+1}(\mathcal T\varphi_m^{L,N})$ contains one transport operator for which no further inverse Ornstein-Uhlenbeck generator has been introduced and we cannot simply use the fast growth of the decorrelation rates as for the estimates of the correctors. Here we exploit the fact that the decay exponent in \eqref{eq:formal_gain} is strictly larger than one. This allows us to accumulate a gain (in decay) by increasing the number of correctors. In particular, after $m$ correctors, we obtain a gain of order $L^{-(\max\{\gamma,0\}+m\rho_\gamma)}$, where $\rho_\gamma:=r_*-1+\min\{\gamma,0\}>0$, while the final transport operator has a cost of order $2^{N(1-\min\{\gamma,0\})}$ by \eqref{eq:det.damped.additional.transport}. Combining these bounds with the choice \eqref{eq:definition.L.cutoff} gives
\begin{align*}
    \left|\mathcal P_{m+1}(\mathcal T\varphi_m^{L,N})(\theta,u)\right|
 \lesssim U(u)^{m+1}2^{N\left(1-\min\{\gamma,0\}-\eta(\max\{\gamma,0\}+m\rho_\gamma)-2(\delta+s)\right)}\|\theta\|_{\dot{H}^s_x}^2,
\end{align*}
for some $s\in (-\delta,\beta)$. Since $\delta+\beta=1-\alpha$, the previous estimate is summable over $N$ if
\begin{align*}
    \eta(\max\{\gamma,0\}+m\rho_\gamma) >2\alpha-1-\min\{\gamma,0\},
\end{align*}
which is exactly \eqref{eq:remainder.order} below. Therefore, since $\rho_\gamma$ is positive, for every fixed $\eta>0$, it is possible to satisfy the condition above by choosing $m$ sufficiently large.

However, increasing $m$ does not improve the control of the terms $\mathcal P_{n-1}(\mathcal T\varphi_n^{L,N})$ and we need a different observation. 
Due to the projection onto the $(n-1)$-th chaos, the additional transport operator has to produce a Gaussian contraction, hence its mode has to coincide with one of the modes already present in the corrector. Thus, although there are $n+1$ transport operators, we have to sum over $n$ independent mode indices only. Additionally, since the outermost transport corresponds to a repeated index, we can use the sharper repeated-mode commutator estimate in \autoref{cor:det.repeated.mode}. Moreover, the contraction replaces the two Gaussian coefficients by their covariance $v_i=\lambda_iq_i/2$. It is important to note that the rate $\lambda_i$ already appears in the partial sums defining $\lambda^\Pi_{i_1,\ldots,i_n}$, since this mode was present in $\varphi_n^{L,N}$ before the additional transport. Thus, one of the existing denominators in $\varphi_n^{L,N}$ can compensate for the factor $\lambda_i$ introduced by the covariance. In this way, the second occurrence of the mode can be treated without introducing a further inverse Ornstein-Uhlenbeck generator. The asymptotic behaviour of the $q_i$ given by \eqref{eq:coefficients.q.Kraichnan}, together with the aforementioned repeated-mode commutator estimate, then gives
\begin{align*}
 &\left|\mathcal P_{n-1}(\mathcal T\varphi_n^{L,N})(\theta,u)\right|\\
 &\quad\lesssim (1+N)U(u)^{n-1}2^{-2N(\delta+s)}\left(1+2^{N(1-\gamma-2\rho_\gamma)}+L^{-(2\max\{\gamma,0\}+\rho_\gamma)}2^{N(1-\gamma-\rho_\gamma)}\right)\|\theta\|_{\dot{H}^s_x}^2,
\end{align*}
where the factor $2^{-2N(\delta+s)}$ reflects the comparison of localized norms in \eqref{eq_comparison_localized_norms}. Then, the choice \eqref{eq:definition.L.cutoff} allows us to sum this estimate over $N$, for $s<\beta$ sufficiently close to $\beta$, if
\begin{align*}
     1-\gamma-2\rho_\gamma<2(1-\alpha),\qquad
     1-\gamma-\rho_\gamma-\eta(2\max\{\gamma,0\}+\rho_\gamma)<2(1-\alpha).
\end{align*}
The first condition is independent of $\eta$ and it will be \eqref{eq:remainder.gamma} below. The second instead improves if $\eta$ is sufficiently large and, together with \eqref{eq:cond_1_eta} obtained from the analysis of the low-frequency terms, gives the final condition
\begin{align*}
    \max\left\{0,\frac{2\alpha-1-\gamma-\rho_\gamma}{2\max\{\gamma,0\}+\rho_\gamma}\right\}
 <\eta<\min\left\{1,\frac{2(1-\alpha)}{1-\gamma}\right\},
\end{align*}
which is exactly \eqref{eq:remainder.parameters} below.
Thus the contraction terms require a larger cutoff on the frequencies, whereas the uncorrected low-frequency terms require a smaller one. However all these conditions can be satisfied under \autoref{ass:concrete} as discussed in \autoref{rem:remainder.parameters}. This analysis, corresponding to \autoref{cl:remainder-completion}, leads for $s\in(-\delta,\beta)$, by interpolation, to  
\begin{align*}
    \sum_{N\geq0}|\mathcal R_m^{L,N}(\theta,u)|\lesssim L_0^bU(u)^{m+1}\|\theta\|_{\dot{H}^s_x}^2\leq \varepsilon\|\theta\|_V^2
 +C_\varepsilon L_0^\nu U(u)^{p_0}\mathcal E(\theta)
\end{align*}
for some $b,\nu,p_0>0$ and every $\varepsilon>0$. 
Thus, increasing $L_0$ changes the coefficient multiplying the energy, while the coefficient of the more regular norm can still be made arbitrarily small and lead to a bound that can be handled by Gr\"onwall to obtain useful regularization estimates.

\subsubsection{Estimates on the correctors} \label{sssec:corr}
We first establish summable estimates over the dyadic scales $N$ for the correctors $\varphi_n^{L,N}$ and the additional terms generated by diffusivity.
These bounds allow us to use the corrected energy as a proxy for the actual energy $\mathcal E$ and to sum the localized It\=o identities of \autoref{prop:ito_scale_N}. 

\begin{lemma}
\label{lem:viscous.correctors}
Under the same assumptions of \autoref{thm:well-posedness}, let $\delta, \mathfrak{m}$ and $L$ given by \eqref{eq:concrete_ito} and \eqref{eq:definition.L.cutoff}, $m\geq 2$,  $\gamma\in(1-r_*,\alpha-r^*/2)$ and  $U$ be given by \eqref{eq:definition.function.U}.
Then there exist $c,c_1>0$, independent of $L_0$, such that $\mu$-a.s. it holds for every
$N\geq0$, $n\in\{1,\ldots,m\}$ and $\theta\in \dot{H}^{-\delta}_x $,
\begin{equation}\label{eq:endpoint.form}
 |\varphi_n^{L,N}(\theta,u)| \lesssim L_0^{-c}2^{-c_1N}U(u)^n\mathcal E(\theta).
\end{equation}
Moreover, on the same set of full $\mu$-measure, for every $N\geq0$, $n\in\{1,\ldots,m\}$ and $\theta\in \dot{H}^1_x$ it holds
\begin{equation}\label{eq:summed.viscous.form}
       |\mathscr D_n^{L,N}(\theta,u)|\lesssim L_0^{-c}2^{-c_1N}U(u)^n\|\theta\|_{\dot{H}^1_x}^2.
\end{equation}
\end{lemma}

\begin{proof}
As in the proof of \autoref{lem:convergence.truncated.correctors}, fix
\begin{align*}
 1-r_*<\gamma_0<\gamma,\qquad
 \gamma_1:=\gamma_0+r_*-1>0,\qquad 0<c<\gamma_1
\end{align*}
and recall the self-adjoint operators $\mathfrak A_{\boldsymbol i}$ and $\mathfrak A_n^R(u)$ introduced in the proof of
\autoref{lem:convergence.truncated.correctors}. 
To stress the dependence on $N$, hereafter we write $\mathfrak A_{N,\boldsymbol i}:=\mathfrak A_{\boldsymbol i}$ and $\mathfrak A_{N,n}^R(u):=\mathfrak A_n^R(u)$ for the corresponding operators associated with $\mathfrak{M}_N$. 

We first observe that the assumptions imply $\delta:=1-\alpha-\beta \in (0,1/2)$. Indeed, in \eqref{eq:assumption.lambda.holder.u} this is a consequence of
$1<r_*\leq r^*<2\alpha$, hence $\delta\leq1-\alpha<1/2$.
In \eqref{eq:assumption.lambda.rough.u}, the rate assumption and $r_*\leq r^*$ imply $(r^*-2(1-\alpha))(r^*-6(1-\alpha))<0.$
Thus $r^*>2(1-\alpha)$. Since $\beta>r^*/2-\alpha$ in this regime, we have $\delta<1-r^*/2<\alpha$. Combining this with $\delta\leq1-\alpha$ again gives $\delta<1/2$.
Also recall that, in view of \autoref{rem:assumptions_symbol}, the estimates of \autoref{cor:det.commutator.sobolev} apply.

After these preliminary observations, let us move to the proof of the results. It is divided into a first part, in which we give deterministic estimates on the quadratic forms involved, and a second part, where the Gaussian structure is employed.

\smallskip
\noindent\emph{Step 1. Deterministic estimates on the coefficients $\mathfrak A_{N,\boldsymbol i}$.}
First we prove, for $z_1,\ldots,z_n\in\RR^{\mathcal I}$ satisfying $U(z_j)<\infty$ for every $j \in \{1,\dots,n\}$, the following bounds uniform in $R,L,N$:
\begin{subequations}
    \begin{align}
 \quad \left\|\sum_{i_1,\ldots,i_n\in\mathcal J_R}
 z_1^{i_1}\cdots z_n^{i_n}\mathfrak A_{N,\boldsymbol i}\right\|_{
              \mathcal L(\dot{H}^{-\delta}_x;\dot{H}^\delta_x)} &\lesssim
 L^{-\gamma_1}
                         \prod_{j=1}^nU(z_j),
 \label{eq:block.multilinear.endpoint}\\
 \quad \left\|\sum_{i_1,\ldots,i_n\in\mathcal J_R}
 z_1^{i_1}\cdots z_n^{i_n}\mathfrak A_{N,\boldsymbol i}\right\|_{
              \mathcal L(\dot{H}^1_x)}&\lesssim 2^{-2\delta N}L^{-\gamma_1}\prod_{j=1}^nU(z_j).\label{eq:block.multilinear.diffusivity}
\end{align}
\end{subequations}
We use again the representation \eqref{eq:representation_formula_A_i}, and let $w_j=w_j(\boldsymbol t)$ be the divergence-free velocity field associated with the auxiliary transport operator $T_{w_j}$, localized at frequencies $\sim 2^{\ell_j}$ (adopting also here the convention that $w_1$ retains an additional factor $\chi_L(i)$ in the sum defining it).
In particular, by \eqref{eq:det.cutoff}, only frequencies $2^{\ell_1}\gtrsim L$ contribute to $w_1$, and \eqref{eq:viscous.damped.block} holds for every $w_j$. 

Denote
\begin{align}
A_0(\boldsymbol t):=\mathfrak M_N,
\quad
A_h(\boldsymbol t):=[T_{w_h(\boldsymbol t)},A_{h-1}(\boldsymbol t)],
\quad
\forall h \in \{1,\dots, n\}.
\end{align}
Since $2\delta-1<0$, $r_*>1$ and $\max_{1\leq j\leq h}2^{\ell_j}\geq2^{\ell_h}$, \eqref{eq:det.commutator.endpoint} and \eqref{eq:det.time.integration}, with $r=r_*$ and $c=c_\Lambda$, give 
\begin{align*}
 \int_{(0,\infty)^n}
 \|A_n(\boldsymbol t)\|_{\mathcal L(\dot{H}^{-\delta}_x;\dot{H}^\delta_x)}
  \dd\boldsymbol t&\lesssim
 \left(1+2^{-N}\max_{1\leq j\leq n}2^{\ell_j}\right)^{2\delta-1}
 \prod_{j=1}^n\left(2^{-\ell_j\gamma_0}U(z_j)\right)
 \prod_{h=1}^n\left(\max_{1\leq j\leq h}2^{\ell_j}\right)^{1-r_*}\\
 &\quad\leq\prod_{j=1}^n2^{-\gamma_1\ell_j}U(z_j),
\end{align*}
while \eqref{eq:det.commutator.H1} leads to
\begin{align*}
 &\int_{(0,\infty)^n}\|A_n(\boldsymbol t)\|_{\mathcal L(\dot{H}^1_x)} \dd\boldsymbol t \lesssim 2^{-2\delta N}\prod_{j=1}^n2^{-\gamma_1\ell_j}U(z_j).
\end{align*}
Combining the inequalities above with the elementary bound 
\begin{align*}
 \sum_{\substack{\ell_1,\ldots,\ell_n\geq0\\
                  2^{\ell_1}\gtrsim L}}
 \prod_{j=1}^n2^{-\gamma_1\ell_j}
 \lesssim L^{-\gamma_1},   
\end{align*}
we obtain \eqref{eq:block.multilinear.endpoint} and \eqref{eq:block.multilinear.diffusivity}.

\smallskip
\noindent\emph{Step 2. Estimates for $\mathfrak A_{N,n}^R$.}
Following verbatim Step 3 of the proof of \autoref{lem:convergence.truncated.correctors} and using \eqref{eq:block.multilinear.endpoint} and \eqref{eq:block.multilinear.diffusivity}, we obtain
\begin{align*}
 \|\mathfrak A_{N,n}^R(u)\|_{\mathcal L(\dot{H}^{-\delta}_x;\dot{H}^\delta_x)}
 &\lesssim L^{-\gamma_1}U(u)^n,\\
 \|\mathfrak A_{N,n}^R(u)\|_{\mathcal L(\dot{H}^1_x)}
 &\lesssim 2^{-2\delta N} L^{-\gamma_1}U(u)^n,
\end{align*}
where the constants are uniform in $R,L,N$ and $n\in \{1,\dots, m\}$. 
Using duality, the definition of $\mathfrak A_{N,n}^R$ and recalling the equality
$\mathscr D_n^{L,N,R}(\theta,u)
=2\langle\Delta\theta,\mathfrak A_{N,n}^R(u)\theta\rangle$, the inequalities above imply
\begin{subequations}
    \begin{align}\label{eq:improved_varphi}
 |\varphi_n^{L,N,R}(\theta,u)|
 &\lesssim L^{-\gamma_1}U(u)^n\|\theta\|_{\dot{H}^{-\delta}_x}^2,\\
 |\mathscr D_n^{L,N,R}(\theta,u)|
 &\lesssim 2^{-2\delta N} L^{-\gamma_1}U(u)^n\|\theta\|_{\dot{H}^1_x}^2.\label{eq:improved_D}
\end{align}
\end{subequations}

\smallskip
\noindent\emph{Step 3. End of the proof.}
At each fixed $N,\ n$, the convergences in \autoref{lem:convergence.truncated.correctors} and \autoref{lem:viscous_corrector} allow us to take the limit as $R \to \infty$ in both \eqref{eq:improved_varphi} and \eqref{eq:improved_D}. 
Indeed, by the norm convergences in \autoref{lem:convergence.truncated.correctors} and \autoref{lem:viscous_corrector}, a diagonal extraction gives a common subsequence converging $\mu$-a.s. in the respective quadratic-form spaces, simultaneously for $n\in \{1,\dots,m\}$ and $N\geq0$.
The bounds \eqref{eq:improved_varphi} and \eqref{eq:improved_D} therefore pass to the limits $\mu$-a.e, simultaneously for all $\theta\in H$ in the first estimate and all $\theta\in \dot{H}^1_x$ in the second. The first estimate therefore extends $\varphi_n^{L,N}$ continuously to $\dot{H}^{-\delta}_x$. Since $L=L(N)=L_02^{\eta N}\geq1$ and $c<\gamma_1$, 
\begin{align*}
    L^{-\gamma_1}\leq L_0^{-c}2^{-\eta\gamma_1 N},\qquad 2^{-2\delta N}L^{-\gamma_1}
 \lesssim L_0^{-c}2^{-\eta\gamma_1 N}.
\end{align*}
Thus \eqref{eq:improved_varphi} and \eqref{eq:improved_D} prove \eqref{eq:endpoint.form} and \eqref{eq:summed.viscous.form}, with $c_1=\eta\gamma_1>0$.
\end{proof}

We next evaluate previous \autoref{lem:viscous.correctors} along the processes $t \mapsto (\theta_t,u_t)$ and  $t \mapsto (\theta_t^\kappa,u_t)$, where $\theta$ is a solution of \eqref{eq:TE} in $\mathcal X_V$ and $\theta^\kappa$ is the solution of \eqref{eq:ADE} given by \autoref{lem:AD}.

\begin{cor}
\label{cl:quadratic-summed-versions}
Under the assumptions and parameter choices of \autoref{lem:viscous.correctors}, let $\theta$ be a solution of \eqref{eq:TE} in $\mathcal X_V$.
There exist $c,c_1>0$, independent of $L_0$, such that, $\PP$-a.s. it holds for every $t\in[0,T]$ 
\begin{equation}\label{eq:absolute.corrector.sum}
 \sum_{N\geq0}\left|\sum_{n=1}^m\varphi_n^{L,N}(\theta_t,u_t)\right|
 \lesssim L_0^{-c}U_t^m\mathcal E(\theta_t).
\end{equation}
Moreover, the series $\sum_{N\geq0}\sum_{n=1}^m \varphi_n^{L,N}(\theta_\cdot,u_\cdot)$ converges uniformly, $\PP$-a.s. and in $L^1_\omega C_t$.
For any $\kappa \in (0,1)$, the same results hold true if we replace $\theta$ with the solution $\theta^\kappa$ of \eqref{eq:ADE}, given by \autoref{lem:AD}. 
\end{cor}

\begin{proof}
First of all, notice that for each $N$ the process $\mathcal E_N(\theta_\cdot)$ is continuous since $\theta$ has weakly continuous $H$-valued paths.
By \autoref{prop:ito_scale_N}, the sum $\sum_{n=1}^m\varphi_n^{L,N}(\theta_\cdot,u_\cdot)$ is continuous, since it is the difference between the continuous corrected energy and $\mathcal E_N(\theta_\cdot)$.
Also, the compact embedding $H\hookrightarrow \dot{H}^{-\delta}_x$ and the bounded $H$ norm of $\theta$ imply continuity of $\mathcal E(\theta_\cdot)$.

For each fixed $t$, by stationarity of $u$ and \eqref{eq:endpoint.form}, there exists $c_1>0$, independent of $L_0$, such that, $\PP$-a.s. it holds for every $N\geq0$,
\begin{equation}\label{eq:corrector-tail}
 \left|\sum_{n=1}^m\varphi_n^{L,N}(\theta_t,u_t)\right|
 \lesssim L_0^{-c}2^{-c_1N}U_t^m\mathcal E(\theta_t).
\end{equation}
Intersecting these $\mathbb{P}$-a.s. events over a countable dense set of times, and using time continuity of $\sum_{n=1}^m\varphi_n^{L,N}(\theta_\cdot,u_\cdot)$, $U_\cdot$, and $\mathcal E(\theta_\cdot)$, gives one event of full probability on which \eqref{eq:corrector-tail} holds, simultaneously, for every $t\in[0,T]$ and $N\geq0$; summing over $N$ gives \eqref{eq:absolute.corrector.sum}. 

Moreover, on the same event:
\begin{align*}
 &\sup_{t\in[0,T]}\sum_{N>N_0}
 \left|\sum_{n=1}^m\varphi_n^{L,N}(\theta_t,u_t)\right|\lesssim L_0^{-c}2^{-c_1N_0}
 \|\theta\|_{L^\infty_{\omega,t}H}^2 \sup_{t\in [0,T]}U_t^m.
\end{align*}
The last supremum has finite expectation by \autoref{lem:velocity.control}, in particular it is $\PP$-a.s. finite. 
Therefore, the series converges uniformly, almost surely and in $L^1_\omega C_t$. Finally, it is easy to observe that the same proof applies verbatim to $\theta^\kappa$; we omit the details.
\end{proof}

\subsubsection{Estimate on the remainder} \label{sssec:rem}
So far, the corrector order $m\geq2$ has been arbitrary. 
To control the remainder, we now need to choose $m$ sufficiently large. Indeed, increasing the number of correctors improves the decay of the term in the highest Gaussian chaos.
The following lemma specifies the required order $m$ and establishes the resulting absorption estimate.
The compatibility of its parameter conditions under \autoref{ass:concrete} is verified in
\autoref{rem:remainder.parameters}.

\begin{lemma}
\label{cl:remainder-completion}
Under the same assumptions of \autoref{thm:well-posedness}, let $\delta, \mathfrak{m}$ be given by \eqref{eq:concrete_ito} and $L=L(N)=L_02^{\eta N}$ for some $L_0\geq 1$. Fix $\gamma\in ( \max\{-\beta,1-r_*\},\alpha-r^*/2),\ \eta\in (0,1) $ and an integer $m\geq 2 $ such that, denoting by $\gamma_-:=\min\{\gamma,0\},\ \gamma_+:=\max\{\gamma,0\}$ and $\rho_\gamma:=r_*-1+\gamma_-$, it holds
\begin{subequations}
    \begin{align}
 \label{eq:remainder.gamma}1-\gamma-2\rho_\gamma&<2(1-\alpha),\\
\max\left\{0,\frac{2\alpha-1-\gamma-\rho_\gamma}{2\gamma_++\rho_\gamma}\right\}
 <\eta&<\min\left\{1,\frac{2(1-\alpha)}{1-\gamma}\right\}, \label{eq:remainder.parameters}\\
\label{eq:remainder.order}
\eta(\gamma_++m\rho_\gamma)&>2\alpha-1-\gamma_-.
\end{align}
\end{subequations}
Then, for every $\varepsilon>0$, there exist $\nu, p_0, C_\varepsilon\in (0,\infty)$, independent of $L_0$ and $T$, such that for $\mathbb P\otimes\mathrm dt$-almost every $(\omega,t)\in\Omega\times[0,T]$ and every $\theta\in V$ it holds
\begin{equation}
\label{eq:remainder.absorption}
    \sum_{N\geq0}
    |\mathcal R_m^{L,N}(\theta,u_t)|
    \leq
    \varepsilon\|\theta\|_V^2+C_\varepsilon L_0^\nu U_t^{p_0}\mathcal E(\theta),
\end{equation}
where $U_t$ is defined in \eqref{eq:definition.process.Ut}.
Consequently, for every $\theta\in\mathcal X_V$,
\begin{align*}
    \sum_{N\geq0}\|\mathcal R_m^{L,N} (\theta_\cdot,u_\cdot)\|_{L^1_{\omega,t}}<\infty.
\end{align*}
\end{lemma}

\begin{proof}
First observe that the restrictions on $\gamma$ imply $\rho_\gamma>0$.
We also introduce a nonzero $\gamma_0<\gamma$, sufficiently close to $\gamma$ such that all the strict inequalities \eqref{eq:remainder.gamma}, \eqref{eq:remainder.parameters}, \eqref{eq:remainder.order} remain valid for all the quantities depending on $\gamma$, like $\gamma_\pm$, $\rho_\gamma$, and $\gamma$ itself, evaluated at $\gamma=\gamma_0$. 

In particular, setting $\rho_0:=r_*-1+\min\{\gamma_0,0\}$, we require $\rho_0>0$. We also define the sequence of numbers $\{c_n\}_{n\in \NN}$ by 
\begin{align*}
    c_0:=0,\qquad
 c_n:=\max\{\gamma_0,0\}+n\rho_0\quad \text{for each }n\geq 1.
\end{align*}
As discussed at the beginning of \autoref{subsec:ito_f}, the exponents $c_n$ quantify the decay $L^{-c_n}$ associated with the $n$-th corrector. Since $c_{n+1}-c_n=\rho_0>0$ for every $n\geq1$, each additional corrector yields a further factor $L^{-\rho_0}$. This increasing decay will allow us to compensate for the final transport operator in the highest chaos term of the remainder and it is the reason behind the condition \eqref{eq:remainder.order}.

In the next steps we will prove a bound of the form
\begin{align*}
\sum_{N\geq0}
    |\mathcal R_m^{L,N}(\theta,u)|\lesssim L_0^bU(u)^{m+1}\|\theta\|_{\dot{H}^s_x}^2,    
\end{align*}
for some $b>0$ and $s<\beta<1$, and then interpolate. 
In particular, $s$ will be chosen sufficiently close to $\beta$, such that $s>-\delta$ and the following holds
\begin{align}
 \max\{&\eta(1-\gamma_0),\ 2\eta(1-\alpha),\ 0,\ 1-\gamma_0-2\rho_0,\notag\\
 &1-\gamma_0-\rho_0-\eta(c_1+\max\{\gamma_0,0\}),\
 1-\min\{\gamma_0,0\}-\eta c_m\}<2(\delta+s).
 \label{eq:remainder.strict.orders}
\end{align}
Moreover, if $\gamma_0<0$, we also require $s>-\gamma_0$, while if $\gamma_0>0$, we require $s>-\frac{\gamma_0}{2}$. We observe that, in the latter case, it holds $\rho_0>\gamma_0$.

We finally recall that \eqref{eq:defnition.remainder.limit} provides an explicit expression for $\mathcal R_m^{L,N}$.
We separately give estimates on the first line of the right-hand side of \eqref{eq:defnition.remainder.limit}, corresponding to low-frequency terms, and the second line, corresponding to the high-frequency ones.

\smallskip
\noindent\emph{Step 1. Decomposition and the low-frequency terms.}
To realize our strategy, we exploit the prelimit expression for $\mathcal R_m^{L,N,R}$ given by \eqref{eq:defnition.remainder}. We introduce the notation
\begin{align*}
    v_{R,L}:=\sum_{i\in\mathcal J_R}  (1-\chi_L(i))u^i\sigma_i
\end{align*}
for the low-frequency part of the velocity truncated at $R$. We observe that \autoref{eq:det.cutoff}, the triangle inequality, the definition of $U$ and Bernstein's inequality give, for each $L\geq1$,
\begin{align*}
    \left\|\nabla v_{R,L} \right\|_{L^\infty_x} \lesssim L^{1-\gamma_0}U(u).
\end{align*}
We now express the two terms in the first line of the right-hand side of \eqref{eq:defnition.remainder} as quadratic forms of commutators. Since $\mathcal E_N(\theta)=\langle \theta,\mathfrak M_N\theta\rangle$,
incompressibility gives
\begin{align*}
 &\sum_{i\in\mathcal J_R}(1-\chi_L(i))u^i\partial_\sigma^i\mathcal E_N(\theta)
 =-\langle \theta,[T_{v_{R,L}},\mathfrak M_N]\theta\rangle,\\
 &\sum_{i\in\mathcal J_R}(1-\chi_L(i))q_i
                         \partial_\sigma^{i,i}\mathcal E_N(\theta)=
 \left\langle \theta,
 \left(\sum_{i\in\mathcal J_R}(1-\chi_L(i))q_i
 [\mathcal{T}_i,[\mathcal{T}_i,\mathfrak M_N]]\right)\theta\right\rangle.
\end{align*}
The commutators in the duality above can be treated by \autoref{lem:det.commutator}, obtaining 
\begin{align*}
 \|[T_{v_{R,L}},\mathfrak M_N]\|_{\mathcal L(H)}&
 \lesssim 2^{-2\delta N}L^{1-\gamma_0}U(u),\\
    \|[\mathcal{T}_i,[\mathcal{T}_i,\mathfrak M_N]]\|_{\mathcal L(H)}
&  \lesssim 2^{-2\delta N}|i|^2.
\end{align*}
Consequently,
\begin{align*}
 &\left\|\sum_{i\in\mathcal J_R}(1-\chi_L(i))q_i
 [\mathcal{T}_i,[\mathcal{T}_i,\mathfrak M_N]]\right\|_{\mathcal L(H)}\lesssim
 2^{-2\delta N}\sum_{|i|\leq2L}q_i|i|^2
 \lesssim 2^{-2\delta N}L^{2(1-\alpha)}.
\end{align*}
We now use these operator estimates to bound the corresponding terms in \eqref{eq:defnition.remainder}. 
Fix $C_m\geq1$ so that, uniformly in $N$, \eqref{eq:det.annulus.condition} holds for commutators with either one or two transport fields supported on the Fourier modes $\{|k|\leq2^{N+1}/C_m\}$. 
We distinguish two cases. 

Suppose first that $L=L(N)\leq2^N/C_m$.
In this case, $v_{R,L}$ and every $\sigma_i$ with $1-\chi_L(i)\neq 0$ have Fourier support below $2L$.
Applying \autoref{lem:det.commutator} with $n=1$ to the first operator and $n=2$ to each double commutator in the second, we obtain
\begin{align*}
   [T_{v_{R,L}},\mathfrak M_N]=\Pi_{c_{\mathrm{in}}2^N,c_{\mathrm{out}}2^N}[T_{v_{R,L}},\mathfrak M_N]\Pi_{c_{\mathrm{in}}2^N,c_{\mathrm{out}}2^N}, 
\end{align*}
for some constants $c_{\mathrm{in}},c_{\mathrm{out}}$ satisfying $0<c_{\mathrm{in}}<1<c_{\mathrm{out}}$ and independent of $N,L,R$,
and analogously for $(1-\chi_L(i))q_i
 [\mathcal{T}_i,[\mathcal{T}_i,\mathfrak M_N]]$. 

 Thus, the previous operator bound and \eqref{eq:det.sobolev.annulus} imply
 \begin{align*}
    \left| \sum_{i\in\mathcal J_R}(1-\chi_L(i))u^i
                         \partial_\sigma^i\mathcal E_N(\theta)\right|&\lesssim
 U(u)L^{1-\gamma_0}2^{-2N(\delta+s)}\|\theta\|_{\dot{H}^s_x}^2
 \\
 &=L_0^{1-\gamma_0}U(u)2^{-N(2(\delta+s)-\eta(1-\gamma_0))}\|\theta\|_{\dot{H}^s_x}^2,
 \end{align*}
 and similarly
 \begin{align*}
 \left|\sum_{i\in\mathcal J_R}(1-\chi_L(i))q_i
       \partial_\sigma^{i,i}\mathcal E_N(\theta)\right|\lesssim
 L_0^{2(1-\alpha)}2^{-N(2(\delta+s)-2\eta(1-\alpha))} \|\theta\|_{\dot{H}^s_x}^2.
 \end{align*}
Both sequences decay geometrically in $N$ by \eqref{eq:remainder.strict.orders}, so the bounds are summable in $N$.

If instead $L=L(N)>2^N/C_m$ is true, then $2^{(1-\eta)N}\lesssim L_0$ and $2^N+L(N)\lesssim L_0^{1/(1-\eta)}.$
In this case the first part of \autoref{lem:det.commutator} applies, and both operators annihilate Fourier modes of $\theta$ with frequency above $C_m(2^N+L(N))$ and have range supported below that frequency.
Thus 
\begin{align*}
    \left|\sum_{i\in\mathcal J_R}(1-\chi_L(i))u^i
                         \partial_\sigma^i\mathcal E_N(\theta)\right|
 &\leq \|[T_{v_{R,L}},\mathfrak M_N]\|_{\mathcal L(H)}\|\Pi_{1,C_m(2^N+L(N))}\theta\|_{H}^2\\ & \lesssim 2^{-2\delta N}U(u)
L_0^{\frac{1-\gamma_0+2\max\{0,-s\}}{1-\eta}}\|\theta\|_{\dot{H}^s_x}^2,
\end{align*}
and similarly
\begin{align*}
     \left|\sum_{i\in\mathcal J_R}(1-\chi_L(i))q_i
\partial_\sigma^{i,i}\mathcal E_N(\theta)\right|
&\lesssim 
2^{-2\delta N}L_0^{\frac{2(1-\alpha)+2\max\{0,-s\}}{1-\eta}}
 \|\theta\|_{\dot{H}^s_x}^2.
\end{align*}
Since in this case we have $N<\frac{\log_2(C_mL_0)}{1-\eta}$, summing over $N$ we obtain the existence of $b_{\mathrm{low}}\in (0,+\infty)$ such that, uniformly in $R$,
\begin{align*}
     \sum_{N\geq 0}\left|\sum_{i\in\mathcal J_R}(1-\chi_L(i))u^i
                         \partial_\sigma^i\mathcal E_N(\theta)\right|+\sum_{N\geq 0 }\left|\sum_{i\in\mathcal J_R}(1-\chi_L(i))q_i
                       \partial_\sigma^{i,i}\mathcal E_N(\theta)\right|\lesssim L_0^{b_{\mathrm{low}}}U(u)\|\theta\|_{\dot{H}^s_x}^2.
\end{align*}

\smallskip
\noindent\emph{Step 2. Estimates on the higher-order terms.}
We separately estimate the last two terms at the right-hand side \eqref{eq:defnition.remainder}.
More precisely, we prove, uniformly in $R,N,L_0$, and $n\in \{2,\dots,m\}$:
\begin{subequations}
    \begin{align}
\left|\mathcal P_{m+1}
(\T^R\varphi_m^{L,N,R})(\theta,u)\right|&\lesssim
 2^{-NC_1} U(u)^{m+1}
 \|\theta\|_{\dot{H}^s_x}^2,
 \label{eq:remainder.terminal}
 \\
 \left|\mathcal P_{n-1}(\T^R\varphi_n^{L,N,R})(\theta,u)\right|
 &\lesssim 
 (1+N) 2^{-NC_2} U(u)^{n-1}
 \|\theta\|_{\dot{H}^s_x}^2,
\label{eq:remainder.contraction.bound}
\end{align}
\end{subequations}
for some constants
\begin{align}
    C_1 &:= 2(\delta+s)-(1-\min\{\gamma_0,0\}-\eta c_m)>0,
    \\
    C_2 &:= 2(\delta+s)-\max \{ 0,1-\gamma_0-2\rho_0,1-\gamma_0-\rho_0-\eta(c_1+\max\{\gamma_0,0\})\}>0.
\end{align}
The fact that $C_1,C_2>0$ follows by the choice of parameters \eqref{eq:remainder.strict.orders}; in particular, these bounds are summable over $N$. We begin with some dyadic estimates used in both arguments.

\smallskip
\emph{Dyadic estimates.}
We first prove that summing the velocity frequencies of a corrector of order $n$ gives the decay $L^{-c_n}$, namely for each $L\geq1$ it holds \begin{equation}\label{eq:remainder.prefix}
 \sum_{\substack{\ell_1,\ldots,\ell_n\geq0\\2^{\ell_1}\gtrsim L}}
 \prod_{j=1}^n2^{-\ell_j\gamma_0}
 \prod_{j=1}^n \left(\max_{1\leq h\leq j}2^{\ell_h}\right)^{1-r_*}
 \lesssim L^{-c_n}.
\end{equation}
We prove \eqref{eq:remainder.prefix} by summing successively over $\ell_n,\ldots,\ell_2$ and using the following inequality valid for every $\xi\geq1$ and integer $k\geq0$
\begin{align*}
 \sum_{\ell\geq0}2^{-\ell\gamma_0}\max\{\xi,2^\ell\}^{1-r_*-k\rho_0}
 \lesssim \xi^{-(k+1)\rho_0}.
\end{align*}
Indeed, for $2^\ell\leq \xi$, the sum of $2^{-\ell\gamma_0}$ is bounded by a constant if $\gamma_0>0$ and, up to a multiplicative constant, by $\xi^{-\gamma_0}$ if $\gamma_0<0$.
For $2^\ell>\xi$, the geometric series converges because
\begin{align*}
    \gamma_0+r_*-1+k\rho_0  =\max\{\gamma_0,0\}+(k+1)\rho_0>0.
\end{align*}
In both cases we obtain the inequality. Applying this estimate first with $k=0$ to the sum over $\ell_n$, then with $k=1$ to the sum over $\ell_{n-1}$, and continuing in this way, yields \eqref{eq:remainder.prefix}.
Next, we show that for all integers $0\leq k_0\leq k$ and $1\leq n\leq m$, we have 
\begin{align}
 \sum_{
 \substack{
 \ell_1,\ldots,\ell_n\geq0,
 \\
 \ell_1\geq k_0,\\ \max_{1\leq j\leq n}\{\ell_j \}=k}}
 \prod_{j=1}^n2^{-\ell_j\gamma_0}
 \prod_{j=1}^n\left(\max_{1\leq h\leq j}2^{\ell_h}\right)^{1-r_*}&
 \lesssim 
 \sum_{h=1}^n2^{-k_0c_{h-1}}2^{-kc_{n-h+1}}
 \lesssim 
 2^{-k_0c_n}2^{-c_1(k-k_0)}.
 \label{eq:remainder.maximum}
\end{align}

Indeed, if $k=\max_{1\leq j\leq n}\{\ell_j \}$ first occurs for the index $\ell_h$, with $h \in \{1,\dots,n\}$, then  we can apply \eqref{eq:remainder.prefix} to the indices $\ell_1,\dots,\ell_{h-1}$; for the remaining indices $j \in \{h,\dots,n\}$, we observe that $\max_{1\leq h\leq j}2^{\ell_h}=2^k$, and summing over these $\ell_j$'s gives the upper bound
\begin{align*}
    2^{-k\gamma_0}2^{k(n-h+1)(1-r_*)}\left(\sum_{\ell=0}^k2^{-\ell\gamma_0}\right)^{n-h}
 \lesssim 2^{-kc_{n-h+1}}.
\end{align*}
This proves the first inequality in \eqref{eq:remainder.maximum}. 
The second follows from $c_{h-1}+c_{n-h+1}\geq c_n$ and $c_{n-h+1}\geq c_1$. 

Furthermore, for every $n\geq 2$ and $a\in\{1,\ldots,n\}$ we can prove the following:
\begin{align}
 &\sum_{
 \substack{
 \ell_1,\ldots,\ell_n\geq0,
 \\
 \ell_1\geq k_0,\\ \max_{1\leq j\leq n}\{\ell_j \}=k}}
 2^{-\ell_a\gamma_0}\prod_{j=1}^n2^{-\ell_j\gamma_0}
 \prod_{h=1}^n \left(\max_{1\leq j\leq h}2^{\ell_j}\right)^{1-r_*}\lesssim
 2^{-k(\gamma_0+2\rho_0)}+2^{-k_0(c_1+\max\{\gamma_0,0\})}2^{-k(\gamma_0+\rho_0)}.
 \label{eq:remainder.paired.maximum}
\end{align}
To show \eqref{eq:remainder.paired.maximum}, we distinguish two cases.
If $\gamma_0<0$, we simply use $2^{-\ell_a\gamma_0}\leq2^{-k\gamma_0}$, $c_h=h\rho_0$ for $h\geq1$, and the first inequality in \eqref{eq:remainder.maximum}, obtaining
\begin{align*}
 2^{-k\gamma_0}\left(2^{-kc_n}
      +\sum_{h=2}^n2^{-k_0c_{h-1}}2^{-kc_{n-h+1}}\right)
      \lesssim 2^{-k(\gamma_0+2\rho_0)}+2^{-k_0\rho_0}2^{-k(\gamma_0+\rho_0)}.
\end{align*}

Suppose instead that $\gamma_0>0$, and recall that in this case it holds $\rho_0>\gamma_0$. 
Let us distinguish two further subcases: 
The case $n=2$ can be easily treated by considering separately the cases $a=1$ and $a=2$, and splitting the sum into $\ell_1=k\geq\ell_2$ and $\ell_2=k>\ell_1$; The remaining case $n\geq 3$ follows from the first inequality in \eqref{eq:remainder.maximum}, using $2^{-\ell_a\gamma_0}\leq1$. 
Indeed, the $h=1$ term is bounded by $2^{-k(\gamma_0+2\rho_0)}$, whereas for $h\geq2$ it holds
\begin{align*}
 k_0c_{h-1}+kc_{n-h+1}-k_0(2\gamma_0+\rho_0)-k(\gamma_0+\rho_0)
 &=k_0((h-2)\rho_0-\gamma_0)+k(n-h)\rho_0\\
 &\geq k_0((n-2)\rho_0-\gamma_0)\geq0.
\end{align*}
Thus each remaining term is bounded by $2^{-k_0(2\gamma_0+\rho_0)}2^{-k(\gamma_0+\rho_0)}$, completing the proof of \eqref{eq:remainder.paired.maximum}.

\smallskip
\emph{Proof of \eqref{eq:remainder.terminal}.}
We first prove that for $z_0,\ldots,z_m\in\RR^{\mathcal I}$ with $U(z_j)<\infty$, it holds
\begin{align}\label{eq:bound_1_reminder}\qquad
 &\left|
 \sum_{i_0,\ldots,i_m\in\mathcal J_R}
 \frac{\chi_{L}(i_1)}{\lambda^\Pi_{i_1,\ldots,i_m}}
 \prod_{j=0}^m z_j^{i_j}
 \partial_\sigma^{i_0,i_m,\ldots,i_1}\mathcal E_N(\theta)
 \right|\lesssim
 2^{N(1-\min\{\gamma_0,0\}-2\delta-2s-\eta c_m)}\prod_{j=0}^mU(z_j)\|\theta\|_{\dot{H}^s_x}^2.
\end{align}
We recall that $L$ above depends on $N$, and is explicitly given by the formula \eqref{eq:definition.L.cutoff}. 
Once \eqref{eq:bound_1_reminder} is established, the same argument from Step 3 of the proof of \autoref{lem:convergence.truncated.correctors} will then give \eqref{eq:remainder.terminal}. 

Similarly to Step 2 of the proof of \autoref{lem:convergence.truncated.correctors}, define
\begin{align*}
 v_0&:=\sum_{i\in\mathcal J_R}z_0^i\sigma_i,\\
 w_1&:=\Delta_{\ell_1}e^{-(t_1+\cdots+t_m)\Lambda}
       \sum_{i\in\mathcal J_R}\chi_{L(N)}(i)z_1^i\sigma_i,\\
 w_j&:=\Delta_{\ell_j}e^{-(t_j+\cdots+t_m)\Lambda}
       \sum_{i\in\mathcal J_R}z_j^i\sigma_i,
       \qquad \text{for } j\in \{2,\dots,m\}.
\end{align*}
Arguing as there, the expression to estimate is bounded by
\begin{align*}
 \sum_{\substack{\ell_1,\ldots,\ell_m\geq0\\
                  2^{\ell_1}\gtrsim L(N)}}
 \int_{(0,\infty)^m}
 \left|\left\langle\theta,
 [T_{v_0},[T_{w_m},[\cdots,[T_{w_1},\mathfrak M_N]]
                       \cdots]\theta
 \right\rangle\right|\dd\boldsymbol t.
\end{align*}
By \eqref{eq:viscous.damped.block} and \autoref{eq:det.cutoff}, these fields satisfy
\begin{align*}
 \|\Delta_\ell v_0\|_{L^\infty_x}&\lesssim 2^{-\ell\gamma_0}U(z_0),\\
 \|w_j(\boldsymbol t)\|_{L^\infty_x}&\lesssim 2^{-\ell_j\gamma_0}U(z_j)
 e^{-c_\Lambda2^{\ell_jr_*}(t_j+\cdots+t_m)},\qquad  \text{for } j\in \{1,\dots,m\}.
\end{align*}
Therefore, \autoref{lem:det.damped.transport} implies
\begin{align*}
 &\int_{(0,\infty)^m}
 \left|
 \left\langle\theta,\left[T_{v_0},
 [T_{w_m},[\cdots,[T_{w_1},\mathfrak M_N]]\cdots\right]\theta\right\rangle\right|\dd\boldsymbol t\\
 &\quad\lesssim 2^{N(1-\min\{\gamma_0,0\}-2\delta-2s)}
 \left(1+2^{-N}\max_{1\leq j\leq m}2^{\ell_j}\right)^{
                                      2\max\{-s,0\}}\prod_{j=0}^mU(z_j)\|\theta\|_{\dot{H}^s_x}^2
 \prod_{j=1}^m2^{-\ell_j\gamma_0}\prod_{h=1}^m
 \left(\max_{1\leq j\leq h}2^{\ell_j}\right)^{1-r_*}.
\end{align*}
It remains to sum the velocity blocks. This amounts to summing the $\ell$-dependent part of the right hand side of the inequality above. For every integer $M\geq0$ and
$0\leq a<c_1$, \eqref{eq:remainder.maximum} gives
\begin{align}
 &\sum_{\substack{\ell_1,\ldots,\ell_m\geq0\\\ell_1\geq M}}
 2^{a\max_{1\leq j\leq m}\ell_j}\prod_{j=1}^m2^{-\ell_j\gamma_0}
 \prod_{j=1}^m\left(\max_{1\leq h\leq j}2^{\ell_h}\right)^{1-r_*}\notag\\
 &\quad=\sum_{k\geq M}2^{ak}
\sum_{\substack{\ell_1,\ldots,\ell_m\geq0\\ \ell_1\geq M,\ \max_{1\leq j\leq m}\ell_j=k}}
 \prod_{j=1}^m2^{-\ell_j\gamma_0}\prod_{j=1}^m
 \left(\max_{1\leq h\leq j}2^{\ell_h}\right)^{1-r_*}\\ 
 &\quad\lesssim 2^{-Mc_m}\sum_{k\geq M}2^{ak}2^{-c_1(k-M)}\notag\\
 &\quad= 2^{-M(c_m-a)}\sum_{r\geq0}2^{-(c_1-a)r}\lesssim 2^{-M(c_m-a)}.
 \label{eq:remainder.weighted.maximum}
\end{align}
We now use this estimate with $a=0$ and $a=2\max\{-s,0\}< c_1$.
In particular, since $L\geq2^{\eta N}$, the condition $2^{\ell_1}\gtrsim L$ implies $\ell_1\geq M:=\max\{0,\lceil\eta N-C\rceil\}$ for a fixed $C$. Consequently, since $\eta<1,$ we obtain
\begin{align}
 &\sum_{\substack{\ell_1,\ldots,\ell_m\geq0\\
                  2^{\ell_1}\gtrsim L}}
 \left(1+2^{-N}\max_{1\leq j\leq m}2^{\ell_j}\right)^{
                                      2\max\{-s,0\}}
 \prod_{j=1}^m2^{-\ell_j\gamma_0}
 \prod_{j=1}^m\left(\max_{1\leq h\leq j}2^{\ell_h}\right)^{1-r_*}\notag\\
 &\quad\lesssim 2^{-\eta Nc_m} \left(1+2^{-2(1-\eta)N\max\{-s,0\}}\right)
 \lesssim 2^{-\eta Nc_m}. \label{eq:remainder.weighted.sum}
\end{align}
Multiplying the inequality above by the prefactor $2^{N(1-\min\{\gamma_0,0\}-2\delta-2s)}$ and by $\prod_{j=0}^mU(z_j)\|\theta\|_{\dot{H}^s_x}^2$ proves \eqref{eq:bound_1_reminder}.
By \eqref{eq:wick.products.relation}, projecting onto $\mathscr H_{m+1}$, we obtain
\begin{align*}
 &\mathcal P_{m+1}(\T^R\varphi_m^{L,N,R})(\theta,u)=(-1)^m
 \sum_{i_0,\ldots,i_m\in\mathcal J_R}
 \frac{\chi_{L}(i_1)}{\lambda^\Pi_{i_1,\ldots,i_m}}
 u^{:i_0,\ldots,i_m:}
 \partial_\sigma^{i_0,i_m,\ldots,i_1}\mathcal E_N(\theta).
\end{align*}

As in Step 3 of the proof of \autoref{lem:convergence.truncated.correctors}, we now use \eqref{eq:wick_ordering}, where $P$ ranges over collections of disjoint pairs of positions in $\{0,\ldots,m\}$. Fix $P$ with $|P|=\ell$. In the preceding multilinear estimate, set $z_a=u$ at unpaired positions and insert the same auxiliary Gaussian vector at the two positions of each pair, using independent vectors for different pairs as in Step 3 of the proof of \autoref{lem:convergence.truncated.correctors}.
Consequently, arguing as there,
\begin{align*}
 &\left|
 \sum_{i_0,\ldots,i_m\in\mathcal J_R}
 \frac{\chi_{L}(i_1)}{\lambda^\Pi_{i_1,\ldots,i_m}}
 \prod_{(a,b)\in P}\delta_{i_a,i_b}v_{i_a}
 \prod_{a\notin V(P)}u^{i_a}
 \partial_\sigma^{i_0,i_m,\ldots,i_1}\mathcal E_N(\theta)
 \right|\\
 &\quad\lesssim 2^{N(1-\min\{\gamma_0,0\}-2\delta-2s-\eta c_m)}U(u)^{m+1-2\ell}
 \left(\int U(y)^2\,\mu(\mathrm{d} y)\right)^\ell \|\theta\|_{\dot{H}^s_x}^2.
\end{align*}
Since $U\geq1$ and $U\in L^2(\mu)$, summing over the finitely many $P$'s and recalling the definition of $C_1$ gives \eqref{eq:remainder.terminal}.

\smallskip
\emph{Proof of \eqref{eq:remainder.contraction.bound}.}
Recalling the forms $D(\boldsymbol i,j)$ from \eqref{eq:definition.C}, Step 3 of the proof of \autoref{lem:limit.corrected.generator} gives
\begin{align}
 \mathcal P_{n-1}(\T^R\varphi_n^{L,N,R})(\theta,u)
 =(-1)^n\sum_{a=1}^n \sum_{\boldsymbol i\in\mathcal J_R^n}
 v_{i_a}D(\boldsymbol i,i_a)(\theta) u^{:i_1,\ldots,\widehat{i_a},\ldots,i_n:}. \label{eq:remainder.contractions}
\end{align}
For each $a\in\{1,\ldots,n\}$, we first prove
\begin{align}
 &\left|\sum_{\boldsymbol i\in\mathcal J_R^n}v_{i_a}D(\boldsymbol i,i_a)(\theta)
 \prod_{\substack{1\leq j\leq n\\j\ne a}}z_j^{i_j}\right|\notag\\
 &\quad\lesssim (1+N)2^{-2N(\delta+s)}
 \left(1+2^{N(1-\gamma_0-2\rho_0)}
 +L^{-\left(c_1+\max\{\gamma_0,0\}\right)}2^{N(1-\gamma_0-\rho_0)}
 \right)\prod_{j\ne a}U(z_j)\|\theta\|_{\dot{H}^s_x}^2.
 \label{eq:remainder.contraction.multilinear}
\end{align}
The Gaussian argument already used for \eqref{eq:remainder.terminal} will then give the required estimate. By \eqref{eq:representation_formula_A_i}, we have
\begin{align*}
 &(-1)^{n+1}\sum_{\boldsymbol i\in\mathcal J_R^n}
 v_{i_a}D(\boldsymbol i,i_a)(\theta)
 \prod_{j\ne a}z_j^{i_j}\\
 &=\int_{(0,\infty)^n}
 \sum_{\boldsymbol i\in\mathcal J_R^n}
 \chi_{L(N)}(i_1)v_{i_a}\prod_{j\ne a}z_j^{i_j}
 e^{-\sum_{j=1}^n\lambda_{i_j}(t_j+\cdots+t_n)}
 \left\langle\theta,
 \left[\mathcal T_{i_a},
 [\mathcal T_{i_n},[\cdots,[\mathcal T_{i_1},\mathfrak M_N]]\cdots
 \right]\theta\right\rangle \dd\boldsymbol t.
\end{align*}
We decompose the velocity fields into Littlewood-Paley blocks. In particular, we recall the fields $v_0,w_1,\ldots,w_n$ defined above, with $n$ in place of $m$, and set $z_0=z_a=y$. For fixed block indices and times, let $A_i^{(a)}$ be the operator in \autoref{cor:det.repeated.mode} with $\hat j=a$ and the fields $w_j$ at positions $j\ne a$. Also define
\begin{align*}
    d_i(\boldsymbol t):=\one_{\mathcal J_R}(i)v_ie^{-\lambda_i(t_a+\cdots+t_n)}
 \begin{cases}
  \chi_{L(N)}(i),&a=1,\\
  1,&a\ne1.
 \end{cases}
\end{align*}
Since $\int y^iy^j\,\mu(\mathrm{d} y)=\delta_{i,j}v_i$, it holds
\begin{align}
 &\int
 [T_{v_0},[T_{w_n},[\cdots,[T_{w_1},\mathfrak M_N]]\cdots]
 \,\mu(\mathrm{d} y)
 =\sum_{i\in\mathcal I_{\ell_a}}d_i(\boldsymbol t)A_i^{(a)}.\label{eq:remainder.paired.block}
\end{align}
Let $k:=\max_{1\leq j\leq n}\ell_j$. Since the fields $w_j(\boldsymbol t)$ are localized around Littlewood-Paley blocks, they satisfy the assumptions of \eqref{eq:det.repeated.annular}. Consequently, the aforementioned inequality with $\hat j=a$ and $s_0=s$, implies 
\begin{align}
 &\sum_{\substack{\ell_1,\ldots,\ell_n\geq0\\
                  2^{\ell_1}\gtrsim L}}
 \int_{(0,\infty)^n}\left\|\sum_{i\in\mathcal I_{\ell_a}}
          d_i(\boldsymbol t)A_i^{(a)}\right\|_{
                      \mathcal L(\dot{H}^s_x;\dot{H}^{-s}_x)}\dd\boldsymbol t\\
 &\lesssim
 \sum_{\substack{\ell_1,\ldots,\ell_n\geq0\\
                  2^{\ell_1}\gtrsim L}}\frac{2^{-2N(\delta+s)}2^k}
 {(1+2^{k-N})^{1+s+\min\{s,0\}}}
 \prod_{h=1}^n \max_{1\le j\le h}2^{\ell_j}
 \int_{(0,\infty)^n}\prod_{j\ne a}\|w_j(\boldsymbol t)\|_{L^\infty_x}
 \sum_{i\in\mathcal I_{\ell_a}}|d_i(\boldsymbol t)|\dd\boldsymbol t.\label{eq:remainder.paired.operator}
\end{align}
We first estimate the time integral appearing in the preceding bound. By \eqref{eq:viscous.damped.block}, \eqref{eq:det.time.integration} and
\begin{align*}
 \sum_{i\in\mathcal I_{\ell_a}}|d_i(\boldsymbol t)|
 &\lesssim e^{-c_\Lambda2^{\ell_ar_*}(t_a+\cdots+t_n)} 2^{-\ell_a(d+2\alpha)}
 \sum_{i\in\mathcal I_{\ell_a}}\lambda_i\\
 &\lesssim 2^{-2\ell_a\gamma_0} e^{-c_\Lambda2^{\ell_ar_*}(t_a+\cdots+t_n)},
\end{align*}
we obtain 
\begin{align}\label{eq:time_integral_dyadic}
 \int_{(0,\infty)^n}
 \sum_{i\in\mathcal I_{\ell_a}}|d_i(\boldsymbol t)|
 \prod_{j\ne a}\|w_j(\boldsymbol t)\|_{L^\infty_x}
  \dd\boldsymbol t&\lesssim 2^{-\ell_a\gamma_0} \prod_{j=1}^n2^{-\ell_j\gamma_0} \prod_{j\ne a}U(z_j) \int_{(0,\infty)^n} \prod_{j=1}^n e^{-c_\Lambda2^{\ell_jr_*}(t_j+\cdots+t_n)}
  \dd\boldsymbol t\notag\\
 &\lesssim 2^{-\ell_a\gamma_0} \prod_{j=1}^n2^{-\ell_j\gamma_0} \prod_{j\ne a}U(z_j)
 \prod_{h=1}^n \left(\max_{1\leq j\leq h}2^{\ell_j}\right)^{-r_*}.
\end{align}
We group the blocks in the sum in the right hand side of \eqref{eq:remainder.paired.operator} according to the value of $\max_{1\leq j\leq n}\ell_j$. 
Then \eqref{eq:remainder.paired.maximum} implies
\begin{align*}
 &\sum_{\substack{\ell_1,\ldots,\ell_n\geq0\\ 2^{\ell_1}\gtrsim L}}
 \int_{(0,\infty)^n}
 \left\|\sum_{i\in\mathcal I_{\ell_a}}
 d_i(\boldsymbol t)A_i^{(a)}\right\|_{\mathcal L(\dot{H}^s_x;\dot{H}^{-s}_x)} \dd\boldsymbol t
 \\ &\quad\lesssim 2^{-2N(\delta+s)}\prod_{j\neq a}U(z_j)
 \sum_{k\geq0} \frac{2^k}{(1+2^{k-N})^{1+s+\min\{s,0\}}}
 \sum_{\substack{\ell_1,\ldots,\ell_n\geq0\\
          2^{\ell_1}\gtrsim L,\,
          \max_{1\leq j\leq n}\ell_j=k}}
 2^{-\ell_a\gamma_0}
 \prod_{j=1}^n2^{-\ell_j\gamma_0}
 \prod_{h=1}^n \left(\max_{1\leq j\leq h}2^{\ell_j}\right)^{1-r_*} \\
 &\quad\lesssim 2^{-2N(\delta+s)}\prod_{j\neq a}U(z_j)
 \sum_{k\geq0}
 \frac{2^{k(1-\gamma_0-2\rho_0)}
 +L^{-(c_1+\max\{\gamma_0,0\})}
       2^{k(1-\gamma_0-\rho_0)}}{(1+2^{k-N})^{1+s+\min\{s,0\}}}\\
 &\quad\lesssim (1+N)2^{-2N(\delta+s)}
 \left(1+2^{N(1-\gamma_0-2\rho_0)}
 +L^{-(c_1+\max\{\gamma_0,0\})}
       2^{N(1-\gamma_0-\rho_0)}\right)\prod_{j\neq a}U(z_j),
\end{align*}
where the last inequality follows splitting the sum into $k\leq N$ and $k>N$ and using $\gamma_0+\rho_0+s+\min\{s,0\}>0$, which follows from our choice of $s$. Consequently, this inequality and relation \eqref{eq:remainder.paired.block} imply \eqref{eq:remainder.contraction.multilinear}. Finally, we apply \eqref{eq:wick_ordering} as in Step 3 of the proof of \autoref{lem:convergence.truncated.correctors}, with $P$ ranging over collections of disjoint pairs of positions in $\{1,\ldots,n\}\setminus\{a\}$.
Summing over $a$, we obtain \eqref{eq:remainder.contraction.bound} from \eqref{eq:remainder.contraction.multilinear}.

\smallskip
\noindent\emph{Step 3. Passage to the limit and interpolation.}
Combining Steps 1 and 2, and using $U\geq1$, we obtain, uniformly in $R$, for some $b>0$
\begin{align*}
    \sum_{N\geq 0}|\mathcal R_m^{L,N,R}(\theta,u)|\lesssim L_0^bU(u)^{m+1}\|\theta\|_{\dot{H}^s_x}^2.
\end{align*}
By \autoref{lem:limit.corrected.generator}, a diagonal extraction gives $\mu$-almost surely convergence of $\mathcal R_m^{L,N,R}$ to $\mathcal R_m^{L,N}$ in $\mathscr Q_\beta$, for every $N\in \NN$.
Hence, Fatou's lemma yields the preceding bound for the limiting remainder, simultaneously for every $\theta\in V$. Consequently, since $s\in (-\delta,\beta)$, by interpolation and Young's inequality on the same $\mu$-a.s. set it holds for some $\nu, p_0\in (0,+\infty)$ and every $\theta\in V$ 
\begin{align*}
 \sum_{N\geq0}|\mathcal R_m^{L,N}(\theta,u)|
    \leq \varepsilon\|\theta\|_V^2+ C_\varepsilon L_0^\nu U(u)^{p_0}
    \mathcal E(\theta).
\end{align*}
By stationarity and Fubini's theorem, the same inequality holds for $\mathbb P\otimes\mathrm dt$-almost every $(\omega,t)\in\Omega\times[0,T]$, with $u$ replaced by $u_t(\omega)$, simultaneously for every $\theta\in V$, proving \eqref{eq:remainder.absorption}.
In particular, it applies to $\theta_t(\omega)$ for every $\theta\in\mathcal X_V$. The claimed integrability then follows from the bounded $H$ norm of $\theta$, its $L^2_{\omega,t}V$ bound and the finite moments of $U_t$.
\end{proof}

\begin{rmk}
\label{rem:remainder.parameters}
Under \autoref{ass:concrete}, the parameter conditions in \autoref{cl:remainder-completion} can be satisfied.
We first check them at the endpoint $\gamma=\alpha-r^*/2$.
In the H\"older regime, $\gamma>0$ and $\rho_\gamma=r_*-1>0$. 
Condition \eqref{eq:remainder.gamma} becomes
\begin{align*}
    1-\gamma-2\rho_\gamma&<2(1-\alpha)\iff\quad r_*>\frac{1+\alpha}{2}+\frac{r^*}{4}.
\end{align*}
The lower endpoint for $\eta$ is in this case
$\frac{\alpha+r^*/2-r_*}{2\alpha-r^*+r_*-1}$ and is smaller than one. Indeed, the preceding condition gives $\alpha+r^*/2-r_*<r_*-1$, while $2\alpha-r^*+r_*-1>r_*-1$.
Consequently, the interval defining $\eta$ is not empty if and only if
\begin{align*}
 \frac{\alpha+r^*/2-r_*}{2\alpha-r^*+r_*-1}&<\frac{2(1-\alpha)}{1-\alpha+r^*/2}\\
 &\iff r_*>
 \frac{(1-\alpha+r^*/2)(2-\alpha+r^*/2)-2(1-\alpha)(\alpha-r^*/2)}
      {3(1-\alpha)+r^*/2}.
\end{align*}
Therefore we recovered the second and third thresholds in \eqref{eq:assumption.lambda.holder.u}. In the distributional regime, $\gamma\leq0$ and $\rho_\gamma=r_*-(1-\alpha)-r^*/2>0$.
Condition \eqref{eq:remainder.gamma} becomes $ r_*>\frac{1-\alpha}{2}+\frac{3r^*}{4}.$ Since $r^*>2(1-\alpha)$, the upper endpoint for $\eta$ is smaller than one. The interval defining $\eta$ is nonempty if and only if
\begin{align*}
 \frac{r^*-r_*}{r_*-(1-\alpha)-r^*/2}
 &<\frac{2(1-\alpha)}{1-\alpha+r^*/2}\iff
 r_*>\frac{2(1-\alpha+r^*/2)^2}{3(1-\alpha)+r^*/2}.
\end{align*}
Both thresholds follow from \eqref{eq:assumption.lambda.rough.u}, since
\begin{align*}
 &\frac{r^*}{2}+\frac{3(1-\alpha)}4+\frac{(r^*)^2}{16(1-\alpha)}>
 \frac{2(1-\alpha+r^*/2)^2}{3(1-\alpha)+r^*/2}
 > \frac{1-\alpha}{2}+\frac{3r^*}{4}.
\end{align*}
In both regimes, these strict inequalities continue to hold for $\gamma<\alpha-r^*/2$ sufficiently close to $\alpha-r^*/2$.
The admissible choices of $\beta$ imply that it is possible to take $\gamma>\max\{-\beta,1-r_*\}$.
Finally, choosing $\eta$ satisfying \eqref{eq:remainder.parameters}, since $\rho_\gamma>0$, condition \eqref{eq:remainder.order} is then satisfied, for instance, by
\begin{equation}\label{eq:remainder.m}
 m=\max\left\{2,1+
 \left\lfloor\frac{(2\alpha-1-\gamma_-)/\eta-\gamma_+}{\rho_\gamma}\right\rfloor\right\}.
\end{equation}
\end{rmk}
\subsubsection{Sum over $N$} \label{sssec:sum}
We can finally sum the It\=o Formulae obtained by \autoref{prop:ito_scale_N} over $N$, as the next result shows.
\begin{proposition}\label{prop:summed_ito_formula} Under the same assumptions of \autoref{thm:well-posedness}, let $\delta, \mathfrak{m}$ and $L$ given by \eqref{eq:concrete_ito} and \eqref{eq:definition.L.cutoff}. Let $\theta\in\mathcal X_V$ be a distributional solution of \eqref{eq:TE} and $\theta^\kappa$ the unique solution of \eqref{eq:ADE} given by \autoref{lem:AD}.
Then, for every $\gamma\in ( \max\{-\beta,1-r_*\},\alpha-r^*/2),\ \eta\in (0,1) $ and integer $m\geq 2 $ satisfying \eqref{eq:remainder.gamma}, \eqref{eq:remainder.parameters}, \eqref{eq:remainder.order} it holds
\begin{align}
\mathcal E(\theta_\cdot)
+
\sum_{N\in \NN}\sum_{n=1}^m \varphi_n^{L,N}(\theta_\cdot,u_\cdot)   &\in L^1_\omega C_t,\qquad \mathcal E(\theta^{\kappa}_\cdot)
+
\sum_{N\in \NN}\sum_{n=1}^m \varphi_n^{L,N}(\theta^{\kappa}_\cdot,u_\cdot)   \in L^1_\omega C_t
\\
\mathcal{C}_{Q,\mathcal E}(\theta_\cdot)+\sum_{N\in \NN}\mathcal{R}_m^{L,N}(\theta_\cdot,u_\cdot) &\in L^1_{\omega,t},\qquad \mathcal{C}_{Q,\mathcal E}(\theta^{\kappa}_\cdot)+\sum_{N\in \NN}\mathcal{R}_m^{L,N}(\theta^{\kappa}_\cdot,u_\cdot)+\sum_{N\in \NN}\sum_{n=1}^m \mathscr D_n^{L,N}(\theta_\cdot^\kappa,u_\cdot) \in L^1_{\omega,t}
\end{align}
and there exist continuous martingales $\mathcal{M}_m,\ \mathcal{M}^{\kappa}_m\in L^1_\omega C_t$ such that $\PP$-a.s. it holds
\begin{align}
\mathcal E(\theta_t)
+
\sum_{N\in \NN}\sum_{n=1}^m \varphi_n^{L,N}(\theta_t,u_t)
&=
\mathcal E(\theta_0)
+
\sum_{N\in \NN}\sum_{n=1}^m \varphi_n^{L,N}(\theta_0,u_0)
\\
&\quad+
\int_0^t \left( 
\mathcal{C}_{Q,\mathcal E}(\theta_s)+\sum_{N\in \NN}\mathcal{R}_m^{L,N}(\theta_s,u_s) \right) \dd s
+
\mathcal M_m(t), \quad \text{for each } t \in [0,T],\label{eq:ito.formula_full}\\
\mathcal E(\theta^{\kappa}_t)
+
\sum_{N\in \NN}\sum_{n=1}^m \varphi_n^{L,N}(\theta^{\kappa}_t,u_t)
&=
\mathcal E(\theta_0)
+
\sum_{N\in \NN}\sum_{n=1}^m \varphi_n^{L,N}(\theta_0,u_0)
\\
&\quad+
\int_0^t \left( 
\mathcal{C}_{Q,\mathcal E}(\theta^{\kappa}_s)+\sum_{N\in \NN}\mathcal{R}_m^{L,N}(\theta^{\kappa}_s,u_s) \right) \dd s
+\mathcal M_m^{{\kappa}}(t)\\
&\quad+\kappa  \int_0^t \left(
-2 \|\nabla\mathfrak{M}^{1/2}\theta^\kappa_s\|^2_{L^2_x} 
+
\sum_{N\in \NN}\sum_{n=1}^m \mathscr{D}^{L,N}_n(\theta^\kappa_s,u_s)\right) \dd s,
\quad \text{for each } t \in [0,T].\label{eq:ito.formula_viscous_full}
\end{align}     
\end{proposition}

\begin{proof}
As in the proof of \autoref{prop:ito_scale_N}, we detail the proof for $\kappa=0$ and just describe what we have to change in case of $\kappa>0.$ For each $N_0\in \NN$ we can sum \eqref{eq:ito.formula} for $N\in \{0,\dots, N_0\}$ obtaining some continuous martingales $\mathcal{M}_{m,N_0}$ satisfying $\mathbb{P}$-a.s. for each $t\in [0,T]$
\begin{align*}
   \mathcal M_{m,N_0}(t)&= \sum_{N=0}^{N_0}\mathcal E_N(\theta_t)
+\sum_{N=0}^{N_0}\sum_{n=1}^m \varphi_n^{L,N}(\theta_t,u_t)
-\sum_{N=0}^{N_0}\mathcal E_N(\theta_0)
-\sum_{N=0}^{N_0}\sum_{n=1}^m \varphi_n^{L,N}(\theta_0,u_0)
\\
&\quad-
\int_0^t \left( 
\sum_{N=0}^{N_0}\mathcal{C}_{Q,\mathcal E_N}(\theta_s)+\sum_{N=0}^{N_0}\mathcal{R}_m^{L,N}(\theta_s,u_s) \right) \dd s.
\end{align*}
By \autoref{cl:quadratic-summed-versions} and the elementary bound
\begin{align*}
    \left|\sum_{N=0}^{N_0}\mathcal E_N(\theta_t)-\mathcal E(\theta_t)\right|&\lesssim 2^{-2\delta N_0}\|\theta\|_{L^\infty_{\omega,t}H}^2\quad \mathbb{P}\text{-a.s. for each }t\in [0,T]
\end{align*}
we obtain convergence of the first line in $L^1_\omega C_t$. On the other side, \autoref{lem:covariance-dyadic}, \autoref{lem:velocity.control} and the remainder bound \eqref{eq:remainder.absorption}, imply
\begin{align*}
 &\sum_{N\geq0}\EE\left[\int_0^T
 |\mathcal C_{Q,\mathcal E_N}(\theta_r)|
       +|\mathcal R_m^{L,N}(\theta_r,u_r)|\dd r \right]\lesssim \|\theta\|_{L^2_{\omega,t}V}^2+L_0^\nu\|\theta\|_{L^\infty_{\omega,t}H}^2
 \int_0^T\mathbb E[U_r^{p_0}]\dd r
 <\infty.
\end{align*}
Consequently, also the second line in the formula above converges in $L^1_\omega C_t$ to the corresponding objects. Therefore, also the family $\{ \mathcal M_{m,N_0}\}_{N_0\geq 0}$ is Cauchy in $L^1_\omega C_t$ and the limit, call it $ \mathcal M_{m}$, is a continuous martingale. This completes the proof of \eqref{eq:ito.formula_full}.

In the viscous case $\kappa>0$, we have to additionally prove the convergence in $L^1_\omega C_t$ of the viscous integral terms. By stationarity, Fubini's theorem and \eqref{eq:summed.viscous.form} it holds for $\mathbb P\otimes\mathrm dt$-almost every $(\omega,t)\in\Omega\times[0,T]$:
\begin{align*}
  \kappa \sum_{N\geq0}\sum_{n=1}^m|\mathscr D_n^{L,N}(\theta^{\kappa}_t,u_t)|
 \lesssim L_0^{-c}U(u_t)^m \kappa\|\theta^{\kappa}_t\|_{\dot{H}^1_x}^2
\end{align*}
Consequently, by \autoref{lem:AD}, the series
 $\kappa \sum_{N\geq0}\sum_{n=1}^m\mathscr D_n^{L,N}(\theta^{\kappa}_t,u_t)$ converges in $L^1_{\omega,t}$, and therefore its time integral converges in $L^1_\omega C_t$.
Finally, the sums of the negative ordinary diffusion terms in \eqref{eq:ito.formula_viscous} converge to the corresponding, finite, limit in $L^1_\omega C_t$ by definition of the partition of unity. This completes the proof of \eqref{eq:ito.formula_viscous_full}.
\end{proof}

\section{Anomalous Regularization and Pathwise Uniqueness}\label{sec:pathwise_uniqueness}
This section is devoted to the proof of \autoref{thm:well-posedness}. Subsequently, we show that the solution map given by \autoref{thm:well-posedness} is a random transport map in the sense of \autoref{def:transport.map}.

We first show that the It\=o Formula from the previous section provides uniform regularization of the viscous solutions.
\begin{proposition}\label{prop:anomalous_reg}
    Under the same assumptions of \autoref{thm:well-posedness}, the unique solution of \eqref{eq:ADE} given by \autoref{lem:AD} satisfies
    \begin{align}\label{eq:particle.regularization}
        \sup_{\kappa\in (0,1)}\|\theta^\kappa\|_{L^2_{\omega,t}V}^2\lesssim (1+T)\|\theta_0\|_H^2.
    \end{align}
\end{proposition}
\begin{proof}
    Let us fix $L_0=1$ and $\gamma, \eta, m $ such that \autoref{prop:summed_ito_formula} applies. Moreover, taking the expected value of \eqref{eq:ito.formula_viscous_full}, we have by \autoref{lem:AD}, \autoref{cl:quadratic-summed-versions}, \autoref{cl:remainder-completion}, \autoref{prop:covariance.coercivity}, and the embedding $H\hookrightarrow \dot{H}^{-\delta}_x$
    \begin{align*}
        \|\theta^\kappa\|_{L^2_{\omega,t}V}^2
        &\lesssim 
        \mathbb{E}\left[U_T^m\mathcal{E}(\theta^\kappa_T)+U_0^m\mathcal{E}(\theta^\kappa_0)\right]
        +
        \kappa\mathbb{E}\left[\int_0^T\|\nabla \theta^\kappa_t\|^2U_t^m \dd t\right]
        +
        \mathbb{E}\left[\int_0^T \mathcal{E}(\theta^\kappa_t)U_t^{p_0}dt\right]
        \\ 
        & \lesssim 
        \|\theta_0\|_H^2 \mathbb{E}\left[\sup_{t\in [0,T]}U_t^m+\int_0^T U_t^{p_0}dt\right],
    \end{align*}
    for some hidden constant independent of $\kappa,\theta_0$ and $T$, and constant $p_0$ as in the statement of \autoref{cl:remainder-completion}. 
    The claim then follows by the bound \eqref{eq:input.U}.
\end{proof}
We prove now that the It\=o Formula \eqref{eq:ito.formula_full} implies pathwise uniqueness for \eqref{eq:TE}.
\begin{proposition}\label{prop:path_uniq}
    Under the same assumptions of \autoref{thm:well-posedness}, pathwise uniqueness holds for solutions of \eqref{eq:TE} in $\mathcal{X}_V$, for every initial condition $\theta_0\in H$.
\end{proposition}
\begin{proof}
    By linearity, it is enough to show that the unique solution of \eqref{eq:TE} in $\mathcal{X}_V$ with initial condition $0$ is the trivial one. 
    Fix parameters $\gamma, \eta, m $ such that \autoref{prop:summed_ito_formula} applies, and introduce for each threshold value $R \in (1,\infty)$ the event $A_R:=\{U_0<R\}\in \mathcal{F}_0$ and the stopping time
    \begin{align*}
        \tau_R:=\inf \{t\geq 0: U_t\geq R\}\wedge T.
    \end{align*}
    Choose now $L_0\gg 1$ such that 
    \begin{align*}
        CL_0^{-c}R^m\leq \frac{1}{4},
    \end{align*}
    where $C,c$ are respectively the hidden constant and (minus) the exponent of $L_0$ in the inequality \eqref{eq:absolute.corrector.sum}.
    Moreover, evaluating the It\=o Formula \eqref{eq:ito.formula_full} at time $t\wedge \tau_R$ on the event $A_R$, by the inequality above and \autoref{prop:covariance.coercivity}, \autoref{cl:quadratic-summed-versions}, \autoref{cl:remainder-completion}, and the embedding $H\hookrightarrow \dot{H}^{-\delta}_x$, it holds:
    \begin{align*}
        \one_{A_R}\mathcal{E}(\theta_{t\wedge \tau_R})&\lesssim \one_{A_R}\mathcal{M}_m(t\wedge \tau_R)+\one_{A_R}(1+R^{p_0})\int_0^{t\wedge \tau_R} \mathcal{E}(\theta_{s})\dd s\\ & \leq \one_{A_R}\mathcal{M}_m(t\wedge \tau_R)+\one_{A_R}(1+R^{p_0})\int_0^{t} \mathcal{E}(\theta_{s\wedge \tau_R})\dd s. 
    \end{align*}
    Consequently, taking the expectation in the inequality above, we obtain, by Gr\"onwall's lemma, 
    \begin{align*}
\mathbb{E}\left[\one_{A_R}\mathcal{E}(\theta_{t\wedge \tau_R})\right]\equiv 0.
    \end{align*}
    Hence, by weak continuity in $H$ of $\theta$ it follows that $\PP$-almost surely it holds
    \begin{align*}
        \theta_t\equiv 0, \quad \forall t\in [0,\tau_R].
    \end{align*}
    By \eqref{eq:input.U},  $\lim_{R\rightarrow +\infty}\tau_R=T $ with probability one. Therefore, the latter implies that $\mathbb{P}$-a.s. it holds $\theta_t\equiv 0$ on the time interval $[0,T]$, completing the proof.
\end{proof}
Combining the two results above it is possible to show also strong existence of solutions of \eqref{eq:TE} exhibiting anomalous regularization.
\begin{proposition}\label{prop:strong_existence}
    Under the same assumptions as in \autoref{thm:well-posedness}, for every $\theta_0\in H$ there exists a unique solution $\theta\in\mathcal X_V$ of
\eqref{eq:TE} with initial condition $\theta_0$. Moreover,
\begin{align}\label{eq:energy_bound_time_0}
  \|\theta_t\|_H\leq\|\theta_0\|_H,
  \quad\PP\text{-a.s. for each }t\in [0,T].
\end{align}
Finally, for every $\beta$ satisfying \eqref{eq:definition.beta.rough} in case of \eqref{eq:assumption.lambda.rough.u} or \eqref{eq:definition.beta.holder} in case of \eqref{eq:assumption.lambda.holder.u}, it holds
\begin{subequations}
    \begin{align}
\| \theta\|_{L^2_{\omega,t}\dot{H}^{\beta}_x}^2
&\lesssim_\beta(1+T)\|\theta_0\|_H^2,\label{eq:particle.scalar.anomalous_reg}\\
\lim_{\kappa \rightarrow 0} \|\theta^\kappa-\theta\|_{L^2_{\omega,t}\dot{H}^{\beta}_x}&=0\label{eq:particle.scalar.strong},
\end{align}
and
\begin{equation}\label{eq:scalar.uniform.time}
 \lim_{\kappa\rightarrow 0}\|\theta^\kappa-\theta\|_{C_tL^2_{\omega}H}=0,
\end{equation}
\end{subequations}
where $\theta^\kappa$ are the unique solutions of \eqref{eq:ADE} given by \autoref{lem:AD}.
\end{proposition}
\begin{proof}
    Pathwise uniqueness is already provided by \autoref{prop:path_uniq}. Here we only focus on strong existence, the non-increase of the $H$ norm and the strong convergence of viscous approximations \eqref{eq:particle.scalar.strong} and \eqref{eq:scalar.uniform.time}. We first choose $\beta_+\in (\max\{0,\beta\},1-\alpha)$, so that in particular \autoref{prop:anomalous_reg} applies and the family $\{\theta^\kappa\}_{\kappa\in (0,1)}$ is uniformly bounded in $L^\infty_{\omega,t}H\cap L^2_{\omega,t}\dot{H}^{\beta_+}_x.$ 
    We furthermore choose $\gamma<\alpha-\frac{r^*}{2}$ such that $\beta+\gamma>0$.
    By incompressibility of $u$, the weak formulation satisfied by $\theta^\kappa$ implies that for each $0\leq s\leq t\leq T$ 
    \begin{align*}
        \| \theta^\kappa_t-\theta^\kappa_s\|_{\dot{H}^{\min\{\gamma,\beta\}-2}_x}&\lesssim \sqrt{t-s}\|\theta^\kappa\|_{L^2_t\dot{H}^{\min\{\gamma,\beta\}}_x}+\sqrt{t-s}\|u\theta^\kappa\|_{L^2_tH^{\min\{\gamma,\beta\}-1}_x}\\ & \lesssim \sqrt{t-s}\left(1+\|u\|_{C_tC^\gamma_x}\right)\|\theta^\kappa\|_{L^2_t\dot{H}^\beta_x}.
    \end{align*}
    Consequently, \autoref{prop:anomalous_reg} and \autoref{prop:regularity.u} imply 
    \begin{align*}
        \sup_{\kappa\in (0,1)}\mathbb{E}\left[\|\theta^\kappa\|_{C^{1/2}_t\dot{H}^{\min\{\gamma,\beta\}-2}_x}\right]\lesssim 1.
    \end{align*}
    Hence, the following compact embedding, cf. \cite{simon1986compact}, 
    \begin{align*}
        L^\infty_{t}H\cap L^2_{t}\dot{H}^{\beta_+}_x\cap C^{1/2}_t\dot{H}^{\min\{\gamma,\beta\}-2}_x \hookrightarrow  L^2_{t}\dot{H}^{\beta}_x\cap C_t\dot{H}^{\min\{\gamma,\beta\}-3}_x
    \end{align*}
    implies that the family $\{\theta^\kappa\}_{\kappa\in (0,1)}$ is tight in $ L^2_{t}\dot{H}^{\beta}_x\cap C_t\dot{H}^{\min\{\gamma,\beta\}-3}_x .$ Finally, denoting by $c^\gamma_x$ the \emph{little H\"older} space, i.e. the closure of smooth functions in $C^\gamma_x$, the convergence of the Littlewood-Paley partial sums given in the proof of \autoref{prop:regularity.u} proves tightness of the law of $u$ in the Polish space $C_tc^\gamma_x.$ Therefore, the laws of the processes $\{(\theta^\kappa,u,\{W^i\}_{i\in \mathcal{I}})\}_{\kappa \in (0,1)}$ are tight in the Polish space
    \begin{align*}
       \mathcal{Y}_T:=L^2_{t}\dot{H}^{\beta}_x\cap C_t\dot{H}^{\min\{\gamma,\beta\}-3}_x\times C_tc^\gamma_x \times C_t\R^\mathcal{I}. 
    \end{align*}
    Consequently, we can apply Skorokhod's representation theorem. The following arguments are standard and are detailed, for instance, in \cite[Chapter 2]{flandoli_stochastic_2023}. Up to extracting a non-relabeled subsequence, there exist an auxiliary probability space $(\tilde{\Omega},\tilde{\mathcal{F}},\tilde{\mathbb{P}})$ and processes $(\tilde{\theta}^{\kappa_n},\tilde{u}^{\kappa_n},\{\tilde{W}^{\kappa_n,i}\}_{i\in \mathcal{I}})$, $(\tilde{\theta},\tilde{u},\{\tilde{W}^{i}\}_{i\in \mathcal{I}})$ defined on it such that the processes $(\theta^{\kappa_n},u,\{W^i\}_{i\in \mathcal{I}})$ and $(\tilde{\theta}^{\kappa_n},\tilde u^{\kappa_n},\{\tilde{W}^{\kappa_n,i}\}_{i\in \mathcal{I}})$ have the same law on $\mathcal{Y}_T$, and the convergences
    \begin{subequations}
        \begin{align} \label{convergence_theta}
    \tilde{\theta}^{\kappa_n}&\rightarrow \tilde{\theta}  &&\hspace{-2cm}\textit{in } L^2_{t}\dot{H}^{\beta}_x\cap C_t\dot{H}^{\min\{\gamma,\beta\}-3}_x,\\
    \label{convergence_u}\tilde{u}^{\kappa_n} &\rightarrow \tilde{u} &&\hspace{-2cm}\textit{in }  C_tc^\gamma_x,\\
    \label{convergence_W}\{\tilde{W}^{\kappa_n,i}\}_{i\in \mathcal{I}}&\rightarrow \{\tilde{W}^{i}\}_{i\in \mathcal{I}}  
    &&\hspace{-2cm}\textit{in } C_t\R^{\mathcal{I}},
\end{align}
    \end{subequations}
hold $\tilde{\mathbb{P}}$-almost surely. Denoting by $(\tilde{\mathcal{F}}^n_t)_{t\geq 0}$ the complete right-continuous filtration generated by $(\tilde{\theta}^{\kappa_n},\tilde{u}^{\kappa_n},\{\tilde{W}^{\kappa_n,i}\}_{i\in \mathcal{I}})$, the process $\tilde{\theta}^{\kappa_n}$ is the unique probabilistically strong, analytically weak solution of \eqref{eq:ADE} on the filtered probability space $(\tilde{\Omega},\tilde{\mathcal{F}},(\tilde{\mathcal{F}}^n_t)_{t\geq 0},\tilde{\mathbb{P}})$ with initial datum $\theta_0$ given by \autoref{lem:AD}. 
Consequently, \eqref{convergence_theta}, \autoref{prop:anomalous_reg} and lower-semicontinuity of the norms imply that, in the auxiliary probability space $(\tilde{\Omega},\tilde{\mathcal{F}},\tilde{\mathbb{P}})$
\begin{align}\label{eq:apriori_bound_auxiliary}
\|\tilde\theta\|^2_{L^2_{\omega,t}\dot{H}^{\beta_+}_x}&\lesssim_{\beta_+} (1+T) \|\theta_0\|_H^2,\\
\label{eq:apriori_bound_auxiliary2}
\|\tilde\theta_t\|_{H}&\leq \|\theta_0\|_H,\qquad \tilde{\mathbb{P}}\text{-a.s. for every }t\in [0,T].
\end{align}
Denoting by $(\tilde{\mathcal{F}}_t)_{t\geq 0}$ the complete right-continuous filtration generated by $(\tilde{\theta},\tilde{u},\{\tilde{W}^{i}\}_{i\in \mathcal{I}})$, by  \eqref{convergence_theta}, \eqref{convergence_u} and \eqref{convergence_W} it is easy to pass to the limit in the weak formulation satisfied by $\tilde{\theta}^{\kappa_n}$ and show that the tuple $(\tilde{\Omega},\tilde{\mathcal{F}},(\tilde{\mathcal{F}}_t)_{t\geq 0},\tilde{\mathbb{P}},\tilde{\theta},\tilde{u},\{\tilde{W}^{i}\}_{i\in \mathcal{I}})$ is a weak solution to \eqref{eq:TE}. The uniform $H$ bound and negative-Sobolev continuity give
$\tilde\theta\in C_w([0,T];H)$, while \eqref{convergence_theta} evaluated at $t=0$ yields $\tilde\theta_0=\theta_0$. In particular, by \autoref{prop:path_uniq}, it is the unique solution of \eqref{eq:TE} in $\mathcal{X}_V$. 

Notice that the argument above can be repeated with subsequences of the form $(\theta^{\kappa_n},\theta^{\kappa'_n},u,\{W^i\}_{i\in \mathcal{I}})$.
By pathwise uniqueness of the limit equation \eqref{eq:TE} and  Gy\"ongy-Krylov criterion, cf. \cite[Lemma 1.1]{GyongyKrylov1996}, it follows that, in the original probability space $(\Omega,\mathcal{F},\mathbb{P}),$ the family $\{\theta^\kappa\}_{\kappa\in (0,1)}$ converges in probability, as $L^2_{t}\dot{H}^{\beta}_x\cap C_t\dot{H}^{\min\{\gamma,\beta\}-3}_x$-valued random variables, to $\theta\in \mathcal{X}_V\cap L^2_{\omega,t}\dot{H}^{\beta_+}_x$ which is a weak solution of \eqref{eq:TE} and satisfies \eqref{eq:apriori_bound_auxiliary}-\eqref{eq:apriori_bound_auxiliary2}. 

We are left to show the strong convergences \eqref{eq:particle.scalar.strong} and \eqref{eq:scalar.uniform.time}. Since $\beta\geq0$, convergence in probability in $L^2_t\dot{H}^\beta_x$ implies convergence in probability in $L^2_tH$. Moreover,
\begin{align*}
    \|\theta^\kappa-\theta\|^2_{L^2_t H}&\lesssim T\|\theta_0\|^2_H\quad \mathbb{P}\text{-a.s.}
\end{align*}
Uniform integrability therefore yields $\lim_{\kappa\rightarrow 0}\|\theta^\kappa-\theta\|_{L^2_{\omega,t} H}=0$. Consequently, by \eqref{eq:apriori_bound_auxiliary}, \autoref{prop:anomalous_reg}, and interpolation it holds
\begin{align*}
    \|\theta^\kappa-\theta\|_{L^2_{\omega,t} \dot{H}^{\beta}_x}&\lesssim  \|\theta^\kappa-\theta\|_{L^2_{\omega,t} \dot{H}^{\beta_+}_x}^{\beta/\beta_+} \|\theta^\kappa-\theta\|_{L^2_{\omega,t} H}^{1-\beta/\beta_+} \lesssim \|\theta^\kappa-\theta\|_{L^2_{\omega,t} H}^{1-\beta/\beta_+}.
\end{align*}
Letting $\kappa\rightarrow 0$ completes the proof of \eqref{eq:particle.scalar.strong}. To prove \eqref{eq:scalar.uniform.time}, we now show that the family $\{\theta^\kappa\}_{\kappa\in (0,1)}$ is Cauchy in $C_tL^2_\omega H$ that implies the claim by uniqueness of the limit. To this end, fix $\kappa,\kappa'\in (0,1)$, $t\in [0,T]$ and $h\in [0,1]$. By stationarity of $u$ and the well-posedness for \eqref{eq:ADE} given by \autoref{lem:AD}, the pair $(\theta^\kappa_t,\theta^{\kappa'}_t)$ solving \eqref{eq:ADE} with diffusivities $\kappa,{\kappa'}$, respectively, initial time $s=0$ and initial condition $\theta_0$ has the same law as the pair $(\tilde\theta^\kappa_{h+t},\tilde\theta^{\kappa'}_{h+t})$ of solutions of \eqref{eq:ADE} at time $t+h$, driven by the same $u$ and starting from $\theta_0$ at time $h$. Since $\tilde\theta^\kappa-\theta^\kappa$ solves
\eqref{eq:ADE} on $[h,T+1]$ with diffusivity $\kappa$
and initial datum $\theta_0-\theta^\kappa_h$,
\eqref{eq:viscous_energy_balance} gives
\begin{align*}
     \|\tilde\theta^\kappa_{t+h}-\theta^\kappa_{t+h}\|_{L^2_\omega H}\leq
 \|\theta_0-\theta^\kappa_h\|_{L^2_\omega H},
\end{align*}
and analogously for $\tilde\theta^{\kappa'}_{t+h}-\theta^{\kappa'}_{t+h}$. Consequently, the equality in law above and the triangle inequality yield
\begin{align*}
 \|\theta^\kappa_t-\theta^{\kappa'}_t\|_{L^2_\omega H}
 &=\|\tilde\theta^\kappa_{t+h}-\tilde\theta^{\kappa'}_{t+h}\|_{L^2_\omega H}\\
 &\leq \|\tilde\theta^\kappa_{t+h}-\theta^\kappa_{t+h}\|_{L^2_\omega H}
 +\|\theta^\kappa_{t+h}-\theta^{\kappa'}_{t+h}\|_{L^2_\omega H}+
 \|\theta^{\kappa'}_{t+h}-\tilde\theta^{\kappa'}_{t+h}\|_{L^2_\omega H}\\
 &\leq \|\theta^\kappa_{t+h}-\theta^{\kappa'}_{t+h}\|_{L^2_\omega H}
 +\|\theta^\kappa_h-\theta_0\|_{L^2_\omega H}
 +\|\theta^{\kappa'}_h-\theta_0\|_{L^2_\omega H}.
\end{align*}
Averaging the right hand side of this inequality over $h\in[0,\varepsilon]$, with
$\varepsilon\in(0,1)$, and taking the supremum over $t\in[0,T]$, we obtain
\begin{align*}
 \|\theta^\kappa-\theta^{\kappa'}\|_{C_tL^2_\omega H} &\leq
 \frac1\varepsilon\int_0^{T+1}\|\theta^\kappa_s-\theta^{\kappa'}_s\|_{L^2_\omega H}\,\dd s+
 \frac1\varepsilon\int_0^\varepsilon
 \left(\|\theta^\kappa_h-\theta_0\|_{L^2_\omega H}+\|\theta^{\kappa'}_h-\theta_0\|_{L^2_\omega H}
 \right)\,\dd h.
\end{align*}
Taking the limsup of the inequality above as $\kappa,{\kappa'}\rightarrow 0$ we obtain, by \eqref{eq:particle.scalar.strong},
\begin{align}\label{eq:cauchy_ineq_final}
     \limsup_{\kappa,{\kappa'}\rightarrow 0}\|\theta^\kappa-\theta^{\kappa'}\|_{C_tL^2_\omega H}
 \leq \frac2\varepsilon\int_0^\varepsilon\|\theta_h-\theta_0\|_{L^2_\omega H}\,\dd h\leq 2\sup_{h\in [0,\varepsilon]}\|\theta_h-\theta_0\|_{L^2_\omega H}.
\end{align}
Finally, since $\theta$ is a weakly continuous process with values in $H$, \eqref{eq:energy_bound_time_0} yields
\begin{align*}
    \limsup_{h\rightarrow 0}\|\theta_h-\theta_0\|_H^2\leq
 2\|\theta_0\|_H^2-2\lim_{h\rightarrow 0}\langle\theta_h,\theta_0\rangle_H=0
 \quad\mathbb P\text{-a.s.}
\end{align*}
Therefore, dominated convergence implies $\limsup_{h\rightarrow 0}\|\theta_h-\theta_0\|_{L^2_\omega H}^2=0$. Consequently, letting $\varepsilon\rightarrow0$ in
\eqref{eq:cauchy_ineq_final} proves that $\{\theta^\kappa\}_{\kappa\in(0,1)}$ is Cauchy in
$C_tL^2_\omega H$. Its limit coincides with $\theta$ for almost every time by \eqref{eq:particle.scalar.strong}, and hence at every time by weak continuity of $\theta$ in $L^2_\omega H$. This completes the proof of \eqref{eq:scalar.uniform.time}.
\end{proof}
\begin{rmk}\label{rmk:deterministic_shift}
Let $s\in[0,T]$ and $\bar \theta\in H$.
Then, the conclusions of \autoref{prop:anomalous_reg}, \autoref{prop:path_uniq} and \autoref{prop:strong_existence} also apply to the interval $[s,T]$, with initial condition $\theta_s=\bar \theta$.
In particular, $T$ and $\|\theta_0\|_H^2$ are replaced by $T-s$ and $\|\bar \theta\|_{H}^2$ in \eqref{eq:particle.regularization} and \eqref{eq:particle.scalar.anomalous_reg}, respectively. Moreover, almost surely,
\begin{align*}
    \|\theta_t\|_H\leq\|\bar \theta\|_H, \quad\text{for every }t\in[s,T],
\end{align*}
and the viscous approximations $\theta^\kappa$ given by \autoref{lem:AD} converge to $\theta$ in $L^2(\Omega\times(s,T);\dot{H}^\beta_x)\cap C([s,T];L^2_\omega H)$ for every admissible $\beta$.

Indeed, by stationarity, the shifted velocity $u(s+\cdot)$ is a stationary Ornstein-Uhlenbeck process with the same parameters, driven by the Brownian motions $\{W^i_{s+t}-W^i_s\}_{i\in\mathcal I}$ with respect to the filtration $\{\mathcal F_{s+t}\}_{t\geq0}$.
Applying \autoref{prop:anomalous_reg}, \autoref{prop:path_uniq} and \autoref{prop:strong_existence} on $[0,T-s]$ with initial datum $\bar\theta$ proves the claims.
\end{rmk}

We can finally complete the proof of \autoref{thm:well-posedness}.
\begin{proof}[Proof of \autoref{thm:well-posedness}.]
It remains to prove \eqref{eq:apriori_bounds.diss}, since all other claims of the theorem follow from \autoref{prop:strong_existence}. Therefore, we fix $s\in [0,T]$. By \eqref{eq:scalar.uniform.time}, there exists a sequence $\kappa_n\rightarrow 0$ such that, on an event of full probability, it holds
\begin{align*}
 \theta_r^{\kappa_n}\rightarrow\theta_r\quad\text{in }H,
 \text{ for every }r\in\{s\}\cup(\mathbb Q\cap[s,T]).
\end{align*}
On the same event, the convergence above and the energy equality \eqref{eq:viscous_energy_balance} for \eqref{eq:ADE} give, for every $r\in\mathbb Q\cap[s,T]$,
\begin{align*}
 \|\theta_r\|_H=\lim_{n\to\infty}\|\theta_r^{\kappa_n}\|_H
 \leq\lim_{n\to\infty}\|\theta_s^{\kappa_n}\|_H=\|\theta_s\|_H.
\end{align*}
By weak continuity of $\theta$ in $H$, this inequality extends to every $t\in[s,T]$ completing the proof.
\end{proof}
We conclude this section showing that the solution map of \eqref{eq:TE} satisfies the  abstract assumptions of \autoref{subsec:abstract_map}. With this aim in mind, we first prove that it is positivity-preserving. This is the content of the following lemma.
\begin{lemma}
\label{lem:linear_positive_ext}
Under the hypotheses of \autoref{thm:well-posedness}, denote $S^0_t:H\to L^\infty_\omega H$, for $t \in [0,T]$, the solution map of \eqref{eq:TE}, and extend it to all scalar data $f \in L^2_x$ by setting \begin{equation}\label{eq:transport.constant.extension}
 S_tf:=S^0_t(f-\overline f)+\overline f\,1,
 \qquad \overline f:=\fint_{\TT^d}  f(x) \dd x.
\end{equation}
Then for every $t \in [0,T]$ the map $S_t : L^2_x \to L^\infty_\omega L^2_x$ is linear, continuous and preserves constants. Moreover, $S$ is positivity-preserving, namely for every $f\in L^2_x$ with $f\geq 0$ it holds $\PP$-a.s.
\begin{align*}
     S_tf\geq 0\quad \text{for every }t\in[0,T], \text{ for almost every }x \in \TT^d.
\end{align*}
\end{lemma}
\begin{proof}
Linearity and preservation of constants follow directly from \autoref{thm:well-posedness} and the definition \eqref{eq:transport.constant.extension}. We therefore only prove positivity.

Fix $f\in L^2_x$ with $f\geq 0$. Recall that, because of \eqref{AD:positivity}, the result holds for the diffusive approximations $\theta^\kappa$ given by \autoref{lem:AD} with initial condition $f$; in particular,
\begin{align*}
     \|\max\{-S_\cdot f,0\}\|_{C_tL^2_{\omega,x}}
 \leq \|S_\cdot f-\theta^\kappa\|_{C_tL^2_{\omega,x}}\rightarrow0,
\end{align*}
where the latter convergence follows by applying \eqref{eq:scalar.uniform.time} to $f-\overline f$, and using preservation of constants. 

Thus, for every fixed $t\in[0,T]$, we have $S_tf\geq0$ almost everywhere, $\mathbb P$-almost surely. Then, by Fubini's theorem, there exists an event of probability one such that, for each $\omega$ in this event, $ S_{\cdot} f\in C_w([0,T];L^2_x)$ and $ S_t f\geq 0$ for almost every $(t,x)$. Then, using the weak continuity, on the same event of probability one, $ S_t f\geq 0$ for every $t\in [0,T]$ and almost every $x\in \TT^d$ completing the proof.
\end{proof}
\begin{rmk}
\label{rmk:space.homogeneity.solutions}
For every $f\in L^2_x$ and $z\in\TT^d$, spatial homogeneity of the velocity, established in \autoref{lem:u.homogeneous}, implies
\begin{equation}\label{eq:space.homogeneity.solutions}
 \EE\left[\|S_T(\tau_z f)\|_{L^2_x}^2\right]=\EE\left[\|S_Tf\|_{L^2_x}^2\right].
\end{equation}
Indeed, by spatial translation of the equation, $\tau_z(S_\cdot f)$ solves \eqref{eq:TE} with velocity $\tau_z u$ and initial datum $\tau_z f$.
Since $\tau_z u$ and $u$ have the same law, the vanishing-diffusivity construction in \autoref{lem:linear_positive_ext} gives
\begin{align*}
    \mathrm{Law} (\tau_z(S_\cdot f) ) = \mathrm{Law} (S_\cdot(\tau_z f)).
\end{align*}
This identity holds for the viscous approximations and passes to the limit in the continuous negative-Sobolev path space used there.
Evaluating at $T$ and using that $\tau_z$ is an isometry of $L^2_x$ gives \eqref{eq:space.homogeneity.solutions}.
\end{rmk}

The positivity and conservation properties given by \autoref{lem:linear_positive_ext} allow us to apply the abstract results of \autoref{subsec:abstract_map}. More precisely, we have:
\begin{cor}
\label{cor:transport.variance.pde}
The map ${S}:[0,T]\times L^2_x\rightarrow L^\infty_{\omega}L^2_x$ given by \autoref{lem:linear_positive_ext} is a random transport solution map in the sense of \autoref{def:transport.map}.
\end{cor}

\begin{proof}
Let $\widehat S$ denote the pathwise realization of $ S$ given by \autoref{lem:pathwise.contraction}. By property $(3)$ of \autoref{lem:pathwise.contraction}, for each $f\in L^2_x$, the processes $S(\cdot,f)$ and $\widehat S(\cdot,\cdot,f)$ are indistinguishable.
Hence, positivity and preservation of constants provided by \autoref{lem:linear_positive_ext} also hold for $\widehat S$, $\PP$-a.s., simultaneously for all times $t \in [0,T]$. 
All the requirements of \autoref{def:transport.map} are therefore satisfied.
\end{proof}

\section{Anomalous dissipation and path-by-path non-uniqueness} \label{sec:proofs}
This section proves \autoref{thm:diss} and \autoref{thm:path-by-path}.
We first derive strict energy dissipation from anomalous regularization for \eqref{eq:TE} in a space $V$ compactly embedded in $H$.
We then combine almost sure dissipation with time-reversal symmetry to construct a nontrivial distributional solution of \eqref{eq:TE} with zero initial datum, establishing non-uniqueness for almost every realization of the velocity.
\subsection{Anomalous dissipation}
This subsection is devoted to the proof of \autoref{thm:diss}.
We include \autoref{rmk:orthonormal.family.dissipation} discussing the validity of our result in more general settings, cf. \autoref{def:transport.map} and \autoref{thm:abstract-diss}, and \autoref{cor:an_dissADE} proving anomalous dissipation for the corresponding solutions of \eqref{eq:ADE}, meant more classically as persistence of energy dissipation in the vanishing-diffusivity limit.

The two dissipation statements are obtained from the following abstract criterion. Informally, it says that a family of non-expanding (random) linear maps that gain regularity for positive times retains little energy when averaged over large orthonormal families,
since regularization concentrates most of the energy in finitely many directions.
\begin{proposition}\label{pro:abstract_diss}
Let $\mathcal{V}$ and $\mathcal{H}$ be separable Hilbert spaces such that the embedding $\mathcal{V}\hookrightarrow \mathcal{H}$ is compact, and let $\mathcal{S}_t(\omega):\mathcal{H}\to \mathcal{H}$, with $t\geq0$, be linear non-expanding maps such that  $(\omega,t)\mapsto \mathcal{S}_t(\omega)f$ is jointly measurable for every fixed $f\in \mathcal{H}$.

Suppose there exists a continuous non-decreasing function $C:\R_+\to\R_+$ such that, for every $f\in \mathcal{H}$, the map $t \mapsto \EE\left[\|\mathcal{S}_tf\|_{\mathcal{H}}^2\right]$ is non-increasing, and for each $t\geq 0$ it holds
\begin{align}\label{eq:abstract_reg_bound}
 \EE\left[\int_0^t\|\mathcal{S}_sf\|_{\mathcal{V}}^2 \dd s\right]
 \lesssim \left(1+C(t)\right)\|f\|_{\mathcal{H}}^2.
\end{align}
Then, for every finite-rank orthogonal projection $\Pi:\mathcal H\to\mathcal H$, every finite orthonormal family $\{e_1,\ldots,e_m\}\subset\mathcal H$ and weights $a_1,\ldots,a_m\geq0$ with $\sum_{j=1}^m a_j=1$, it holds
\begin{align}
 \sum_{j=1}^m a_j\EE\left[
              \|\mathcal S_te_j\|_{\mathcal H}^2\right]
 &\lesssim
 \operatorname{rank}(\Pi)\max_{1\leq j\leq m}a_j+
 \frac{1+C(t)}{t}
 \|I-\Pi\|_{\mathcal L(\mathcal V;\mathcal H)}^2,
 \quad \forall t>0,
\end{align}
where the implicit constant is independent of $\Pi,m,t$, the orthonormal family and the weights.
\end{proposition}
\begin{proof}
    Let $\{g_1,\ldots,g_{\operatorname{rank}(\Pi)}\}$ be an orthonormal basis of the range of $\Pi$. By assumption, the adjoint $\mathcal{S}^*_t(\omega)$ exists and has at most unit operator norm almost surely. By Parseval's identity and Bessel's inequality we have for every $s\geq 0$
\begin{align*} 
\sum_{j=1}^m \| \Pi \mathcal{S}_s e_j \|_{\cH}^2 
=
\sum_{h=1}^{\operatorname{rank}(\Pi)}\sum_{j=1}^m |\langle g_h, \mathcal{S}_s e_j \rangle_{\cH}|^2
\leq 
\sum_{h=1}^{\operatorname{rank}(\Pi)} \|\mathcal{S}_s^* g_h\|_{\cH}^2 \leq \operatorname{rank}(\Pi),
\quad \PP\mbox{-a.s.}
\end{align*}
Consequently,
\begin{align*}
 \sum_{j=1}^m a_j\|\Pi\mathcal S_s e_j\|_{\mathcal H}^2
 \leq \operatorname{rank}(\Pi)\max_{1\leq j\leq m}a_j\quad \PP\mbox{-a.s.}
\end{align*}
Moreover, for every $v\in\mathcal V$,
\begin{align*}
 \|(I-\Pi)v\|_{\mathcal H}^2\leq\|I-\Pi\|_{\mathcal L(\mathcal V;\mathcal H)}^2
      \|v\|_{\mathcal V}^2.
\end{align*}
Consequently, by monotonicity of the expected energy, orthogonality of $\Pi$, the preceding bounds and the regularization estimate \eqref{eq:abstract_reg_bound}, we obtain, for each $t>0$,
\begin{align*}
 \sum_{j=1}^m a_j\EE\left[\|\mathcal S_te_j\|_{\mathcal H}^2\right]
 &\leq\frac1t\EE\left[\int_0^t
       \sum_{j=1}^m a_j\|\mathcal S_s e_j\|_{\mathcal H}^2 \dd s\right]\\
 &=\frac1t\EE\left[\int_0^t\sum_{j=1}^m a_j
       \left(\|\Pi\mathcal S_se_j\|_{\mathcal H}^2
       +\|(I-\Pi)\mathcal S_se_j\|_{\mathcal H}^2\right) \dd s\right]\\
 &\leq \operatorname{rank}(\Pi)\max_{1\leq j\leq m}a_j
       +\frac{\|I-\Pi\|_{\mathcal L(\mathcal V;\mathcal H)}^2}{t}
       \sum_{j=1}^m a_j
       \EE\left[\int_0^t\|\mathcal S_se_j\|_{\mathcal V}^2 \dd s\right]\\
 &\lesssim \operatorname{rank}(\Pi)\max_{1\leq j\leq m}a_j
       +\frac{1+C(t)}{t}
       \|I-\Pi\|_{\mathcal L(\mathcal V;\mathcal H)}^2.
\end{align*}
This is exactly the claim since the implicit constant is the one appearing in \eqref{eq:abstract_reg_bound}.
\end{proof}

\begin{proof}[Proof of \autoref{thm:diss}]
With a slight abuse of notation, we denote by $S(\omega,t,\cdot)$ the pathwise realization of the solution map given by \autoref{cor:transport.variance.pde} and, for $f\in L^2_x$, we set 
\begin{align*}
    \mathcal D_t(f)(\omega):=\|f\|_{L^2_x}^2-\|S(\omega,t,f)\|_{L^2_x}^2.
\end{align*}
\smallskip
\noindent\emph{Step 1. Strict dissipation for orthonormal families.}
Compactness of the embedding $V \hookrightarrow H$ implies that, for every finite constant $R\geq 1$, there exists a finite-rank orthogonal projection $\Pi_R:H\to H$ such that
\begin{align} \label{eq:projector.smallness}
\| f-\Pi_R f \|_{H}^2 \leq R^{-1} \| f \|_V^2,
\quad \forall f \in V,
\end{align}
see for instance \cite[Remark 1, Chapter 6]{brezis2011functional}. We denote by $n_R$ the rank of the operator $\Pi_R$. 

In view of \autoref{thm:well-posedness}, $S(\omega,t,\cdot)$ satisfies all the assumptions of 
\autoref{pro:abstract_diss}. Therefore, if $m\in\NN $ and $\{e_1,\ldots,e_m\} \subset H$ is an orthonormal family in $H$, it holds
\begin{align}
 \frac{1}{m}\sum_{j=1}^m \EE\left[\| S_Te_j\|_{H}^2\right]
 &\lesssim \frac{n_R}{m}+\frac{1+T}{T R}
 \lesssim \frac{n_R}{m}+\frac{1}{R}.\label{eq:bound.ej}
\end{align}

\smallskip
\noindent\emph{Step 2. Almost sure dissipation for continuous initial data.}
Let $\Omega_0$ be the event of full probability given by \autoref{lem:transport.no.dissipation}, fix a nonconstant continuous $\theta_0\in H$ and introduce the event 
\begin{align}
    E := \Omega_0\cap \{ \| \theta_T \|_H = \| \theta_0\|_H\} = \Omega_0\cap\{ \mathcal{D}_T(\theta_0)=0\}.
\end{align}
By \eqref{eq:apriori_bounds.diss}, it suffices to prove $\PP(E)=0$.

Fix $\omega\in E$, then $\mathcal{D}_T(\theta_0)(\omega)=0$ and \autoref{lem:transport.no.dissipation} imply 
\begin{align} \label{eq:zero.diss.polynomials}
\mathcal D_T(\Phi(\theta_0))(\omega)=0,
\quad
\text{for each } \omega \in E
\end{align}
and $\Phi:\RR\rightarrow \RR$ bounded and Borel measurable.

Since $\theta_0$ is continuous and nonconstant, its image contains a non-empty open interval $I$.
Consequently, the polynomials of $\theta_0$
\begin{align}
    P_j(x) := \theta_0^j(x) - \fint_{\TT^d} \theta_0^j(y) \dd y ,
    \quad
    j \in \NN, \, j \geq 1.
\end{align}
are linearly independent in $H$: indeed, if there exist real numbers $a_1,a_2,\dots,a_N$ such that $a_1 P_1+a_2P_2+\dots a_NP_N =0$, then by construction of the $P_j$'s and continuity of $\theta_0$ there is some constant $a_0$ such that
\begin{align}
    a_0+a_1 \theta_0(x)+a_2\theta_0^2(x)+\dots+a_N\theta_0^N(x)=0,
    \quad \forall x \in \TT^d.
\end{align}
This means that the real polynomial $t \mapsto a_0+a_1 t+a_2 t^2+\dots+a_Nt^N$ must vanish for every $t$ in the interval $I$, implying $a_0=a_1=\dots=a_N=0$. 

Thus, since the $P_j$'s are linearly independent in $H$, we can apply Gram-Schmidt orthonormalization procedure to produce an orthonormal family $\{p_j\}_{j \in \NN} \subset H$, with each $p_j$ being a polynomial in $\theta_0$ by construction. Since the range of $\theta_0$ is compact, \eqref{eq:zero.diss.polynomials} can be applied with $\Phi=p_j$ implying
\begin{align*}
    \|S_Tp_j\|_H^2=\|p_j\|_H^2=1 \quad\text{on }E,\text{ for each }j\geq1.
\end{align*}
Consequently, it holds
\begin{align}
    \PP (E) \leq 
    \frac{1}{m} \sum_{j=1}^m \EE \left[\|S_T p_j\|_H^2 \right]\lesssim \frac{n_R}{m}+\frac{1}{R},
\end{align}
where the second inequality comes from \eqref{eq:bound.ej}. Since $m,R$ are arbitrary, we get $\PP(E)=0$, as desired.

\smallskip
\noindent\emph{Step 3. Strict dissipation for every initial condition.}
Recall the partition $\Z^d_0 = \Z^d_+ \cup \Z^d_-$ from the introduction. For every $k\in\Z^d_+$ define
\begin{align}\label{eq:fourier_modes}
    c_k(x) := \frac{\sqrt{2}}{(2\pi)^{d/2}} \cos(k\cdot x),
 \quad
 s_k(x) := \frac{\sqrt{2}}{(2\pi)^{d/2}} \sin(k\cdot x).
\end{align}
By Step 2, each of them strictly dissipates its norm almost surely. Moreover, spatial homogeneity \eqref{eq:space.homogeneity.solutions} implies
\begin{align*}
 \delta_k
 :=\EE\left[\mathcal D_T(c_k)\right]=\EE\left[\mathcal D_T(s_k)\right]>0,\qquad \text{for each }k\in\ZZ^d_+.
\end{align*}

We claim that only finitely many $k\in\ZZ^d_+$ satisfy $\delta_k<1/2$. Otherwise, for every $m \in \NN$ we could choose distinct $k_1,\ldots,k_m \in\ZZ^d_+$ satisfying 
\begin{align*}
 \frac12
 &<\frac1m\sum_{j=1}^m
   \EE\left[\|S_Tc_{k_j}\|_H^2\right].
\end{align*}
This would contradict \eqref{eq:bound.ej} after choosing first $R$ sufficiently large and then $m$ sufficiently large.
Since every $\delta_k$ is positive, it follows that $\delta:=\inf_{k\in\ZZ^d_+}\delta_k>0$ and, equivalently,
\begin{align*}
 \sup_{k\in\ZZ^d_+}\EE\left[\|S_Tc_k\|_H^2\right]
 =\sup_{k\in\ZZ^d_+}\EE\left[\|S_Ts_k\|_H^2\right]=1-\delta<1.
\end{align*}

In order to transfer this lower bound to arbitrary $\theta_0 \in H$, let us consider first those $\theta_0$ that can be written as finite sums
\begin{align}
    \theta_0 = \sum_{k \in \Z^d_+,\,|k| \leq N} (a_k c_k + b_ks_k),
    \quad
    \mbox{for some }N \in \NN.
\end{align}
Translation invariance and orthogonality of the family $\{c_k,s_k\}_{k \in \Z^d_+}$ together with \eqref{eq:space.homogeneity.solutions} give
\begin{align}
 \|\theta_0\|_H^2-\EE\left[\|\theta_T\|_H^2\right]=   \EE \left[\mathcal{D}_T(\theta_0)\right]
    =
    \fint_{\TT^d} \EE \left[\mathcal{D}_T(\tau_z\theta_0) \right]\dd z
    =
    \sum_k (a_k^2+b_k^2) \delta_k
    \geq \delta \|\theta_0\|_H^2.
\end{align}
Since the solution map $S_T : H \to L^\infty_\omega H$ is continuous, we can extend this inequality to all $\theta_0 \in H$ by density; rearranging we finally get \eqref{eq:dissipation}.
\end{proof}

Before moving to the next results, an important remark is in order.

\begin{rmk} \label{rmk:orthonormal.family.dissipation}
Observe that Step 1 in the proof above is completely general, and holds in the general setting of \autoref{pro:abstract_diss}. In particular, in this abstract setting, strict expected dissipation holds for every nonconstant $\theta_0$ outside a finite dimensional subspace of $\cH$. 

Steps 2 and 3 also extend beyond our concrete model \eqref{eq:TE}. Indeed, \autoref{lem:transport.no.dissipation}, the crucial ingredient of Step 2, applies for every random transport solution map in the sense of \autoref{def:transport.map} with non-increasing expected energy. Together with compact regularization, it implies almost sure strict dissipation for every fixed continuous nonconstant initial datum. 
On the other hand, Step 3 additionally requires the spatial homogeneity assumption $\EE\left[\|S_T(\tau_zf)\|_H^2\right]  =\EE\left[\|S_Tf\|_H^2\right]$ for each $f\in H,\ z\in\TT^d$.
\end{rmk}

In virtue of the previous remark, we can give a more general statement for our dissipation result, whose proof is obtained by repeating verbatim the proof of \autoref{thm:diss} detailed above.
\begin{theorem} \label{thm:abstract-diss}
Fix $T \in (0,\infty)$, let $\mathcal{S} : [0,T] \times L^2_x \to L^\infty_\omega L^2_x$ be a random transport map in the sense of \autoref{def:transport.map}, and denote $\widehat{\mathcal S}$ its pathwise realization.
Suppose that 
\begin{itemize}
    \item For every $\theta_0\in H$, the map $t\mapsto \EE\left[\|\widehat{\mathcal S}(\cdot,t,\theta_0)\|_H^2\right]$ is non-increasing on $[0,T]$;
    \item There exists a separable Hilbert space $V \hookrightarrow H$, with compact embedding, such that for every $\theta_0 \in H$:
\begin{align}
  \EE\left[\int_0^T \|\widehat{\mathcal{S}}(\cdot,t,\theta_0)\|_V^2\dd t\right]
 \lesssim\|\theta_0\|_H^2.
\end{align}
\end{itemize}

Then $\mathcal{S}$ strictly dissipates the $L^2_x$ norm of each continuous and nonconstant $\theta_0 \in H$, with probability one. Namely
\begin{align} \label{eq:abstract-a.s.dissipation}
\PP \left( \|\widehat{\mathcal{S}}(\cdot,T,\theta_0)\|_{H} < \|\theta_0\|_{H} \right) = 1.
\end{align}
Assume in addition that, for every $\theta_0\in H$ and $z\in\TT^d$,
\begin{align*}
    \EE\left[\|\widehat{\mathcal S}(\cdot,T,\theta_0(\cdot+z))\|_H^2\right]
    = \EE\left[\|\widehat{\mathcal S}(\cdot,T,\theta_0)\|_H^2\right].
\end{align*}
Then there exists a constant $\delta>0$ such that 
\begin{align}  \label{eq:abstract-dissipation}
\EE\left[\| \widehat{\mathcal{S}}(\cdot,T,\theta_0) \|_{H}^2\right] \leq (1-\delta) \|\theta_0\|_{H}^2, \quad \forall \theta_0 \in H.
\end{align}

\end{theorem}

\begin{rmk}
By \autoref{thm:well-posedness} and \autoref{cor:transport.variance.pde}, the solution map associated to \eqref{eq:TE} under the working assumption \autoref{ass:concrete}, extended to the whole of $L^2_x$ as in \autoref{lem:linear_positive_ext}, satisfies the assumptions of \autoref{thm:abstract-diss}.  
Notice that the latter does not require \autoref{ass:concrete}. As a consequence, if one is able to prove the same properties for \eqref{eq:TE} in a larger regime of decorrelation rates $\{\lambda_{k,\ell}\}$, then the anomalous dissipation properties \eqref{eq:a.s.dissipation}-\eqref{eq:dissipation} would immediately follow.

Another possible application of the previous \autoref{thm:abstract-diss} is to study anomalous dissipation for general transport equations (e.g. with deterministic or white-in-time velocity fields) that regularize initial data into a space $V$ compactly embedded in $H$.

We refer to \cite[Theorems 1.3 and 1.16]{Rowan25OC} for stochastic examples driven by white-in-time velocity fields, and to \cite[Theorem 1.5 and Corollary 2.11]{hess2025turbulent} for deterministic examples.
In both cases, the associated solution maps are random transport solution maps in the sense of \autoref{def:transport.map} exhibiting compact anomalous regularization. In view of the discussion in this remark, our argument yields both \eqref{eq:dissipation} and \eqref{eq:a.s.dissipation} for the former, and \eqref{eq:a.s.dissipation} for the latter. 

The aforementioned works obtain stronger quantitative dissipation results by exploiting the structure of their models, including exponential decay of the expected energy uniformly in diffusivity \cite[Theorems 1.3 and 1.16]{Rowan25OC} and asymptotic total dissipation with an explicit vanishing-diffusivity rate \cite[Theorem 1.1]{hess2025turbulent}.
\end{rmk}

We conclude this subsection with the following result, obtained combining the strong convergence \eqref{eq:scalar.uniform.time} with \autoref{thm:diss}, that yields anomalous dissipation for the viscous solutions of \eqref{eq:ADE} in the vanishing-diffusivity limit.
\begin{cor}\label{cor:an_dissADE}
Under the same assumptions of \autoref{thm:diss}, there exists a constant $\delta>0$ such that for every $\theta_0 \in H$, the unique solutions $\theta^\kappa$ of \eqref{eq:ADE} given by \autoref{lem:AD} satisfy
\begin{align}  \label{eq:dissipation_ad}
\lim_{\kappa\rightarrow 0}\kappa\EE\left[\int_0^T\| \nabla\theta^\kappa_t \|_{L^2_x}^2 \dd t\right] \geq \delta \|\theta_0\|_{H}^2 .
\end{align}
Moreover, for every continuous and nonconstant $\theta_0 \in H$ it also holds
\begin{align} \label{eq:a.s.dissipation_ade}
\limsup_{\kappa\rightarrow 0}\kappa \int_0^T\| \nabla\theta^\kappa_t \|_{L^2_x}^2 \dd t>0\quad \mathbb{P}\text{-a.s.}
\end{align}    
\end{cor}
\begin{proof}
Let $\theta$ be the solution of \eqref{eq:TE} with initial datum $\theta_0$ given by \autoref{thm:well-posedness}.
By \eqref{eq:viscous_energy_balance} for every $\kappa\in(0,1)$, it holds $\mathbb P$-a.s.
\begin{align}\label{eq:dissipation_viscous}
 \kappa\int_0^T\|\nabla\theta_t^\kappa\|_{L^2_x}^2 \dd t
 &=\frac12\left(\|\theta_0\|_H^2-\|\theta_T^\kappa\|_H^2\right).
\end{align}
Therefore, taking the expected value in the equality above and passing to the limit, \eqref{eq:scalar.uniform.time} and \eqref{eq:apriori_bounds.diss} give
\begin{align*}
 \lim_{\kappa\rightarrow 0}
 \kappa\EE\left[\int_0^T\|\nabla\theta_t^\kappa\|_{L^2_x}^2\dd t\right]
 &\geq\frac12\left(
       \|\theta_0\|_H^2-\EE\|\theta_{T}\|_H^2\right)\geq\delta\|\theta_0\|_H^2,
\end{align*}
where $\delta>0$ is half of the constant in \eqref{eq:dissipation} applied at time $T$.
This proves \eqref{eq:dissipation_ad}.

Suppose now that $\theta_0$ is continuous and nonconstant. The strong convergence \eqref{eq:scalar.uniform.time} implies that there exists a sequence $\kappa_n\downarrow0$ along which 
\begin{align*}
    \lim_{n\rightarrow +\infty}\|\theta_{T}^{\kappa_n}-\theta_{T}\|_H^2 =0 \quad \mathbb{P}\text{-a.s.}
\end{align*}
Passing to the limit along this sequence in \eqref{eq:dissipation_viscous}, we obtain
$\mathbb P$-a.s.
\begin{align*}
 \limsup_{\kappa \rightarrow 0}
 \kappa\int_0^T\|\nabla\theta_t^\kappa\|_{L^2_x}^2 \dd t
 &\geq\frac12\left(\|\theta_0\|_H^2-\|\theta_{T}\|_H^2\right)>0,
\end{align*}
where the strict inequality follows from \eqref{eq:a.s.dissipation} at time $T$.
This proves \eqref{eq:a.s.dissipation_ade}.
\end{proof}

\subsection{Path-by-path non-uniqueness} \label{ssec:path-by-path}
We now regard the transport equation \eqref{eq:TE} as a deterministic PDE after fixing a realization of the velocity.
As discussed in \autoref{ssec:dissipation_nonuni}, uniqueness in this setting is a stronger concept than pathwise uniqueness and, indeed, we are going to show the existence of a nontrivial distributional solution with zero initial datum.

\begin{proof}[Proof of \autoref{thm:path-by-path}]

\emph{Step 1. Preparation.}
Choose a continuous, non-constant $\psi\in H$ and set $\bar u_r:=-u_{T-r}$ for $r\in[0,T]$. By reversibility and symmetry of the stationary OU processes, the coefficients of $\bar u$ form a family of independent stationary OU processes with the same parameters as those of $u$, driven by a family of independent Brownian motions with respect to the augmented natural filtration generated by the reversed OU coefficients. 
Therefore, we can apply \autoref{thm:well-posedness} on this filtered probability space. Let $\eta$ be the solution of
\begin{align*}
    \partial_r\eta_r+\bar u_r\cdot\nabla\eta_r=0,  \qquad \eta_0=\psi.
\end{align*}
and define $\psi_t:=\eta_{T-t}$. Time reversal of the distributional formulation shows that $\psi_t$ solves, in the distributional sense, \eqref{eq:TE} with velocity $u$ and terminal condition $\psi_T=\psi\neq 0$. Moreover it satisfies $\| \psi \|_{L^\infty_{\omega,t}H} \leq \|\psi\|_H< \infty$, and $\| \psi \|_{L^2_{\omega,t}V}< \infty$ with $V = \dot{H}^\beta_x$ as in the statement of \autoref{thm:well-posedness}.
By \autoref{thm:diss}, and more specifically \eqref{eq:a.s.dissipation}, it holds $\| \psi_s\|_H < \|\psi\|_H$ $\PP$-a.s. 

Fix a deterministic time $s \in (0,T)$ such that $\EE\left[ \|\psi_s\|^2_V\right]<\infty$, and let us consider the solution map $S^{u,s}:[s,T] \times H \to L^\infty_\omega H$ associated with $\eqref{eq:TE}$ on the time interval $[s,T]$ given by \autoref{thm:well-posedness} and \autoref{rmk:deterministic_shift}.
By \autoref{lem:pathwise.contraction} we can consider its pathwise realization $\widehat S^{u,s}:\Omega\times [s,T] \times H \to H$. To simplify notation we denote
\begin{align}
    S^u_{s,t} (\omega,f) := \widehat S^{u,s}(\omega,t,f).
\end{align}
Then, given $\psi_s$ as above, we define
\begin{align}
    \phi_t(\omega) :=  S^u_{s,t}(\omega,\psi_s(\omega)),
    \quad \omega \in \Omega,
    \quad t \in [s,T].
\end{align}
Notice that $\psi_s$ is not a priori $\mathcal{F}_s$-measurable, but the map $S^u_{s,t} \psi_s$ can still be defined $\omega$-wise using the pathwise realization of the solution map $S^u$, and is $\mathcal{F}$-measurable since $S^u_{s,t}$ is $\mathcal{F} \otimes \mathcal{B}(H)$-measurable and $\psi_s \in L^\infty_\omega H$. Observe that \eqref{eq:hat.Sf.weak.cont} gives
\begin{align}
    \phi_\cdot(\omega)\in C_w([s,T];H), \quad \PP \mbox{-a.s.}
\end{align}
\smallskip
\noindent\emph{Step 2. Pathwise $\dot{H}^{\beta_*}_x$ regularization.}
Next, we want to say that $\phi$ is $\PP$-a.s. a solution of the deterministic transport equation \eqref{eq:deterministic.TE} on the time interval $[s,T]$. Since a priori we don't know that the duality between $u(\omega)$ and $C_w([s,T];H)$ is well-defined, in order to define the product in \eqref{eq:deterministic.TE} we show first that $\PP$-a.s. $S^u_{s,\cdot}(\omega,f) \in L^2([s,T];\dot{H}^{\beta_*})$ for some $\beta_*>-\gamma$ and every $f \in V$, uniformly in $\| f \|_V$.

To do this, let $\{e_k\}_{k \in \Z^d_0}$ be a complete orthonormal system of $H$ made of eigenfunctions of the Laplacian, with $\Delta e_k = -|k|^2e_k$, and fix 
\begin{align}
    0<\beta_* < \min\{\beta,\frac{2}{d}\beta^2\},
    \quad \beta_*+\gamma>0,
    \quad m:=\frac{\beta^2}{\beta_*} > \frac{d}{2}.
\end{align}
By \eqref{eq:apriori_bounds.reg} applied on the time interval $[s,T]$, there is an implicit constant such that uniformly in  $f \in H$ it holds
\begin{align}
 \int_s^T \EE \left[\|S_{s,t}^u (\cdot,f)\|_V^2\right] \dd t
 \lesssim \|f\|_H^2.  
\end{align}
Then the random variable
\begin{align}
   K(\omega) := \left( \sum_{k \in \Z^d_0} |k|^{-2m} \| S_{s,\cdot}^u (\omega,e_k)\|_{L^2([s,T];V)}^2 \right)^{1/2}  
\end{align}
satisfies $\EE [K^2] < \infty$ and, by Cauchy-Schwarz, $\PP$-a.s.
\begin{align}
    \| S_{s,\cdot}^u (\omega,f)\|_{L^2([s,T];V)}
    =
    \left\| \sum_{k \in \Z^d_0} \langle f,e_k \rangle S_{s,\cdot}^u (\omega,e_k)\right\|_{L^2([s,T];V)}
    \leq K(\omega) \|f\|_{\dot{H}^m_x},
    \quad \forall f \in \dot{H}^m_x.
\end{align}
By interpolation between the line above and \eqref{eq:hat.Sf.contraction.as} with interpolation parameter $\beta_*/\beta \in (0,1)$ we get
\begin{align} \label{eq:bound.restart.s}
  \| S_{s,\cdot}^u (\omega,f)\|_{L^2([s,T];\dot{H}^{\beta_*}_x)}
  \lesssim
  K^{\beta_*/\beta}(\omega) \|f \|_{V},
  \quad \forall f \in V.
\end{align}
\smallskip
\noindent\emph{Step 3. End of the proof.}
    By \eqref{eq:hat.Sf.contraction.as} and the corresponding bound on $\psi$, the map $\phi$ satisfies $\| \phi \|_{L^\infty_\omega L^\infty([s,T],H)} $ $\leq \| \psi \|_H< \infty$; moreover, by \eqref{eq:bound.restart.s} we have $\| \phi \|_{L^2([s,T];\dot{H}^{\beta_*}_x)} \lesssim K^{\beta_*/\beta} \|\psi_s\|_V < \infty$, $\PP$-a.s.
Next we claim that $\phi$ is almost surely a distributional solution of \eqref{eq:TE} on the time interval $[s,T]$. 

Take the complete orthonormal system $\{e_k\}_{k \in \Z^d_0}$ as above and observe that, for every fixed $t \in [s,T]$ and $e_k$ the random variable $S^u_{s,t}(\cdot,e_k)$ coincides $\PP$-a.s. with the unique solution of \eqref{eq:TE} given by \autoref{thm:well-posedness} starting from $e_k$ at time $s$. By countable intersection and weak continuity of trajectories, there is a full probability set $\Omega_0$ on which the path $t \mapsto  S^u_{s,t}(\omega,e_k)$ is a weak solution of \eqref{eq:deterministic.TE}, namely for every smooth test function $\chi$ and time $t \in [s,T]$ it holds
\begin{align} \label{eq:test.function.TE}
    \langle S^u_{s,t}(\omega,e_k)-e_k, \chi \rangle
    =
    \int_s^t \langle S^u_{s,r}(\omega,e_k) u_r(\omega) , \nabla \chi \rangle \dd r.
\end{align}

Let $\Pi_n$ be the Fourier projector onto Fourier modes with wavenumber $|k| \leq n$, and denote 
\begin{align}
    \phi^n_t(\omega) = S^u_{s,t}(\omega,\Pi_n \psi_s(\omega))
    = \sum_{|k| \leq n} \langle \psi_s(\omega),e_k\rangle S^u_{s,t}(\omega,e_k).
\end{align}
Since the coefficient $\langle \psi_s(\omega),e_k\rangle$ in each summand above is independent of $t$, linearity and \eqref{eq:test.function.TE} give 
\begin{align} \label{eq:test.function.TE.summed}
    \langle \phi^n_t(\omega)-\Pi_n \psi_s(\omega), \chi \rangle
    =
    \int_s^t \langle \phi^n_r(\omega) u_r(\omega) , \nabla \chi \rangle \dd r.
\end{align}
Moreover, by \eqref{eq:hat.Sf.contraction.as} and \eqref{eq:bound.restart.s} we have for every $\omega \in \Omega_0$ that 
\begin{align}
   \sup_{t \in [s,T]} \| \phi^n_t-\phi_t\|_H + \| \phi^n-\phi\|_{L^2([s,T];\dot{H}^{\beta_*}_x)} \to 0, \quad
   \PP \mbox{-a.s.},
\end{align}
which allows us to pass to the limit in \eqref{eq:test.function.TE.summed} and obtain that $\phi_t(\omega)$ solves \eqref{eq:TE} for $\PP$-almost every $\omega \in \Omega$.

To conclude, the random function
\begin{align}
    f_t := \begin{cases}
        0, &\mbox{if } t \in [0,s];
        \\
       \displaystyle \frac{\psi_t-\phi_t}{1+(1+K^{\beta_*/\beta})\|\psi_s\|_V}, &\mbox{if } t \in [s,T],
    \end{cases}
\end{align}
solves \eqref{eq:deterministic.TE} and satisfies
\begin{align}
    \| f \|_{L^\infty_{\omega,t}H} < \infty,
    \quad
    \|f\|_{L^2_{\omega,t} \dot{H}^{\beta_*}_x} < \infty.
\end{align}
Moreover, $f$ has weakly continuous $H$-valued paths since both $\psi$ and $\phi$ are weakly continuous on $[s,T]$ and their values agree at $s$.
Finally, $\PP \{f_T \neq 0 \} =1$ since
\begin{align}
    \| f_T\|_H 
    \geq 
    \frac{\|\psi\|_H-\|S^u_{s,T} (\cdot,\psi_s)\|_H}{1+(1+K^{\beta_*/\beta})\|\psi_s\|_V}
    \geq
    \frac{\|\psi\|_H-\| \psi_s\|_H}{1+(1+K^{\beta_*/\beta})\|\psi_s\|_V} >0,
    \quad
    \PP \mbox{-a.s.}
\end{align}
\end{proof}

In the same spirit of previous \autoref{rmk:orthonormal.family.dissipation} and \autoref{thm:abstract-diss}, let us isolate the key properties used in the proof of \autoref{thm:path-by-path}. For simplicity, let us restrict ourselves to random solution maps associated with the equation \eqref{eq:TE}, for our particular choice of stationary and spatially homogeneous velocity field $u$.

Our previous \autoref{thm:abstract-diss} gives sufficient conditions for which anomalous regularization implies anomalous dissipation. Therefore, it motivates the following: 
\begin{definition}
    We say that \eqref{eq:TE} admits an \emph{anomalous solution theory in $V$} if $V$ is a separable Hilbert space compactly embedded in $H$, \eqref{eq:TE} admits strong existence and pathwise uniqueness in $\mathcal{X}_V$ for every $\theta_0 \in H$,  and the associated solution map $S:[0,T] \times L^2_x \to L^\infty_\omega L^2_x$ satisfies the assumptions of \autoref{thm:abstract-diss}, with the same space $V$.
\end{definition}
With this definition, an abstract version of \autoref{thm:path-by-path} reads as follows, with identical proof:
\begin{theorem} \label{thm:abstract-path-by-path}
Let $\gamma$ denote the spatial H\"older regularity of the velocity field $u$, given by \eqref{eq:regularity.u}, and suppose that \eqref{eq:TE} admits an anomalous solution theory in $\dot{H}^\beta_x $, with $\beta>0$ satisfying $\beta+\gamma>0$ and $2\beta^2/d+\gamma >0$.
Then the conclusions of \autoref{thm:path-by-path} hold true.
\end{theorem}

 \section{$n$-point motions, separation and ODE non-uniqueness}\label{sec:proofs_particles} 
 
This section is divided into two parts.
In \autoref{ssec:particle.separation}, we establish quantitative separation estimates for the particles solving \eqref{eq:particle.SDE}, proving \autoref{thm:particle.separation}.
In \autoref{ssec:ode.nonunuq}, we identify the unique limit of the joint laws of the velocity and $n$ particle trajectories as $\kappa\downarrow0$, and deduce non-uniqueness of solutions to \eqref{eq:particle.ODE}, proving \autoref{thm:particle.diffuse.limits}.

Before moving to the proofs, we introduce the particle transition operators and their relation to the scalar equation \eqref{eq:ADE}. These facts will be used in both proofs below.

Fix $t>0$, $\kappa\in(0,1)$, and a deterministic divergence-free velocity $v\in C([0,t]\times\TT^d;\mathbb R^d)$. For $r\in[0,t],\ s\in [r,t]$ and $x\in\TT^d$, let $X_{r,s}^{v,\kappa,x}$ solve 
\begin{align}\label{eq:deterministic_diffusion}
    \begin{cases}
 \mathrm dX_{r,s}^{v,\kappa,x}
 =v(s,X_{r,s}^{v,\kappa,x})\,\mathrm ds+\sqrt{2\kappa}\,\mathrm dB_s,\\
 X_{r,r}^{v,\kappa,x}=x,
 \end{cases}
\end{align}
where $B$ is a standard $d$-dimensional Brownian motion. Since $v$ is bounded, strong existence and pathwise uniqueness for \eqref{eq:deterministic_diffusion} hold by \cite[Theorem 1]{Veretennikov1981}. 
Uniqueness in law then follows from the Yamada-Watanabe theorem.
For $f\in C^\infty_x$ and $r,s $ satisfying $0\leq r\leq s\leq t$, define 
\begin{align}\label{eq:semigroup_particles}
    P_{r,s}^{v,\kappa}f(x):=\EE\left[f(X_{r,s}^{v,\kappa,x})\right].
\end{align}
Finally, denoting  
\begin{align*}
\bar{v}(s,x):=-v(t-s,x),
\quad
 s\in [0,t], 
\end{align*}
we obtain  
\begin{equation}\label{eq:particle.operator.reversal}
 P_{0,t}^{v,\kappa}f=S_t^{\kappa, \bar v}f,\qquad \|P_{0,t}^{v,\kappa}f\|_{L^2_x}\leq\|f\|_{L^2_x},
\end{equation}
where $S^{\kappa,v}$ is the solution operator of \eqref{eq:ADE}, with velocity $v$ and initial time zero.
\autoref{lem:linear_positive_ext} and \autoref{lem:AD} allow us to apply \autoref{lem:pathwise.contraction} to the solution maps of \eqref{eq:TE} and \eqref{eq:ADE} with initial time zero. With a slight abuse of notation, we denote the corresponding
pathwise realizations by $S_t$ and $S_t^\kappa$, respectively.
\subsection{Particle separation}
\label{ssec:particle.separation}
As discussed in \autoref{ssec:particles_main_results}, we consider two particles $X^{\kappa,1,x},\ X^{\kappa,2,x}$ solving \eqref{eq:particle.SDE} driven by two independent Brownian motions that are jointly independent of $u,$ and starting from the same point. Combining \autoref{pro:abstract_diss} and \eqref{eq:particle.operator.reversal}, we translate the anomalous regularization estimates for $\theta^\kappa$ into a quantitative form of separation for $X^{\kappa,1,x},\ X^{\kappa,2,x}$, uniformly in the molecular diffusivity.

\begin{proof}[Proof of \autoref{thm:particle.separation}]
We first estimate a weighted average of scalar energies by \autoref{pro:abstract_diss}.
We then use this estimate to study the separation of the particles in \eqref{eq:particle.SDE}.

\smallskip
\noindent\emph{Step 1. A weighted dissipation estimate.}
This step closely resembles Step 1 in the proof of \autoref{thm:diss}. In particular, we introduce a weighted analogue of the averaged scalar energy estimated in \eqref{eq:bound.ej}, adapted to the Fej\'er weights used to estimate the dispersion of particles.

Let $\beta \in (0,1-\alpha)$, $\kappa \in (0,1)$ be fixed and let $c_k, s_k$ be as in \eqref{eq:fourier_modes}, so that the family $\{(2\pi)^{-d/2},c_k,s_k:k\in\ZZ^d_+\}$ is an orthonormal basis of $L^2_x$.
For any integer $K\geq1$, we set 
\begin{gather} \label{eq:defi.H_K}
 \Z^d_{K,+}:=\{k\in\ZZ^d_+:|k|_{\infty}\leq K\},\qquad H_K:=\operatorname{span}\{c_k,s_k:k\in \Z^d_{K,+} \}.
 \end{gather}
Next, we introduce the weights  
\begin{gather} 
 a_{K,k}:=\prod_{j=1}^d\left(1-\frac{|k_j|}{K+1}\right),
 \quad
 k \in \Z^d_{K,+},
\end{gather}
and the renormalization constant
\begin{align*}
    M_K:=1+2\sum_{k\in\Z^d_{K,+}}a_{K,k}
    \label{eq:weight_fejer}.
\end{align*}
We note that the value of $M_K$ can be explicitly computed since, expanding the definition, it holds
\begin{align}
    M_K&=\sum_{k_1=-K}^K\dots \sum_{k_d=-K}^K\prod_{j=1}^d \left(1-\frac{|k_j|}{K+1}\right)\\ & =\prod_{j=1}^d \sum_{k_j=-K}^K \left(1-\frac{|k_j|}{K+1}\right)=\left(\sum_{n=-K}^K \left(1-\frac{|n|}{K+1}\right)\right)^d=(K+1)^d.
    \label{eq:M_K=(K+1)d}
\end{align}
Finally, define 
\begin{align*}
 I_K(t):=\frac1{M_K}\left(
 \frac{1}{(2\pi)^d}\EE\left[\|S_t^{\kappa}1\|_{L^2_x}^2\right]+\sum_{k\in\Z^d_{K,+}}a_{K,k}
   \left(\EE\left[\|S_t^{\kappa}c_k\|_{L^2_x}^2\right]
        +\EE\left[\|S_t^{\kappa}s_k\|_{L^2_x}^2\right]\right)\right).
\end{align*}
Similarly to Step 1 in the proof of \autoref{thm:diss}, for $R \geq 1$ we denote by $\Pi_R:L^2_x\rightarrow L^2_x$ the orthogonal projection on the space $\operatorname{span}\{1\}\oplus H_{\lfloor R^{1/(2\beta)}\rfloor}$, defined as in \eqref{eq:defi.H_K} above, and we observe that $\Pi_R$ satisfies \eqref{eq:projector.smallness} with $V={H}^\beta_x$.
Moreover, thanks to \eqref{eq:particle.regularization} and \autoref{lem:pathwise.contraction}, $S^{\kappa}_t$ satisfies the assumptions of \autoref{pro:abstract_diss}; therefore
\begin{equation}\label{eq:particle.fejer.trace} 
 I_K(t)
 \lesssim\frac{R^{d/(2\beta)}}{M_K}
       +\frac{1+t}{tR}
\lesssim \left(\frac{1+t}{t}\right)^{\frac{d}{d+2\beta}}
 (K+1)^{-\frac{2d\beta}{d+2\beta}},
\end{equation}
where the second inequality is obtained by recalling \eqref{eq:M_K=(K+1)d} and optimizing with respect to $R$.

\smallskip
\noindent\emph{Step 2. Representation formulae.}
Fix $t>0$ and $\kappa\in(0,1)$. Given $f\in L^2_x$, the solution map $v\mapsto S_t^{\kappa,v}f$ is Borel measurable.
Consequently, since the Brownian motions in \eqref{eq:particle.SDE} are independent of $u$, \eqref{eq:semigroup_particles} gives
\begin{align}\label{eq:representation_formula}
    P_{0,t}^{u,\kappa}f(x)
 =\EE\left[f(X_t^{\kappa,j,x})\mid u\right],\qquad\text{for } j\in\{1,2\}.
\end{align}
Also, setting $\bar u(s,x):=-u(t-s,x)$, \autoref{rmk:signed.reversal} and \eqref{eq:particle.operator.reversal} imply
\begin{align}\label{eq:forward_op}
     P_{0,t}^{u,\kappa}f
 =S_t^{\kappa,\bar u}f
 \stackrel{\mathrm{Law}}{=}S_t^\kappa f,
 \quad\text{in }L^2_x.
\end{align}
Therefore we have $\EE\left[\|P_{0,t}^{u,\kappa}f\|_{L^2_x}^2\right]
 =\EE\left[\|S_t^\kappa f\|_{L^2_x}^2\right].$
Applying this identity to $f$ equal to $1,c_k,s_k$, and recalling the definition of $I_K(t)$, yields the alternative representation
\begin{align}\label{eq:particle.forward.trace}
I_K(t)= \frac1{M_K}\left(
 \frac{1}{(2\pi)^d}\EE\left[\|P_{0,t}^{u,\kappa}1\|_{L^2_x}^2\right]+\sum_{k\in\ZZ^d_{K,+}}a_{K,k}
   \left(\EE\left[\|P_{0,t}^{u,\kappa}c_k\|_{L^2_x}^2\right]
        +\EE\left[\|P_{0,t}^{u,\kappa}s_k\|_{L^2_x}^2\right]\right)\right).
\end{align}
 
\smallskip
\noindent\emph{Step 3. From the weighted dissipation to separation probabilities.}
We next use the representation formulae from Step 2 to express $I_K(t)$ as the expectation of a nonnegative function of the difference between the two particles.
Define the normalized product Fej\'er polynomial \cite[Chapter I.2.5]{katznelson1968introduction}
\begin{align}\label{eq:particle.fejer.polynomial}
 \Phi_K(z)
 &:=\frac1{M_K}\left(1+2\sum_{k\in\ZZ^d_{K,+}}a_{K,k}\cos(k\cdot z)\right)
 =\prod_{j=1}^d\left(\frac{\sin((K+1)z_j/2)}{(K+1)\sin(z_j/2)}\right)^2.
\end{align}
Since $K$ is an integer, we have $|\sin\left((K+1)a\right)|\leq (K+1)|\sin(a)|$ for each $a\in \R$. Consequently, $0\leq\Phi_K\leq 1$. We also have
\begin{equation}\label{eq:particle.fejer.lower}
 \Phi_K(z)\geq (\sin1)^{2d} \quad\text{if}\quad \operatorname{dist}(z,0)\leq\frac2{K+1}.
\end{equation}
Indeed, the condition on the distance from the origin implies $(K+1)|z_j|/2\leq1$. Combining this with the elementary inequalities $\sin a/a \geq \sin1$ for $0<a \leq 1$ and $|\sin b|\leq|b|$, we can bound each ratio from below by $\sin1$.

Moreover, recalling the elementary relation 
\begin{align}\label{eq:elementary_rel_cos}
    2\cos(k\cdot(y-z))=(2\pi)^d \left(c_k(y)c_k(z)+s_k(y)s_k(z)\right)
\end{align}
and using \eqref{eq:representation_formula} and that $X_t^{\kappa,1,x},X_t^{\kappa,2,x}$ are independent and identically distributed conditionally on $u$,  we obtain
\begin{align*}
 \EE\left[\Phi_K
       (X_t^{\kappa,1,x}-X_t^{\kappa,2,x})\right]=\frac1{M_K}\left(
 1+(2\pi)^d\sum_{k\in\ZZ^d_{K,+}}a_{K,k}
 \EE\left[(P_{0,t}^{u,\kappa}c_k(x))^2+(P_{0,t}^{u,\kappa}s_k(x))^2\right]\right).
\end{align*}
The translated processes $X_t^{\kappa,j,x}-x$, $j=1,2$, solve \eqref{eq:particle.SDE} starting from $0$, with velocity $\tau_xu$ and the same Brownian motions.
By \autoref{lem:u.homogeneous} and independence of $(B^1,B^2)$ from $u$, the triples $(\tau_xu,B^1,B^2)$ and $(u,B^1,B^2)$ have the same law.
Uniqueness of the conditional joint particle law therefore gives that $\EE\left[\Phi_K(X_t^{\kappa,1,x}-X_t^{\kappa,2,x})\right]$ is independent of $x \in \TT^d$. 
Consequently, averaging over $\TT^d$ and recalling \eqref{eq:particle.forward.trace} and \eqref{eq:particle.fejer.trace}, we obtain
\begin{align}\label{eq:particle.forward.fejer}
\EE\left[\Phi_K
       (X_t^{\kappa,1,x}-X_t^{\kappa,2,x})\right]
 &=
       \fint_{\TT^d}\EE\left[\Phi_K
       (X_t^{\kappa,1,y}-X_t^{\kappa,2,y})\right] \dd y\notag\\
 &=\frac1{M_K}\left(
 1+\sum_{k\in\ZZ^d_{K,+}}a_{K,k}
 \left(
 \EE\left[\|P_{0,t}^{u,\kappa}c_k\|_{L^2_x}^2\right]
 +\EE\left[\|P_{0,t}^{u,\kappa}s_k\|_{L^2_x}^2\right]
 \right)\right)\notag\\
 &=I_K(t)
 \lesssim \left(\frac{1+t}{t}\right)^{\frac d{d+2\beta}}(K+1)^{-\frac{2d\beta}{d+2\beta}}.
\end{align}

We are now ready to show \eqref{eq:particle.smallball}. For $r\in(0,1]$, choose an integer $K:=\lfloor r^{-1}\rfloor\geq1$, so that $(K+1)r\leq2$ and $(K+1)^{-1}\leq r$.
By nonnegativity of $\Phi_K$ and \eqref{eq:particle.fejer.lower}, the bound \eqref{eq:particle.forward.fejer} above implies \begin{align}
 \PP\left(
 \operatorname{dist}
 (X_t^{\kappa,1,x},X_t^{\kappa,2,x})\leq r
 \right)&\leq (\sin1)^{-2d} \EE\left[\Phi_K
       (X_t^{\kappa,1,x}-X_t^{\kappa,2,x})\right]\\
 &\lesssim  \left(\frac{1+t}{t}\right)^{\frac d{d+2\beta}} r^{\frac{2d\beta}{d+2\beta}},
\end{align}
uniformly in $x\in\TT^d$ and $\kappa\in(0,1)$.
This proves \eqref{eq:particle.smallball}.

\smallskip
\noindent\emph{Step 4. Mean-square separation.}
Fix $c_*\in (0,1]$ such that $Cc_*^{\frac{2d\beta}{d+2\beta}}\leq\frac12$, where $C$ is the hidden constant in \eqref{eq:particle.smallball}, and denote
\begin{align*}
    r_t:=c_*\left(\frac{t}{1+t}\right)^{1/(2\beta)}\in(0,1].
\end{align*}
Hence, \eqref{eq:particle.smallball} implies
\begin{align*}
     \PP\left(\operatorname{dist}(X_t^{\kappa,1,x},X_t^{\kappa,2,x})>r_t\right)\geq\frac12.
\end{align*}
Consequently, Markov's inequality gives
\begin{align*}
 \EE\left[\operatorname{dist}(X_t^{\kappa,1,x},X_t^{\kappa,2,x})^2\right]&\geq r_t^2
 \PP\left(\operatorname{dist}(X_t^{\kappa,1,x},X_t^{\kappa,2,x})>r_t\right)\\
 &\geq\frac{c_*^2}{2}\left(\frac{t}{1+t}\right)^{1/\beta}.
\end{align*}
Since this bound is uniform in $x$ and $\kappa$, it proves \eqref{eq:particle.dispersion}.
\end{proof}

\subsection{ODE non-uniqueness}
\label{ssec:ode.nonunuq}
In this section we study the vanishing molecular diffusivity limit of \eqref{eq:particle.SDE}. We first characterize in \autoref{lem:particle.joint.limits} the joint limit of the velocity and any finite number of particles. This defines a family of particle laws for \eqref{eq:particle.ODE}, providing an analogue of the $n$-point motions associated with the stochastic flows of kernels studied in \cite{LeJRai2004}. We then use this result to prove \autoref{thm:particle.diffuse.limits}.

The proof of \autoref{lem:particle.joint.limits} relies on transferring the strong convergence of the viscous solution maps, cf. \autoref{prop:strong_existence}, to the transition operators of \eqref{eq:particle.SDE} acting on general data $f\in L^2_{\omega,x}$, without requiring $f$ to be $\mathcal F_0$-measurable.

Therefore, we first need to explain how these operators act on $L^2_{\omega,x}$. To this end, we fix $0\leq s<t$ and $\kappa\in(0,1)$. By \eqref{eq:semigroup_particles} and stationarity of Brownian increments, for every divergence-free velocity $v\in\mathscr U$ and $f\in C^{\infty}_x$, we have
\begin{align*}
P_{s,t}^{v,\kappa}f(x):=\EE\left[f(X_{s,t}^{v,\kappa,x})\right]=\EE\left[f(X_{0,t-s}^{v(s+\cdot),\kappa,x})\right]=P_{0,t-s}^{v(s+\cdot),\kappa}f(x).
\end{align*}
Moreover, \eqref{eq:particle.operator.reversal} gives $\|P_{s,t}^{v,\kappa}f\|_{L^2_x}\leq\|f\|_{L^2_x}.$
Thus these operators extend uniquely to non-expanding maps on $L^2_x$. Additionally, given $f\in L^2_x$, the solution map $v\mapsto S_{t-s}^{\kappa,v}f$ is Borel measurable. Consequently, \eqref{eq:particle.operator.reversal} implies that $v\mapsto P_{s,t}^{v,\kappa}f$ is Borel measurable with values in $L^2_x$. We can therefore evaluate this map at $v=u$ and, since the Brownian motions in \eqref{eq:particle.SDE} are independent of $u$, for $f\in L^2_x$ we obtain the representation
\begin{align}\label{eq:representation_particle}
 \qquad P_{s,t}^{u,\kappa}f(x)=\EE\left[f(X_{s,t}^{u,\kappa,x})\mid u\right]=\EE\left[f(X_{0,t-s}^{u(s+\cdot),\kappa,x})\mid u\right]=P_{0,t-s}^{u(s+\cdot),\kappa}f(x)\quad \text{as elements of }L^2_{\omega,x}
\end{align}
and 
\begin{align}\label{eq:dissipation_particle}
 \|P_{s,t}^{u,\kappa}f\|_{L^2_x}&\leq\|f\|_{L^2_x}\quad\PP\text{-a.s.}
\end{align}
Next, we extend this definition to simple random variables $f=\sum_{j=1}^J\one_{A_j}f_j$, where the measurable sets $A_j$ are disjoint and $f_j\in L^2_x$, and set
\begin{align*}
 P_{s,t}^{u,\kappa}f &:=\sum_{j=1}^J\one_{A_j}P_{s,t}^{u,\kappa}f_j
 =\sum_{j=1}^J\one_{A_j}P_{0,t-s}^{u(s+\cdot),\kappa}f_j=:P_{0,t-s}^{u(s+\cdot),\kappa}f.
\end{align*}
Then, equation \eqref{eq:dissipation_particle} implies
\begin{align}\label{eq:eq_non_expansion_transiction}
 \|P_{s,t}^{u,\kappa}f\|_{L^2_{\omega,x}}^2&=\sum_{j=1}^J
   \EE\left[\one_{A_j}
       \|P_{s,t}^{u,\kappa}f_j\|_{L^2_x}^2\right] \leq\sum_{j=1}^J\PP(A_j)\|f_j\|_{L^2_x}^2
=\|f\|_{L^2_{\omega,x}}^2.
\end{align}
Therefore, since simple random variables are dense in $L^2_{\omega,x}$, the definition above extends to a non-expanding map on $L^2_{\omega,x}$ by density. We can now show the convergence of the transition operators.

\begin{lemma}\label{lem:scalar.shifted.convergence}
Under the assumptions of \autoref{thm:particle.diffuse.limits}, for every $0\leq s<t$ and every $f\in L^2_{\omega,x}$,
\begin{align}\label{eq:convergence_time_shift}
 \lim_{\kappa, \kappa'\rightarrow 0}
 \|P_{s,t}^{u,\kappa'}f-P_{s,t}^{u,\kappa}f\|_{L^2_{\omega,x}}=0.
\end{align}
\end{lemma}
\begin{proof}
We first consider $f\in L^2_x$ and deduce \eqref{eq:convergence_time_shift} from \eqref{eq:scalar.uniform.time} and \eqref{eq:particle.operator.reversal}. By \eqref{eq:scalar.uniform.time}, for every $t\geq 0$ it holds
\begin{align*}
    \lim_{\kappa\rightarrow 0}\|S_{t}^{\kappa}f-S_{t} f\|_{L^2_{\omega,x}}=0
\end{align*}
for every $f\in L^2_x$ and, in particular, it holds
\begin{equation}\label{eq:particle.scalar.good.times}
 \lim_{\kappa,\kappa'\to 0}
 \|S_{t}^{\kappa}f-S_{t}^{\kappa'}f\|_{L^2_{\omega,x}}=0.
\end{equation}
Now fix $0\leq s<t$ and define
\begin{align*}
 \bar u(r,x):=-u(t-s-r,x),\quad r\in[0,t-s].
\end{align*}
By stationarity, $u(s+\cdot)$ and $u$ have the same law on $[0,t-s]$. Moreover, \autoref{rmk:signed.reversal} implies that also $\bar u$ and $u$ have the same law on this interval. Thus, from \eqref{eq:representation_particle} and \eqref{eq:particle.operator.reversal}, we obtain
\begin{align*}
 \left\|P_{s,t}^{u,\kappa}f-P_{s,t}^{u,\kappa'}f\right\|_{L^2_{\omega,x}}^2&=\EE\left[\left\|P_{0,t-s}^{u(s+\cdot),\kappa}f
          -P_{0,t-s}^{u(s+\cdot),\kappa'}f\right\|_{L^2_x}^2\right]\\
 &=\EE\left[\left\|P_{0,t-s}^{u,\kappa}f
          -P_{0,t-s}^{u,\kappa'}f\right\|_{L^2_x}^2\right]\\
 &=\EE\left[\left\|S_{t-s}^{\kappa,\bar u}f
        -S_{t-s}^{\kappa',\bar u}f\right\|_{L^2_x}^2\right]=\left\|S_{t-s}^{\kappa,u}f-S_{t-s}^{\kappa',u}f\right\|_{L^2_{\omega,x}}^2.
\end{align*}
The equalities above and \eqref{eq:particle.scalar.good.times} yield \eqref{eq:convergence_time_shift} for $f\in L^2_x$.
To finally prove \eqref{eq:convergence_time_shift}, fix $0\leq s<t$ and consider first the case in which $f$ is a simple random variable $f=\sum_{k=1}^K\one_{A_k}f_k$, where the sets $A_k\in\mathcal F$ are disjoint and $f_k\in L^2_x$. Linearity and the convergence for deterministic data yield
\begin{align*}
 &\left\|P_{s,t}^{u,\kappa}f-P_{s,t}^{u,\kappa'}f\right\|_{L^2_{\omega,x}}^2\leq
 \sum_{k=1}^K
 \left\|P_{s,t}^{u,\kappa}f_k-P_{s,t}^{u,\kappa'}f_k\right\|_{L^2_{\omega,x}}^2\rightarrow0.
\end{align*}
Since both transition operators are non-expanding on $L^2_{\omega,x}$ by \eqref{eq:eq_non_expansion_transiction}, and simple random variables are dense in $L^2_{\omega,x}$, the convergence extends to every $f\in L^2_{\omega,x}$, concluding the proof.
\end{proof}
We now use the convergence in \autoref{lem:scalar.shifted.convergence} to identify the joint vanishing-diffusivity limit of the velocity and the $n$-point motion $(X^{\kappa,1,x_1},\dots,X^{\kappa,n,x_n})$, whose components solve \eqref{eq:particle.SDE} starting from $x_1,\dots,x_n\in\TT^d$, respectively, and are driven by mutually independent $d$-dimensional Brownian motions $B^1,\dots,B^n$, independent of $u$.
\begin{proposition}\label{lem:particle.joint.limits}
Under the assumptions of \autoref{thm:particle.diffuse.limits}, there exists a family of probability measures $\{\mathsf Q^x:x\in\TT^d\}\subset\mathrm{Prob}(\mathscr U\times\mathscr C)$ with disintegrations
\begin{align}\label{eq:disintegration}
 \mathsf Q^x(\mathrm{d} v,\mathrm{d} X)
 =\mathsf P_u(\mathrm{d} v)\,\mathsf Q_v^x(\mathrm{d} X),
\end{align}
such that for every $x\in\TT^d$, the measure $\mathsf Q_v^x$ is supported on solutions of \eqref{eq:particle.ODE} with velocity $v$ and initial point $x$, for $\mathsf P_u$-almost every $v$.
Moreover, for every $n\geq1$ and $x_1,\ldots,x_n\in\TT^d$,
\begin{align}\label{eq:particle.joint.limit}
 \operatorname{Law}\bigl(u,X^{\kappa,1,x_1},\ldots,X^{\kappa,n,x_n}\bigr)
 \rightarrow
 \mathsf P_u(\mathrm{d} v)\prod_{i=1}^n\mathsf Q_v^{x_i}(\mathrm{d} X^i)\quad\text{as $\kappa\downarrow0$ in $\mathrm{Prob}(\mathscr U\times\mathscr C^n)$}.
\end{align}
\end{proposition}

\begin{proof}
Fix $n\geq1$ and $x_1,\ldots,x_n\in\TT^d$. We first prove tightness and identify the support of every limit. We then apply \autoref{lem:scalar.shifted.convergence} to identify the limit laws considering first the case $n=1$.

\smallskip
\noindent\emph{Step 1. Compactness of particles.}
For every finite $T$, $0\leq s\leq t\leq T$ and $j\in \{1,\dots, n\}$, we have the bound
\begin{align*}
    \operatorname{dist}(X_t^{\kappa,j,x_j},X_s^{\kappa,j,x_j})  \leq \|u\|_{C([0,T]\times\TT^d)}|t-s|+\sqrt{2\kappa}|B_t^j-B_s^j|.
\end{align*}
By the Arzel\`a-Ascoli theorem and standard arguments, the inequality above and \autoref{prop:regularity.u} imply tightness of the particle laws on each finite time interval.
Since the law of $u$ is independent of $\kappa$, a diagonal argument gives tightness of the joint laws of $(u,X^{\kappa,1,x_1},\dots, X^{\kappa,n,x_n})$ in $\mathscr U\times\mathscr C^n$.

Arguing as in \cite[Proposition 11]{delarue2014transition}, it follows that every subsequential limit, as $\kappa \downarrow 0$, of $\mathrm{Law}(u,X^{\kappa,1,x_1},\dots, X^{\kappa,n,x_n})$ is supported on tuples $(v,X^1,\dots, X^n)$ for which $X^j,\ j\in \{1,\dots,n\}$ solves \eqref{eq:particle.ODE} with velocity $v$ and initial point $x_j$.
In particular, the velocity coordinate $v$ has law $\mathsf P_u=\operatorname{Law}(u)$, since the velocity marginal is preserved under weak convergence.
Moreover, the limiting paths are $C^1$ because the velocity is continuous.

\smallskip
\noindent\emph{Step 2. The one-particle limit.}
We first consider a single particle starting from $x\in\TT^d$ and prove uniqueness of its joint limit with the velocity. Therefore, let $(\kappa_h^{(1)})_{h\geq 1},(\kappa_h^{(2)})_{h\geq 1}$ be two sequences approaching zero such that
\begin{align*}
 \operatorname{Law}(u,X^{\kappa_{h}^{(j)},1,x})
 \rightarrow\mathsf Q^{(j)}
 \quad \text{weakly, for }j\in\{1,2\}.
\end{align*}
We show that $\mathsf Q^{(1)}=\mathsf Q^{(2)}$.  

First observe that, if we fix $\kappa>0$ and condition on the entire velocity $u$, the viscous particle solving \eqref{eq:particle.SDE} is a time-inhomogeneous Markov process with the prescribed velocity, whose forward densities satisfy \eqref{eq:ADE}.

Now fix an integer $m\geq1$, times $0=t_0<t_1<\cdots<t_m$, and let $f_\ell(y):=e^{\mathrm i k_\ell\cdot y}$, for $k_\ell\in\ZZ^d$. With this notation in mind, we set for $y\in \TT^d$
\begin{align*}
 F^\kappa(u,y):=
 \EE\left[\prod_{\ell=1}^m f_\ell(X^{\kappa,1,y}_{t_\ell}) \,\middle| u\right]
\end{align*}
By the Markov property conditional on $u$,
\eqref{eq:representation_particle}, and the tower property applied at the times $t_{m-1},\ldots,t_1$ we obtain for $m\geq 2$
\begin{align}
 F^\kappa(u,y)
 &=\EE\left[
\prod_{\ell=1}^{m-1}f_\ell(X^{\kappa,1,y}_{t_\ell})
\EE\left[f_m(X^{\kappa,1,y}_{t_m})
 \,\middle|\,u,(X^{\kappa,1,y}_r)_{r\leq t_{m-1}}\right]
\,\middle|u\right] \\
 &=\EE\left[
 \prod_{\ell=1}^{m-1}f_\ell(X_{t_\ell}^{\kappa,1,y})\,
 (P_{t_{m-1},t_m}^{u,\kappa}f_m)
      (X_{t_{m-1}}^{\kappa,1,y})
 \,\middle|\,u\right]\notag\\
 &\ \vdots\notag\\
 &=\EE\left[
 \left(f_1P_{t_1,t_2}^{u,\kappa}
       \left(f_2\cdots P_{t_{m-1},t_m}^{u,\kappa}f_m\right)\right)
       (X_{t_1}^{\kappa,1,y})
 \,\middle|\,u\right]=P_{0,t_1}^{u,\kappa}
 \left(f_1P_{t_1,t_2}^{u,\kappa}
       \left(f_2\cdots P_{t_{m-1},t_m}^{u,\kappa}f_m\right)\right)(y),
 \label{eq:particle.conditional.cylinder}
\end{align}
and for $m=1$ the expression above reduces to $P_{0,t_1}^{u,\kappa}f_1(y)$. This rewriting of $F^\kappa$ allows us to identify its $L^2_{\omega,x}$-limit, along the subsequences $\kappa_h^{(j)}$ and  $ j\in \{1,2\}$, using \autoref{lem:scalar.shifted.convergence} and boundedness of the $f_\ell$. 
More precisely, for each $\kappa>0$, we define
\begin{align*}
 g_\ell^\kappa:=\begin{cases}
    1\quad &\text{if }\ell=m,\\
     P_{t_\ell,t_{\ell+1}}^{u,\kappa}
       (f_{\ell+1}g_{\ell+1}^\kappa)
 \quad &\text{if }\ell\in \{0,\dots,m-1\}
 \end{cases}.
 \end{align*}
In particular, \eqref{eq:particle.conditional.cylinder} implies 
$g_0^\kappa=F^\kappa(u,\cdot)$. We show, by backward induction, that, for every $\ell\in\{0,\ldots,m\}$,
the two sequences $g_\ell^{\kappa_h^{(j)}}$,
$j\in\{1,2\}$, converge strongly in $L^2_{\omega,x}$ to the same limit, denoted by $g_\ell$. The claim is immediate for $\ell=m$, since $g_m^\kappa=1$.
Suppose that it holds for $\ell+1$. Since the transition operators are non-expansive on $L^2_{\omega,x}$, cf. \eqref{eq:eq_non_expansion_transiction}, for every
$j,j'\in\{1,2\}$ by triangle inequality, the induction hypothesis and \eqref{eq:convergence_time_shift} we have
\begin{align*}
 \|g_\ell^{\kappa_h^{(j)}}
       -g_\ell^{\kappa_{h'}^{(j')}}\|_{L^2_{\omega,x}}
 &\leq
 \|f_{\ell+1}\|_{L^\infty_x}
 \left(
 \|g_{\ell+1}^{\kappa_h^{(j)}}-g_{\ell+1}\|_{L^2_{\omega,x}}
 +\|g_{\ell+1}^{\kappa_{h'}^{(j')}}-g_{\ell+1}\|_{L^2_{\omega,x}}
 \right)\\
 &\qquad+
 \left\|
 \left(P_{t_\ell,t_{\ell+1}}^{u,\kappa_h^{(j)}}-
       P_{t_\ell,t_{\ell+1}}^{u,\kappa_{h'}^{(j')}}\right)
 (f_{\ell+1}g_{\ell+1})\right\|_{L^2_{\omega,x}}
 \rightarrow0\quad \text{as }h,h'\to\infty.
\end{align*}
Thus the two sequences are Cauchy and have the same strong limit $g_\ell$. This proves the induction step. In particular, the claim for $\ell=0$ gives the convergence of $F^{\kappa_h^{(j)}}(u,\cdot)$ in $L^2_{\omega,x}$.
We now use spatial homogeneity to upgrade the $L^2_{\omega,x}$ convergence to convergence in $L^2_{\omega}$ for every $x\in \TT^d$. For a given velocity field $v\in C_{t,x}$, the translated process $X_{0,r}^{v,\kappa,y}-y$ solves \eqref{eq:deterministic_diffusion} with velocity $\tau_yv$ and initial point $0$, driven by the same Brownian motion. Uniqueness therefore gives
\begin{align*}
 X_{0,r}^{v,\kappa,y} =y+X_{0,r}^{\tau_yv,\kappa,0}, \quad \text{for }r\in [0, t_m].
\end{align*}
Since the Brownian motion is independent of $u$, conditionally on $u$ the translated process $X_r^{\kappa,1,y}-y$ solves \eqref{eq:deterministic_diffusion} starting from $0$ with prescribed velocity $\tau_yu$. Therefore, the elementary identity $f_j(z+y)=e^{\mathrm i k_j\cdot y}f_j(z)$ gives
\begin{align*}
 F^\kappa(u,y)
 &=\EE\left[\prod_{j=1}^m f_j(X_{t_j}^{\kappa,1,y})
 \,\middle|\,u\right]\\
 &=e^{\mathrm i y\cdot\sum_{j=1}^m k_j}
 \EE\left[\prod_{j=1}^m f_j(X_{t_j}^{\kappa,1,y}-y)\,\middle|\,u\right]=e^{\mathrm i y\cdot\sum_{j=1}^m k_j} F^\kappa(\tau_yu,0).
\end{align*}
Consequently, \autoref{lem:u.homogeneous} and the $L^2_{\omega,x}$ convergence properties of $F^{\kappa}$ imply
\begin{align}\label{eq:convergene_F}
 &\EE\left[
 \left|F^{\kappa_h^{(j)}}(u,x)
       -F^{\kappa_{h'}^{(j')}}(u,x)\right|^2\right]=
 \frac1{(2\pi)^d} \left\|F^{\kappa_h^{(j)}}(u,\cdot)
       -F^{\kappa_{h'}^{(j')}}(u,\cdot)\right\|_{L^2_{\omega,x}}^2 \rightarrow0.
\end{align}
We denote the common strong limit by $F(u,x)$. Since all the approximations are $\sigma(u)$-measurable and bounded in absolute value by $1$, the same applies also to $F(u,x)$.

We have now all the ingredients to conclude. For every $G\in C_b(\mathscr U)$ and $j\in\{1,2\}$, weak convergence of the joint laws and the preceding strong convergence yield
\begin{align}\label{eq:limit_1_particle_law_ident}
 \int_{\mathscr U\times\mathscr C}
 G(v)\prod_{\ell=1}^m f_\ell(X_{t_\ell})\,\mathsf Q^{(j)}(\mathrm{d} v,\mathrm{d} X)
 &=\lim_{h\to\infty}
   \EE\left[G(u)F^{\kappa_h^{(j)}}(u,x)\right]=\EE[G(u)F(u,x)].
\end{align}
Thus $\mathsf Q^{(1)}$ and $\mathsf Q^{(2)}$ agree on these tests for every choice of the observation times. Since Fourier modes determine measures on finite products
of $\TT^d$ and the paths are continuous, these identities characterize the joint law of the velocity and the path. Hence $\mathsf Q^{(1)}=\mathsf Q^{(2)}$. Consequently, the tightness from Step 1 and uniqueness of the subsequential limits give
\begin{align}\label{eq:particle.unique.limit}
 \operatorname{Law}(u,X^{\kappa,1,x})\rightarrow\mathsf Q^x
 \quad\text{in }\mathrm{Prob}(\mathscr U\times\mathscr C)\quad\text{as }\kappa\downarrow0.
\end{align}
Since the marginal of $\mathsf Q^x$ on the first component (the velocity field) is $\mathsf P_u$, the disintegration formula \eqref{eq:disintegration} follows. 

\smallskip
\noindent\emph{Step 3. The joint limit of $n$ particles.}
We now return to $n$ particles starting from $x_1,\ldots,x_n\in\TT^d$. By Step 1, it is sufficient to identify every subsequential limit of the joint laws of the $n$ particles and the velocity field. Therefore, let $(\kappa_h)_{h\geq1}$ be a sequence approaching zero such that
\begin{align*}
 \operatorname{Law}
 \left(u,X^{\kappa_h,1,x_1},\ldots,X^{\kappa_h,n,x_n}\right)
 \rightarrow\mathsf Q
 \quad\text{in }\mathrm{Prob}(\mathscr U\times\mathscr C^n).
\end{align*}

In order to characterize $\mathsf Q$, we preliminarily identify the limit of $F^\kappa(u,x)$ along this subsequence. For $m\geq1$, $0=t_0<t_1<\cdots<t_m$ and Fourier modes $f_\ell$ as above and every fixed $x\in\TT^d$, \eqref{eq:convergene_F} gives strong convergence of $F^{\kappa_h}(u,x)$ in $L^2_\omega$ to a limit $F(u,x)$. Moreover, \eqref{eq:particle.unique.limit} and \eqref{eq:disintegration} imply, for every $G\in C_b(\mathscr U)$,
\begin{align*}
 \EE[G(u)F(u,x)]
 &=\lim_{h\to\infty}
   \EE[G(u)\prod_{\ell=1}^m f_\ell(X^{\kappa_h,1,x}_{t_\ell})]\\
 &=\int_{\mathscr U\times\mathscr C}
   G(v)\prod_{\ell=1}^m f_\ell(X_{t_\ell})\,\mathsf Q^x(\mathrm{d} v,\mathrm{d} X)\\
 &=\EE\left[
 G(u)\int_{\mathscr C}\prod_{\ell=1}^m f_\ell(X_{t_\ell})\,\mathsf Q_u^x(\mathrm{d} X)
 \right].
\end{align*}
By \cite[Lemma 1.37]{kallenberg1997foundations}, $C_b(\mathscr U)$ is dense in
$L^2(\mathscr U,\mathsf P_u(\mathrm{d} v))$. Since both $F(u,x)$ and the integral on the right hand side are measurable with respect to $u$ and bounded, the preceding identity extends by density to every $G\in L^2(\mathscr U,\mathsf P_u(\mathrm{d} v))$ and implies
that they agree almost surely. Consequently, recalling \eqref{eq:convergene_F}, for every fixed $x\in\TT^d$ it holds
\begin{align}\label{eq:particle.conditional.strong}
 \EE\left[\prod_{\ell=1}^m f_\ell(X^{\kappa_h,1,x}_{t_\ell})\,\middle|\,u\right]
 \rightarrow
 \int_{\mathscr C} \prod_{\ell=1}^m f_\ell(X_{t_\ell})\,\mathsf Q_u^x(\mathrm{d} X)
 \quad\text{in }L^2_\omega\quad \text{as }h\rightarrow+\infty.
\end{align}
We now apply \eqref{eq:particle.conditional.strong} to each of the $n$ particles. For every $j\in\{1,\ldots,n\}$, let $k_\ell^j\in\ZZ^d$ and $f_\ell^j(y):=e^{\mathrm i k_\ell^j\cdot y}$.
Since the Brownian motions $B^1,\ldots,B^n$ are mutually independent and independent of $u$, the viscous particles $(X^{\kappa_h,1,x_1},\ldots,X^{\kappa_h,n,x_n})$ are independent conditionally on $u$. Moreover, \eqref{eq:particle.conditional.strong} gives, for every $j\in\{1,\dots,n\}$,
\begin{align*}
 \EE\left[\prod_{\ell=1}^m f^j_\ell(X^{\kappa_h,j,x_j}_{t_\ell})\,\middle|\,u\right]
 \rightarrow
 \int_{\mathscr C} \prod_{\ell=1}^m f^j_\ell(X_{t_\ell})\,\mathsf Q_u^{x_j}(\mathrm{d} X)
 \quad\text{in }L^2_\omega\quad \text{as }h\rightarrow+\infty.
\end{align*}
All these conditional expectations and their limits are bounded in absolute value by $1$, 
therefore the latter implies
\begin{align*}
    &\left\|\prod_{j=1}^n \EE\left[\prod_{\ell=1}^m f^j_\ell(X^{\kappa_h,j,x_j}_{t_\ell})\,\middle|\,u\right]-\prod_{j=1}^n \int_{\mathscr C} \prod_{\ell=1}^m f^j_\ell(X_{t_\ell})\,\mathsf Q_u^{x_j}(\mathrm{d} X)\right\|_{L^1_{\omega}}\\ &\qquad \leq \sum_{j=1}^n\left\|\EE\left[\prod_{\ell=1}^m f^j_\ell(X^{\kappa_h,j,x_j}_{t_\ell})\,\middle|\,u\right]-\int_{\mathscr C} \prod_{\ell=1}^m f^j_\ell(X_{t_\ell})\,\mathsf Q_u^{x_j}(\mathrm{d} X)\right\|_{L^2_\omega}\rightarrow 0\quad \text{as }h\rightarrow+\infty.
\end{align*}
For every $G\in C_b(\mathscr U)$, weak convergence of the joint laws, conditional independence and the preceding $L^1_\omega$ convergence give
\begin{align*}
 \int_{\mathscr U\times\mathscr C^n}G(v)\prod_{j=1}^n\prod_{\ell=1}^m
 f_\ell^j(X^j_{t_\ell})\,\mathsf Q(\mathrm{d} v,\mathrm{d} X^1,\ldots,\mathrm{d} X^n)
 &=\lim_{h\to\infty}\EE\left[G(u)\prod_{j=1}^n\prod_{\ell=1}^m
 f_\ell^j(X^{\kappa_h,j,x_j}_{t_\ell})\right]\\
 &=\lim_{h\to\infty}\EE\left[G(u)\prod_{j=1}^n\EE\left[\prod_{\ell=1}^m
 f_\ell^j(X^{\kappa_h,j,x_j}_{t_\ell}) \,\middle|\,u\right]\right]\\
 &=\EE\left[G(u)\prod_{j=1}^n\left(\int_{\mathscr C}\prod_{\ell=1}^m
 f_\ell^j(X_{t_\ell})\,\mathsf Q_u^{x_j}(\mathrm{d} X)\right)\right]\\
 &=\int_{\mathscr U}G(v)\prod_{j=1}^n\left(\int_{\mathscr C}\prod_{\ell=1}^m
 f_\ell^j(X_{t_\ell})\,\mathsf Q_v^{x_j}(\mathrm{d} X)\right)\mathsf P_u(\mathrm{d} v).
\end{align*}
Thus $\mathsf Q$ and
$\mathsf P_u(\mathrm{d} v)\prod_{j=1}^n\mathsf Q_v^{x_j}(\mathrm{d} X^j)$
agree on these tests. As in Step 2, the fact that Fourier modes determine measures and continuity of paths imply
\begin{align*}
 \mathsf Q(\mathrm{d} v,\mathrm{d} X^1,\ldots,\mathrm{d} X^n)
 =\mathsf P_u(\mathrm{d} v)\prod_{j=1}^n
 \mathsf Q_v^{x_j}(\mathrm{d} X^j).
\end{align*}
Every subsequential limit therefore has this representation. Together with tightness from Step 1, this proves \eqref{eq:particle.joint.limit} and completes the proof.
\end{proof}

We can now complete the proof of our final main result.
\begin{proof}[Proof of \autoref{thm:particle.diffuse.limits}]
The convergence, disintegration and support claim directly follow from \autoref{lem:particle.joint.limits} and $n=1$. We prove \eqref{eq:particle.conditional.smallball} using the same proposition with two particles, and then deduce non-uniqueness of \eqref{eq:particle.ODE}.

\smallskip
\noindent\emph{Step 1. Proof of \eqref{eq:particle.conditional.smallball}.}
Fix $\beta\in(0,1-\alpha)$ and $x\in\TT^d$. Applying \eqref{eq:particle.joint.limit} with $n=2$ and $x_1=x_2=x$, we obtain
\begin{align*}
 \operatorname{Law}(u,X^{\kappa,1,x},X^{\kappa,2,x})
 \rightarrow
 \mathsf P_u(\mathrm{d} v)\,
 \mathsf Q_v^x(\mathrm{d} X^1)\mathsf Q_v^x(\mathrm{d} X^2)\quad \text{in }\mathrm{Prob}(\mathscr U\times\mathscr C\times \mathscr C).
\end{align*}
Fix $t>0$ and increase the hidden constant in \eqref{eq:particle.smallball} so that \eqref{eq:particle.smallball} also holds trivially for $r>1$. For $r'>r$, Portmanteau's theorem and \eqref{eq:particle.smallball} give
\begin{align*}
 \int_{\mathscr U}
 (\mathsf Q_{v,t}^x\otimes\mathsf Q_{v,t}^x)
 \left\{(y,z):\operatorname{dist}(y,z)\leq r\right\}
 \,\mathsf P_u(\mathrm{d} v)&\leq
 \liminf_{\kappa\downarrow0}
 \PP\left(\operatorname{dist}
 (X_t^{\kappa,1,x},X_t^{\kappa,2,x})<r'\right)\\
 &\lesssim
 \left(\frac{1+t}{t}\right)^{\frac d{d+2\beta}} (r')^{\frac{2d\beta}{d+2\beta}}.
\end{align*}
Letting $r'\downarrow r$ proves \eqref{eq:particle.conditional.smallball}.

\smallskip
\noindent\emph{Step 2. Non-atomicity and ODE non-uniqueness.}
Letting $r\downarrow0$ in \eqref{eq:particle.conditional.smallball} gives, for every fixed $x\in\TT^d$ and $t>0$,
\begin{align*}
 \int_{\mathscr U} (\mathsf Q_{v,t}^x\otimes\mathsf Q_{v,t}^x)\{y=z\}\,\mathsf P_u(\mathrm{d} v)=0.
\end{align*}
Thus $\mathsf Q_{v,t}^x$ is nonatomic for $\mathsf P_u$-almost every $v$.

Fix $x\in\TT^d$. By \autoref{lem:particle.joint.limits}, there is a measurable set $\mathscr U_{\mathrm{ODE}}\subset\mathscr U$ of full $\mathsf P_u$-measure such that, for every $v\in \mathscr U_{\mathrm{ODE}}$, the measure $\mathsf Q_v^x$ is concentrated on solutions of \eqref{eq:particle.ODE} with velocity $v$ and initial point $x$.
For each positive rational $q$, choose a measurable set $\mathscr U_q\subset\mathscr U$ of full $\mathsf P_u$-measure on which $\mathsf Q_{v,q}^x$ is nonatomic. The set
\begin{align*}
    \mathscr U^x:=\mathscr U_{\mathrm{ODE}}\cap
       \bigcap_{q\in\mathbb Q\cap(0,\infty)}\mathscr U_q
\end{align*}
has full $\mathsf P_u$-measure, since the intersection is countable.

Fix $v\in \mathscr U^x$ and any $T>0$, and choose $q\in(0,T)\cap \mathbb{Q}$.
Suppose that there are at most countably many solutions of \eqref{eq:particle.ODE} on $[0,T]$ with velocity $v$ and initial point $x$. Their positions at time $q\in \mathbb{Q}$ then form a countable Borel set $E\subset\TT^d$.
Since $\mathsf Q_v^x$ is concentrated on solutions of \eqref{eq:particle.ODE}, its law evaluated at time $q$ satisfies $\mathsf Q_{v,q}^x(E)=1$.
On the other hand, $v\in \mathscr U_q$ and nonatomicity give 
\begin{align*}
    1=\mathsf Q_{v,q}^x(E)=\sum_{y\in E}\mathsf Q_{v,q}^x(\{y\})=0,
\end{align*}
leading to a contradiction. Thus, for every $v\in \mathscr U^x$, local uniqueness fails for solutions of \eqref{eq:particle.ODE} starting from $x$. More precisely, for every $T>0$, however small, there are uncountably many distinct solutions on $[0,T]$ with velocity $v$ and initial point $x$.
Finally, since $u$ has law $\mathsf P_u$, the event
\begin{align*}
    \Omega_x:=\{\omega:u(\omega)\in \mathscr U^x\}
 \qquad\text{satisfies}\qquad
 \PP(\Omega_x)=\mathsf P_u(\mathscr U^x)=1.
\end{align*}
Consequently, the same non-uniqueness claim for \eqref{eq:particle.ODE} holds on $\Omega_x$.

We finally prove that there is a common event of probability one on which local non-uniqueness holds for a.e. initial point $x\in \TT^d$. To this end, let $\mathscr U^0$ be the full-measure Borel set constructed above for the starting point $0$. If $\tau_xv\in\mathscr U^0$ and $X$ solves \eqref{eq:particle.ODE} with velocity $\tau_xv$ starting from $0$, then $X+x$ solves it with velocity $v$ starting from $x$.
Consequently, there are uncountably many such solutions of \eqref{eq:particle.ODE} with velocity $v$ starting from $x$ on every interval $[0,T]$.

Secondly, since the map $(v,x)\mapsto\tau_xv$ is continuous, the set $\{(v,x)\in\mathscr U\times\TT^d:\tau_xv\in\mathscr U^0\}$
is Borel measurable. Moreover, \autoref{lem:u.homogeneous} gives $\mathsf P_u\left(\{v:\tau_xv\in\mathscr U^0\}\right)=1$ for every $x\in\TT^d.$
Combining these two observations, we can apply Fubini's theorem and obtain that the set
\begin{align*}
     \mathscr U_*:=\left\{v\in\mathscr U:\fint_{\TT^d}\mathbf1_{\mathscr U^0}(\tau_xv)
         \dd x=1\right\}
\end{align*}
is measurable and satisfies $\mathsf P_u\left( \mathscr U_*\right)=1$. Consequently, setting $\Omega_*:=\{\omega:u(\omega)\in\mathscr U_*\}$, it holds $\PP(\Omega_*)=1$. Combining this fact, the definition of $\Omega_*$ and the first observation, for every $\omega\in\Omega_*$ and a.e.
$x\in\TT^d$, \eqref{eq:particle.ODE} with velocity $u(\omega)$ admits uncountably many solutions starting from $x$ on every interval $[0,T]$, $T>0$. This concludes the proof.
\end{proof}

\begin{rmk}\label{cor:particle.pair.limits}
We conclude by returning to the pair of particles in \eqref{eq:particle.SDE}.
For every $\kappa>0$, the two particles starting from $x\in\TT^d$ are conditionally independent and identically distributed given $u$. Although conditional independence
need not be preserved under weak convergence of the joint laws, \autoref{lem:particle.joint.limits} shows that it is preserved in this situation. More precisely, the unique joint limit is
\begin{align*}
 \mathsf Q^{x,x}(\mathrm{d} v,\mathrm{d} X^1,\mathrm{d} X^2):=\mathsf P_u(\mathrm{d} v)\,\mathsf Q_v^x(\mathrm{d} X^1)\mathsf Q_v^x(\mathrm{d} X^2).
\end{align*}
Thus, after conditioning on the velocity field, the limiting pair consists of two independent paths with law $\mathsf Q_v^x$, both solving \eqref{eq:particle.ODE} starting from $x$.

This limit pair also preserves the quantitative separation estimates of \autoref{thm:particle.separation}.
\begin{subequations}
Indeed, for every $\beta\in(0,1-\alpha)$, $t>0$ and $r\in(0,1]$, the bound \eqref{eq:particle.conditional.smallball}, obtained from \eqref{eq:particle.smallball} in the proof of \autoref{thm:particle.diffuse.limits}, can be rewritten using the product representation above as
\begin{equation}\label{eq:particle.limit.smallball}
 \mathsf Q^{x,x} \left(\operatorname{dist}(X_t^1,X_t^2)\leq r\right)
 \lesssim \left(\frac{1+t}{t}\right)^{\frac d{d+2\beta}} r^{\frac{2d\beta}{d+2\beta}}.
\end{equation}
Moreover, since the squared distance at a fixed time is
bounded and continuous, \eqref{eq:particle.joint.limit}
allows us to pass to the limit in
\eqref{eq:particle.dispersion}, giving
\begin{equation}\label{eq:particle.limit.dispersion}
 \int_{\mathscr U\times\mathscr C\times\mathscr C}
 \operatorname{dist}(X_t^1,X_t^2)^2 \dd\mathsf Q^{x,x}
 \gtrsim \left(\frac{t}{1+t}\right)^{1/\beta}.
\end{equation}
\end{subequations}
In particular, the quantitative separation estimate \eqref{eq:particle.limit.smallball} ensures that the two limiting ODE solutions cannot coincide on any interval of positive length,
$\mathsf Q^{x,x}$-almost surely.
Indeed, letting $r\downarrow0$ in \eqref{eq:particle.limit.smallball} gives $\mathsf Q^{x,x}(X_t^1=X_t^2)=0$ for every fixed $t>0$.
Taking the intersection of the events $\{X_q^1\neq X_q^2\}$ over all positive rational $q$ proves the claim.
\end{rmk}

Let us conclude this section by isolating the main properties of the solution map associated with \eqref{eq:TE} that we have used in the proofs above.

Observe that, contrary to \autoref{thm:abstract-diss} and \autoref{thm:abstract-path-by-path}, which only needed properties of the solution map at zero diffusivity, our \autoref{thm:particle.separation} relies on the regularization estimate \eqref{eq:particle.regularization} for solutions of the diffusive approximations \eqref{eq:ADE}, uniform in the molecular diffusivity. 
Similarly, identification of the limiting particle laws given by  \autoref{lem:particle.joint.limits} uses the strong convergence of the viscous approximations \eqref{eq:scalar.uniform.time}.
It is worth mentioning that, once this convergence is available, the space $V$ of anomalous regularization quantitatively determines the \emph{separation rate} of the limiting particles.

\begin{theorem}\label{thm:abstract-particles}
Let $u$ be the velocity field given by \eqref{eq:u} and assume that $u\in C_{t,x}$, $\PP$-a.s., and that \eqref{eq:TE} admits an anomalous solution theory in $V=\dot{H}^{\beta_\ast}_x$, for some $\beta_\ast>0$. 
Then, if \eqref{eq:particle.regularization} holds, the estimates \eqref{eq:particle.smallball}-\eqref{eq:particle.dispersion} of \autoref{thm:particle.separation} hold true with $\beta=\beta_\ast$.
If in addition \eqref{eq:scalar.uniform.time} holds, then also the conclusions of \autoref{lem:particle.joint.limits}, \autoref{thm:particle.diffuse.limits} and \autoref{cor:particle.pair.limits} hold, up to restricting the estimates \eqref{eq:particle.conditional.smallball}-\eqref{eq:particle.limit.smallball}-\eqref{eq:particle.limit.dispersion} therein to the particular value $\beta=\beta_\ast$.
\end{theorem}

\section*{AI disclosure}
This work has been developed by the authors making large use of OpenAI's ChatGPT (5.6 Sol and subsequent versions) throughout different phases of the project. 
At the beginning, the authors independently devised the relevant research questions, provided main conceptual ideas, and proposed solution strategies, directing ChatGPT towards their concrete mathematical development.
The authors consider ChatGPT's contributions to have been essential to the completion of the work.
In particular, the proofs in \autoref{sec:pertubed_test} and \autoref{app:transport.commutators}, as well as the suggestion of using the Fej\'er kernel in \autoref{sec:proofs_particles}, are entirely due to ChatGPT, and the authors consider it unlikely that they would have independently arrived at these results in the form presented here. 
Then, ChatGPT has been used to sharpen the results, simplify some proofs, and proofreading. All suggested revisions have been carefully evaluated by the authors before implementation.
The entire manuscript has been written by the authors, except for some help with typesetting.
The authors take full responsibility for the correctness of this work.

\section*{Acknowledgements}
This work started while EL was funded by the Deutsche Forschungsgemeinschaft (DFG, German Research Foundation) under Germany's Excellence Strategy -- The Berlin Mathematics Research Center MATH+ (EXC-2046/2, project ID: 390685689), whose support is gratefully acknowledged. EL is a member of GNAMPA (INdAM).

UP has received funding from the Swiss National Science Foundation under the SNSF Ambizione grant No. 233216.
\appendix

\section{Complements to \autoref{sec:preliminaries}} \label{app:preliminaries}
In this section we collect the proofs of some of the results stated in \autoref{sec:preliminaries}.
\subsection{Complements to \autoref{subsec:advection_diff}}
\begin{proof}[Proof of \autoref{lem:AD}]
First note that, by the assumptions and \autoref{prop:regularity.u}, there exists $\gamma>-1$ such that $u\in  L^p_{\omega}C_tC^\gamma_x$ for each $p\in [1,+\infty).$
We use the divergence-free structure of $u$ to construct a bounded antisymmetric potential. This allows us to rewrite \eqref{eq:ADE} as a divergence-form equation with bounded coefficients and apply Lions' variational theorem.

\smallskip
\noindent\emph{Step 1. Reformulation of the equation.}
Since $u$ can be a distribution in space, the idea is to apply the skew-potential reduction of \cite{seregin2012divergence}. 
Define for each $i,j\in \{1,\dots,d\}$ the antisymmetric potential
\begin{align*}
     Z_{ij}(t):= -(-\Delta)^{-1}\left(\partial_i u^j(t)-\partial_j u^i(t)\right).
\end{align*}
By construction, $Z$ is a progressively measurable process and $u^j=\sum_{i=1}^d \partial_i Z_{ij}$.
Moreover, standard elliptic theory implies $\|Z(t)\|_{L^{\infty}_x}  \lesssim_\gamma \|u(t)\|_{C^{\gamma}}$.
 
For smooth $v_1,v_2$, antisymmetry of $Z$ gives 
\begin{align}\label{properties_nonlinearity_pot}
    \langle u\cdot\nabla v_1,v_2\rangle& =-\langle Z\nabla v_1,\nabla v_2\rangle=\langle \nabla v_1,Z\nabla v_2\rangle,\\ \label{properties_nonlinearity_pot_2}\left\lvert\langle u\cdot\nabla v_1,v_2\rangle\right\rvert &\lesssim \|Z\|_{L^\infty_x}\|\nabla v_1\|_{L^2_x}\|\nabla v_2\|_{L^2_x}.
\end{align}
These relations extend to $v_1, v_2\in H^1_x$ by continuity. Consequently, \eqref{eq:ADE} can be rewritten as 
\begin{align} \label{eq:ADE_2} 
    \mathrm{d} \theta^\kappa + \operatorname{div}(Z\nabla \theta^{\kappa}) \dd t = \kappa \Delta \theta^\kappa \dd t.
\end{align}
We will mainly use this formulation in the following.

\smallskip
\noindent\emph{Step 2. Well-posedness.}
Let us consider, for a.e. $\omega\in \Omega$, the bilinear forms on $H^1_x$ given by
\begin{align*}
     a_t(v,w):=\langle(\kappa I-Z_t)\nabla v,\nabla w\rangle.
\end{align*}
Thanks to the previous step, they are measurable in time and satisfy
\begin{align*}
 |a_t(v,w)|&\lesssim
 \left(\kappa+\|Z_t\|_{L^\infty_x}\right) \|v\|_{H^1_x}\|w\|_{H^1_x},\\
 a_t(v,v)+\kappa\|v\|_{L^2_x}^2 &=\kappa\|v\|_{H^1_x}^2.
\end{align*}
Consequently, Lions' theorem \cite[Chapter~IV]{Lions1961}, applied pathwise on $[s,T]$, gives for almost every $\omega\in \Omega$ a unique solution with initial condition $\bar\theta$ and
\begin{align*}
    \theta^\kappa\in L^2([s,T];H^1_x) \cap W^{1,2}([s,T];H^{-1}_x) \hookrightarrow C([s,T];L^2_x).
\end{align*}
Conversely, the bound \eqref{properties_nonlinearity_pot_2} implies that every distributional solution of \eqref{eq:ADE_2} in $C([s,T];L^2_x)\cap L^2([s,T];H^1_x)$ has time derivative in the space $L^{2}([s,T];H^{-1}_x)$; it therefore belongs to $W^{1,2}([s,T];$ $H^{-1}_x)$ too, which proves path-by-path uniqueness. Finally, on the same event of full probability, the Lions-Magenes lemma allows us to test \eqref{eq:ADE_2} against $\theta^\kappa$, giving \eqref{eq:viscous_energy_balance} for every $t\in[s,T]$ by antisymmetry of $Z$.

We are left to show that the $\theta^\kappa$ constructed in this way are progressively measurable. To show this, let $\theta^{\kappa,n}$ be the Fourier-Galerkin approximations of \eqref{eq:ADE_2}, with the corresponding projections of $\bar\theta$ as initial data. For each fixed $\kappa$, the finite-dimensional equations have progressively measurable coefficients and $\mathcal F_s$-measurable initial data. Their solutions $\theta^{\kappa,n}$ are therefore progressively measurable. Hence, the standard Galerkin convergence argument, carried out pathwise, together with uniqueness of the parabolic solution \eqref{eq:ADE_2}, gives almost sure convergence of the full sequence in $C([s,T];L^2_x)\cap L^2([s,T];H^1_x).$ Their limit, extended by zero on the exceptional null event, is progressively measurable and coincides with $\theta^{\kappa}$.

\smallskip
\noindent\emph{Step 3. Conservation of mean and positivity.}
Testing \eqref{eq:ADE_2} against the constant function $1$ immediately gives \eqref{AD:mean} $\mathbb{P}$-a.s. for every $t\in[s,T]$.
Finally, suppose that $\bar\theta\geq0$ almost everywhere, $\mathbb P$-a.s. Then, denoting by $(\theta^\kappa_t)^-:=\max\{-\theta^\kappa_t,0\}$, \cite[Lemma~2.3]{arendt2014invariance} implies by antisymmetry of $Z$
\begin{align*}
     \|(\theta^\kappa_t)^-\|_{L^2_x}^2 
     +2\kappa\int_s^t \|\nabla(\theta^\kappa_r)^-\|_{L^2_x}^2 \dd r
 =\|\bar\theta^-\|_{L^2_x}^2=0.
\end{align*}
This proves \eqref{AD:positivity} on an event of probability one.
\end{proof}

\subsection{Complements to \autoref{ssec:wick}}
\begin{proof}[Proof of \autoref{lem:velocity.control}]
We use the same Littlewood-Paley blocks as in \autoref{prop:regularity.u} and without loss of generality we can assume that \eqref{eq:assumption.lambda} holds for every indices, since the finitely many ones can be treated just by enlarging the hidden constants. In particular, \eqref{eq:assumption.lambda} implies 
\begin{equation}\label{eq:velocity.rate.bounds}
 \lambda_i\geq c_*2^{jr_*}\quad\text{if }\Delta_j\sigma_i\neq 0,
 \qquad
 \max_{i\in\mathcal I_j}\lambda_i
 \leq\sum_{i\in\mathcal I_j}\lambda_i
 \lesssim 2^{j(d+r^*)}.
\end{equation}
Also, since the $\sigma_i$ are uniformly bounded in $x,$ it holds by \eqref{eq:coefficients.q.Kraichnan}
\begin{equation}\label{eq:velocity.variance}
 \sum_{i\in \mathcal{I}} v_i|\Delta_j\sigma_i(x)|^2
 \lesssim 2^{-j(d+2\alpha)}\sum_{i\in\mathcal I_j}\lambda_i
 \lesssim 2^{-2j(\alpha-r^*/2)}.
\end{equation}
We split the proof into three steps: in the first two we show properties of $U(z)$. In the last one we explain how to apply them to recover the corresponding ones for $U_t$.

\smallskip
\noindent\emph{Step 1. Gaussian moments of $U(z)$.}
Since $\Delta_j\sigma_i=0$ for $i\notin\mathcal I_j$, we have 
\begin{align*}
    \Delta_j\sum_{\substack{i\in\mathcal J_R\\\lambda_i\leq G}}
 z^i\sigma_i =
 \sum_{\substack{i\in\mathcal J_R\cap\mathcal I_j\\\lambda_i\leq G}}
 z^i\Delta_j\sigma_i.
\end{align*}
Thus, for fixed $j$ and $G$, the sum depends on $R$ only through $\mathcal J_R\cap\mathcal I_j$ and vanishes whenever this intersection is empty. It is easy to check that $\mathcal J_R\cap\mathcal I_j=\emptyset$ for $R\leq j-5$ and $\mathcal J_R\cap\mathcal I_j=\mathcal I_j$ for $R\geq j$, so at most six distinct sets need to be considered, independently of $j$.
In particular, introducing $\mathscr A_j:=\{\mathcal J_R\cap\mathcal I_j:R\in\NN\}$
as the family of subsets of $\mathcal I_j$ obtained by varying $R$, we have $|\mathscr A_j|\leq6$, uniformly in $j$.

Fix $A\in \mathscr A_j$ and order its indices by increasing $\lambda_i$, grouping indices with equal rates. At each fixed $x$, these groups give independent centered Gaussian vectors.
As $G$ increases, the sum $\sum_{\substack{i\in A\\\lambda_i\leq G}} z^i\Delta_j\sigma_i(x)$ successively includes these groups of indices, and therefore forms a martingale with respect to the filtration $\sigma(z^i:i\in A,\ \lambda_i\leq G)$.
We can consequently apply Doob's maximal inequality to control the supremum over $G$:
\begin{align*}
 \left\|\sup_{G\in[0,\infty]}
 \left|\sum_{\substack{i\in A\\\lambda_i\leq G}}
 z^i\Delta_j\sigma_i(x)\right|\right\|_{L^q(\mu)}
 &\lesssim  \left\|\sum_{i\in A}z^i\Delta_j\sigma_i(x)\right\|_{L^q(\mu)}\\ 
 &\lesssim
 \left(\int\left|\sum_{i\in A}z^i\Delta_j\sigma_i(x)\right|^2\,\mu(\mathrm{d} z)\right)^{1/2}
 \lesssim 2^{-j(\alpha-r^*/2)},
\end{align*}
where in the lines above $q \in (1,\infty)$ and we have also used Gaussianity and \eqref{eq:velocity.variance}.
Thus,
\begin{align}
&  \left\|
 \sup_{R\in \NN,G\in [0,+\infty]}\left|
 \Delta_j\sum_{\substack{i\in\mathcal J_R\\\lambda_i\leq G}}
 z^i\sigma_i(x)\right|\right\|_{L^q(\mu)}\\ 
 &\quad \leq
 \left(
 \sum_{A\in\mathscr A_j}
 \left\|\sup_{G\in [0,+\infty]}\left|
 \sum_{\substack{i\in A\\\lambda_i\leq G}}
 z^i\Delta_j\sigma_i(x)\right|\right\|_{L^q(\mu)}^q \right)^{1/q}
 \lesssim 2^{-j(\alpha-r^*/2)}.\label{eq:velocity.cutoff.moment}
\end{align}
Therefore, Bernstein's inequality implies
\begin{align}
 &\left\|\sup_{R\in \NN,G\in [0,+\infty]}\left\|
 \Delta_j\sum_{\substack{i\in\mathcal J_R\\\lambda_i\leq G}}
 z^i\sigma_i(x)\right\|_{L^\infty_x}\right\|_{L^q(\mu)}     \\
 &\quad \lesssim 2^{jd/q}
      \left(\int_{\TT^d}\int\sup_{R\in \NN,G\in [0,+\infty]}\left|
 \Delta_j\sum_{\substack{i\in\mathcal J_R\\\lambda_i\leq G}}
 z^i\sigma_i(x)\right|^q\,\mu(\mathrm{d} z)\dd x\right)^{1/q}
 \lesssim 2^{j(-\alpha+r^*/2+d/q)}.\label{eq:velocity.gaussian.block}
\end{align}
Finally, choose $q>\max\{p,1\}$ with $d/q<\alpha-r^*/2-\gamma$.
Minkowski's inequality and \eqref{eq:velocity.gaussian.block} then yield
\begin{align*}
\|U\|_{L^p(\mu)}\leq\|U\|_{L^q(\mu)}
 \lesssim 1+\sum_{j\geq0}2^{j(\gamma-\alpha+r^*/2+d/q)}<\infty.
\end{align*}
This proves integrability of $U(z).$

\smallskip
\noindent\emph{Step 2. The damped estimate.}
Fix $z\in \RR^\mathcal{I}$ with $U(z)<\infty$, a block $j$, and a cutoff $R$.
By \eqref{eq:velocity.rate.bounds} we have
\begin{align*}
  \Delta_j \sum_{\substack{i\in\mathcal J_R\\\lambda_i\leq G}} z^i\sigma_i=0 
\end{align*}
for every $G<c_*2^{jr_*}$, where $c_*$ has been defined in \eqref{eq:velocity.rate.bounds}. Therefore, the elementary identity
$e^{-s\lambda}=\int_\lambda^\infty s e^{-sG}\dd G$ implies
\begin{align*}
    \Delta_j e^{-s\Lambda}\sum_{\substack{i\in\mathcal J_R}} z^i\sigma_i
 = \sum_{\substack{i\in\mathcal J_R}} z^i
 e^{-s\lambda_i}\Delta_j\sigma_i=s\int_{c_*2^{jr_*}}^\infty e^{-sG}\Delta_j \sum_{\substack{i\in\mathcal J_R\\ \lambda_i\leq G}} z^i\sigma_i\dd G.
\end{align*}
Consequently,
\begin{align*}
 \|\Delta_j e^{-s\Lambda}\sum_{\substack{i\in\mathcal J_R}}z^i\sigma_i\|_{L^\infty_x}
 \leq e^{-c_*2^{jr_*}s}\sup_{G\in [0,+\infty]}\left\|\Delta_j \sum_{\substack{i\in\mathcal J_R\\\lambda_i\leq G}} z^i\sigma_i\right\|_{L^\infty_x}
 \lesssim  e^{-c_*2^{jr_*}s}2^{-j\gamma}U(z).
\end{align*}
The same estimate trivially holds at $s=0$.
Therefore, for $c_\Lambda\in (0,c_*)$, taking the suprema over $R,s$, and summing in the inequality above, it holds
\begin{align}
    \sum_{j\geq0}2^{j\gamma_*}\sup_{R\in \NN}\sup_{s\geq0}
 e^{c_\Lambda2^{jr_*}s}\|\Delta_j e^{-s\Lambda}\sum_{\substack{i\in\mathcal J_R}} z^i\sigma_i\|_{L^\infty_x}
 \lesssim U(z)\sum_{j\geq0}2^{-j(\gamma-\gamma_*)}
 \lesssim U(z),
\end{align}
proving \eqref{eq:input.damped}.

\smallskip
\noindent\emph{Step 3. The stationary OU process.}
We now evaluate the Gaussian functions of Steps 1-2 along the stationary Ornstein-Uhlenbeck coordinate process $u_t=(u_t^i)_{i\in\mathcal I}$ given by \autoref{prop:regularity.u}.
Since $u_t$ has law $\mu$ at every fixed time, \eqref{eq:velocity.cutoff.moment} also holds with $z^i$ replaced by $u_t^i$ and the $L^q(\mu)$ norm replaced by $L^q(\Omega)$. To obtain a bound uniform in time, we use the bound \eqref{eq:stationary_bounds} on the time increments of $u^i$, combined with \eqref{eq:velocity.rate.bounds} and \eqref{eq:velocity.variance}: putting $M:=\max\{d+r^*,0\}$ gives
\begin{align*}
    \sum_{i\in \mathcal{I}}\EE\left[|u_t^i-u_s^i|^2\right]|\Delta_j\sigma_i(x)|^2
 \lesssim 2^{-2j(\alpha-r^*/2)}\min\{1,2^{jM}|t-s|\}.
\end{align*}
For each fixed $s,t$, the increments $\{u_t^i-u_s^i\}_{i\in\mathcal I}$ are independent centered Gaussian variables. Thus the same arguments employed in Step 1 to prove \eqref{eq:velocity.cutoff.moment} can be applied to the time increments to obtain
\begin{equation}\label{eq:velocity.cutoff.increment}
 \left\|\sup_{R\in \NN,G\in [0,+\infty]}\left|
 \Delta_j\sum_{\substack{i\in\mathcal J_R\\\lambda_i\leq G}}
 (u_t^i-u_s^i)\sigma_i(x)\right|\right\|_{L^q_\omega}
 \lesssim_q 2^{-j(\alpha-r^*/2)}\min\{1,2^{jM}|t-s|\}^{1/2}.
\end{equation}
Next, we choose $q>\max\{p,4\}$ sufficiently large such that
\begin{align*}
    \gamma-(\alpha-r^*/2)+\frac{d+2M}{q}<0,
\end{align*}
and define $\vartheta:=2/q$. Arguing as in the fractional Sobolev and Bernstein computation in the proof of \autoref{prop:regularity.u}, on $[0,1]$ with $W^{\vartheta,q}_tL^q_x\hookrightarrow C_tL^q_x$, we obtain by \eqref{eq:velocity.cutoff.moment} and \eqref{eq:velocity.cutoff.increment}
\begin{equation}
\label{eq:velocity.block.maximum}
 \left\|\sup_{t\in [0,1]}\sup_{R\in \NN,G\in [0,+\infty]}\left\|
 \Delta_j\sum_{\substack{i\in\mathcal J_R\\\lambda_i\leq G}}
 u_t^i\sigma_i(x)\right\|_{L^\infty_x}\right\|_{L^q_\omega}
 \lesssim_q 2^{j(-(\alpha-r^*/2)+(d+2M)/q)}.
\end{equation}
This is the version uniform in time of \eqref{eq:velocity.gaussian.block}.
Summing over $j$ as at the end of Step 1 gives $\left\|\sup_{t\in [0,1]}U_t\right\|_{L^p(\Omega)}<\infty.$
Splitting $[0,T]$ into unit intervals and using stationarity gives \eqref{eq:input.U}. To prove continuity, set 
\begin{align*}
    U_t^{(J)}
 :=1+\sup_{R\in\NN ,G\in [0,+\infty]}
       \left\|\sum_{j=0}^J\Delta_j\sum_{\substack{i\in\mathcal J_R\\\lambda_i\leq G}}
                             u^i_t\sigma_i\right\|_{C^\gamma_x}.
\end{align*}
$U^{(J)}$ is the maximum of finitely many continuous functions and is continuous.
Moreover, equation \eqref{eq:velocity.block.maximum} and stationarity imply, for every fixed $T$,
\begin{align*}
     \sup_{t\in[0,T]}|U_t-U_t^{(J)}|
 \lesssim \sum_{j>J}2^{j\gamma}\sup_{t\in[0,T]}\sup_{R\in \NN,G\in [0,+\infty]}\|\Delta_j\sum_{\substack{i\in\mathcal J_R\\\lambda_i\leq G}}
 u^i_t\sigma_i\|_{L^{\infty}_x} \rightarrow 0, \qquad\PP\text{-a.s.}
\end{align*}
Hence $U$ has continuous paths on $[0,T]$ since it is the uniform limit of a family of continuous functions, while adaptedness follows from measurability of the Gaussian function $U(\cdot)$. Finally, Step 2 gives the damped estimate for every coordinate vector $z$ with $U(z)<\infty$. On the event where $\sup_{t\in[0,T]}U_t<\infty$, we can therefore apply \eqref{eq:input.damped} with $z=u_t$ simultaneously for every $t\in[0,T]$, proving \eqref{eq:input.damped.temporal}.
\end{proof}

\subsection{Complements to \autoref{subsec:abstract_map}}
\begin{proof}[Proof of \autoref{lem:pathwise.contraction}]
We denote for simplicity $\mathcal{S}_t := \mathcal{S}(t,\cdot)$.
For every fixed $t \in [0,T]$, $f,g \in \cH$, and real numbers $a,b$, linearity of $\mathcal{S}_t$ implies $\mathcal{S}_t(af+bg) = a\mathcal{S}_tf+b\mathcal{S}_tg$ meant as an identity in $L^\infty_\omega \cH$. In particular, for $\PP$-almost every $\omega \in \Omega$ it holds
\begin{align} \label{eq:S.linearity}
    (\mathcal{S}_t(af+bg))(\omega) =a(\mathcal{S}_tf)(\omega)+b(\mathcal{S}_tg) (\omega).
\end{align}

Since $\cH$ is separable, there is a dense countable family $D \subset \cH$ such that
\eqref{eq:Sf.weak.cont} holds $\PP$-a.s. for every $f \in D$, and \eqref{eq:Sf.contraction.as}, \eqref{eq:S.linearity} hold $\PP$-a.s. for every $t \in [0,T] \cap \QQ$, $f,g \in D$, and $a,b \in \QQ$. 
Call this full probability event $\Omega_0$.

Without loss of generality we can take $D$ closed under linear combinations with rational coefficients, so that by weak continuity the relations \eqref{eq:Sf.contraction.as} and \eqref{eq:S.linearity} extend to every $t \in [0,T]$, $f,g \in D$, $a,b \in \QQ$, and $\omega \in \Omega_0$.

Next, for every $f \in \cH$, let $\{f_n \}_{n \in \NN} \subset D$ be a sequence such that $f_n \to f$ in $\cH$ and consider, for each fixed $\omega \in \Omega_0$ and $t \in [0,T]$: 
\begin{align}
    s_n := \mathcal{S}_t(f_n)(\omega) \in \cH.
\end{align}
First, let us show that $s_n$ converges in $\cH$. Indeed, by \eqref{eq:S.linearity} and  \eqref{eq:Sf.contraction.as}
\begin{align}
   \| s_n - s_m \|_\cH = \| \mathcal{S}_t(f_n-f_m)(\omega) \|_\cH \leq \|f_n -f_m \|_\cH \to 0,
   \quad
   \mbox{as }n,m \to \infty.
\end{align}
Hence the sequence is Cauchy and converges in $\cH$. Moreover, the line above shows that the limit does not depend on the approximating sequence $\{s_n\}_{n \in \NN}$, thus we can define
\begin{align}
    \widehat{\mathcal{S}}(\omega,t,f) := \begin{cases}
    \displaystyle \lim_{n \to \infty} s_n, &\mbox{if } \omega \in \Omega_0,
    \\
    f, &\mbox{otherwise}.
    \quad 
    \end{cases}
\end{align}
By construction, the map $\widehat{\mathcal{S}}(\omega,t,\cdot)$ satisfies for every $f,g \in D$ and $a,b \in \QQ$
\begin{align}
\widehat{\mathcal{S}}(\omega,t,af+bg) &= a \widehat{\mathcal{S}}(\omega,t,f)+b \widehat{\mathcal{S}}(\omega,t,g),
\\
\|\widehat{\mathcal{S}}(\omega,t,f-g)\|_\cH &\leq \| f-g\|_\cH,
\end{align}
which extend to arbitrary $f,g \in \cH$ and $a,b \in \R$ by approximation. This gives the property at point $(1)$ above. 
To show weak continuity of trajectories, fix $\omega\in\Omega_0$ and $f\in \cH$; by construction and property $(1)$ we have for every $f_n \in D$
\begin{align}
    \sup_{t\in[0,T]}
\|\widehat{\mathcal{S}}(\omega,t,f)-\mathcal{S}_t(f_n)(\omega)\|_\cH
\leq \|f-f_n\|_\cH.
\end{align}
Therefore, for every $g \in \cH$ and times $t,r \in [0,T]$
\begin{align}
 |\langle \widehat{\mathcal{S}}(\omega,t,f)-\widehat{\mathcal{S}}(\omega,r,f) ,g \rangle_\cH| 
 \leq 2 \|f-f_n \|_\cH \|g\|_\cH
 + |\langle \mathcal{S}_t(f_n)(\omega)-\mathcal{S}_r(f_n)(\omega) ,g \rangle_\cH|.
\end{align}
The first term at the right-hand side above goes to zero when $n \to \infty$, while the last term is infinitesimal when $r \to t$ for every fixed $n \in \NN$ by \eqref{eq:Sf.weak.cont}. 
If $\omega \notin \Omega_0$ then $\widehat{\mathcal{S}}(\omega,\cdot,f)$ is constant. This proves $(2)$.

Let us show measurability. Rewrite the dense $D$ as $D = \{g_n\}_{n \in \NN}$ and define 
\begin{align}
    n_\varepsilon = n_\varepsilon(f) := \min \left\{ n \in \NN : \, \| f-g_{n}\|_\cH < \varepsilon \right\}
\end{align}
so that $g_{n_\varepsilon}$ is an approximation of $f$. For each $\varepsilon>0$ the map $f \mapsto g_{n_\varepsilon}$ is Borel since for every $g_N \in D$ we have
\begin{align}
    \{ f : g_{n_\varepsilon}=g_N\} 
    =
    \{ f : n_\varepsilon = N \}
    =
    \bigcap_{n<N} \{ f : \|f-g_n \|_\cH \geq \varepsilon \} \cap \{ f : \|f-g_N \|_\cH < \varepsilon \} \in \mathcal{B}(\cH).
\end{align}
Similarly, let $t_\varepsilon := \varepsilon \lfloor t/\varepsilon\rfloor$ be an approximation of $t$.
Consequently, for every fixed $\varepsilon>0$ the maps
\begin{align}
    \widehat{\mathcal{S}}^\varepsilon(\omega,t,f) := \mathbf{1}_{\Omega_0}(\omega) \widehat{\mathcal{S}}(\omega,t_\varepsilon,g_{n_\varepsilon})
    +
    \mathbf{1}_{\Omega_0^c}(\omega) g_{n_\varepsilon} 
\end{align}
are jointly measurable and, by weak continuity, weakly converge pointwise to $\widehat{\mathcal{S}}$ when $\varepsilon$ goes to zero. Pettis's measurability Theorem gives joint measurability of $\widehat{\mathcal{S}}$.

Moreover, by construction $\widehat{\mathcal{S}}(\cdot,t,f)$ is a representative of $\mathcal{S}(t,f)$ in $L^\infty_\omega \cH$ for every $t \in[0,T]$ and $f \in D$, and this also extends to every $f \in \cH$ by linearity and \eqref{eq:Sf.contraction.as}, \eqref{eq:hat.Sf.contraction.as}. To obtain indistinguishability, for each $t\in [0,T]\cap \QQ$, the representative property gives
$\widehat{\mathcal{S}}(\cdot,t,f)=\mathcal{S}(t,f) \ \PP\text{-a.s.}$
Intersecting these countably many events with the event in \eqref{eq:Sf.weak.cont} gives $\Omega_f\in\mathcal F$ with $\PP(\Omega_f)=1$ where both properties hold, i.e. for every $\omega\in\Omega_f$, both trajectories $\mathcal{S}(\cdot,f)(\omega)$ and $\widehat{\mathcal{S}}(\omega,\cdot,f)$ are weakly continuous and agree on $[0,T]\cap \QQ$.
They therefore agree at every time. This proves $(3)$.

Finally, if $\tilde{\mathcal{S}}$ satisfies the properties above, then by $(3)$ we have for every fixed $f \in \cH$ that $\tilde{\mathcal{S}}(\cdot,\cdot,f)=\widehat{\mathcal{S}}(\cdot,\cdot,f)$, $\PP$-a.s. as processes; by countable intersection and properties $(1)$-$(2)$-$(3)$ we can invert the quantifiers, giving $(4)$.
\end{proof}

\subsection{Complements to \autoref{subsec:coercivity_cov}}
\begin{proof}[Proof of \autoref{lem:covariance-dyadic}]
Set $s:=1-\alpha-\delta$. With a slight abuse of notation, in this proof we write $\mathfrak m$ also for a smooth radial extension to $\RR^d$, chosen to vanish near the
origin and to satisfy $\mathfrak m(\xi)=|\xi|^{-2\delta}$ for $|\xi|\geq1$. Consequently, we set $\mathfrak m_N(\xi)=\rho_N(\xi)\mathfrak m(\xi)$ for $\xi\in\RR^d$.

We start observing that, by the assumptions on the supports of $\rho_N$ and its derivatives, we have for each multi-index $\eta$ with $|\eta|\leq 2$
\begin{align}\label{cutcov:partition-bounds}
 \sum_{N\geq 0}\mathfrak m_N(\xi)=\mathfrak m(\xi),
 \qquad
 \sum_{N\geq 0}|\partial^\eta\mathfrak m_N(\xi)|\lesssim\langle\xi\rangle^{-2\delta-|\eta|},
\end{align}
where the second inequality descends from Leibniz's rule.
We first prove that, for every $n\neq 0$,
\begin{align}\label{cutcov:joint-absolute}
 &\sum_{N\geq 0}\sum_{k\neq 0}
 \frac{|P_k^\perp n|^2}{|k|^{d+2\alpha}}
 \left|\mathfrak m_N(n+k)+\mathfrak m_N(n-k)-2\mathfrak m_N(n)\right|\lesssim |n|^{2s},
\end{align}
where $P_n^\perp:=I_d-\frac{n \otimes n}{|n|^2}$ denotes the orthogonal projection onto $n^\perp$.
Indeed, if $|k|\leq |n|/2$, Taylor's formula and \eqref{cutcov:partition-bounds} imply
\begin{align*}
 \sum_{N\geq 0}
 \left|\mathfrak m_N(n+k)+\mathfrak m_N(n-k)-2\mathfrak m_N(n)\right|
 \lesssim |k|^2|n|^{-2\delta-2}.
\end{align*}
Consequently we obtain
\begin{align*}
 \sum_{N\geq 0}\sum_{0<|k|\leq |n|/2}
 &\frac{|P_k^\perp n|^2}{|k|^{d+2\alpha}}
 \left|\mathfrak m_N(n+k)+\mathfrak m_N(n-k)
                         -2\mathfrak m_N(n)\right|
\\
&\lesssim|n|^{-2\delta}
 \sum_{0<|k|\leq |n|/2}|k|^{2-d-2\alpha}
 \lesssim 
 |n|^{2s}.
\end{align*}
Since the $\mathfrak m_N$ are nonnegative and $\rho_N$ are a partition of unity, for the remaining terms we have
\begin{align*}
 & \sum_{N\geq 0}\sum_{|k|> |n|/2}
 \frac{|P_k^\perp n|^2}{|k|^{d+2\alpha}}
 \left|\mathfrak m_N(n+k)+\mathfrak m_N(n-k)
                         -2\mathfrak m_N(n)\right|\\ & \qquad\leq 
 \sum_{|k|> |n|/2}\frac{|P_k^\perp n|^2}{|k|^{d+2\alpha}}\left(\mathfrak m(n+k)+\mathfrak m(n-k)+2\mathfrak m(n)\right).
\end{align*}
Consequently, for the last term we easily get
\begin{align*}
 2\sum_{|k|> |n|/2}\frac{|P_k^\perp n|^2}{|k|^{d+2\alpha}}\mathfrak m(n)\lesssim |n|^{2-2\delta}
 \sum_{|k|>|n|/2}|k|^{-d-2\alpha}
 \lesssim |n|^{2s}.
\end{align*}
For the two shifted terms, we further distinguish between  $|k|\leq2|n|$ and $|k|>2|n|$.
In the first case, since $|n\pm k|\lesssim |n|,$ we have
\begin{align*}
 \sum_{|n|/2<|k|\leq2|n|}
 \frac{|P_k^\perp n|^2}{|k|^{d+2\alpha}}\mathfrak m(n\pm k)
 &\lesssim 
 |n|^{-d-2\alpha} \sum_{|n|/2<|k|\leq2|n|} |n\pm k|^{2(1-\delta)}
 \lesssim |n|^{2s}.
\end{align*}
In the second case, since $ |n\pm k|\sim |k|$, it holds
\begin{align*}
 \sum_{|k|>2|n|}\frac{|P_k^\perp n|^2}{|k|^{d+2\alpha}}\mathfrak m(n\pm k)
 &\lesssim
 |n|^2\sum_{|k|>2|n|}|k|^{-d-2\alpha-2\delta}\lesssim |n|^{2s}.
\end{align*}
Consequently, \eqref{cutcov:joint-absolute} follows. 
On the other side, a Fourier calculation gives
\begin{align*}
   \sum_{N\geq 0}|\mathcal{C}_{\mathcal{E}_N}(\theta)|&=  \frac1{4(2\pi)^d}\sum_{N\geq 0}\left|\sum_{n\in \ZZ^d_0} |\hat{\theta}(n)|^2 
 \sum_{k\neq 0}\sum_{\ell=1}^{d-1}
 q_{k,\ell}(a_{k,\ell}\cdot n)^2
 \left(\mathfrak m_N(n+k)+\mathfrak m_N(n-k)
                         -2\mathfrak m_N(n)\right)\right|
\end{align*}
We also observe that, since the indices for which \eqref{eq:coefficients.q.Kraichnan} fails are finitely many, it holds $q_{k,\ell}\lesssim |k|^{-d-2\alpha}$.
Consequently, since $\sum_{\ell=1}^{d-1}(a_{k,\ell}\cdot n)^2 =|P_k^\perp n|^2$, the triangle inequality, Tonelli's theorem and \eqref{cutcov:joint-absolute} give
\begin{align*}
 \sum_{N\geq 0}|\mathcal C_{\mathcal E_N}(\theta)|&\lesssim \sum_{N\geq 0}\sum_{n\in \ZZ^d_0}  
 \sum_{k\neq 0}\sum_{\ell=1}^{d-1}
 |\hat{\theta}(n)|^2\left|q_{k,\ell}(a_{k,\ell}\cdot n)^2
 \left(\mathfrak m_N(n+k)+\mathfrak m_N(n-k)
                         -2\mathfrak m_N(n)\right)\right|\\
 &\lesssim
 \sum_{n\neq 0}|n|^{2(1-\alpha-\delta)}
                       |\widehat\theta(n)|^2\lesssim\|\theta\|_{\dot{H}^{1-\alpha-\delta}_x}^2.
\end{align*}
This proves the first claim of the statement. The second one simply follows by the absolute convergence of the series above. We can therefore sum first in $N$ and use the first identity in \eqref{cutcov:partition-bounds} to prove the second conclusion.
\end{proof}
\section{Transport commutator estimates}\label{app:transport.commutators}
In this appendix we prove some commutator estimates related to transport operators $T_w:=w\cdot\nabla$, where $w$ is a smooth, divergence-free vector field. They will be repeatedly used in \autoref{sec:pertubed_test}. The $\ell_j$ appearing in the next statements are nonnegative integers and $C_w\geq1$ is a fixed constant bounding the Fourier supports of the Littlewood-Paley blocks.
\begin{lemma}\label{eq:det.cutoff}
    Let $w$ be a smooth real divergence-free field and $\chi\in C^\infty([0,\infty);[0,1])$ vanish on $[0,1]$ and equal one on $[2,\infty)$. Denoting by $\chi_L$ the operator with Fourier multiplier $\chi(|\cdot|/L)$ it holds
\begin{equation}
 \|\Delta_\ell\chi_Lw\|_{L^\infty_x}\lesssim\|\Delta_\ell w\|_{L^\infty_x},
 \qquad L>0.
\end{equation}
uniformly in $L$ and $\ell$. Moreover, $\Delta_\ell\chi_Lw=0$ if $C_w2^\ell\leq L$.
\end{lemma}
\begin{proof}
The smooth complementary symbol $1-\chi(|\cdot|/L)$ has a periodized convolution kernel with uniformly bounded $L^1_x$ norm. Young's inequality applied to $\chi_L=I-(1-\chi_L)(\cdot)$, which commutes with $\Delta_\ell$, proves \eqref{eq:det.cutoff}. The vanishing statement follows from the Fourier supports and $\chi(|k|/L)=0$ for $|k|\leq L$.
\end{proof}
We next establish kernel bounds for the dyadic Fourier multipliers used to localize the energy.
\begin{lemma}
\label{lem:det.kernel}
Let $\delta\in\RR$ and let $\mathfrak M_N$ be a Fourier multiplier with real even smooth symbol $\mathfrak m_N$.
Assume that, for fixed $0<\underline c\leq1\leq\overline c$, every $N\geq 1$ and every multi-index $b$, it holds
\begin{align}\label{eq:assumptions_M}
 \supp\mathfrak m_N \subset\{\underline c2^N\leq|\xi|\leq\overline c2^N\},\qquad
 |\partial^b\mathfrak m_N(\xi)|\lesssim_b2^{-N(2\delta+|b|)},
\end{align}
 and that $\mathfrak m_0$ is smooth and supported in $\{|\xi|\leq\overline c\}$.
If $k_N$ is the periodic convolution kernel of $\mathfrak M_N$ for each $N\geq 0$, then for every integer $q\geq0$ 
\begin{align}
 \int_{\TT^d}\operatorname{dist}(x,0)^q |\nabla^q k_N(x)|\dd x &\lesssim_q2^{-2\delta N}.
 \label{eq:det.kernel}
\end{align}
\end{lemma}
\begin{proof}
    First observe that $k_N$, the periodic convolution kernel of $\mathfrak M_N$, i.e. 
\begin{align*}
    k_N(x)=\frac1{(2\pi)^d}\sum_{n\in\ZZ^d}\mathfrak m_N(n)e^{in\cdot x}
\end{align*}
is well defined for each $N\geq 0$ since the sum above is finite because $\mathfrak m_N$ has compact support. For $N\geq1$, the rescaled symbols $2^{2\delta N}\mathfrak m_N(2^N\cdot)$ have common compact support and uniformly bounded derivatives. Their inverse Fourier transforms therefore decay rapidly, uniformly in $N$.
After rescaling and periodization, this observation yields for every integer $q\geq 0 $ and $l>d+q$,
\begin{align*}
 |\nabla^q k_N(x)|&\lesssim_{q,l}
 2^{N(d+q-2\delta)}(1+2^N\operatorname{dist}(x,0))^{-l}.
\end{align*}
The inequality above implies the claim for $N\geq 1$. Indeed, the change of variables $y=2^Nx$ gives
\begin{align}
 \int_{\TT^d}\operatorname{dist}(x,0)^q|\nabla^q k_N(x)|\dd x
 \lesssim 2^{-2\delta N}\int_{\RR^d}|y|^q(1+|y|)^{-l}\dd y
 &\lesssim_q2^{-2\delta N},
\end{align}
while the block with $N=0$ can be included just by enlarging the constants. This proves \eqref{eq:det.kernel}.
\end{proof}

\begin{rmk}\label{rem:assumptions_symbol}
    Let $\mathfrak m$ be the symbol in \eqref{eq:concrete_ito}, extended as in the proof of \autoref{lem:covariance-dyadic}. The bounds on $\rho_N$ and Leibniz's rule then imply that $\mathfrak m_N=\rho_N\mathfrak m$ satisfies \eqref{eq:assumptions_M}.
\end{rmk}
Before studying commutators, we record a simple Sobolev bound for operators localized both in input and output around a Fourier annulus.
\begin{lemma}\label{lem:det.sobolev} Let $A\in\mathcal L(H)$ and assume that for some $N\in \NN$ and $C>c>0$ it annihilates the modes outside $\{c2^N\leq|k|\leq C2^N\}$ and has range supported in this annulus. Then for every $s_0,\ s_1\in\RR$
\begin{equation}
 \|A\|_{\mathcal L(\dot{H}^{s_0}_x;\dot{H}^{s_1}_x)}\lesssim_{s_0,s_1,c,C}2^{N(s_1-s_0)}\|A\|_{\mathcal L(H)}.\label{eq:det.sobolev.annulus}
\end{equation}
\end{lemma}

\begin{proof}
The proof of \eqref{eq:det.sobolev.annulus} simply follows by the equivalence of Sobolev norms on an annulus.
\end{proof}
We now collect the elementary transport estimates used below to control individual factors in the expansion of the commutators. Recall the notation from \autoref{sec:pertubed_test}: for real numbers $0\leq n_1\leq n_2$,  $\Pi_{n_1,n_2}$  denotes the Fourier projection onto modes $k$ satisfying $n_1\leq |k|<n_2.$
\begin{lemma}
\label{lem:det.transport}
Let $w$ be a smooth real divergence-free field, $p,q\geq0$ and $K\geq1$.
Then the following inequalities hold
\begin{subequations}
    \begin{align}
 \|\Pi_{2^p,2^{p+1}}T_w\Pi_{2^q,2^{q+1}}\|_{\mathcal L(H)}
 &\lesssim\min\{2^p,2^q\}\|w\|_{L^\infty_x},\label{eq:det.transport.shell}\\
 \|\Pi_{1,K}T_w\Pi_{2^q,2^{q+1}}\|_{\mathcal L(H)}
 &\lesssim\min\{K,2^q\}\|w\|_{L^\infty_x}.\label{eq:det.transport.low.output}
\end{align}
\end{subequations}
Moreover, if $\supp\widehat w\subset\{|k|\leq C_w2^\ell\}$, the operator $\Pi_{2^p,2^{p+1}}T_w\Pi_{2^q,2^{q+1}}$ is zero unless
\begin{equation}
 2^{\max\{p,q\}}\lesssim 2^{\min\{p,q\}}+C_w2^\ell. \label{eq:det.transport.compatibility}
\end{equation}
If also $\supp\widehat w\subset\{|k|\geq c_w2^\ell\}$, where $c_w>0$, it is zero unless
\begin{equation}
 c_w2^\ell\leq2^{p+1}+2^{q+1}. \label{eq:det.transport.annular.compatibility}
\end{equation}
\end{lemma}

\begin{proof}
The elementary estimate 
\begin{align*}
    \|\Pi_{N_0,N_1} \nabla \theta\|_{L^2_x}\leq N_1 \|\theta\|_{H},
\end{align*}
valid for each $1\leq N_0\leq N_1<+\infty$, immediately gives \eqref{eq:det.transport.shell}, \eqref{eq:det.transport.low.output} writing $T_w\theta$ as $w\cdot \nabla \theta$ or $\operatorname{div}(w \theta)$.
If $\supp\widehat w\subset\{|k|\leq C_w2^\ell\}$, the Fourier support of a product also shows that the operator in \eqref{eq:det.transport.shell} is zero unless \eqref{eq:det.transport.compatibility} holds.
If also $\supp\widehat w\subset\{|k|\geq c_w2^\ell\}$, with $c_w>0$, it is zero unless \eqref{eq:det.transport.annular.compatibility} holds.
\end{proof}
We finally turn to iterated commutators. We first record the bounds that follow from Fourier localization of the initial operator.
\begin{lemma}
\label{lem:det.fourier}
Let us fix $K_0, n\geq1$, consider $w_1,\ldots,w_n$ smooth divergence-free vector fields and $A_0\in\mathcal L(H)$. Assume that, for each $j\in \{1,\dots,n\}$, $\supp\widehat w_j\subset\{|k|\leq C_w2^{\ell_j}\}$ and $A_0$ annihilates all modes with $|k|\geq K_0$ and has range supported in $\{|k|<K_0\}$. Denoting by $ A_h:=[T_{w_h},A_{h-1}]$, with $h\in \{1,\dots,n\}$, it annihilates the modes with $|k|\geq K_0+C_w\sum_{j=1}^h2^{\ell_j}$, it has range supported below the same bound, and it holds
\begin{subequations}
    \begin{align}
\|A_n\|_{\mathcal L(H)}
 &\lesssim_n\|A_0\|_{\mathcal L(H)}
 \prod_{h=1}^n\left(K_0+\max_{1\leq j<h}2^{\ell_j}\right)\prod_{j=1}^n\|w_j\|_{L^\infty_x},
 \label{eq:det.commutator.elementary}\\
\|A_n\|_{\mathcal L(H;\dot{H}^1_x)}&\lesssim_n
 \left(K_0+\max_{1\leq j\leq n}2^{\ell_j}\right)\|A_0\|_{\mathcal L(H)}
 \prod_{h=1}^n\left(K_0+\max_{1\leq j<h}2^{\ell_j}\right)
 \prod_{j=1}^n\|w_j\|_{L^\infty_x}.
 \label{eq:det.commutator.elementary.H1}
\end{align}
\end{subequations}
where $\max\varnothing=0$. 
\end{lemma}

\begin{proof}
If $A\in \mathcal{L}(H)$ annihilates all modes with $|k|\geq K$ and has range supported in $\{|k|<K\}$, arguing as in the proof of \autoref{lem:det.transport} we obtain by incompressibility
\begin{align*}
     \|[T_w,A]\|_{\mathcal L(H)}\leq\|T_wA\|_{\mathcal L(H)}+\|AT_w\|_{\mathcal L(H)}
 \lesssim K\|w\|_{L^\infty_x}\|A\|_{\mathcal L(H)}.
\end{align*}
Since multiplication by $w_h$ shifts Fourier frequencies by at most $C_w2^{\ell_h}$, the previous observation and induction prove the support statement and \eqref{eq:det.commutator.elementary}. The latter and  Bernstein's inequality immediately imply \eqref{eq:det.commutator.elementary.H1}. 
\end{proof}
When the operator $A_0$ is a dyadic multiplier as in \autoref{lem:det.kernel}, we can improve the commutator bound in \autoref{lem:det.fourier} using the kernel estimates \eqref{eq:det.kernel}.
\begin{lemma}
\label{lem:det.commutator}
Let $\mathfrak M_N$ satisfy the assumptions of \autoref{lem:det.kernel}, $\mathfrak{M}_{N,*}\in \mathcal{L}(H)$ be the operator with Fourier symbol $\mathfrak{m}_{N,*}(k)=\min\{1,|k|/2^N\}$ and for every $n\geq1$, let $w_1,\ldots,w_n$ be smooth divergence-free fields satisfying the same support assumptions of \autoref{lem:det.fourier}.
For every smooth divergence-free field $w$,
\begin{equation}
 \|[T_w,\mathfrak M_N]\|_{\mathcal L(H)}\lesssim2^{-2\delta N}\|\nabla w\|_{L^\infty_x}.
 \label{eq:det.commutator.lipschitz}
\end{equation}
Setting $A_0:=\mathfrak M_N$ and $ A_h:=[T_{w_h},A_{h-1}]$ for $h\in \{1,\dots,n\}$, each $A_h$ is self-adjoint, annihilates the modes with $|k|>\overline c2^N+C_w\sum_{j=1}^h2^{\ell_j}$, has range supported below that bound and satisfies, uniformly in $N$,
\begin{align}
\|A_n\|_{\mathcal L(H)}&\lesssim_n
 \frac{2^{-2\delta N}}{1+2^{-N}\max_{1\leq j\leq n}2^{\ell_j}}
 \prod_{h=1}^n\left(\max_{1\leq j\leq h}2^{\ell_j}\right)
 \prod_{j=1}^n\|w_j\|_{L^\infty_x},
 \label{eq:det.commutator.uniform}\\
 \label{eq:det.commutator.weighted}
 \|\mathfrak M_{N,*}^{-1}A_n\mathfrak M_{N,*}^{-1}\|_{\mathcal L(H)}
 &\lesssim_n \frac{2^{-2\delta N }}{1+2^{-N}\max_{1\le j\le n}2^{\ell_j}}
 \prod_{h=1}^n \left(\max_{1\le j\le h}2^{\ell_j}\right)\prod_{h=1}^n\|w_h\|_{L^\infty_x}.
\end{align}
Moreover, if
\begin{equation}
 C_w\sum_{j=1}^n2^{\ell_j}\leq\frac{\underline c}{4}2^N,\label{eq:det.annulus.condition}
\end{equation}
$A_n$ annihilates the modes outside $\{(\underline c/2)2^N\leq|k|\leq2\overline c2^N\}$, and
its range has Fourier support in this annulus.
\end{lemma}

\begin{proof}
The kernel of $[T_w,\mathfrak M_N]$ is $(w(x)-w(y))\cdot\nabla k_N(x-y)$. Young's inequality and \eqref{eq:det.kernel} with $q=1$ therefore imply \eqref{eq:det.commutator.lipschitz}. Each further commutator applies $w_h(x)\cdot\nabla_x+w_h(y)\cdot\nabla_y$ to the preceding kernel. By induction and Bernstein's inequality, it is easy to show that, after $h$ commutators, the kernel is a sum of terms of the form $a_q(x,y)\nabla^q k_N(x-y)$ with $q\in \{1,\dots, h\}$ and $a_q$ satisfying
\begin{align*}
    |a_q(x,y)|\lesssim \operatorname{dist}(x,y)^q
 \prod_{j=1}^h\left(\max_{1\leq i\leq j}2^{\ell_i}\right)
 \prod_{j=1}^h\|w_j\|_{L^{\infty}_x}.
\end{align*}
Indeed, differentiating the convolution kernel introduces the additional difference $w_h(x)-w_h(y)$, while differentiating a coefficient preserves its structure as a sum of products of differences $F(x)-F(y)$, with Bernstein's inequality yielding in either case an additional frequency factor bounded by $\max_{1\leq i\leq h}2^{\ell_i} \|w_h\|_{L^\infty_x}$. Consequently, Schur's lemma \cite[Section A.1]{Grafakos} gives 
\begin{align}
\|A_n\|_{\mathcal L(H)}
 &\lesssim_n2^{-2\delta N} \prod_{h=1}^n\left(\max_{1\leq j\leq h}2^{\ell_j}\right)
 \prod_{j=1}^n\|w_j\|_{L^\infty_x}. \label{eq:det.commutator.kernel}
\end{align}
Self-adjointness follows by induction from $T_{w_h}^*=-T_{w_h}$. To show the support statements, we observe that, expanding the commutators, every term contains one multiplier $\mathfrak M_N$. Each scalar endpoint frequency differs from a frequency in its support by at most $C_w\sum_{j=1}^n2^{\ell_j}$. This proves both support statements since $\mathfrak m_N$ is supported at scale $2^N$.

We are left to improve \eqref{eq:det.commutator.kernel} to get \eqref{eq:det.commutator.uniform} and \eqref{eq:det.commutator.weighted}. We first observe that it is enough to show \eqref{eq:det.commutator.weighted}, then the other follows from $\|\mathfrak{M}_{N,*}\|_{\mathcal{L}(H)}\leq 1$.
Fix $K_*>\max\{2,4nC_w/\underline c\}$.
If $\max_{1\le j\le n}2^{\ell_j}<2^N/K_*$, the annular support just proved and \eqref{eq:det.commutator.kernel} give \eqref{eq:det.commutator.weighted}.
Otherwise let $j_0$ be the first index with $2^{\ell_{j_0}}\geq2^N/K_*$. Up to position $j_0-1$ we can use the kernel bound \eqref{eq:det.commutator.kernel} and the annular support properties already proved. Then for $p\geq2^N$ and smooth divergence-free $w$ we have
\begin{equation}\label{eq:det.weighted.transport}
 \|\mathfrak{M}_{N,*}^{-1}T_w\Pi_{1,p}\|_{\mathcal L(H)}
 +\|\Pi_{1,p}T_w\mathfrak{M}_{N,*}^{-1}\|_{\mathcal L(H)}\lesssim p\|w\|_{L^\infty_x}.
\end{equation}
Indeed, on frequencies $|k|<2^N$ the multiplier $\mathfrak{M}_{N,*}^{-1}\operatorname{div}$ has symbol $2^N ik\cdot/|k|$, and hence by incompressibility
\begin{align*}
     \|\Pi_{1,2^N}\mathfrak{M}_{N,*}^{-1}T_w\Pi_{1,p}f\|_{H}
 \lesssim2^N\|w\|_{L^\infty_x}\|f\|_{H}.
\end{align*}
On frequencies $|k|\geq2^N$, the multiplier $\mathfrak{M}_{N,*}^{-1}$ is the identity, so Bernstein's inequality gives
\begin{align*}
     \|(I-\Pi_{1,2^N})\mathfrak{M}_{N,*}^{-1}T_w\Pi_{1,p}f\|_{H}
 \leq\|w\|_{L^\infty_x}\|\nabla\Pi_{1,p}f\|_{L^2_x}
 \lesssim p\|w\|_{L^\infty_x}\|f\|_{H}.
\end{align*}
Since $p\geq2^N$, the two inequalities above prove the first estimate in \eqref{eq:det.weighted.transport}, while the second simply follows taking adjoints and using $T_w^*=-T_w$. Moreover, if $T\in \mathcal L(H)$ annihilates all Fourier modes with $|k|\geq p$, and its range consists of functions with Fourier support in $\{1\leq |k|<p\}$, denoting by $T_{N,*}:=\mathfrak{M}_{N,*}^{-1}T\mathfrak{M}_{N,*}^{-1}$, the same localization property holds for $T_{N,*}$.
Furthermore, the identity
\begin{align*}
    \mathfrak{M}_{N,*}^{-1}[T_w,T]\mathfrak{M}_{N,*}^{-1}
 =(\mathfrak{M}_{N,*}^{-1}T_w\mathfrak{M}_{N,*})T_{N,*}-T_{N,*}(\mathfrak{M}_{N,*}T_w\mathfrak{M}_{N,*}^{-1}),
\end{align*}
\eqref{eq:det.weighted.transport}, and $\|\mathfrak{M}_{N,*}\|_{\mathcal L(H)}\leq1$, imply \begin{equation}\label{eq:weighted.commutator}
 \|\mathfrak{M}_{N,*}^{-1}[T_w,T]\mathfrak{M}_{N,*}^{-1}\|_{\mathcal L(H)}
 \lesssim p\|w\|_{L^\infty_x}
             \|\mathfrak{M}_{N,*}^{-1}T\mathfrak{M}_{N,*}^{-1}\|_{\mathcal L(H)}.
\end{equation}
We are now ready to show \eqref{eq:det.commutator.weighted}. 
If $j_0=1$ we have $\|\mathfrak M_N\|_{\mathcal L(H)}\leq\|k_N\|_{L^1_x}\lesssim 2^{-2\delta N}$. For $N\geq1$, $\mathfrak M_{N,*}^{-1}$ is uniformly bounded on the Fourier support of $\mathfrak m_N$, so
\begin{align*}
    \|\mathfrak M_{N,*}^{-1}\mathfrak M_N \mathfrak M_{N,*}^{-1}\|_{\mathcal L(H)}
 \lesssim 2^{-2\delta N}.
\end{align*}
For $N=0$, the same estimate follows from $\mathfrak M_{0,*}=I$ on $H$.
If $j_0>1$, the definition of $j_0$ implies that $A_{j_0-1}$ is localized on both sides to a fixed annulus of scale $2^N$. Since the multiplier $\mathfrak{M}_{N,*}^{-1}$ is uniformly bounded on that annulus, \eqref{eq:det.commutator.kernel} also holds for the operator $\mathfrak{M}_{N,*}^{-1}A_{j_0-1}\mathfrak{M}_{N,*}^{-1}$. 
To estimate the $j_0$-th commutator we can apply \eqref{eq:weighted.commutator} with $p=
 2\left(\overline cK_*+nC_w\right)2^N$, and at each subsequent commutator $h$ with
 \begin{align*}
     p=2(\overline cK_*+nC_w)\max_{1\leq i<h}2^{\ell_i}\geq2^N.
 \end{align*} Consequently,
\begin{align*}
 \|\mathfrak M_{N,*}^{-1}A_n
                  \mathfrak M_{N,*}^{-1}\|_{\mathcal L(H)}&\lesssim_n
 2^{-2\delta N}2^N
 \prod_{h<j_0}
       \left(\max_{1\leq i\leq h}2^{\ell_i}\right)
 \prod_{h>j_0}
       \left(\max_{1\leq i<h}2^{\ell_i}\right)
 \prod_{h=1}^n\|w_h\|_{L^\infty_x}
 \\
 &\quad=
 2^{-2\delta N}
 \frac{2^N}{\max_{1\leq i\leq n}2^{\ell_i}}
 \prod_{h=1}^n
       \left(\max_{1\leq i\leq h}2^{\ell_i}\right)
 \prod_{h=1}^n\|w_h\|_{L^\infty_x}.
\end{align*}
Since $K_*\max_{1\leq i\leq n}2^{\ell_i}\geq2^N$ implies

\begin{align*}
    \frac{2^N}{\max_{1\leq i\leq n}2^{\ell_i}}
 \leq \frac{K_*+1}{1+2^{-N}\max_{1\leq i\leq n}2^{\ell_i}}
\end{align*}
the latter completes the proof of \eqref{eq:det.commutator.weighted}.
\end{proof}

The lemma above, in particular the weighted commutator estimate \eqref{eq:det.commutator.weighted}, implies the following Sobolev bounds.

\begin{cor}
\label{cor:det.commutator.sobolev}
Under the assumptions and with the notation of \autoref{lem:det.commutator}, the following bounds hold for $A_n$:
\begin{enumerate}
\item For every fixed $C_*\geq1$, $s_0<1$ and $s_1>-1$, and every $\ell_1,\dots \ell_n$ satisfying $\max_{1\leq j\leq n}2^{\ell_j}\leq C_*2^N$ it holds
\begin{align}
 \|A_n\|_{\mathcal L(\dot{H}^{s_0}_x;\dot{H}^{s_1}_x)}
 &\lesssim_{n,s_0,s_1,C_*}
 2^{-N(2\delta+s_0-s_1)}
 \prod_{h=1}^n\left(\max_{1\leq j\leq h}2^{\ell_j}\right)
 \prod_{j=1}^n\|w_j\|_{L^\infty_x}. \label{eq:det.commutator.near.sobolev}
\end{align}
\item If $\delta$ in \eqref{eq:assumptions_M} satisfies $\delta>0$, then
\begin{subequations}
    \begin{align}
 \|A_n\|_{\mathcal L(\dot{H}^{-\delta}_x;\dot{H}^\delta_x)}
 &\lesssim_n
 (1+2^{-N}\max_{1\leq j\leq n}2^{\ell_j})^{2\delta-1}
 \prod_{h=1}^n\left(\max_{1\leq j\leq h}2^{\ell_j}\right)
 \prod_{j=1}^n\|w_j\|_{L^\infty_x},
 \label{eq:det.commutator.endpoint}\\
 \|A_n\|_{\mathcal L(\dot{H}^1_x;\dot{H}^1_x)}
 &\lesssim_n
 2^{-2\delta N}
 \prod_{h=1}^n\left(\max_{1\leq j\leq h}2^{\ell_j}\right)
 \prod_{j=1}^n\|w_j\|_{L^\infty_x}
 \label{eq:det.commutator.H1}.\end{align}
\end{subequations}
\item For every $s_0<1$ and $\delta$ as in \eqref{eq:assumptions_M}, 
\begin{align}
 &\|A_n\|_{\mathcal L(\dot{H}^{s_0}_x;H)}\lesssim_{n,s_0}
 \frac{2^{-(2\delta+s_0)N}}
 {(1+2^{-N}\max_{1\leq j\leq n}2^{\ell_j})^{1+\min\{s_0,0\}}}
 \prod_{h=1}^n\left(\max_{1\leq j\leq h}2^{\ell_j}\right)
 \prod_{j=1}^n\|w_j\|_{L^\infty_x}.
 \label{eq:det.commutator.one.sided}
\end{align}
\end{enumerate}
\end{cor}
\begin{proof}
    We start setting
\begin{align*}
    K:=2\max\{\overline c,nC_w\}\left(2^N+\max_{1\leq j\leq n}2^{\ell_j}\right).
\end{align*}
To prove \eqref{eq:det.commutator.near.sobolev}, we observe that, by the first support statement in \autoref{lem:det.commutator}, $A_n$ annihilates Fourier modes with frequencies above $K$ and takes value on the subspace spanned by the Fourier modes with frequencies below $K$. We also observe that, recalling the definition of $\mathfrak M_{N,*}$ from \autoref{lem:det.commutator}, for every $s\geq-1$ it holds

\begin{align}\label{eq:estimate_multiplier_laplacian}
 \|(-\Delta)^{s/2}\mathfrak M_{N,*}\Pi_{1,K}\|_{\mathcal L(H)}
 &=\sup_{1\leq|k|<K}|k|^s\min\{1,2^{-N}|k|\}\lesssim_s
 2^{N\min\{s,0\}}K^{\max\{s,0\}}.
 \end{align}
Moreover, under the frequency assumption of the first item, $
 K\lesssim_{n,C_*}2^N.$ Consequently, the factorization $A_n=\mathfrak M_{N,*}
       (\mathfrak M_{N,*}^{-1}A_n\mathfrak M_{N,*}^{-1})
       \mathfrak M_{N,*}$, \eqref{eq:estimate_multiplier_laplacian} and \eqref{eq:det.commutator.weighted} imply
\begin{align*}
 &\|A_n\|_{\mathcal L(\dot{H}^{s_0}_x;\dot{H}^{s_1}_x)}
 \lesssim
 \|(-\Delta)^{s_1/2}\mathfrak M_{N,*}\Pi_{1,K}\|_{\mathcal L(H)}
 \|\mathfrak M_{N,*}^{-1}A_n
                  \mathfrak M_{N,*}^{-1}\|_{\mathcal L(H)}
 \|\Pi_{1,K}\mathfrak M_{N,*}
                  (-\Delta)^{-s_0/2}\|_{\mathcal L(H)}\\
                  & \qquad\lesssim_{n,s_0,s_1,C_*}
2^{-N(2\delta+s_0-s_1)}
 \prod_{h=1}^n\left(\max_{1\leq j\leq h}2^{\ell_j}\right)
 \prod_{j=1}^n\|w_j\|_{L^\infty_x}
\end{align*}
completing the proof of \eqref{eq:det.commutator.near.sobolev}. 
Inequalities \eqref{eq:det.commutator.endpoint}, \eqref{eq:det.commutator.H1} and \eqref{eq:det.commutator.one.sided} follow similarly, using that, by definition,
\begin{align*}
    2^{-N}K=2\max\{\overline c,nC_w\}
       \left(1+2^{-N}\max_{1\leq j\leq n}2^{\ell_j}\right).
\end{align*}
\end{proof}

We next consider iterated commutators whose velocity fields decay exponentially in auxiliary time variables.

\begin{cor}
\label{cor:det.damped.commutators}
Let $\mathfrak M_N$ satisfy the assumptions of \autoref{lem:det.kernel} and fix $n\geq1$, block indices $\ell_1,\ldots,\ell_n$.
For $j\in \{1,\dots,n\}$, let $w_j(\boldsymbol t)$ be measurable families of smooth divergence-free fields satisfying
\begin{align*}
 \supp\widehat w_j(\boldsymbol t)\subset\{|k|\leq C_w2^{\ell_j}\},\qquad
 \|w_j(\boldsymbol t)\|_{L^\infty_x} \leq a_j e^{-c2^{\ell_jr}(t_j+\cdots+t_n)}
\end{align*}
for some $r,c>0$ and $a_1,\ldots,a_n\geq0$ and set
\begin{align*}
     A_0(\boldsymbol t):=\mathfrak M_N,\qquad
 A_h(\boldsymbol t):=[T_{w_h(\boldsymbol t)},A_{h-1}(\boldsymbol t)],\quad 1\leq h\leq n.
\end{align*}
Then, for every $s<1$,
\begin{align}
 &\qquad \int_{(0,\infty)^n}
 \|A_n(\boldsymbol t)\|_{\mathcal L(\dot{H}^s_x;H)}
  \dd\boldsymbol t\lesssim_{n,c,r,s}
 \frac{2^{-N(2\delta+s)}}
 {(1+2^{-N}\max_{1\leq j\leq n}2^{\ell_j})^{1+\min\{s,0\}}}
 \prod_{j=1}^n a_j
 \prod_{h=1}^n\left(\max_{1\leq j\leq h}2^{\ell_j}\right)^{1-r}
 \label{eq:det.damped.one.sided}
\end{align}
and the exponential weights satisfy
\begin{align}
 \int_{(0,\infty)^n}\prod_{j=1}^n
 e^{-c2^{\ell_jr}(t_j+\cdots+t_n)} \dd\boldsymbol t\lesssim_{n,c,r}
 \prod_{h=1}^n\left(\max_{1\leq j\leq h}2^{\ell_j}\right)^{-r}.
 \label{eq:det.time.integration}
\end{align}
\end{cor}

\begin{proof}
We first compute the time integral. Since
\begin{align*}
     \sum_{j=1}^n2^{\ell_jr}(t_j+\cdots+t_n)=\sum_{h=1}^nt_h\sum_{j=1}^h2^{\ell_jr},
\end{align*}
integrating each variable separately gives
\begin{align*}
 \int_{(0,\infty)^n}\prod_{j=1}^n
 e^{-c2^{\ell_jr}(t_j+\cdots+t_n)} \dd\boldsymbol t
 &=\prod_{h=1}^n\int_0^\infty
 e^{-ct_h\sum_{j=1}^h2^{\ell_jr}} \dd t_h
 \\ & =\prod_{h=1}^n
 \left(c\sum_{j=1}^h2^{\ell_jr}\right)^{-1}\leq c^{-n}
 \prod_{h=1}^n
 \left(\max_{1\leq j\leq h}2^{\ell_j}\right)^{-r},
\end{align*}
which proves \eqref{eq:det.time.integration}. Applying \eqref{eq:det.commutator.one.sided} at each $\boldsymbol t$ we obtain, by the assumptions on $w_j(\boldsymbol t)$,
\begin{align*}
 &\int_{(0,\infty)^n}\|A_n(\boldsymbol t)\|_{\mathcal L(\dot{H}^s_x;H)} \dd\boldsymbol t\\
 &\quad\lesssim_{n,s}
 \frac{2^{-N(2\delta+s)}}
 {(1+2^{-N}\max_{1\leq j\leq n}2^{\ell_j})^{1+\min\{s,0\}}}
 \prod_{h=1}^n
 \left(\max_{1\leq j\leq h}2^{\ell_j}\right)
 \prod_{j=1}^n a_j
 \int_{(0,\infty)^n}\prod_{j=1}^n
 e^{-c2^{\ell_jr}(t_j+\cdots+t_n)} \dd\boldsymbol t.
\end{align*}
The integral inequality \eqref{eq:det.time.integration} then implies  \eqref{eq:det.damped.one.sided}.
\end{proof}
The following corollary combines the projected transport estimates of \autoref{lem:det.transport} with the integrated commutator bound of \autoref{cor:det.damped.commutators}.
It controls an additional transport commutator when the extra velocity is bounded through its Littlewood-Paley blocks.
\begin{cor}
\label{lem:det.damped.transport}
Let $w$ be a smooth divergence-free field satisfying $ \|\Delta_\ell w\|_{L^\infty_x}\leq a_0 2^{-\ell\gamma}$ for every $\ell\geq0$ and some  $a_0\geq0$ and $\gamma\neq 0$.
Fix $s<1$ with $s+\gamma>0$ and $K\geq 1$. Then
\begin{equation}
 \|T_w\Pi_{1,K}\|_{\mathcal L(H;\dot{H}^{-s}_x)}\lesssim_{s,\gamma}a_0 K^{1-s-\min\{\gamma,0\}}.
 \label{eq:det.transport.rough}
\end{equation}
Moreover, under the assumptions and with the notation of \autoref{cor:det.damped.commutators}, for every $\theta\in \dot{H}^s_x$,
\begin{align}
 \int_{(0,\infty)^n}
 |\langle\theta,[T_w,A_n(\boldsymbol t)]\theta\rangle|
  \dd\boldsymbol t\lesssim_{n,c,r,s,\gamma}&
 2^{N(1-\min\{\gamma,0\}-2\delta-2s)}
 (1+2^{-N}\max_{1\leq j\leq n}2^{\ell_j})^{2\max\{-s,0\}}\notag\\
 &\qquad\times \prod_{j=0}^n a_j
 \prod_{h=1}^n\left(\max_{1\leq j\leq h}2^{\ell_j}\right)^{1-r}\|\theta\|_{\dot{H}^s_x}^2.
 \label{eq:det.damped.additional.transport}
\end{align}
\end{cor}

\begin{proof}
We start proving \eqref{eq:det.transport.rough}. For every $\theta\in H$, orthogonality of the Fourier shells gives
\begin{align*}
 \|T_{\Delta_\ell w}\Pi_{1,K}\theta\|_{\dot{H}^{-s}_x}^2
 &\lesssim_s\sum_{p\geq0}2^{-2sp}
 \|\Pi_{2^p,2^{p+1}}T_{\Delta_\ell w}\Pi_{1,K}\theta\|_{H}^2.
\end{align*}
To estimate the right hand side, first observe that by incompressibility, \eqref{eq:det.transport.low.output} implies, taking the adjoint of the operator $\Pi_{2^p,2^{p+1}}T_{\Delta_\ell w}\Pi_{1,K}$,  
\begin{align}\label{eq:projected_estimate}
 \|\Pi_{2^p,2^{p+1}}T_{\Delta_\ell w}\Pi_{1,K}\|_{\mathcal L(H)}
 &\lesssim\min\{2^p,K\}\|\Delta_\ell w\|_{L^\infty_x}.
\end{align}
Now fix $C\gg 1$. If $2^\ell\leq CK$, the output of $T_{\Delta_\ell w}\Pi_{1,K}$
has Fourier support below $C'K$, for some $C'$ depending on $C$. Applying the projected estimate \eqref{eq:projected_estimate} and using $\min\{2^p,K\}\leq2^p$ and $s<1$, we obtain
\begin{align*}
 \|T_{\Delta_\ell w}\Pi_{1,K}\theta\|_{\dot{H}^{-s}_x}^2
 &\lesssim_s
 \|\Delta_\ell w\|_{L^\infty_x}^2\|\theta\|_{H}^2\sum_{2^p\leq C'K}2^{2(1-s)p}\\
 &\lesssim_s K^{2(1-s)}\|\Delta_\ell w\|_{L^\infty_x}^2\|\theta\|_{H}^2.
\end{align*}
If $2^\ell>CK$, the output frequencies are comparable to $2^\ell$, so only shells with $|p-\ell|\leq C'$ contribute. Using $\min\{2^p,K\}\leq K$ in \eqref{eq:projected_estimate} gives in this case
\begin{align*}
 \|T_{\Delta_\ell w}\Pi_{1,K}\theta\|_{\dot{H}^{-s}_x}^2
 &\lesssim_s K^2 
 \|\Delta_\ell w\|_{L^\infty_x}^2\|\theta\|_{H}^2\sum_{|p-\ell|\leq C'}2^{-2sp}\\
 &\lesssim_s K^2 2^{-2s\ell}\|\Delta_\ell w\|_{L^\infty_x}^2\|\theta\|_{H}^2.
\end{align*}
Consequently summing over $\ell$, since $\gamma\neq 0$ and $s+\gamma>0$, we obtain
\begin{align*}
 \|T_w\Pi_{1,K}\|_{\mathcal L(H;\dot{H}^{-s}_x)}
 &\leq\sum_{\ell\geq0}
 \|T_{\Delta_\ell w}\Pi_{1,K}\|_{\mathcal L(H;\dot{H}^{-s}_x)}\\
 &\lesssim_s a_0\left(
 K^{1-s}\sum_{2^\ell\leq CK}2^{-\ell\gamma}
 +K\sum_{2^\ell>CK}2^{-\ell(s+\gamma)}\right)\\
 &\lesssim_{s,\gamma}a_0K^{1-s-\min\{\gamma,0\}}.
\end{align*}
For the second estimate, in view of support conclusion of \autoref{lem:det.commutator} fix $K:=2\max\{\overline c,nC_w\}(2^N+\max_{1\leq j\leq n}2^{\ell_j}).$
For smooth $\theta$, self-adjointness and incompressibility give
\begin{align*}
 |\langle\theta,[T_w,A_n]\theta\rangle|
 &=2|\langle\theta,T_wA_n\theta\rangle|\\
 &\leq2\|\theta\|_{\dot{H}^s_x}
 \|T_w\Pi_{1,K}\|_{\mathcal L(H;\dot{H}^{-s}_x)}
 \|A_n\|_{\mathcal L(\dot{H}^s_x;H)}\|\theta\|_{\dot{H}^s_x}.
\end{align*}
The second claim then follows by \eqref{eq:det.transport.rough} and \eqref{eq:det.damped.one.sided}.
\end{proof}
The next lemma gives a bound for the commutators of \autoref{lem:det.commutator} under the additional assumption that the velocity fields have annular Fourier support. 
\begin{lemma}
\label{lem:det.annular.commutator}
Under the assumptions and with the notation of \autoref{lem:det.commutator}, suppose also that, for a fixed $c_w>0$, $\supp\widehat w_j\subset  \{c_w2^{\ell_j}\leq|k|\leq C_w2^{\ell_j}\}$ for every $j\in \{1,\dots,n\}$ such that $\ell_j\geq1$.
Then, for every $s_0<1$, 
\begin{equation}\label{eq:det.commutator.annular.sobolev}
 \|A_n\|_{\mathcal L(\dot{H}^{s_0}_x;\dot{H}^{-s_0}_x)}
 \lesssim_{n,s_0,c_w}
 \frac{2^{-2(\delta+s_0)N}}
 {(1+2^{-N}\max_{1\leq j\leq n}2^{\ell_j})^{1+s_0+\min\{s_0,0\}}} \prod_{h=1}^n\left(\max_{1\leq j\leq h}2^{\ell_j}\right)
 \prod_{j=1}^n\|w_j\|_{L^\infty_x}.
\end{equation}
\end{lemma}

\begin{proof}
We first observe that, in case of  $s_0\leq0$, the claim follows directly from the first support statement in \autoref{lem:det.commutator}, together with \eqref{eq:estimate_multiplier_laplacian} and \eqref{eq:det.commutator.weighted}. We are left to treat the case of $s_0\in (0,1)$. If $\max_{1\leq j\leq n}2^{\ell_j}\leq  2^N$ the claim follows from \eqref{eq:det.commutator.near.sobolev}.
We can therefore assume that $\max_{1\leq j\leq n}2^{\ell_j}>2^N$ and we will focus on this case in the following. To shorten the notation in the following we denote by $C_n:=2(1+\overline c+nC_w)$ and $K_*:=\max\{2,8nC_w/\underline c\}$.

\smallskip
\noindent\emph{Step 1. Weighted bounds for the expansion terms.}
Similarly to the proof of \eqref{eq:det.commutator.weighted} let $j_0$ be the first index satisfying $2^{\ell_{j_0}}\geq2^N/K_*$.
For $j_0>1$, \eqref{eq:det.commutator.weighted}, applied at order $j_0-1$, gives
\begin{align*}
    \|\mathfrak M_{N,*}^{-1}A_{j_0-1}\mathfrak M_{N,*}^{-1}\|_{\mathcal L(H)}
 \lesssim_n 2^{-2\delta N}\prod_{h<j_0}\max_{1\leq j\leq h}2^{\ell_j}
 \prod_{h<j_0}\|w_h\|_{L^\infty_x}.
\end{align*}
The case $j_0=1$ follows directly from the properties of the symbol of $\mathfrak M_N$ for $N>0$. When $N=0$, the mean-zero condition and the fixed upper support of $\mathfrak M_0$ give the same conclusion.
We expand now the commutator, in terms of vector fields with indices after $j_0-1$. Each term of this expansion has, up to a sign, the form
\begin{align*}
     A_{j_0,\boldsymbol{i},\boldsymbol{j}}=T_{w_{i_u}}\cdots T_{w_{i_1}}A_{j_0-1}
                         T_{w_{j_1}}\cdots T_{w_{j_v}},
 \qquad \text{for some }i_1<\cdots<i_u,\quad j_1<\cdots<j_v,
\end{align*}
where the two sets $\{i_1,\dots,i_u\}$ and $\{j_1,\dots,j_v\}$ form a partition of $\{j_0,\ldots,n\}$. 
Consequently, for each $h\geq  j_0$, before the $h$-th transport has been applied, the Fourier support, both to the left and to the right of $A_{j_0-1}$, lies below $C_nq_{h-1},$ where $q_{h}:=2^N+\sum_{i=j_0}^h 2^{\ell_i}$.
Therefore, the elementary relation $q_{h-1}\lesssim_n \max_{1\leq j\leq h-1}2^{\ell_j}$ for $h>j_0$ implies by \eqref{eq:det.weighted.transport}
\begin{align}
 &\|\mathfrak M_{N,*}^{-1}A_{j_0,\boldsymbol{i},\boldsymbol{j}}
                       \mathfrak M_{N,*}^{-1}\|_{\mathcal L(H)}\\ &\leq \|\mathfrak M_{N,*}^{-1}T_{w_{i_u}}\mathfrak M_{N,*}\Pi_{1,C_nq_{i_u-1}}
                       \|_{\mathcal L(H)}\dots  \|\mathfrak M_{N,*}^{-1}A_{j_0-1}
                       \mathfrak M_{N,*}^{-1}\|_{\mathcal L(H)}\dots \|\Pi_{1,C_nq_{j_v-1}}\mathfrak M_{N,*}T_{w_{j_v}}\mathfrak M^{-1}_{N,*}
                       \|_{\mathcal L(H)} \\ 
 &\lesssim_n2^{-2\delta N}
 \prod_{h<j_0}\max_{1\leq j\leq h}2^{\ell_j}\prod_{h=j_0}^nq_{h-1}
 \prod_{h=1}^n\|w_h\|_{L^\infty_x} \label{eq:det.annular.term.product}\\
 &\lesssim_n2^{-2\delta N}\frac{2^N}{\max_{1\leq j\leq n}2^{\ell_j}}
 \prod_{h=1}^n\max_{1\leq j\leq h}2^{\ell_j}\prod_{h=1}^n\|w_h\|_{L^\infty_x}\label{eq:det.annular.term.weighted}
\end{align}

\smallskip
\noindent\emph{Step 2. $\dot{H}^1_x\to \dot{H}^{-1}_x$ estimate and conclusion.}
We prove the estimate separately for each expansion term.
Choose an index $j$ attaining $\max_{1\leq i\leq n}2^{\ell_i}$ and consider the side containing that transport. Without loss of generality we can assume that this is the left side, otherwise we take the adjoint. Also let $h=i_u$ be its outermost index. The purpose of this choice is to estimate the additional factor $(-\Delta)^{-1/2}$ at the output and obtain a gain with respect to the final inequalities of previous step. We first use the elementary estimate 
\begin{align}\label{eq_elementary_input}
    \|(-\Delta)^{-1/2}A_{j_0,\boldsymbol i,\boldsymbol j}(-\Delta)^{-1/2}\|_{\mathcal L(H)}&\leq \|(-\Delta)^{-1/2}A_{j_0,\boldsymbol i,\boldsymbol j}\mathfrak M_{N,*}^{-1}\|_{\mathcal L(H)}\|\mathfrak M_{N,*}(-\Delta)^{-1/2}\|_{\mathcal L(H)}\\ & \leq 2^{-N}\|(-\Delta)^{-1/2}A_{j_0,\boldsymbol i,\boldsymbol j}\mathfrak M_{N,*}^{-1}\|_{\mathcal L(H)}.
\end{align}
We are therefore left to bound $\|(-\Delta)^{-1/2}A_{j_0,\boldsymbol i,\boldsymbol j}\mathfrak M_{N,*}^{-1}\|_{\mathcal L(H)}$. Suppose first that $h=j$ and
\begin{align}\label{eq:condition_input}
    C_nq_{h-1}< \frac{c_w}{2}\max_{1\leq i\leq n}2^{\ell_i}.
\end{align}
Consequently, the input of the outermost transport in $A_{j_0,\boldsymbol i,\boldsymbol j}$ has Fourier support below $C_nq_{h-1}$, whereas the Fourier support of $w_h$ lies above $c_w2^{\ell_h} =c_w\max_{1\leq i\leq n}2^{\ell_i}$.
Consequently, $A_{j_0,\boldsymbol i,\boldsymbol j}$ takes values on Fourier frequencies that satisfy
\begin{align*}
    |k| \geq c_w\max_{1\leq i\leq n }2^{\ell_i}-C_nq_{h-1} >\frac{c_w}{2}\max_{1\leq i\leq n}2^{\ell_i}.
\end{align*}
Combining this observation with \eqref{eq_elementary_input} and \eqref{eq:det.annular.term.weighted}, we obtain
\begin{align*}
 \|(-\Delta)^{-1/2}
 A_{j_0,\boldsymbol i,\boldsymbol j}
 (-\Delta)^{-1/2}\|_{\mathcal L(H)}
 &\lesssim_{c_w}
 \frac{2^{-N}}{\max_{1\leq i\leq n}2^{\ell_i}}
 \|\mathfrak M_{N,*}^{-1}
 A_{j_0,\boldsymbol i,\boldsymbol j}
 \mathfrak M_{N,*}^{-1}\|_{\mathcal L(H)}
 \\
 &\lesssim_{n,c_w}
 \frac{2^{-2\delta N}}
      {(\max_{1\leq i\leq n}2^{\ell_i})^2}
 \prod_{r=1}^n
       \left(\max_{1\leq i\leq r}2^{\ell_i}\right)
 \prod_{r=1}^n\|w_r\|_{L^\infty_x}.
\end{align*}

In the remaining cases, the bound we have on the input of the outermost transport in $A_{j_0,\boldsymbol i,\boldsymbol j}$, $q_{h-1}$, is comparable to the maximal velocity frequency. Indeed, if $h>j$, by definition $q_{h-1}\geq2^{\ell_j}=\max_{1\leq i\leq n}2^{\ell_i}.$ If $h=j$, the failure of \eqref{eq:condition_input} gives the same conclusion up to a fixed constant. Hence, in the remaining cases
\begin{align*}
    q_{h-1}\geq \min\{1,c_w/(2C_n)\}\max_{1\leq i\leq n}2^{\ell_i}.
\end{align*}
Consequently, since by incompressibility
\begin{align}\label{eq:det.annular.outer.transport}
 &\|(-\Delta)^{-1/2}T_{w_h}\mathfrak M_{N,*}\Pi_{1,C_nq_{h-1}}\|_{\mathcal L(H)}
 \lesssim\|w_h\|_{L^\infty_x},
\end{align}
we obtain from \eqref{eq:det.weighted.transport} and \eqref{eq_elementary_input}
\begin{align*}
 \|(-\Delta)^{-1/2}A_{j_0,\boldsymbol i,\boldsymbol j}(-\Delta)^{-1/2}\|_{\mathcal L(H)}
 &\lesssim_n 2^{-2\delta N-N}
 \prod_{r<j_0}\left(\max_{1\leq i\leq r}2^{\ell_i}\right)
 \prod_{\substack{j_0\leq r\leq n\\r\neq h}}q_{r-1}
 \prod_{r=1}^n\|w_r\|_{L^\infty_x}\\
 &\quad\lesssim_n
 \frac{2^{-2\delta N}}
      {q_{h-1}\max_{1\leq i\leq n}2^{\ell_i}}
 \prod_{r=1}^n\left(\max_{1\leq i\leq r}2^{\ell_i}\right)
 \prod_{r=1}^n\|w_r\|_{L^\infty_x}\\
 &\quad\lesssim_{n,c_w}
 \frac{2^{-2\delta N}}{(\max_{1\leq i\leq n}2^{\ell_i})^2}
 \prod_{r=1}^n\left(\max_{1\leq i\leq r}2^{\ell_i}\right)
 \prod_{r=1}^n\|w_r\|_{L^\infty_x}.
\end{align*}
Both cases therefore give the same estimate. Hence, summing the finitely many terms yields
\begin{align}\label{eq:det.annular.endpoint}
 \|A_n\|_{\mathcal L(\dot{H}^1_x;\dot{H}^{-1}_x)}
 &\lesssim_{n,c_w}
 \frac{2^{-2\delta N}}{(\max_{1\leq i\leq n}2^{\ell_i})^2}
 \prod_{r=1}^n\left(\max_{1\leq i\leq r}2^{\ell_i}\right)
 \prod_{r=1}^n\|w_r\|_{L^\infty_x}.
\end{align}
Interpolating between  \eqref{eq:det.annular.endpoint} and  \eqref{eq:det.commutator.uniform} we obtain 
\begin{align*}
 &\|A_n\|_{\mathcal L(\dot{H}^{s_0}_x;\dot{H}^{-s_0}_x)}
 \lesssim_{n,s_0,c_w}
 2^{N(1-2\delta-s_0)}
 (\max_{1\leq j\leq n}2^{\ell_j})^{-1-s_0}
 \prod_{h=1}^n\max_{1\leq j\leq h}2^{\ell_j}
 \prod_{j=1}^n\|w_j\|_{L^\infty_x}.
\end{align*}
Since $\max_{1\leq j\leq n}2^{\ell_j}>2^N$, inequality
\eqref{eq:det.commutator.annular.sobolev} follows.

\end{proof}

The following specialization of \autoref{lem:det.annular.commutator} treats a trigonometric mode occurring twice in the same commutator, as needed for the Gaussian contractions in \autoref{cl:remainder-completion}.
\begin{cor}
\label{cor:det.repeated.mode}
Let $\mathfrak M_N$ satisfy the assumptions of \autoref{lem:det.kernel}. Fix $n\geq1$, $\hat{j}\in\{1,\ldots,n\}$ and $\ell_1,\ldots,\ell_n\in \NN$. For $j\ne \hat{j}$, let $w_j$ be smooth divergence-free fields with $\supp\widehat w_j\subset\{|k|\leq C_w2^{\ell_j}\}$ and for every $i\in\mathcal I$ define
\begin{align*}
 w_j^{\,i}&:=
 \begin{cases}
 w_j,&j\ne \hat{j},\\
 \Delta_{\ell_{\hat{j}}}\sigma_i,&j=\hat{j},
 \end{cases}\qquad
 A_i^{(\hat{j})}:=[\mathcal T_i,
 [T_{w_n^{\,i}},[\cdots,[T_{w_1^{i}},\mathfrak M_N]]\cdots].
\end{align*}
 If for every $j\neq\hat j$ with $\ell_j\geq1$, $\supp\widehat w_j\subset  \{c_w2^{\ell_j}\leq|k|\leq C_w2^{\ell_j}\}$ for some $c_w>0$, then for every $s_0<1$ and  $(d_i)_{i\in\mathcal I}\in \ell^\infty(\mathcal{I})$ it holds
\begin{multline}
 \left\|\sum_{i\in\mathcal I}d_iA_i^{(\hat j)}
           \right\|_{\mathcal L(\dot{H}^{s_0}_x;\dot{H}^{-s_0}_x)}\\
 \lesssim_{n,s_0,c_w}
 \frac{
 2^{-2N(\delta+s_0)}
 \max_{1\leq j\leq n}2^{\ell_j}}
 {(1+2^{-N}\max_{1\leq j\leq n}2^{\ell_j})^{
       1+s_0+\min\{s_0,0\}}}
 \prod_{h=1}^n
       \left(\max_{1\leq j\leq h}2^{\ell_j}\right)
 \prod_{j\neq\hat j}\|w_j\|_{L^\infty_x}
 \sum_{i\in\mathcal I_{\ell_{\hat j}}}|d_i|.
 \label{eq:det.repeated.annular}
 \end{multline}

\end{cor}

\begin{proof}
If $\Delta_{\ell_{\hat j}}\sigma_i=0$, then $A_i^{(\hat j)}=0$.
Otherwise, since $\sigma_i$ is a trigonometric mode, 
\begin{align*}
    \supp\widehat\sigma_i\subset\{|k|\leq C_w2^{\ell_{\hat j}}\},
 \qquad
 \|\sigma_i\|_{L^\infty_x}
 +\|\Delta_{\ell_{\hat j}}\sigma_i\|_{L^\infty_x}\lesssim1.
\end{align*} 
We also observe that, if $\ell_{\hat j}\geq1$ and $\Delta_{\ell_{\hat j}}\sigma_i\neq0$, the support of the Littlewood-Paley multiplier and \eqref{eq:definition.annuli} imply
\begin{align*}
    \supp\widehat\sigma_i\cup
 \supp\widehat{\Delta_{\ell_{\hat j}}\sigma_i}
 \subset \{2^{\ell_{\hat j}-2}\leq|k|
                       \leq C_w2^{\ell_{\hat j}}\}.
\end{align*}
Thus the $n+1$ fields satisfy the assumptions of \autoref{lem:det.annular.commutator}, with block indices $\ell_1,\ldots,\ell_n,\ell_{\hat j}$ and lower support constant $\min\{c_w,1/4\}$.
Applying \eqref{eq:det.commutator.annular.sobolev} and summing, then proves \eqref{eq:det.repeated.annular}.
\end{proof}

\bibliography{biblio}{}

@article {GaKoMa27+,
    AUTHOR = {Galeati, Lucio and Kotitsas, Sotirios and Maurelli, Mario},
     TITLE = {T{he Kraichnan and Kasantzev--Kraichnan models on the torus} (in preparation)},
}

@book{Krengel1985,
  author    = {Krengel, Ulrich},
  title     = {Ergodic Theorems},
  series    = {De Gruyter Studies in Mathematics},
  volume    = {6},
  publisher = {Walter de Gruyter},
  address   = {Berlin and New York},
  year      = {1985},
  note      = {With a supplement by Antoine Brunel}
}

@book{Lions1961,
  author    = {Lions, Jacques-Louis},
  title     = {{\'E}quations diff{\'e}rentielles op{\'e}rationnelles et probl{\`e}mes aux limites},
  series    = {Grundlehren der mathematischen Wissenschaften},
  volume    = {111},
  publisher = {Springer-Verlag},
  address   = {Berlin, Heidelberg},
  year      = {1961},
  doi       = {10.1007/978-3-662-25839-2}
}

@article{bianchi2021linear,
  title={L{inear Stochastic Dyadic Model}},
  author={Bianchi, Luigi Amedeo and Morandin, Francesco},
  journal={Journal of Statistical Physics},
  volume={183},
  number={2},
  pages={20},
  year={2021},
  publisher={Springer}
}

@article{BuSzWu26,
  author        = {Burczak, Jan and Sz{\'e}kelyhidi, Jr., L{\'a}szl{\'o} and Wu, Bian},
  title         = {Scalar Anomalous Dissipation and Optimal Regularity via Iterated Homogenization},
  year          = {2026},
  journal       = {arXiv 2604.13912},
  primaryClass  = {math.AP},
  note          = {arXiv:2604.13912}
}

@article {HoPaZhZh25,
    AUTHOR = {Hofmanov\'a, Martina and Pappalettera, Umberto and Zhu,
              Rongcahn and Zhu, Xiangchan},
     TITLE = {Anomalous and total dissipation due to advection by solutions
              of randomly forced {N}avier-{S}tokes equations},
   JOURNAL = {Ann. Appl. Probab.},
  FJOURNAL = {The Annals of Applied Probability},
    VOLUME = {35},
      YEAR = {2025},
    NUMBER = {5},
     PAGES = {3119--3149},
      ISSN = {1050-5164,2168-8737},
   MRCLASS = {60H15 (35B40 35Q30 76F25)},
  MRNUMBER = {4975044},
MRREVIEWER = {Martin\ Ondrej\'at},
       DOI = {10.1214/25-aap2168},
       URL = {https://doi.org/10.1214/25-aap2168},
}

@article {JiaLuo2026,
    AUTHOR = {Jiao, Shuaijie and Luo, Dejun},
     TITLE = {Strong uniqueness by {K}raichnan transport noise for the 2{D}
              {B}oussinesq equations with zero viscosity},
  JOURNAL = {Mathematische Annalen},
    VOLUME = {396},
      YEAR = {2026},
    NUMBER = {1},
     PAGES = {Paper No. 16},
       DOI = {10.1007/s00208-026-03555-w},
}

@article {JiaLuo2025,
    AUTHOR = {Jiao, Shuaijie and Luo, Dejun},
     TITLE = {On the pathwise uniqueness of stochastic 2{D} {E}uler equations with {K}raichnan noise and {$L^p$}-data},
  JOURNAL = {Journal of Mathematical Fluid Mechanics},
    VOLUME = {27},
      YEAR = {2025},
    NUMBER = {3},
     PAGES = {Paper No. 38, 9},
       DOI = {10.1007/s00021-025-00943-1},
}

@article{LuTa26,
      title={Anomalous regularity and scaling limit by rough transport noise for stochastic 2D fluid models on the torus}, 
      author={Dejun Luo and Bin Tang},
      year={2026},
      journal={arXiv:2611.12003},
}

@article{CrLuPa25,
  title={Zero-noise {selection and Large Deviations in $ L^{\infty}_t L^p_x$  for the stochastic transport equation beyond DiPerna-Lions}},
  author={Crippa, Gianluca and Luongo, Eliseo and Pappalettera, Umberto},
  journal={arXiv:2506.06947},
  year={2025}
}

@article{maurelli2026,
      title={P{article separation in a time-correlated Gaussian velocity field: a numerical study}}, 
      author={Mario Maurelli and Silvia Morlacchi},
      journal={arXiv:2611.28147},
      year={2026}
}

@article{drivas2024statistical,
  title={Statistical determinism in non-{L}ipschitz dynamical systems},
  author={Drivas, Theodore D and Mailybaev, Alexei A and Raibekas, Artem},
  journal={Ergodic Theory and Dynamical Systems},
  volume={44},
  number={7},
  pages={1856--1884},
  year={2024},
  publisher={Cambridge University Press}
}

@article{shraiman2000scalar,
  title={Scalar turbulence},
  author={Shraiman, Boris I and Siggia, Eric D},
  journal={Nature},
  volume={405},
  number={6787},
  pages={639--646},
  year={2000},
  publisher={Nature Publishing Group UK, London}
}

@article{bernard1998slow,
  title={Slow modes in passive advection},
  author={Bernard, Denis and Gawedzki, Krzysztof and Kupiainen, Antti},
  journal={Journal of Statistical Physics},
  volume={90},
  number={3},
  pages={519--569},
  year={1998},
  publisher={Springer}
}

@article{mailybaev2026renormalization,
  title={Renormalization-group perspective on spontaneous stochasticity},
  author={Mailybaev, Alexei A and Moriconi, Luca},
  journal={arXiv preprint arXiv:2602.24221},
  year={2026}
}

@article{chaves2003lagrangian,
  title={Lagrangian dispersion in {G}aussian self-similar velocity ensembles},
  author={Chaves, Marta and Gawedzki, Krzysztof and Horvai, Peter and Kupiainen, Antti and Vergassola, Massimo},
  journal={Journal of statistical physics},
  volume={113},
  number={5},
  pages={643--692},
  year={2003},
  publisher={Springer}
}

@article{gawedzki1995anomalous,
  title={Anomalous scaling of the passive scalar},
  author={Gawedzki, Krzysztof and Kupiainen, Antti},
  journal={Physical review letters},
  volume={75},
  number={21},
  pages={3834},
  year={1995},
  publisher={APS}
}

@article{kraichnan1994anomalous,
  title={Anomalous scaling of a randomly advected passive scalar},
  author={Kraichnan, Robert H},
  journal={Physical review letters},
  volume={72},
  number={7},
  pages={1016},
  year={1994},
  publisher={APS}
}

@article{seregin2012divergence,
  title={On divergence-free drifts},
  author={Seregin, Gregory and Silvestre, Luis and {\v{S}}ver{\'a}k, Vladim{\'\i}r and Zlato{\v{s}}, Andrej},
  journal={Journal of Differential Equations},
  volume={252},
  number={1},
  pages={505--540},
  year={2012},
  publisher={Elsevier}
}

@book{kallenberg1997foundations,
AUTHOR = {Kallenberg, Olav},
     TITLE = {Foundations of modern probability},
    SERIES = {Probability Theory and Stochastic Modelling},
    VOLUME = {99},
   EDITION = {Third},
 PUBLISHER = {Springer, Cham},
      YEAR = {[2021] \copyright 2021},
     PAGES = {xii+946},
      ISBN = {978-3-030-61871-1; 978-3-030-61870-4},
   MRCLASS = {60-01 (60A10 60G05)},
  MRNUMBER = {4226142},
MRREVIEWER = {Myron\ Hlynka},
       DOI = {10.1007/978-3-030-61871-1},
       URL = {https://doi.org/10.1007/978-3-030-61871-1},
}

@book{katznelson1968introduction,
  title={An introduction to harmonic analysis},
  author={Katznelson, Yitzhak},
  year={1968},
  publisher={Wiley, New York, London, Sydney Toronto}
}

@article{Veretennikov1981,
  author = {Veretennikov, Alexander Ju},
  title = {On strong solutions and explicit formulas for solutions
           of stochastic integral equations},
  journal = {Mathematics of the USSR-Sbornik},
  volume = {39},
  number = {3},
  pages = {387--403},
  year = {1981},
  doi = {10.1070/SM1981v039n03ABEH001522}
}

@article{delarue2014transition,
  title={The transition point in the zero noise limit for a 1{D} {P}eano example},
  author={Delarue, Fran{\c{c}}ois and Flandoli, Franco},
  journal={Discrete and Continuous Dynamical Systems-Series A},
  volume={34},
  pages={4071--4084},
  year={2014}
}

@article{GyongyKrylov1996,
  author = {Gy{\"o}ngy, Istv{\'a}n and Krylov, Nicolai},
  title = {Existence of strong solutions for {It\^o}'s stochastic equations
           via approximations},
  journal = {Probability Theory and Related Fields},
  volume = {105},
  number = {2},
  pages = {143--158},
  year = {1996},
  doi = {10.1007/BF01203833}
}

@article{richardson26,
  title={Atmospheric diffusion shown on a distance-neighbour graph},
  author={Richardson, Lewis Fry},
  journal={Proceedings of the royal society of London. Series A, containing papers of a mathematical and physical character},
  volume={110},
  number={756},
  pages={709--737},
  year={1926},
  publisher={The Royal Society London}
}

@article{ThTh04,
  author  = {Thang, Dang Hung and Thinh, Nguyen},
  title   = {Random bounded operators and their extension},
  journal = {Kyushu Journal of Mathematics},
  volume  = {58},
  number  = {2},
  pages   = {257--276},
  year    = {2004},
  doi     = {10.2206/kyushujm.58.257}
}

@article{DrElIyJe22,
  author  = {Drivas, Theodore D. and Elgindi, Tarek M.
             and Iyer, Gautam and Jeong, In-Jee},
  title   = {Anomalous Dissipation in Passive Scalar Transport},
  journal = {Archive for Rational Mechanics and Analysis},
  volume  = {243},
  pages   = {1151--1180},
  year    = {2022},
  doi     = {10.1007/s00205-021-01736-2}
}

@article{CoCrSo23,
  author  = {Colombo, Maria and Crippa, Gianluca
             and Sorella, Massimo},
  title   = {Anomalous Dissipation and Lack of Selection in the
             {Obukhov--Corrsin} Theory of Scalar Turbulence},
  journal = {Annals of PDE},
  volume  = {9},
  eid     = {21},
  year    = {2023},
  doi     = {10.1007/s40818-023-00162-9}}

@article{GaGrMa26,
  author = {Galeati, Lucio and Grotto, Francesco and Maurelli, Mario},
  title = {Anomalous regularization in {Kraichnan}'s passive scalar model},
  journal = {Probability Theory and Related Fields},
  year = {2026},
  doi = {10.1007/s00440-026-01496-8},
  eprint = {2407.16668},
  archivePrefix = {arXiv}
}

@misc{Rowan25OC,
  author = {Rowan, Keefer},
  title = {The {Obukhov--Corrsin} spectrum of passive scalar turbulence
           through anomalous regularization},
  year = {2025},
  eprint = {2512.02853},
  archivePrefix = {arXiv},
  primaryClass = {math.AP}
}

@book{brezis2011functional,
  author    = {Brezis, Haim},
  title     = {Functional Analysis, Sobolev Spaces and Partial Differential Equations},
  series    = {Universitext},
  publisher = {Springer},
  address   = {New York},
  year      = {2011},
  doi       = {10.1007/978-0-387-70914-7},
  isbn      = {978-0-387-70913-0}
}

@article{wang2026space,
  title={Space-time correlations of passive scalars in colored-noise flows},
  author={Wang, Long and He, Guowei},
  journal={arXiv preprint arXiv:2604.07052},
  year={2026}
}

@article{arendt2014invariance,
  title={Invariance of convex sets for non-autonomous evolution equations governed by forms},
  author={Arendt, Wolfgang and Dier, Dominik and Ouhabaz, El Maati},
  journal={Journal of the London Mathematical Society},
  volume={89},
  number={3},
  pages={903--916},
  year={2014},
  publisher={Oxford University Press}
}

@article{le2002integration,
  title={Integration of {B}rownian vector fields},
  author={Le Jan, Yves and Raimond, Olivier},
  journal={the Annals of Probability},
  volume={30},
  number={2},
  pages={826--873},
  year={2002},
  publisher={Institute of Mathematical Statistics}
}

@inproceedings{shaposhnikov2022pathwise,
  title={Pathwise vs. path-by-path uniqueness},
  author={Shaposhnikov, Alexander and Wresch, Lukas},
  booktitle={Annales de l'Institut Henri Poincare (B) Probabilites et statistiques},
  volume={58},
  number={3},
  pages={1640--1649},
  year={2022},
  organization={Institut Henri Poincar{\'e}}
}

@article{falkovich2001particles,
  title={Particles and fields in fluid turbulence},
  author={Falkovich, Gregory and Gawedzki, K and Vergassola, Massimo},
  journal={Reviews of modern Physics},
  volume={73},
  number={4},
  pages={913},
  year={2001},
  publisher={APS}
}

@article{bagnara2026regularity,
  title={Regularity thresholds for anomalous dissipation and related phenomena in passive scalars},
  author={Bagnara, Marco and Boutros, Daniel W and De Lellis, Camillo and Mayboroda, Svitlana},
  journal={arXiv preprint arXiv:2603.11466},
  year={2026}
}

@article{chertkov1996nonuniversality,
  title={Nonuniversality of the scaling exponents of a passive scalar convected by a random flow},
  author={Chertkov, M and Falkovich, Gregory and Lebedev, V},
  journal={Physical review letters},
  volume={76},
  number={20},
  pages={3707},
  year={1996},
  publisher={APS}
}

@incollection{papanicolaou1977martingale,
  author    = {Papanicolaou, George C and Stroock, Daniel W and
               Varadhan, Srinivasa R. S.},
  title     = {Martingale Approach to Some Limit Theorems},
  booktitle = {Duke Turbulence Conference},
  editor    = {Chow, Pao-Liu},
  series    = {Duke University Mathematics Series},
  volume    = {III},
  publisher = {Duke University},
  address   = {Durham, NC},
  year      = {1977}
}

@article{e2000generalized,
  author = {E, Weinan and Vanden-Eijnden, Eric},
  title = {G{eneralized Flows, Intrinsic Stochasticity, and Turbulent Transport}},
  journal = {Proceedings of the National Academy of Sciences},
  volume = {97},
  number = {15},
  pages = {8200--8205},
  year = {2000},
  doi = {10.1073/pnas.97.15.8200},
  url = {https://arxiv.org/abs/nlin/0003028}
}

@article{taylor1935statistical,
  title={Statistical theory of turbulence},
  author={Taylor, Geoffrey Ingram},
  journal={Proceedings of the Royal Society of London. Series A-Mathematical and Physical Sciences},
  volume={151},
  number={873},
  pages={421--444},
  year={1935},
  publisher={The Royal Society, London}
}

@article{majdaKramer1999,
  author = {Majda, Andrew J and Kramer, Peter R},
  title = {S{implified Models for Turbulent Diffusion: Theory, Numerical Modelling, and Physical Phenomena}},
  journal={Physics reports},
  volume={314},
  number={4-5},
  pages={237--574},
  year={1999},
  publisher={Elsevier}
}

@article{oboukhov1949structure,
  title={Structure of the temperature field in turbulent flows},
  author={Oboukhov, AM},
  journal={Isv. Geogr. Geophys. Ser.},
  volume={13},
  pages={58--69},
  year={1949}
}

@article{corrsin1951spectrum,
  title={On the spectrum of isotropic temperature fluctuations in an isotropic turbulence},
  author={Corrsin, Stanley},
  journal={Journal of Applied Physics},
  volume={22},
  number={4},
  pages={469--473},
  year={1951},
  publisher={American Institute of Physics}
}

@article{galeati2026anomalous,
  title={A{nomalous properties of 2D active scalars perturbed by rough transport noise}},
  author={Galeati, Lucio and Luongo, Eliseo and Pappalettera, Umberto},
  journal={arXiv preprint arXiv:2609.25897},
  year={2026}
}

@article{kolmogorov1941local,
  title={The local structure of turbulence in incompressible viscous fluid for very large {R}eynolds},
  author={Kolmogorov, Andrey Nikolaevich},
  journal={Numbers. In Dokl. Akad. Nauk SSSR},
  volume={30},
  pages={301},
  year={1941}
}

@book{kushner1984approximation,
  title={Approximation and weak convergence methods for random processes, with applications to stochastic systems theory},
  author={Kushner, Harold Joseph},
  volume={6},
  year={1984},
  publisher={MIT press}
}

@book {Grafakos,
    AUTHOR = {Grafakos, Loukas},
     TITLE = {Modern {F}ourier analysis},
    SERIES = {Graduate Texts in Mathematics},
    VOLUME = {250},
   EDITION = {Third},
 PUBLISHER = {Springer, New York},
      YEAR = {2014},
     PAGES = {xvi+624},
      ISBN = {978-1-4939-1229-2; 978-1-4939-1230-8},
   MRCLASS = {42-01 (42Bxx)},
  MRNUMBER = {3243741},
MRREVIEWER = {Atanas\ G.\ Stefanov},
       DOI = {10.1007/978-1-4939-1230-8},
       URL = {https://doi.org/10.1007/978-1-4939-1230-8},
}

@article{colombo2026effective,
  title={Effective {L}agrangian regularity and the uniqueness threshold for random {H}\" older velocity fields},
  author={Colombo, Maria and Hess-Childs, Elias and Rowan, Keefer},
  journal={arXiv preprint arXiv:2608.05931},
  year={2026}
}

@article{anzeletti2024comparison,
  title={Comparison of classical and path-by-path solutions to SDEs},
  author={Anzeletti, Lukas},
  journal={Stochastics and Dynamics},
  volume={24},
  number={07},
  pages={2450049},
  year={2024},
  publisher={World Scientific}
}

@article {DebPap2026,
    AUTHOR = {Debussche, Arnaud and Pappalettera, Umberto},
     TITLE = {Second order perturbation theory of two-scale systems in fluid
              dynamics},
  JOURNAL = {Journal of the European Mathematical Society (JEMS)},
    VOLUME = {28},
      YEAR = {2026},
    NUMBER = {4},
     PAGES = {1533--1595},
       DOI = {10.4171/jems/1501},
}

@article{hess2025turbulent,
  title={Turbulent and intermittent phenomena in a universal total anomalous dissipator},
  author={Hess-Childs, Elias and Rowan, Keefer},
  journal={arXiv preprint arXiv:2508.00115},
  year={2025}
}

@article{drivas2017lagrangian,
  title={A Lagrangian fluctuation--dissipation relation for scalar turbulence. Part {I}. {F}lows with no bounding walls},
  author={Drivas, Theodore D and Eyink, Gregory L},
  journal={Journal of Fluid Mechanics},
  volume={829},
  pages={153--189},
  year={2017},
  publisher={Cambridge University Press}
}

@article{drivas2025anomalous,
  title={Anomalous dissipation and regularization in isotropic {G}aussian turbulence},
  author={Drivas, Theodore D and Galeati, Lucio and Pappalettera, Umberto},
  journal={arXiv preprint arXiv:2509.10211},
  year={2025}
}

@article{bogachev2018ou,
  title={Ornstein--{U}hlenbeck operators and semigroups},
  author={Bogachev, Vladimir Igorevich},
  journal={Russian Mathematical Surveys},
  volume={73},
  number={2},
  pages={191--260},
  year={2018},
  publisher={London Mathematical Society, Turpion Ltd and the Russian Academy of Sciences}
}

@book{janson1997gaussian,
  title={Gaussian {H}ilbert spaces},
  author={Janson, Svante},
  number={129},
  year={1997},
  publisher={Cambridge university press}
}

@article{antonov1999anomalous,
  title={Anomalous scaling regimes of a passive scalar advected by the synthetic velocity field},
  author={Antonov, NV},
  journal={Physical Review E},
  volume={60},
  number={6},
  pages={6691},
  year={1999},
  publisher={APS}
}

@book{bahouri2011fourier,
  title={Fourier analysis and nonlinear partial differential equations},
  author={Bahouri, Hajer and Chemin, Jean-Yves and Danchin, Rapha{\"e}l},
  volume={343},
  year={2011},
  publisher={Springer}
}

@article{adzhemyan2002anomalous,
  title={Anomalous scaling of a passive scalar advected by the turbulent velocity field with finite correlation time: {T}wo-loop approximation},
  author={Adzhemyan, L Ts and Antonov, NV and Honkonen, J},
  journal={Physical Review E},
  volume={66},
  number={3},
  pages={036313},
  year={2002},
  publisher={APS}
}

@article{rowan2024anomalous,
  title = {O{n anomalous diffusion in the Kraichnan model and correlated-in-time variants}},
  author = {Rowan, Keefer},
  journal = {Archive for Rational Mechanics and Analysis},
  volume = {248},
  number = {5},
  pages = {93},
  year = {2024},
  publisher = {Springer},
}

@article{eyink2013suppression,
  title={Suppression of particle dispersion by sweeping effects in synthetic turbulence},
  author={Eyink, Gregory L and Benveniste, Damien},
  journal={Physical Review E—Statistical, Nonlinear, and Soft Matter Physics},
  volume={87},
  number={2},
  pages={023011},
  year={2013},
  publisher={APS}
}

@article{fannjiang2003invariance,
  title={Invariance principle for inertial-scale behavior of scalar fields in {K}olmogorov-type turbulence},
  author={Fannjiang, Albert C},
  journal={Physica D: Nonlinear Phenomena},
  volume={179},
  number={3-4},
  pages={161--182},
  year={2003},
  publisher={Elsevier}
}

@article{fannjiang2004convergence,
  title={C{onvergence of passive scalar fields in Ornstein--Uhlenbeck flows to Kraichnan's model}},
  author={Fannjiang, Albert C},
  journal={Journal of statistical physics},
  volume={114},
  number={1},
  pages={115--135},
  year={2004},
  publisher={Springer}
}

@article{komorowski2004transport,
  title={Transport of a passive tracer by an irregular velocity field},
  author={Komorowski, Tomasz and Peszat, Szymon},
  journal={Journal of statistical physics},
  volume={115},
  number={5},
  pages={1361--1388},
  year={2004},
  publisher={Springer}
}

@article{jimenez2026eddies,
  title={Eddies that ride the flow: a model of turbulence with {R}ichardson dispersion and anomalous dissipation},
  author={Jimenez, Raul and Mayboroda, Svitlana and De Lellis, Camillo and Spergel, David N and Engelstein, Max},
  journal={arXiv preprint arXiv:2611.07121},
  year={2026}
}

@article{fefferman2026richardson,
  title={Richardson dispersion and anomalous dissipation for the random velocity model with controlled sweeping},
  author={Fefferman, Charles and Mayboroda, Svitlana},
  journal={arXiv preprint arXiv:2611.07694},
  year={2026}
}

@article{de2026obukhov,
  title={An {Obukhov-Corrsin-Yaglom} law for a kinematic model of turbulence},
  author={De Lellis, Camillo},
  journal={arXiv preprint arXiv:2611.07076},
  year={2026}
}

@book{flandoli2011random,
  title = {Random {P}erturbation of {PDE}s and {F}luid {D}ynamic {M}odels: {\'E}cole d’{\'e}t{\'e} de {P}robabilit{\'e}s de {S}aint-{F}lour {XL}--2010},
  author = {Flandoli, Franco},
  volume = {2015},
  year = {2011},
  publisher = {Springer Science \& Business Media},
}

@article{simon1986compact,
  title = {Compact sets in the space ${L^p (0, T; B)}$},
  author = {Simon, Jacques},
  journal = {Annali di Matematica pura ed applicata},
  volume = {146},
  pages = {65--96},
  year = {1986},
  publisher = {Springer},
}

@book{flandoli_stochastic_2023,
  title = {Stochastic {Partial} {Differential} {Equations} in {Fluid} {Mechanics}},
  author = {Flandoli, Franco and Luongo, Eliseo},
  series = {Lecture {Notes} in {Mathematics}},
  volume = {2330},
  publisher = {Springer},
  year = {2023},
}

@article{Kr68,
  author = {Kraichnan, Robert H.},
  title = {{Small‐Scale Structure of a Scalar Field Convected by Turbulence}},
  journal = {The Physics of Fluids},
  volume = {11},
  number = {5},
  pages = {945-953},
  year = {1968},
}

@article{LeJRai2004,
  author = {Yves Le Jan and Olivier Raimond},
  title = {{Flows, coalescence and noise}},
  volume = {32},
  journal = {The Annals of Probability},
  number = {2},
  publisher = {Institute of Mathematical Statistics},
  pages = {1247 -- 1315},
  year = {2004},
  doi = {10.1214/009117904000000207},
  url = {https://doi.org/10.1214/009117904000000207},
}

@article{CoMa23,
  title = {E{xistence and uniqueness by Kraichnan noise for 2D Euler equations with unbounded vorticity}},
  author = {Coghi, Michele and Maurelli, Mario},
  journal = {Nonlinearity},
  volume = {39},
  number = {5},
  pages = {055003},
  year = {2026},
  publisher = {IOP Publishing},
}

@article{bagnara2024anomalous,
  title = {{Anomalous Regularization in Kazantsev-Kraichnan Model}},
  author = {Bagnara, Marco and Grotto, Francesco and Maurelli, Mario},
  journal = {arXiv preprint arXiv:2411.09482},
  year = {2024},
}

@article{ElLi23+,
  title = {Norm Growth, Non-uniqueness, and Anomalous Dissipation in Passive Scalars},
  author = {Tarek M. Elgindi and Kyle Liss},
  year = {2023},
  journal = {arXiv 2309.08576},
}

@article{ArVi23+,
  title = {Anomalous diffusion by fractal homogenization},
  author = {Scott Armstrong and Vlad Vicol},
  year = {2023},
  journal = {arXiv 2305.05048},
}

@article{BuSzWu23+,
  title = {Anomalous dissipation and {E}uler flows},
  author = {Burczak, Jan and Székelyhidi, Jr., László and Wu, Bian},
  year = {2023},
  journal = {arXiv 2310.02934},
}

@article{JoSo24+,
  title={Anomalous dissipation via spontaneous stochasticity with a two-dimensional autonomous velocity field},
  author={Johansson, Carl Johan Peter and Sorella, Massimo},
  journal={Duke Mathematical Journal},
  volume={175},
  number={11},
  pages={1957--2024},
  year={2026},
  publisher={Duke University Press}
}
\bibliographystyle{alpha}

\end{document}